\documentclass[11pt]{article}
\AtBeginDocument{%
	\setlength{\abovedisplayskip}{7pt plus 2pt minus 2pt}%
	\setlength{\belowdisplayskip}{7pt plus 2pt minus 2pt}%
	\setlength{\abovedisplayshortskip}{0pt plus 2pt}%
	\setlength{\belowdisplayshortskip}{4pt plus 2pt minus 1pt}%
}
\usepackage[T1]{fontenc}
\usepackage{lmodern}
\usepackage[a4paper,left=20mm,right=20mm,top=30mm,bottom=32mm]{geometry}

\usepackage{amsmath,amssymb,amsthm,mathrsfs,xcolor,hyperref}
\usepackage{longtable,array}
\usepackage{graphicx}
\definecolor{revisiongreen}{RGB}{0,115,45}
\definecolor{vaddcolor}{RGB}{255,0,0}
\definecolor{vcorrcolor}{RGB}{0,0,255}
\newcommand{\blackcopy}{\definecolor{revisiongreen}{RGB}{0,0,0}\definecolor{vaddcolor}{RGB}{0,0,0}\definecolor{vcorrcolor}{RGB}{0,0,0}}
\blackcopy
\definecolor{newgreen}{RGB}{0,140,50}

\colorlet{newgreen}{black}
\colorlet{blue}{black}
\colorlet{magenta}{black}
\colorlet{olive}{black}
\colorlet{gray}{black}

\hypersetup{colorlinks=true,linkcolor=revisiongreen,citecolor=revisiongreen,urlcolor=revisiongreen,pdftitle={Variational Eigenvalue Bounds and Parameter Limits for the Fractional Logarithmic p-Laplacian}}
\newtheorem{theorem}{Theorem}[section]
\newtheorem{proposition}[theorem]{Proposition}
\newtheorem{corollary}[theorem]{Corollary}
\newtheorem{lemma}[theorem]{Lemma}
\newtheorem{remark}[theorem]{Remark}
\newtheorem{definition}[theorem]{Definition}
\numberwithin{equation}{section}
\newenvironment{rev}{\begingroup\color{revisiongreen}}{\endgroup}
\newenvironment{vadd}{\begingroup\color{vaddcolor}}{\endgroup}
\newcommand{\vnewt}[1]{{\color{vaddcolor}#1}}
\newcommand{\vcorr}[1]{{\color{vcorrcolor}#1}}
\newcommand{\R}{\mathbb R}
\newcommand{\E}{E_p}
\newcommand{\norm}[1]{\left\|#1\right\|}
\newcommand{\sph}{\mathbb S^{N-1}}
\newcommand{\Fsp}{F_{s,p}}

\allowdisplaybreaks[1]
\begin{document}
\begin{center}
{\Large\bfseries Variational Eigenvalue Bounds and Parameter Limits\\[4pt]
for the Fractional Logarithmic $p$-Laplacian}\\[14pt]
{\large Maha Daoud}\\[2pt]
{Univ. Bordeaux, IMB, UMR 5251, IHU Liryc, F-33400 Talence, France\\
 CARMEN Team, Inria Bordeaux, F-33400 Talence, France\\
email: mahaadaoud@gmail.com}\\[8pt]
{\large Hichem Hajaiej}\\[2pt]
{Department of Mathematics, California State University Los Angeles, Los Angeles, CA 90032, USA\\
email: hhajaie@calstatela.edu}
\end{center}
\vspace{5mm}
\begin{abstract}
\begin{vadd}
Let $\Omega\subset\R^N$ be a bounded Lipschitz domain and $1<p<\infty$. We study the genus
eigenvalues $\lambda^{s+\log}_{k,p}$, $k\ge1$, of the fractional logarithmic $p$-Laplacian
$(-\Delta)^{s+\log}_p=\frac{d}{ds}(-\Delta)^s_p$ in $\Omega$, whose kernel changes sign, and prove rates of convergence at both ends of $0<s<1$.
As $s\uparrow1$ the levels converge to the levels $\Lambda_{k,p}$ of a finite-part energy $Q_{1,p}$, and
\[
 |\lambda^{s+\log}_{k,p}-\Lambda_{k,p}|\le C_k\,(1-s)\qquad\text{for any }k\ge1\text{ and any }p>1 .
\]
This order cannot be improved on small dilates of $\Omega$, and every $\Lambda_{k,p}$ is a weak eigenvalue of the limit problem.
As $s\downarrow0$ the limits are the levels $\lambda^{\log}_{k,p}$ of the logarithmic $p$-Laplacian, and
\[
 |\lambda^{s+\log}_{k,p}-\lambda^{\log}_{k,p}|\le C_k\,s\qquad\text{for any }k\ge1\text{ if }4-2\sqrt2<p<4,\ \text{ and for }k=1\text{ if }p>1 .
\]
The order $s$ cannot be improved on large dilates of $\Omega$. In the other cases we prove explicit rates $s^{\theta}$, up to a power of $\ln\frac1s$, with $\theta=\theta(p)>\frac12$; for $p>4$ and $k\ge2$, $\theta=\frac p{2(p-2)}$.
The first level has exact first-order laws at both ends,
\begin{align*}
 \lambda^{s+\log}_{1,p}&=\Lambda_{1,p}-(1-s)\max_{\mathcal M_{1,p}}S+o(1-s)&&(s\uparrow1,\ p>1),\\
 \lambda^{s+\log}_{1,p}&=\lambda^{\log}_{1,p}+s\,S_0(\varphi_{0,p})+o(s)&&(s\downarrow0,\ p>1),
\end{align*}
where $S,S_0$ are explicit, $\mathcal M_{1,p}$ is the set of normalized first minimizers at $s=1$, and $\varphi_{0,p}$ is the first eigenfunction at $s=0$, which is unique up to sign. For $p=2$ we obtain such
expansions for every eigenvalue, simple or multiple. {\color{newgreen}For every $k\ge1$ the quotients $(\Lambda_{k,p}-\lambda^{s+\log}_{k,p})/(1-s)$, for $p>1$, and $(\lambda^{s+\log}_{k,p}-\lambda^{\log}_{k,p})/s$, for $4-2\sqrt2<p<4$, are asymptotically between the minimum and the maximum of $S$ and of $S_0$, respectively, over solutions of the limit equation at the $k$th level. If the solution is unique up to sign, this is an exact first-order law.} \textcolor{blue}{As $s\uparrow1$, we further establish a first-order
	resolvent expansion in operator norm with a quadratic
	remainder, yielding the same precision for the eigenvalue
	expansions. Moreover, we obtain quantitative convergence estimates
	for the critical dilation thresholds at both endpoints.} The levels are also stable in $p$: each $\lambda^{s+\log}_{k,p}$ is locally Lipschitz in $(s,p)$ for $s\ne\frac12$, and at every simple eigenvalue for $p=2$
\[
 \lambda^{s+\log}_{k,p}=\lambda^{s+\log}_{k,2}+(p-2)\,\dot{\mathcal R}_p(\varphi_k)+o(|p-2|)\qquad(p\to2),
\]
with $\dot{\mathcal R}_p$ explicit and $\varphi_k$ the normalized eigenfunction. {\color{newgreen}At a multiple eigenvalue we determine one-sided first-order terms for the two lowest and the two highest levels of the group, and so for all levels if the multiplicity is at most $4$.} The functions with $Q_{1,p}(u)<\infty$ need not form a vector space. Nevertheless every
$u\in\mathcal M_{1,p}$ solves the endpoint equation and satisfies $\norm{V(\nabla u(\cdot+y))-V(\nabla u)}_{L^2}^2\le C|y|$ with $V(\xi)=|\xi|^{(p-2)/2}\xi$.
Furthermore, we bound every level from below by the volume and from above by the inradius of $\Omega$, with the growth $k^{sp/N}\ln k$, and show that $\lambda^{s+\log}_{k,p}(t\Omega)$ vanishes for exactly one $t>0$.

Finally, we complement our theoretical results with
one-dimensional finite element experiments illustrating
the convergence rates, the first-order asymptotic laws
and the critical dilation thresholds. In the quadratic
case, we also illustrate the second-order accuracy of
the corrected resolvent approximation.
\end{vadd}
\end{abstract}

\noindent\vnewt{\textbf{Mathematics Subject Classification (2020):} 35P30, 35R11, 35P15, 49J35, 49J45, 47J10.}
\tableofcontents
\section{Introduction and main results}\label{S:1}\label{sec:1}
We investigate the spectral properties of the fractional
logarithmic $p$-Laplacian, with particular emphasis on the
dependence of its variational eigenvalues on the fractional
order, the nonlinearity exponent and the geometry of the
domain. We complement our analysis with numerical experiments
that illustrate the asymptotic behavior of the eigenvalues
and the influence of these parameters on the spectrum.

First, we introduce the operator and the associated
eigenvalue problem.
\begin{vadd}
\subsection{The operator and the eigenvalue problem}\label{sec:setting}
For $p=2$, differentiation of the fractional Laplacian with respect to its order gives the operator with the Fourier symbol
\[
 \frac{d}{ds}|\xi|^{2s}=|\xi|^{2s}\ln|\xi|^2,\qquad 0<s<1,
\]
which was introduced and studied by Chen, Chen and Hauer \cite{cch}. The symbol is negative for $|\xi|<1$, and for large
$|\xi|$ it exceeds the fractional symbol by a logarithm. Bahrouni, Gouasmia, Hajaiej and Ouannasser \cite{bgho} introduced the
nonlinear operator, formally written
\begin{equation}
 (-\Delta)^{s+\log}_p u=\frac{d}{ds}(-\Delta)^s_pu,\label{e:1.1}
\end{equation}
which we call the fractional logarithmic $p$-Laplacian. Its energy is
\begin{equation}
 Q_{s,p}(u)=\frac12\iint_{\R^{2N}}|u(x)-u(y)|^pK_{s,p}(x-y)\,dx\,dy,\qquad
 K_{s,p}(z)=C_{N,s,p}\,\frac{B_{N,s,p}-p\ln|z|}{|z|^{N+sp}},\label{e:1.Q}
\end{equation}
where $C_{N,s,p}$ is the normalization of \cite{bgho} and $B_{N,s,p}=\partial_s\ln C_{N,s,p}$; see Section~\ref{S:2}. The kernel is
positive for $|z|<R_{s,p}=\exp(B_{N,s,p}/p)$ and negative for $|z|>R_{s,p}$. Its positive part defines the energy space
$X_{s,p}(\Omega)$, and its negative part is integrable.

Throughout, $\Omega\subset\R^N$ is a nonempty bounded Lipschitz domain, functions on $\Omega$ are extended by zero, and
\begin{equation}
 1<p<\infty,\qquad s\in(0,1)\setminus\{1/2\}.\label{e:1.2}
\end{equation}
The value $s=\frac12$ is excluded because the normalization of \cite{bgho} can jump there. For $p=2$ it does not jump, and there we use
the continuous extension at $s=\frac12$ in the statements on the whole range $0<s<1$. In this work, we study
\[
 (-\Delta)^{s+\log}_pu=\lambda|u|^{p-2}u\ \text{ in }\Omega,\qquad u=0\ \text{ in }\R^N\setminus\Omega,
\]
through the minimax levels $\lambda^{s+\log}_{k,p}(\Omega)$, $k\ge1$, of $Q_{s,p}$ on the unit sphere of $L^p$, defined with the
Krasnosel'skii genus in \eqref{e:4.1}. They are weak eigenvalues, and $\lambda^{s+\log}_{1,p}(\Omega)$ is the smallest value of
$Q_{s,p}$ on the sphere. The question of this paper is how these levels depend on the domain, on the index, and on the
parameters $s$ and $p$, in particular at the two ends $s=0$ and $s=1$, where the operator turns into the logarithmic
$p$-Laplacian of \cite{djs} and into the derivative at $s=1$ of $(-\Delta)^s_p$.

\subsection{Main contributions}\label{sec:contrib}
\begin{enumerate}
\item[\textbf{1.}] \textbf{Rates of convergence for every level at both ends} (Theorems~\ref{o:1.5}, \ref{v:1.17} and \ref{i:zero}). As $s\uparrow1$ the result is complete (Theorem~\ref{o:1.5}): for any $k\ge1$, any $p>1$ and every bounded Lipschitz domain,
\[
 |\lambda^{s+\log}_{k,p}-\Lambda_{k,p}|\le C_k(1-s),
\]
and the error is at least $c(1-s)$ on every small dilate of $\Omega$. In addition every $\Lambda_{k,p}$ is a weak eigenvalue.
As $s\downarrow0$, let $p_*=4-2\sqrt2=1.171\ldots$ For $p_*<p<4$ and any $k\ge1$, and for $k=1$ and every $p>1$,
$|\lambda^{s+\log}_{k,p}-\lambda^{\log}_{k,p}|\le C_ks$. For $k\ge2$ and the other $p$ the upper error is at most a constant times $s\ln(1/s)$ if $p\in\{p_*,4\}$, $s^{4/((2-p)(6-p))}$ if $p<p_*$, and
$s^{\theta_p}(\ln\frac1s)^{1-\theta_p}$ with $\theta_p=\frac p{2(p-2)}>\frac12$ if $p>4$, and the lower error is $O(s)$ for all $p$. No rate better than $s$ is possible in general: for any $p$ and $k$ the error is at least $c\,s$ on every large dilate of $\Omega$.
\item[\textbf{2.}] \textbf{Exact first-order laws for the first level at both ends} (Theorems~\ref{i:rate} and \ref{i:zero}). Both hold for every $p>1$. As $s\uparrow1$,
$\lambda^{s+\log}_{1,p}=\Lambda_{1,p}-(1-s)\max S+o(1-s)$, with the maximum over the normalized first minimizers of the limit problem, and the law selects the limits of the first eigenfunctions. As $s\downarrow0$, $\lambda^{s+\log}_{1,p}=\lambda^{\log}_{1,p}+s\,S_0(\varphi_{0,p})+o(s)$, where $\varphi_{0,p}$ is the first eigenfunction of the logarithmic $p$-Laplacian. The functionals $S$ and $S_0$ are explicit.
{\color{newgreen}\item[\textbf{3.}] \textbf{First-order laws for every level} (Theorem~\ref{i:every}). For $k\ge2$ and $p\ne2$ we bound the first-order quotients from below and from above by the extreme values of an explicit functional over the eigenfunctions at the $k$th level: as $s\uparrow1$ for every $p>1$, with the functional $S$; as $s\downarrow0$ for $p_*<p<4$, with $S_0$, the lower bound for every $p>1$; and at every interior point $(s,p)$ in every direction. If the eigenfunction is unique up to sign, the law is exact. For $p$ near $2$ the levels are strictly increasing in $s$ on compact intervals that do not contain $\frac12$. As $p\to2$ at an eigenvalue of multiplicity $d$, we obtain the first-order terms of the two lowest and the two highest levels of the group, so of all levels if $d\le4$, and bounds for the others.}
\item[\textbf{4.}] \textbf{The limit $p\to2$ and stability in $(s,p)$} (Theorem~\ref{o:1.3}). For every $k$, the genus level $\lambda^{s+\log}_{k,p}$ of the nonlinear problem converges as $p\to2$ to the $k$th eigenvalue of the linear one, counted with multiplicity, with
$|\lambda^{s+\log}_{k,p}-\lambda^{s+\log}_{k,2}|\le C_k|p-2|$. The same holds at any $p_0>1$ and jointly in $(s,p)$. Eigenfunctions converge along subsequences in the energy norm, and for $p\to2$ their distance to the eigenspace of the linear problem is $O(|p-2|)$. The first-order term in $p-2$ is explicit at simple eigenvalues, and for multiple ones at the lowest and the highest level of the group{\color{newgreen}; for the other levels see contribution 3}.
\item[\textbf{5.}] \textbf{Regularity and the weak equation at $s=1$} (Theorem~\ref{v:1.12}). 
\textcolor{blue}{For any $p>1$ and $N\ge1$, we establish the Besov regularity $V(\nabla u)\in B^{1/2}_{2,\infty}(\R^N{\color{newgreen};\R^N})$ for every first minimizer. More precisely,
	$\norm{V(\nabla u(\cdot+y))-V(\nabla u)}_2^2\le C|y|$ with $V(\xi)=|\xi|^{(p-2)/2}\xi$. In addition, every first minimizer solves the endpoint equation, although the functions of finite energy need not form a vector space.}
For every $k$ there is a normalized solution at the level $\Lambda_{k,p}$ with the same regularity, so all $\Lambda_{k,p}$ are weak eigenvalues (Theorem~\ref{o:1.5}).
\item[\textbf{6.}] \textbf{Expansions of every eigenvalue at both ends for $p=2$} (Theorem~\ref{v:1.11}), including the splitting
of multiple eigenvalues, monotonicity in $s$, the {\color{newgreen}first-order expansion of the resolvents in operator norm with remainder $O((1-s)^2)$}, and the bound of the endpoint resolvent from $L^2$ to $H^{1+\varepsilon}$, $\varepsilon<\frac12$, on Lipschitz domains.
\item[\textbf{7.}] \textbf{Variational convergence as $s\uparrow1$, for every $p>1$} (Theorem~\ref{o:1.5}). We establish the Mosco convergence of the signed energies
to a finite-part energy whose sublevels are compact in
$W^{1,p}_0(\Omega)$ under a uniform $L^p$ bound. This identifies the limits $\Lambda_{k,p}$ of contribution~1.
\item[\textbf{8.}] \textbf{A logarithmic energy inequality and explicit bounds at every index} (Theorems~\ref{i:ineq} and \ref{o:1.1}). We have $Q_{s,p}\ge\frac1sF_{s,p}\ln(F_{s,p}/D)$ on the unit sphere, where $F_{s,p}$ is the energy of $(-\Delta)^s_p$. Every level is bounded
below through the volume and above through the inradius, also at $s=1$. The dependence on the shape cannot be removed from the upper bound.
\item[\textbf{9.}] \textbf{Exact dilation laws and one sign change} (Theorem~\ref{i:dil}). For each $k$ there is exactly one $T>0$ with $\lambda^{s+\log}_{k,p}(T\Omega)=0$, of order $k^{1/N}$. The number of nonpositive levels is at most a
constant times $|\Omega|$. On small dilates the levels recover those of $(-\Delta)^s_p$, and of the $p$-Laplacian if $s=1$.
\item[\textbf{10.}] \textbf{Weak eigenvalues at $s=1$ in symmetry classes} (Theorem~\ref{i:sym}), for every $p>1$, for example on balls and spherical shells, with eigenfunctions of prescribed symmetry.

\item[\textbf{11.}] \textbf{Numerical approximation and
	illustration of the asymptotic laws}
(Section~\ref{sec:num}).
We implement a one-dimensional finite element approximation
based on continuous piecewise affine functions and an
analytical treatment of the singular contributions to the
energy. We investigate the convergence rates at both
endpoints, compare the first-order coefficients obtained
by independent numerical procedures, and examine the
dependence on $p$ near $2$ and the critical dilation
thresholds. For $p=2$, we also illustrate the first-order
expansions of higher eigenvalues and the quadratic remainder
in the resolvent expansion.
\end{enumerate}

{\color{blue} For the reader's convenience, Table~\ref{tab:convergence-rates}
	summarizes the convergence rates obtained for the variational
	eigenvalues at each fixed index. We recall that
	$p_*=4-2\sqrt{2}$ and $\theta_p=\frac{p}{2(p-2)}$ for $p>4$.
	
	\begin{table}[htbp]
		\centering
		\small
		\renewcommand{\arraystretch}{1.35}
		\begin{tabular}{llll}
			\hline
			Limit & Index & Range of $p$ & Convergence rate \\
			\hline
			$s\uparrow1$
			& $k\ge1$
			& $p>1$
			& $O(1-s)$ \\
			
			$s\downarrow0$
			& $k=1$
			& $p>1$
			& $O(s)$ \\
			
			$s\downarrow0$
			& $k\ge2$
			& $1<p<p_*$
			& $O(s^{4/((2-p)(6-p))})$ \\
			
			$s\downarrow0$
			& $k\ge2$
			& $p\in\{p_*,4\}$
			& $O(s\ln(1/s))$ \\
			
			$s\downarrow0$
			& $k\ge2$
			& $p_*<p<4$
			& $O(s)$ \\
			
			$s\downarrow0$
			& $k\ge2$
			& $p>4$
			& $O(s^{\theta_p}(\ln(1/s))^{1-\theta_p})$ \\
			
			$p\to2$
			& $k\ge1$
			& $p$ near $2$
			& $O(|p-2|)$ \\
			\hline
		\end{tabular}
				\caption{Upper bounds for the absolute error in the variational
			eigenvalues. In the last row, $s\in(0,1)\setminus\{1/2\}$ is fixed.}
		\label{tab:convergence-rates}
	\end{table}	
	The estimates in Table~\ref{tab:convergence-rates} follow from
	Theorems~\ref{v:5.7}, \ref{v:zero-law}, \ref{v:lip}
	and~\ref{v:allrate}.
	
	\smallbreak
	{\color{newgreen}We also establish} quantitative stability estimates for the
	critical dilation thresholds. In particular, we show that these
	thresholds inherit the convergence rates of the variational
	eigenvalues at both endpoints and remain continuous across
	$s=1/2$, despite the possible discontinuity of the normalization.
	For $p=2$, we further prove their monotonicity with respect
	to $s$ and {\color{newgreen}bound them by the thresholds at the two
	endpoints;} see Proposition~\ref{prop:threshold-stability}.
	
	In the quadratic case, we strengthen the norm resolvent
	convergence by establishing a first-order expansion in
	operator norm with a quadratic remainder as $s\uparrow1$.
	This yields a corresponding refinement of the eigenvalue
	expansions, including multiple eigenvalues{\color{newgreen};}
	see Proposition~\ref{prop:resolvent-expansion}.
	}

\subsection{\textcolor{blue}{Main difficulties and ideas of the proofs}} \label{sec:why}
{\color{magenta}
\textbf{\color{blue} From qualitative to quantitative convergence.} $\Gamma$- or Mosco convergence of the energies gives convergence of the levels, but no rate. For $p=2$ a rate can be read off from quadratic forms on finite-dimensional eigenspaces. For $p\ne2$ and $k\ge2$ a level is an infimum over all symmetric compact sets of genus at least $k$, and nothing is known about almost optimal sets except their energy. A direct proof needs one odd continuous map that makes \emph{every} function of bounded energy admissible, at a uniformly small cost. As $s\downarrow0$ such functions have only a logarithmic modulus of continuity in $L^p$, and the usual smoothing at the scale $\tau$ changes their norm by a power of $1/\ln(1/\tau)$, much more than a power of $\tau$.

\medskip
\textbf{Key ideas of the proofs.}
\begin{enumerate}
\item[(a)] \emph{Smoothing with a small net loss} (Section~\ref{sec:smallorder}). As $s\downarrow0$, the decrease of the energy at small scales pays for the loss of norm. Finitely many steps at the scales $\exp(-2^iL_0)$, each acting only where the function is rough, give competitors with a uniform logarithmic modulus. For $p>4$ the last step rearranges the values monotonically in the cells of a grid, which keeps the mass.
\item[(b)] \emph{Averages of $p$th powers of translates} (Theorem~\ref{v:zero-law}). For first eigenfunctions at $s=0$ this average, known from uniqueness proofs \cite{bf,fp}, replaces convolution. It keeps the $L^p$ norm and gives a power modulus of continuity.
\item[(c)] \emph{Regularization without loss of energy} (Section~\ref{sec:lip}). We replace $u$ by the minimizer $v$ of $P_{s,p}(v)+M\norm{v-u}_p$, where $P_{s,p}$ is the energy with the positive part of the kernel. Since the norm enters with the \emph{first} power, for large $M$ the Rayleigh quotient does not increase, and $v$ has more than $s$ derivatives in $L^p$, uniformly.
\item[(d)] \emph{Averages over directions} (Section~\ref{sec:weakend}). For $1<p<2$ and $N\ge2$ the usual inequalities for $V$ fail in directions almost orthogonal to $\nabla u$. They hold after integration over the sphere.
\item[(e)] \emph{Regularity above a critical scale} (Section~\ref{sec:rateall}). As $s\uparrow1$, the estimate for $V(\nabla u)$ holds for mollified first eigenfunctions, uniformly in $s$, above the scale $e^{-1/(p(1-s))}$, near which the kernel changes sign. This scale is smaller than every power of $1-s$ and does not enter the first-order term.
\item[(f)] \emph{A path of functionals, controlled by its critical points} (Section~\ref{sec:allrate}). For $k\ge2$ we compare $Q_{s,p}$ and $Q_{1,p}$ with the ends of a path of $C^1$ functionals. The derivative of a genus level along the path is bounded by its values at critical points of that level, so no information on almost optimal genus sets is needed.
\item[(g)] \emph{Other tools.} For $p=2$ the identity $r\ln(1+r)=\int_1^\infty\frac{r^2}{\lambda+r}\frac{d\lambda}\lambda$ reduces the endpoint form to local minimum problems (Appendix~\ref{app:reg}). The lower bound at every index counts only the cells of a grid that are mostly filled by $\Omega$ (Section~\ref{S:4.2}).
{\color{newgreen}\item[(h)] \emph{Points of almost optimal sets near the critical set} (Section~\ref{S:fo}). A deformation that moves functions little shows that an almost optimal genus set for a \emph{nearby} functional contains a function that is close to an eigenfunction at the level and whose energy is not below the level. This gives the lower bounds in the first-order laws for every $k$. As $s\uparrow1$ we use two paths of functionals, one from below and one from above, whose ends agree with the levels up to $o(1-s)$.}
\end{enumerate}

\textbf{\color{blue} Some unexpected features.}
\begin{enumerate}
\item[(a)] \emph{Everything singular cancels at $s=1$.} The parts of $Q_{s,p}$ that come from $B_{N,s,p}$ and from the logarithm each grow like $(1-s)^{-1}$, and at every fixed $z\ne0$ the kernel tends to the \emph{negative} kernel $-c_{N,p}|z|^{-N-p}$. Still the error of every level is only $O(1-s)$.
\item[(b)] \emph{At $s=1$, taking absolute values raises the energy of functions that change sign} (Theorem~\ref{v:1.12}(iii)). For the local and the fractional $p$-Laplacian it does not increase the energy, and this is how one proves that ground states have one sign.
\item[(c)] \emph{The first-order term as $p\to2$ is not a quadratic form}, although the limit problem is linear. It contains the entropy $\int u^2\ln|u|\,dx$, so the splitting of a multiple eigenvalue is not covered by linear perturbation theory.
\item[(d)] \emph{For $p\ne2$ monotonicity in $s$ is not clear.} For $p=2$ the levels increase with $s$. For $p\ne2$, our numerical experiments suggest that the
functional $S$ may take negative values on test functions
(see Subsection~\ref{sec:numS}), while its sign on first
minimizers remains open. {\color{newgreen}For $p$ near $2$ the levels increase strictly with $s$ on compact intervals that do not contain $\frac12$ (Corollary~\ref{fo:c-mono}); across $s=\frac12$ this fails in general, because of the normalization.}
\end{enumerate}

\textbf{\color{blue}Analytical difficulties.} For $p\ne2$, Fourier analysis, orthogonality and the spectral theorem are not available. As $p\to2$ the energy space and the unit sphere of $L^p$ both change, so a genus set for one $p$ is not admissible for another. The kernel has no sign: the energy is not convex, estimates that use only the positive part of the kernel blow up as $s\uparrow1$, and the cancellation has to be kept at every step. At $s=1$ bounded energy gives only a logarithmic gain over one derivative, which is not enough for the first-order law, and we have no bound in $L^p$, uniform in $s$, for the gradients of first eigenfunctions of order $s$. Finally, the boundary is only Lipschitz and translations leave the domain, so all competitors are first pushed into $\Omega$, at a cost in the signed energy that must be controlled by $C|y|$ for a translation by $y$.
}

\subsection{The limit \texorpdfstring{$s\uparrow1$}{s to 1}}\label{sec:introone}
Let us write
\[
 F_{s,p}(u)=\frac{C_{N,s,p}}2\iint_{\R^{2N}}\frac{|u(x)-u(y)|^p}{|x-y|^{N+sp}}\,dx\,dy,
\]
\[
 E_p(u)=\int_{\R^N}|\nabla u|^p\,dx,\qquad
 G_u(z)=\int_{\R^N}|u(x+z)-u(x)|^p\,dx,
\]
and, for smooth compactly supported $u$,
\[
 H_p(u)=\int_{|z|<1}\frac{G_u(z)-\int_{\R^N}|\nabla u(x)\cdot z|^p\,dx}
 {|z|^{N+p}}\,dz+\int_{|z|\ge1}\frac{G_u(z)}{|z|^{N+p}}\,dz.
\]
\begin{theorem}[Smooth endpoint energy]\label{o:1.4}
Both integrals defining $H_p$ are absolutely convergent for
$u\in C_c^\infty(\R^N)$ and
\[
 \lim_{s\uparrow1}Q_{s,p}(u)=a_{N,p}E_p(u)-\frac{c_{N,p}}2H_p(u),
\]
where
\[
 c_{N,p}=\frac{p\Gamma((N+p)/2)}{\pi^{(N-1)/2}\Gamma((p+1)/2)},\qquad
 a_{N,p}=1+2\ln2+\frac p2\psi\left(\frac{N+p}{2}\right)-\gamma_E.
\]
\end{theorem}
For $u\in W^{1,p}_0(\Omega)$ the right side is still defined, with values in $(-\infty,\infty]$, because the numerator in the first
integral of $H_p$ is nonpositive. We denote it by $Q_{1,p}(u)$ and put
$X_{1,p}(\Omega)=\{u\in W^{1,p}_0(\Omega):Q_{1,p}(u)<\infty\}$; see \eqref{e:6.8}--\eqref{e:6.9}. For $p=2$,
$Q_{1,2}(u)=\int|\xi|^2\ln|\xi|^2|\hat u|^2d\xi$. Let $\Lambda_{k,p}(\Omega)$ be the genus levels of $Q_{1,p}$ and
\[
 \mathcal M_{1,p}=\{u\in X_{1,p}(\Omega):\norm u_p=1,\ Q_{1,p}(u)=\Lambda_{1,p}(\Omega)\}.
\]

\begin{theorem}[\vnewt{Convergence and rate for all levels as $s\uparrow1$}]\label{o:1.5}
Let $p>1$. The energies $Q_{s,p}$, extended by $+\infty$, converge sequentially in the
Mosco sense on $L^p(\Omega)$ to $Q_{1,p}$: the lower-limit inequality holds under weak
$L^p$ convergence, and finite-energy points admit constant strong recovery
sequences. For every $k\ge1$,
\[
 \lim_{s\uparrow1}\lambda^{s+\log}_{k,p}(\Omega)=\Lambda_{k,p}(\Omega).
\]
If $s_n\to1^-$, $u_n\in X_{s_n,p}(\Omega)$, and both $\norm{u_n}_p$ and
$Q_{s_n,p}(u_n)$ are bounded above, there are a subsequence and
$u\in X_{1,p}(\Omega)$ such that
\[
 u_n\to u\text{ strongly in every }W^{\sigma,p}(\R^N),\quad0<\sigma<1,
 \qquad F_{s_n,p}(u_n)\to E_p(u).
\]
Every sequence of normalized first minimizers has such a subsequence whose
limit is a normalized endpoint first minimizer, and the logarithmic energy
values converge to $\Lambda_{1,p}(\Omega)$.
For $p=2$ the endpoint levels are the weak eigenvalues of the zero-exterior
operator with whole-space symbol $|\xi|^2\ln|\xi|^2$.
\begin{vadd}

Moreover, for every $k\ge1$ there are $C_k$ and $s_0<1$ such that
\[
 |\lambda^{s+\log}_{k,p}(\Omega)-\Lambda_{k,p}(\Omega)|\le C_k(1-s),\qquad s_0\le s<1 .
\]
The order $1-s$ cannot be improved in general: for each sufficiently small $T>0$ there is $c>0$ with $\Lambda_{k,p}(T\Omega)-\lambda^{s+\log}_{k,p}(T\Omega)\ge c(1-s)$ for $s$ near $1$. Every $\Lambda_{k,p}(\Omega)$ is a weak eigenvalue of the endpoint problem \eqref{e:6.35}, with a normalized solution $u$ for which $\norm{V(\nabla u(\cdot+y))-V(\nabla u)}_{L^2}^2\le C|y|$, $|y|\le1$, where $V(\xi)=|\xi|^{(p-2)/2}\xi$.
\end{vadd}
\end{theorem}
Proof: see Theorems~\ref{o:6.3}, \ref{o:6.7} and \ref{v:allrate}. In the quadratic case, we define the zero-exterior operator
through the Fourier form of the zero extensions. This
realization differs from the spectral realization obtained
through the functional calculus of the local Dirichlet
Laplacian on $\Omega$.

\begin{theorem}[Endpoint first eigenfunctions]\label{o:1.12}\label{v:1.12}
Let $p>1$ and $N\ge1$.
\begin{enumerate}
\item[(i)] Every $u\in\mathcal M_{1,p}$ satisfies
\[
 \norm{V(\nabla u(\cdot+y))-V(\nabla u)}_{L^2(\R^N)}^2\le C|y|,\qquad|y|\le1,\qquad V(\xi)=|\xi|^{\frac{p-2}2}\xi,
\]
and is a weak solution of the endpoint equation \eqref{e:6.35}. In particular $\Lambda_{1,p}(\Omega)$ is a weak eigenvalue.
\item[(ii)] Finite energy alone does not give this. For $\Omega=(-3,3)$ and $p=4$ there are $u\in X_{1,4}(\Omega)$ and $\varphi\in C_c^\infty(\Omega)$ with $Q_{1,4}(u+t\varphi)=+\infty$ for every $t\ne0$, so $X_{1,4}(\Omega)$ is not a vector space.
\item[(iii)] For every $u\in X_{1,p}(\Omega)$, $Q_{1,p}(|u|)\ge Q_{1,p}(u)$, with strict inequality if $u$ changes sign.
\end{enumerate}
\end{theorem}
Proof: see Theorems \ref{v:6.9} and \ref{v:6.10}, Proposition~\ref{o:6.6} and Remark~\ref{v:sign}. To establish the first-order expansion, we introduce, for $u\in W^{1,p}(\R^N)$,
\[
 D_u(r)=r^{-p}\int_{\sph}G_u(r\theta)\,d\theta,\qquad
 A_p(u)=\lim_{r\downarrow0}D_u(r)=\frac{2p}{c_{N,p}}E_p(u).
\]
In polar coordinates, we have
\[
 Q_{1,p}(u)=a_{N,p}E_p(u)+\frac{c_{N,p}}2\int_0^1\bigl(A_p(u)-D_u(r)\bigr)\frac{dr}r-\frac{c_{N,p}}2\int_1^\infty D_u(r)\frac{dr}r .
\]

\begin{theorem}[First-order law as $s\uparrow1$, any $p>1$]\label{i:rate}
Let $p>1$. With $b_{N,p}=a_{N,p}^2+\frac{p^2}4\psi'\bigl(\frac{N+p}2\bigr)-1-\frac{\pi^2}6$ we put
\[
 S(u)=b_{N,p}E_p(u)+c_{N,p}\int_0^1(a_{N,p}-p\ln r)\bigl(A_p(u)-D_u(r)\bigr)\frac{dr}r
 -c_{N,p}\int_1^\infty(a_{N,p}-p\ln r)D_u(r)\frac{dr}r .
\]
Then $S$ is finite on $\mathcal M_{1,p}$, attains its maximum there, and
\[
 \lim_{s\uparrow1}\frac{\Lambda_{1,p}(\Omega)-\lambda^{s+\log}_{1,p}(\Omega)}{1-s}=\max_{u\in\mathcal M_{1,p}}S(u).
\]
Every limit in $L^p(\Omega)$ of normalized first eigenfunctions of order $s_n\uparrow1$ belongs to $\mathcal M_{1,p}$, and $S$ attains
this maximum there.
\end{theorem}
Proof: see Theorem \ref{v:rate}. For $p=2$, $S(u)=\int|\xi|^2\ln^2|\xi|^2|\hat u|^2d\xi$, in agreement with Theorem \ref{v:1.11}(ii).

\begin{theorem}[Endpoint eigenvalues in symmetry classes]\label{i:sym}
Let $p>1$. Suppose that $N\ge2$ and that $\Omega$ is invariant under all rotations of a two-dimensional coordinate plane. Then the endpoint problem \eqref{e:6.35} has a sequence of weak eigenvalues that tends to $\infty$. More generally, for every finite group $\mathcal G$ of symmetries of $\Omega$ and every homomorphism $\chi:\mathcal G\to\{1,-1\}$, the smallest value of $Q_{1,p}$ among the normalized $u$ with $u\circ g=\chi(g)u$, $g\in\mathcal G$, is a weak eigenvalue, if there are such $u$ with finite energy.
\end{theorem}
Proof: See Theorem~\ref{v:sym} and Corollary~\ref{v:symc}.
These results identify weak eigenvalues within prescribed symmetry
classes, whose relation to the variational levels
$\Lambda_{k,p}(\Omega)$ remains open.
The latter are established as weak eigenvalues on every bounded
Lipschitz domain in Theorem~\ref{o:1.5}.

\subsection{The limit \texorpdfstring{$s\downarrow0$}{s to 0}, and both limits for \texorpdfstring{$p=2$}{p=2}}\label{sec:introzero}
Let $\lambda^{\log}_{k,p}(\Omega)$ be the genus levels of the logarithmic $p$-Laplacian of \cite{djs}, whose energy is \eqref{e:5.4}; for $p=2$ it is the
logarithmic Laplacian of \cite{chenweth}, with symbol $\ln|\xi|^2$.
\begin{theorem}[Rate of convergence of every level as $s\downarrow0$]\label{o:1.17}\label{v:1.17}
Let $p>1$ and $k\ge1$. There are $C,s_0>0$ depending only on $N,p,\Omega,k$ such that for $0<s<s_0$
\[
 -Cs\le\lambda^{s+\log}_{k,p}(\Omega)-\lambda^{\log}_{k,p}(\Omega)\le C\,\epsilon_p(s),\qquad
 \epsilon_p(s)=\begin{cases}
  s,&k=1\text{ or }p_*<p<4,\\
  s\ln(1/s),&k\ge2,\ p=p_*\text{ or }p=4,\\
  s^{4/((2-p)(6-p))},&k\ge2,\ 1<p<p_*,\\
  s^{\theta_p}\bigl(\ln\frac1s\bigr)^{1-\theta_p},&k\ge2,\ p>4,
 \end{cases}
\]
where $p_*=4-2\sqrt2=1.171\ldots$ and $\theta_p=\frac p{2(p-2)}\in(\frac12,1)$ for $p>4$.
No rate better than $s$ is possible in general: for every $p>1$ and $k\ge1$ there is $t_0$ such that, for each $t\ge t_0$, $\lambda^{s+\log}_{k,p}(t\Omega)-\lambda^{\log}_{k,p}(t\Omega)\ge c\,s$ for small $s$, with $c>0$.
Normalized eigenfunctions converge along subsequences, strongly in the energy space of the logarithmic $p$-Laplacian, to weak
eigenfunctions for $\lambda^{\log}_{k,p}(\Omega)$.
\end{theorem}
Proof: see Theorems~\ref{v:5.7} and \ref{v:zero-law} and Proposition~\ref{v:zero-sharp}. So for $k=1$ and every $p>1$, and for every $k$ if $p_*<p<4$, the order $s$ holds on every bounded Lipschitz domain, and by Proposition~\ref{v:zero-sharp} it cannot be improved on large dilates. For $k\ge2$ and the other $p$ we do not know whether the slower rates are optimal.

\begin{theorem}[First-order law as $s\downarrow0$]\label{i:zero}
Let $p>1$. The energy $Q_{0,p}$ of the logarithmic $p$-Laplacian has, up to sign, exactly one normalized first minimizer $\varphi_{0,p}$. It is bounded, its translations satisfy $\norm{\varphi_{0,p}(\cdot+h)-\varphi_{0,p}}_p\le C|h|^{\alpha_p}$ for some $\alpha_p>0$, and
\[
 \lim_{s\downarrow0}\frac{\lambda^{s+\log}_{1,p}(\Omega)-\lambda^{\log}_{1,p}(\Omega)}s=S_0(\varphi_{0,p}),
\]
where $S_0$ is the explicit functional \eqref{e:S0}. For $t>0$, the limit on $t\Omega$ minus $\lambda^{\log}_{1,p}(t\Omega)^2$ does not depend on $t$, and the limit on $t\Omega$ is different from $0$ except for at most two values of $t$.
\end{theorem}
Proof: see Theorem~\ref{v:zero-law}. That the first eigenfunction is unique up to sign, has one sign and is bounded was proved by Dyda, Jarohs and Sk \cite{djs}; the modulus of continuity and the limit are new. The main point is the regularity of $\varphi_{0,p}$. Convolution loses mass, and for $p\ge4$ the energy does not control this loss. We replace it by the average {\color{newgreen}$\bigl(\int u(\cdot-y)^p\eta_\epsilon(y)\,dy\bigr)^{1/p}$}, which keeps the mass and does not increase the energy. For two functions this is the convexity used by Brasco and Franzina \cite{bf} and Franzina and Palatucci \cite{fp} to prove uniqueness of first eigenfunctions; here it is applied to the translates of one function, and the amount of energy gained is estimated from below. For $p=2$, $S_0(u)=\int\ln^2|\xi|^2|\hat u|^2d\xi$.

\begin{theorem}[Monotonicity and first-order expansions, $p=2$]\label{o:1.11}\label{v:1.11}\label{v:1.10}
Let $p=2$ and $k\ge1$.
\begin{enumerate}
\item[(i)] $\lambda^{s+\log}_{k,2}(\Omega)$ is nondecreasing in $s\in(0,1)$, decreases to $\lambda^{\log}_{k,2}(\Omega)$ as $s\downarrow0$, and increases to
$\Lambda_{k,2}(\Omega)$ as $s\uparrow1$. For every fixed $s_0\in(0,1)$ and every
$\zeta>1/(es_0)$, the resolvents
$(L_s+\zeta I)^{-1}$ are nonincreasing in the operator
order for $s\in[s_0,1]$, and $\norm{(L_s+1)^{-1}-(L_1+1)^{-1}}_{\mathcal L(L^2(\Omega))}\le C(1-s)$ for $s$ near $1$. For every $\varepsilon<\frac12$, $\norm{(L_1+1)^{-1}f}_{H^{1+\varepsilon}(\R^N)}\le C\norm f_{L^2(\Omega)}$.
\item[(ii)] Let $\Lambda=\Lambda_{m,2}(\Omega)=\dots=\Lambda_{m+d-1,2}(\Omega)$ have multiplicity $d$ and eigenspace $E$. The form
$\int|\xi|^2\ln^2|\xi|^2|\hat u|^2d\xi$ is finite on $E$. If $c_1\ge\dots\ge c_d$ are its eigenvalues with respect to the inner product of $L^2(\Omega)$, then $c_d>0$ and
{\color{blue}
 $$\lambda^{s+\log}_{m+j-1,2}(\Omega)=\Lambda-(1-s)c_j+O((1-s)^2)\qquad(s\uparrow1),\quad j=1,\dots,d.$$}
\item[(iii)] Let $\Lambda=\lambda^{\log}_{m,2}(\Omega)=\dots=\lambda^{\log}_{m+d-1,2}(\Omega)$ have multiplicity $d$ and eigenspace $E$. The form $\int\ln^2|\xi|^2|\hat u|^2d\xi$ is finite on $E$. If
$b_1\le\dots\le b_d$ are its eigenvalues with respect to the inner product of $L^2(\Omega)$, then $b_1>0$ and
\[
 \lambda^{s+\log}_{m+j-1,2}(\Omega)=\Lambda+s\,b_j+o(s)\qquad(s\downarrow0),\quad j=1,\dots,d.
\]
\end{enumerate}
\end{theorem}
Proof: (i) is Theorem~\ref{v:5.7}(iii), Proposition~\ref{v:9.2} and Theorems~\ref{v:9.13} and \ref{v:9.14}; {\color{blue}(ii) follows from Theorem~\ref{v:9.15} and
	Proposition~\ref{prop:resolvent-expansion}}; (iii) is Proposition~\ref{v:zero-linear}. 


\subsection{\texorpdfstring{The limit $p\to2$ and stability in $(s,p)$}{The limit p to 2 and stability in (s,p)}}\label{sec:introp}
We define $U=((0,\frac12)\cup(\frac12,1))\times(1,\infty)$. For $\norm u_p=1$ let $\dot{\mathcal R}_s(u)$ and $\dot{\mathcal R}_p(u)$ be the derivatives in $s$ and in $p$ of the quotient $Q_{s,p}(u)/\norm u_p^p$; in particular
\begin{multline*}
 \dot{\mathcal R}_p(u)=\frac12\iint_{\R^{2N}}|u(x)-u(y)|^p\bigl(\ln|u(x)-u(y)|\,K_{s,p}+\partial_pK_{s,p}\bigr)(x-y)\,dx\,dy\\
 -Q_{s,p}(u)\int_{\R^N}|u|^p\ln|u|\,dx .
\end{multline*}
\begin{theorem}[The limit $p\to2$ and stability in the parameters]\label{o:1.8}\label{v:1.8}\label{o:1.3}
Let $k\ge1$.
\begin{enumerate}
\item[(i)] The map $(s,p)\mapsto\lambda^{s+\log}_{k,p}(\Omega)$ is locally Lipschitz on $U$. In particular, for $s\in(0,1)\setminus\{\frac12\}$ and $p$ near $2$,
\begin{equation}
 |\lambda^{s+\log}_{k,p}(\Omega)-\lambda^{s+\log}_{k,2}(\Omega)|\le C_k|p-2| ,\label{e:1.5}
\end{equation}
where $\lambda^{s+\log}_{k,2}(\Omega)$ is the $k$th eigenvalue of the linear problem, counted with multiplicity.
\item[(ii)] If $(s_j,p_j)\to(s_0,p_0)$ in $U$, normalized eigenfunctions for $\lambda^{s_j+\log}_{k,p_j}(\Omega)$ converge along a subsequence, strongly in $X_{s_0,p_0}(\Omega)$ and in $W^{\sigma,p_0}(\R^N)$ for some $\sigma>s_0$, to a normalized eigenfunction for $\lambda^{s_0+\log}_{k,p_0}(\Omega)$. If $p_0=2$, their distance in $X_{s_0,2}(\Omega)$ to the eigenspace of $\lambda^{s_0+\log}_{k,2}(\Omega)$ is $O(|s_j-s_0|+|p_j-2|)$.
\item[(iii)] If $\lambda^{s+\log}_{k,2}(\Omega)$ is simple with normalized eigenfunction $\varphi_k$, then $\lambda^{s+\log}_{k,p}(\Omega)$ is differentiable in $(s,p)$ at $p=2$, and
\[
 \lambda^{s+\log}_{k,p}(\Omega)=\lambda^{s+\log}_{k,2}(\Omega)+(p-2)\,\dot{\mathcal R}_p(\varphi_k)+o(|p-2|)\qquad(p\to2).
\]
If $\lambda=\lambda^{s+\log}_{m,2}(\Omega)=\dots=\lambda^{s+\log}_{m+d-1,2}(\Omega)$ has multiplicity $d$ and $S(E)$ is the unit sphere of $L^2$ in its eigenspace, then as $p\downarrow2$
\[
 \lambda^{s+\log}_{m,p}(\Omega)=\lambda+(p-2)\min_{S(E)}\dot{\mathcal R}_p+o(p-2),\qquad
 \lambda^{s+\log}_{m+d-1,p}(\Omega)=\lambda+(p-2)\max_{S(E)}\dot{\mathcal R}_p+o(p-2),
\]
and as $p\uparrow2$ the same holds with $\min$ and $\max$ exchanged.
\item[(iv)] The first level has one-sided derivatives in every direction at every point $(s,p)$ of $U$. They are the minima, over the normalized first minimizers, of the corresponding derivatives of the quotient.
\end{enumerate}
\end{theorem}
Proof: see Theorems~\ref{v:lip}, \ref{v:stabef} and \ref{v:firstp}. First, we establish continuity by a shorter argument, in Theorems~\ref{v:5.3} and \ref{v:5.6}. The constants are uniform on compact subsets of $U$, not up to $s=0$ or $s=1$.

\subsection{Bounds at every index and dilations}\label{sec:introbounds}

{\color{blue} Now, we turn to the quantitative dependence of the variational
eigenvalues on the spectral index and the geometry of the domain.
We establish two-sided bounds and investigate their behavior
under domain dilations.

Throughout this subsection, universal constants are independent
of the domain and the spectral index. For fixed $s$, these constants
may depend on $s$ and need not remain bounded as $s\uparrow1$.}

The bounds rest on an inequality between the two energies. Let $D_{N,s,p}$ and $D^{\rm end}_{N,p}$ be the constants in Propositions~\ref{o:4.2} and \ref{o:7.1}.
\begin{theorem}[Logarithmic energy inequality]\label{i:ineq}
For $u\in X_{s,p}(\Omega)$ and $u\in X_{1,p}(\Omega)$, respectively, with $\norm u_p=1$,
\[
 Q_{s,p}(u)\ge\frac{F_{s,p}(u)}s\ln\frac{F_{s,p}(u)}{D_{N,s,p}},\qquad
 Q_{1,p}(u)\ge E_p(u)\ln\frac{E_p(u)}{D^{\rm end}_{N,p}} .
\]
\end{theorem}
\begin{theorem}[Growth and explicit bounds]\label{o:1.1}\label{intro:growth}
For fixed parameters \eqref{e:1.2}, the levels $\lambda^{s+\log}_{k,p}(\Omega)$ are
finite weak eigenvalues, are nondecreasing in $k$, and tend to infinity.
Moreover:
\begin{enumerate}
\item[(i)] There are positive constants $c,C,D$, depending on $N,s,p,\Omega$, such that
\begin{equation}
 ck^{sp/N}\ln(1+k)-D\le\lambda^{s+\log}_{k,p}(\Omega)
 \le Ck^{sp/N}\ln(1+k)+D,\qquad k\ge1.\label{e:1.3}
\end{equation}
With possibly different constants,
\begin{equation}
 ck^{1+sp/N}\ln(1+k)-Dk\le\sum_{j=1}^k\lambda^{s+\log}_{j,p}(\Omega)
 \le Ck^{1+sp/N}\ln(1+k)+Dk.\label{e:1.4}
\end{equation}
\item[(ii)] The dependence on $\Omega$ is explicit. Let $\rho_\Omega$ be the inradius. There are $c_*,C_*,A>0$, depending only on $N,s,p$, such that for every $k\ge1$
\begin{equation}
 c_*\Bigl(\frac k{|\Omega|}\Bigr)^{sp/N}\ln\Bigl(1+\frac k{|\Omega|}\Bigr)-C_*\le\lambda^{s+\log}_{k,p}(\Omega)\le
 A\rho_\Omega^{-sp}k^{sp/N}
 [1+\ln k+(\ln(1/\rho_\Omega))_+].\label{e:1.4b}
\end{equation}
The same
bounds hold for $\Lambda_{k,p}(\Omega)$ with $s=1$ and constants depending only on $N,p$.
\item[(iii)] For $N\ge2$ the inradius cannot be replaced by the volume: for every $V>0$ and $k\ge1$, $\Lambda_{k,p}$ and $\sum_{j\le k}\lambda^{s+\log}_{j,p}$ are unbounded on the connected Lipschitz domains of volume $V$.
\end{enumerate}
\end{theorem}
Proof: (i) is proved in Section~\ref{S:4.3}; (ii) is Proposition~\ref{o:4.5}, where the lower bound is an explicit function of $k/|\Omega|$, Corollary~\ref{o:4.8} and Proposition~\ref{o:7.2}; (iii) is Propositions~\ref{o:4.13} and \ref{o:7.3}.

Let $\mu_{k,s,p}(\Omega)$ and $\mu^{\rm loc}_{k,p}(\Omega)$ be the genus levels of the fractional and of the local Dirichlet $p$-Laplacian.
\begin{theorem}[Dilations]\label{i:dil}
Let $k\ge1$, $p>1$, and $s\in(0,1)\setminus\{\frac12\}$.
\begin{enumerate}
\item[(i)] As $t\downarrow0$,
\[
 \frac{t^{sp}\lambda^{s+\log}_{k,p}(t\Omega)}{p\ln(1/t)}\to\mu_{k,s,p}(\Omega),\qquad
 \frac{t^p\Lambda_{k,p}(t\Omega)}{p\ln(1/t)}\to\mu^{\rm loc}_{k,p}(\Omega).
\]
For $k=1$ the rescaled first minimizers converge along subsequences, strongly in $W^{s,p}(\R^N)$ and in $W^{1,p}(\R^N)$, respectively, to first minimizers of $F_{s,p}$ and of $E_p$.
\item[(ii)] There is a unique $T_{k,s,p}(\Omega)>0$ such that $\lambda^{s+\log}_{k,p}(t\Omega)$ is positive for $t<T_{k,s,p}(\Omega)$, zero for
$t=T_{k,s,p}(\Omega)$ and negative for $t>T_{k,s,p}(\Omega)$. With $c,C>0$ depending only on $N,s,p$,
\[
 c\,(k/|\Omega|)^{1/N}\le T_{k,s,p}(\Omega)\le C\,k^{1/N}/\rho_\Omega .
\]
The same holds for $\Lambda_{k,p}(t\Omega)$ with constants depending only on $N,p$.
\item[(iii)] The number of $k$ with $\lambda^{s+\log}_{k,p}(\Omega)\le0$ is at most $C|\Omega|$ with $C=C(N,s,p)$, and the number of $k$ with $\Lambda_{k,p}(\Omega)\le0$ is at most $C|\Omega|$ with $C=C(N,p)$.
\end{enumerate}
\end{theorem}
Proof: see Theorems~\ref{o:8.1} and \ref{o:8.2} and Corollaries~\ref{o:8.3} and \ref{o:8.4}. They rest on the exact identities
\[
 Q_{s,p}(u_t)=t^{-sp}\bigl(Q_{s,p}(u)-p\ln t\,F_{s,p}(u)\bigr),\qquad Q_{1,p}(u_t)=t^{-p}\bigl(Q_{1,p}(u)-p\ln t\,E_p(u)\bigr)
\]
for $u_t(x)=t^{-N/p}u(x/t)$.

{\color{newgreen}
\subsection{First-order laws for every level}\label{sec:introfo}
For $k\ge1$ let $K_k(s,p)$ and $K^0_k$ be the sets of the eigenfunctions with $\norm u_p=1$ for $\lambda^{s+\log}_{k,p}(\Omega)$ and for $\lambda^{\log}_{k,p}(\Omega)$. Let $K^1_k$ be the set of the solutions $u$ of the endpoint equation \eqref{e:6.35} at the level $\Lambda_{k,p}(\Omega)$ with $\norm u_p=1$, $Q_{1,p}(u)=\Lambda_{k,p}(\Omega)$ and $\norm{V(\nabla u(\cdot+y))-V(\nabla u)}_{L^2}^2\le C_*|y|$ for $|y|\le1$, where $C_*=C_*(N,p,\Omega,k)$ is the constant of Theorem~\ref{fo:t-one}.
\begin{theorem}[First-order laws for every level]\label{i:every}
Let $k\ge1$.
\begin{enumerate}
\item[(i)] For every $p>1$ the set $K_k^1$ is nonempty and compact in $W^{1,p}_0(\Omega)$, and
\[
 \min_{K_k^1}S\le\liminf_{s\uparrow1}\frac{\Lambda_{k,p}(\Omega)-\lambda^{s+\log}_{k,p}(\Omega)}{1-s}\le\limsup_{s\uparrow1}\frac{\Lambda_{k,p}(\Omega)-\lambda^{s+\log}_{k,p}(\Omega)}{1-s}\le\max_{K_k^1}S .
\]
\item[(ii)] For every $p>1$ the lower limit of $(\lambda^{s+\log}_{k,p}(\Omega)-\lambda^{\log}_{k,p}(\Omega))/s$ as $s\downarrow0$ is at least $\min_{K_k^0}S_0$. For $p_*<p<4$ the upper limit is at most $\max_{K_k^0}S_0$, which is finite.
\item[(iii)] At every $(s,p)\in U$ and in every direction $e\in\R^2$ the lower and the upper one-sided derivative of $(s,p)\mapsto\lambda^{s+\log}_{k,p}(\Omega)$ lie between the minimum and the maximum of $e_1\dot{\mathcal R}_s+e_2\dot{\mathcal R}_p$ over $K_k(s,p)$. For every compact interval $J\subset(0,1)\setminus\{\frac12\}$ and $p$ sufficiently near $2$, depending on $J$ and $k$, the level is strictly increasing in $s\in J$.
\item[(iv)] Let $s\in(0,1)\setminus\{\frac12\}$ and let $\lambda^{s+\log}_{m,2}(\Omega)=\dots=\lambda^{s+\log}_{m+d-1,2}(\Omega)$ have multiplicity exactly $d$. For $j\in\{1,2,d-1,d\}$, and so for all $j\le d$ if $d\le4$, the function $p\mapsto\lambda^{s+\log}_{m+j-1,p}(\Omega)$ has one-sided derivatives at $p=2$. They are minimax values of $\dot{\mathcal R}_p$ on the unit sphere of the eigenspace.
\end{enumerate}
If the set $K^1_k$, $K^0_k$ or $K_k(s,p)$ consists of $\pm u$ only, then the bounds in \textup{(i)}, in \textup{(ii)} for $p_*<p<4$, or in \textup{(iii)} agree and give an exact first-order law.
\end{theorem}
Proof: see Theorems~\ref{fo:t-one}, \ref{fo:t-zero}, \ref{fo:t-int} and \ref{fo:t-split} and Corollary~\ref{fo:c-mono}. For $k\ge2$ and $p\ne2$ we do not know when the eigenfunction is unique up to sign.
}

\subsection{Relation to earlier work}\label{sec:lit}
\emph{The operator.} For $p=2$, \cite{cch} contains the basic properties of the operator, its limit as $s\downarrow0$ on functions, and the Weyl law, and \cite{dh} contains lower and upper bounds
for sums of eigenvalues. For $p\ne2$, \cite{bgho} defines the operator and its energy space, and \cite{thresholds} studies the effect of the sign change of the kernel on
rearrangements. Normalized solutions of Schr\"odinger equations with this operator are constructed in \cite{gh}. For the
fractional Laplacian and $p$-Laplacian see \cite{dl,bps,is,hasanov}. The lower bound of order $(k/|\Omega|)^{sp/N}$ at every index for the fractional $p$-Laplacian is due to Hasanov \cite{hasanov}. Pohozaev identities for the operator with $p=2$ on $C^{1,1}$ domains, with a boundary term, were proved by Chen and Chen \cite{pohozaev}.

\emph{Continuity in $p$.} For the $p$-Laplacian, continuity in $p$ was first studied by Lindqvist \cite{lindqvist} (first eigenvalue) and Huang \cite{huang} (first and second eigenvalues), and for all variational eigenvalues by Champion and De Pascale \cite{cdp}, Parini \cite{parini}, and Degiovanni and Marzocchi \cite{dm}. Lindqvist showed that on irregular domains continuity from the left can fail. See also \cite{ls} and \cite[Remark 1.1]{bps}. {\color{newgreen}For the first eigenvalue of the $p$-Laplacian, differentiability in $p$ is due to Barbatis and Lamberti \cite{bl}; Bobkov \cite{bobkov} compared the derivatives at $p=2$ of two branches at a double eigenvalue on the square.}
These results give convergence. Theorem~\ref{o:1.3} concerns the operator $(-\Delta)^{s+\log}_p$ and gives in addition a Lipschitz bound at every index and first-order terms. The regularity it uses, for quasi-minimizers, is related to the Besov regularity obtained with local translations by Savar\'e \cite{savare} and, for quasilinear fractional operators including the fractional $p$-Laplacian on Lipschitz domains, by Borthagaray, Li and Nochetto \cite{bln}.

\emph{The end $s=1$.} The limits of $F_{s,p}$ on functions are due to Bourgain, Brezis and Mironescu \cite{bbm} as $s\uparrow1$ and to Maz'ya and Shaposhnikova \cite{ms} as $s\downarrow0$. For the fractional $p$-Laplacian, convergence of the variational eigenvalues as $s\uparrow1$ is due to Brasco, Parini and Squassina \cite{bps}. For
$p=2$, Kubin, Pagliari and Tribuzio \cite{kpt} proved the Mosco convergence of the second-order term in the expansion of the Gagliardo seminorm at $s=1$. Up to a
multiple of $E_2$ and a constant factor their limit is $Q_{1,2}$, and the description of its domain through the Fourier transform is theirs. Here we study the derivative in $s$ instead of the difference quotient, for every $p>1$, and
its eigenvalues. The use of translations into the domain to obtain Besov regularity on Lipschitz
domains goes back to Savar\'e \cite{savare}; for the fractional Laplacian see \cite{bn}, and for the fractional $p$-Laplacian \cite{bln}. Theorem~\ref{v:1.12} and the resolvent bound behind Theorem~\ref{v:1.11}(ii) are
results of this type for energies with a logarithm and a kernel without a sign.

\emph{The end $s=0$.} For $(-\Delta)^s$, Chen and Weth \cite{chenweth} (first eigenvalue) and Feulefack, Jarohs and Weth \cite{fjw} (all eigenvalues) showed that the first-order terms as $s\downarrow0$ are
the eigenvalues of the logarithmic Laplacian; for the first eigenvalue of $(-\Delta)^s_p$ see \cite{djs}. Theorems~\ref{i:zero} and \ref{v:1.11}(iii) are one order further: for $p=2$,
$\lambda^{s+\log}$ is attached to the derivative of $|\xi|^{2s}$, and its first-order term contains the second derivative $\ln^2|\xi|^2$. The operator with this symbol belongs to the logarithmic Laplacians of order $m$, with symbol $(2\ln|\xi|)^m$, which H.~Chen \cite{chenm} introduced in the expansion of $(-\Delta)^s$ in powers of $s$.
An unbounded sequence of minimax eigenvalues of the logarithmic $p$-Laplacian, defined with the cohomological index, was obtained by Arora, Hajaiej and Perera \cite{ahp}; see also \cite{aghv,hlz}.

\emph{Dilations.} For $p=2$ and the first eigenvalue, the scaling formula behind Theorem~\ref{i:dil} and the limit in Theorem~\ref{i:dil}(i) for bounded open sets are due to Chen, Chen and Hua \cite[Section 4]{cchua}; for the logarithmic Laplacian see their Lemma 5.1. Theorem~\ref{i:dil} concerns every level and every $p>1$, also at $s=1$, and the unique change of sign.

\emph{Growth in $k$.} For every $p>1$ we determine the order of growth of $\lambda^{s+\log}_{k,p}$ and $\Lambda_{k,p}$ in $k$, with constants that for large $k$ depend on $\Omega$ only through its volume (Proposition~\ref{o:4.9} and Theorem~\ref{o:7.4}). We do not determine the exact leading coefficient for $p\ne2$.


{\color{blue}\subsection{Open questions and perspectives}\label{sec:open}
	
	Several questions naturally arise from the results established in this
	work. For $p\ne2$, {\color{newgreen}we do not settle here} the uniqueness and sign of the endpoint ground state,
	the strong convergence in $W^{1,p}$ of eigenfunctions associated with
	$\lambda^{s+\log}_{k,p}$, $k\ge2$, as $s\uparrow1$, {\color{newgreen}or the existence of the limits
	in the first-order laws of Theorem~\ref{i:every} for $k\ge2$ when the first-order functional is not constant
	on the eigenfunctions at the level.}
	
	Another interesting question is whether the convergence rate $O(s)$
	as $s\downarrow0$ extends to every index when
	$1<p\le4-2\sqrt2$ or $p\ge4$, beyond the rates established in
	Theorem~\ref{v:1.17}.
	
	Finally, the characterization of the first-order terms as $p\to2$
	for the intermediate levels within a multiple eigenvalue cluster
	{\color{newgreen}of multiplicity at least $5$, other than the two lowest and the two highest levels,}
	provides a further direction for investigation.}

\subsection{Organization and notation}\label{sec:orga}
{\color{blue} The rest of this paper is organized as follows.
	In Sections~\ref{S:2} and~\ref{S:3}, we introduce the weak formulation
	and the associated functional setting.
	In Section~\ref{S:4}, we construct the variational eigenvalues,
	establish two-sided bounds and investigate their dependence on the domain.
	
	Then, we study the stability of the eigenvalues with respect to the
	parameters $s$ and $p$ in Section~\ref{S:5}, with particular emphasis
	on convergence rates and first-order expansions as $s\downarrow0$
	and $p\to2$.
	In Section~\ref{S:6}, we analyze the limit as $s\uparrow1$,
	establish the regularity of endpoint minimizers and derive the
	corresponding weak eigenvalue equations and quantitative convergence
	results.
	
	In Section~\ref{S:7}, we extend the spectral bounds and scaling
	properties to the endpoint problem.
	We investigate the spectral behavior under domain dilations
	in Section~\ref{S:8}, where we also establish quantitative stability
	estimates for the critical dilation thresholds.
	
	{\color{newgreen}Then, in} Section~\ref{S:9}, we focus on the quadratic case,
	establish norm resolvent convergence and derive first-order
	expansions with quadratic remainders.
In Section~\ref{S:fo}, we prove first-order laws for every level.
Finally, in Section~\ref{sec:num}, we present our finite
element approximation and investigate numerically the
asymptotic behavior of the variational eigenvalues, the
critical dilation thresholds and the resolvent expansion.
We also examine the sign of the first-order functional $S$
on a Gaussian test function.
We provide the required regularity estimates for the endpoint
resolvent in Appendix~\ref{app:reg}.
	
	Throughout the paper, we denote the fractional logarithmic
	$p$-Laplacian by $(-\Delta)^{s+\log}_p$ and its variational
	eigenvalues by $\lambda^{s+\log}_{k,p}$, following the notation
	of \cite{bgho}. All logarithms are natural and are denoted by $\ln$.}

{\small
\begin{longtable}{@{}p{0.27\textwidth}p{0.49\textwidth}>{\raggedright\arraybackslash}p{0.17\textwidth}@{}}
\hline
Symbol & Meaning & Defined in\\
\hline
\endhead
\hline
\endfoot
$|\Omega|$ (also $V$), $\rho_\Omega$, $t\Omega$ & volume and inradius of $\Omega$; dilate $\{tx:x\in\Omega\}$ & Section~\ref{sec:contrib}\\
$\norm u_p$, $\hat u$ & norm of $L^p(\R^N)$; unitary Fourier transform & \\
$\psi$, $\gamma_E$ & $\psi=\Gamma'/\Gamma$; Euler's constant & \\
$(-\Delta)^s_p$, $(-\Delta)^{s+\log}_p$ & fractional $p$-Laplacian; its derivative in $s$ & \eqref{e:1.1}, \eqref{e:2.6}\\
$C_{N,s,p}$, $B_{N,s,p}$ & normalization; its logarithmic derivative in $s$ & \eqref{e:2.1}, \eqref{e:2.2}\\
$K_{s,p}$, $R_{s,p}$ & kernel of $(-\Delta)^{s+\log}_p$; radius at which it changes sign & \eqref{e:2.3}, Section~\ref{S:3}\\
$F_{s,p}$, $Q_{s,p}$ & energies of $(-\Delta)^s_p$ and of $(-\Delta)^{s+\log}_p$ & \eqref{e:2.4}, \eqref{e:2.5}\\
$P_{s,p}$, $T_{s,p}$ & energies with $K^+_{s,p}$ and $K^-_{s,p}$; $Q_{s,p}=P_{s,p}-T_{s,p}$ & \eqref{e:3.1}\\
$X_{s,p}(\Omega)$ & energy space, $0<s<1$ & Definition~\ref{o:3.1}\\
$\operatorname{gen}(A)$, $\lambda^{s+\log}_{k,p}$ & Krasnosel'skii genus; genus levels of $Q_{s,p}$ & \eqref{e:4.1}\\
$\mu_{k,s,p}$, $\mu^{\rm loc}_{k,p}$ & genus levels of $F_{s,p}$ and of $E_p$ & Sections~\ref{S:4.2}, \ref{S:8.1}\\
$Q_{0,p}$, $X_{0,p}(\Omega)$, $\lambda^{\log}_{k,p}$ & energy, energy space and levels of the logarithmic $p$-Laplacian & \eqref{e:5.4}\\
$g_p(t)$, $\delta_hu$, $\omega_u(r)$ & $|t|^{p-2}t$; increment $u(\cdot+h)-u$; $\sup_{|h|\le r}\norm{\delta_hu}_p$ & Section~\ref{S:5}\\
$X$, $\kappa$, $\Phi_\tau$ & vector field, constant and map $\mathrm{id}+\tau X$ of the push into $\Omega$ & (M2) in Section~\ref{sec:tools}\\
$\varrho$, $\varrho_s$ & constants of the energies near $s=0$ & Section~\ref{sec:smallorder}\\
$p_*$, $\theta_p$ & $4-2\sqrt2$; $\frac p{2(p-2)}$ for $p>4$ & Theorem~\ref{v:1.17}\\
$E_R$, with $R=1+\operatorname{diam}\Omega$ & near energy at $s=0$ with cutoff $R$ & \eqref{e:cutR}\\
$E_p$, $G_u$, $D_u$, $A_p$ & gradient energy; $\int|u(x+z)-u(x)|^pdx$; its spherical quotient; $A_p=\frac{2p}{c_{N,p}}E_p$ & Section~\ref{sec:introone}\\
$a_{N,p}$, $b_{N,p}$, $c_{N,p}$ & constants at $s=1$ & Theorems~\ref{o:1.4}, \ref{i:rate}\\
$Q_{1,p}$, $X_{1,p}(\Omega)$, $\Lambda_{k,p}$ & endpoint energy, finite-energy domain and levels & \eqref{e:6.8}, \eqref{e:6.9}, Theorem~\ref{o:6.3}\\
$D_p(u)$ & endpoint deficit, $\int_0^1(A_p(u)-D_u(r))\frac{dr}r$ & \eqref{e:6.7}\\
$\mathcal M_{1,p}$, $S$ & normalized first minimizers of $Q_{1,p}$; functional of the first-order law at $s=1$ & Section~\ref{sec:introone}, \eqref{e:S}\\
$\mathcal M_{0,p}$, $\varphi_{0,p}$, $S_0$ & normalized first minimizers $\pm\varphi_{0,p}$ of $Q_{0,p}$; functional of the first-order law at $s=0$ & Section~\ref{sec:smallorder}, \eqref{e:S0}\\
$\dot{\mathcal R}_s$, $\dot{\mathcal R}_p$, $\mathcal R_a$, $\mathcal S_a$ & derivatives of the Rayleigh quotient in $s$ and $p$; the quotient at $a=(s,p)$; regularizing map & Section~\ref{sec:lip}, \eqref{e:DsDp}\\
{\color{newgreen}$K_k(a)$, $K_k^0$, $K_k^1$} & {\color{newgreen}normalized eigenfunctions at the $k$th level, for $a=(s,p)$, for $s=0$ and for $s=1$} & {\color{newgreen}Section~\ref{sec:fores}}\\
$V(\xi)$, $\Theta_u$, $F_u$ & $|\xi|^{(p-2)/2}\xi$; square of the $L^2$ modulus of $V(\nabla u)$; $A_p(u)-D_u$ & Section~\ref{sec:weakend}\\
$\mathcal G_{\omega,\epsilon}$, $\mathcal G_{t,\epsilon}$, $\ell_\epsilon(t)$ & approximating functionals and their $k$th genus level & Section~\ref{sec:allrate}\\
$L_s$, $L_1$, $R_s$, $R_1$ & operators of $Q_{s,2}$ and $Q_{1,2}$; $R_s=(L_s+1)^{-1}$ (in the proof of Theorem~\ref{o:9.1}, $(L_s+\zeta)^{-1}$) & Section~\ref{S:9}\\
$T_{k,p}$, $T_{k,s,p}$ & dilation at which a level vanishes & Section~\ref{S:8.2}\\
$D_{N,s,p}$, $\beta_{s,p}$, $L_k$ & constants of the lower bounds & Section~\ref{S:4.2}\\
\hline
\end{longtable}}
{\color{blue} \medskip
	\noindent\emph{Local notation.}
	Certain symbols are reused in different sections, with their meanings
	specified in the relevant context.
	In Section~\ref{S:2} and Lemma~\ref{o:5.2}, we use the convention
	$\delta_z u(x)=u(x)-u(x-z)$.}
\end{vadd}

\section{Normalization and weak differentiation}\label{S:2}\label{sec:2}
First, we specify the normalization of the fractional $p$-Laplacian and
justify order differentiation in the weak formulation. Following
\cite[Formula (1.4)]{bgho}, set
\begin{equation}
 C_{N,s,p}=\begin{cases}
 \dfrac{sp\,2^{2s-1}\Gamma((N+sp)/2)}{\pi^{N/2}\Gamma(1-s)},&0<s\le1/2,\\[8pt]
 \dfrac{sp\,2^{2(s-1)}\Gamma((N+sp)/2)}
 {\pi^{(N-1)/2}\Gamma(1-s)\Gamma((p+1)/2)},&1/2<s<1.
 \end{cases}\label{e:2.1}
\end{equation}
\begin{rev}
The ratio of the second branch to the first, evaluated at the same $s$,
is
\[
 \mathfrak r_p=\frac{\sqrt\pi}{2\Gamma((p+1)/2)}.
\]
The branches coincide exactly at $p=2$ and at a second exponent
$p_\circ\approx1.847416$. In fact, $\Gamma(1)=1>\Gamma(3/2)=\sqrt\pi/2$ and
$\psi(3/2)=2-\gamma_E-2\ln2>0$, so $\Gamma(x)<\Gamma(3/2)$ just to the left
of $3/2$. Strict convexity of $\ln\Gamma$ gives exactly one other root
in $(1,3/2)$. The uniform exclusion of $s=1/2$ in \eqref{e:1.2} keeps
each branch smooth for all $p>1$. At either matching exponent the
normalization and the weak form extend smoothly across $s=1/2$.
\end{rev}
On each
of $(0,1/2)$ and $(1/2,1)$ it is smooth, with
\begin{equation}
 B_{N,s,p}:=\partial_s\ln C_{N,s,p}
 =\frac1s+2\ln2+\frac p2\psi\left(\frac{N+sp}{2}\right)+\psi(1-s).
 \label{e:2.2}
\end{equation}
The logarithmic kernel is
\begin{equation}
 K_{s,p}(z)=C_{N,s,p}\frac{B_{N,s,p}-p\ln|z|}{|z|^{N+sp}},\qquad z\ne0.
 \label{e:2.3}
\end{equation}
For fixed $s,p$ we write $B=B_{N,s,p}$. For $u\in C_c^\infty(\R^N)$, we define
\begin{align}
 F_{s,p}(u)&=\frac{C_{N,s,p}}2\iint_{\R^{2N}}
 \frac{|u(x)-u(y)|^p}{|x-y|^{N+sp}}\,dx\,dy,\label{e:2.4}\\
 Q_{s,p}(u)&=\frac12\iint_{\R^{2N}}|u(x)-u(y)|^pK_{s,p}(x-y)\,dx\,dy.
 \label{e:2.5}
\end{align}
\vnewt{With these normalizations} the first variations of $F_{s,p}/p$ and $Q_{s,p}/p$ coincide with the weak fractional and fractional logarithmic $p$-Laplacians, respectively.

\begin{proposition}\label{o:2.1}
For fixed $p>1$ and $u\in C_c^\infty(\R^N)$, the map $s\mapsto F_{s,p}(u)$ is smooth on each of the intervals $(0,1/2)$ and $(1/2,1)$ and
\[
 \partial_sF_{s,p}(u)=Q_{s,p}(u).
\]
If $g_p(t)=|t|^{p-2}t$ and $u,\varphi\in C_c^\infty(\R^N)$, then
\begin{equation}
 \bigl\langle(-\Delta)^{s+\log}_pu,\varphi\bigr\rangle=\frac12\iint_{\R^{2N}}g_p(u(x)-u(y))(\varphi(x)-\varphi(y))K_{s,p}(x-y)\,dx\,dy\label{e:2.6}
\end{equation}
is the $s$-derivative of the weak fractional $p$-Laplacian pairing. This assertion holds for all parameters \eqref{e:1.2}, including $1<p<2$ with $sp\ge2(p-1)$, a regime in which the pointwise principal value may fail to exist even for smooth functions at nondegenerate extrema. The weak formulation \eqref{e:2.6} remains well defined because of the additional test-function increment.
\end{proposition}
\begin{proof}
Let us fix $p>1$ and $s_0\in(0,1)\setminus\{1/2\}$. Moreover, we choose numbers $a,b$ such that
\[
 0<a<s_0<b<1,\qquad[a,b]\subset(0,1/2)\quad\text{or}\quad[a,b]\subset(1/2,1).
\]
On this interval, the normalization $C_{N,s,p}$ is smooth, and both $C_{N,s,p}$ and its first derivative are bounded. For $z\ne0$, we set
\[
 H_s(z):=C_{N,s,p}|z|^{-N-sp}.
\]
Direct differentiation gives
\[
 \partial_sH_s(z)=C_{N,s,p}\frac{B_{N,s,p}-p\ln|z|}{|z|^{N+sp}}=K_{s,p}(z).
\]
Consequently, there exists a constant $A>0$, independent of $s\in[a,b]$, such that
\begin{equation}
 |H_s(z)|+|\partial_sH_s(z)|\le\begin{cases}A|z|^{-N-bp}(1+|\ln|z||),&0<|z|<1,\\[4pt]A|z|^{-N-ap}(1+\ln|z|),&|z|\ge1.\end{cases}\label{e:2.7}
\end{equation}
Now, we establish an integrable bound for the expressions appearing in the energy and in the weak pairing. For $u,\varphi\in C_c^\infty(\R^N)$, we write
\[
 \delta_zu(x):=u(x)-u(x-z),\qquad\delta_z\varphi(x):=\varphi(x)-\varphi(x-z).
\]
Since their gradients are bounded, the mean value theorem gives
\[
 |\delta_zu(x)|\le\|\nabla u\|_\infty|z|,\qquad|\delta_z\varphi(x)|\le\|\nabla\varphi\|_\infty|z|.
\]
Using $|g_p(t)|=|t|^{p-1}$, we obtain, for $|z|<1$,
\[
 |\delta_zu(x)|^p+|g_p(\delta_zu(x))\delta_z\varphi(x)|\le A_0|z|^p.
\]
For $|z|\ge1$, the same expression is bounded by a constant, because $u$ and $\varphi$ are bounded.

Let $D$ be a bounded set containing the supports of $u$ and $\varphi$. Both increments vanish unless $x\in D\cup(D+z)$, and $|D\cup(D+z)|\le2|D|$. Combining the preceding estimates with \eqref{e:2.7}, we obtain the following common majorant, uniform for $s\in[a,b]$, for the energy and weak-pairing integrands and their first derivatives with respect to $s$:
\[
 C\mathbf 1_{D\cup(D+z)}(x)\begin{cases}|z|^{-N+p(1-b)}(1+|\ln|z||),&0<|z|<1,\\|z|^{-N-ap}(1+\ln|z|),&|z|\ge1,\end{cases}
\]
for some constant $C>0$, independent of $s\in[a,b]$.

Indeed, integration first in $x$ and then in polar coordinates reduces its integrability to
\[
 \int_0^1r^{p(1-b)-1}(1+|\ln r|)\,dr<\infty\qquad\text{and}\qquad\int_1^\infty r^{-1-ap}(1+\ln r)\,dr<\infty.
\]
The first integral is finite because $b<1$, and the second because $a>0$.

Therefore, the dominated differentiation theorem applies. After the change of variables $z=x-y$, it yields
\begin{align*}
 \partial_sF_{s,p}(u)&=\frac12\iint_{\R^{2N}}|u(x)-u(y)|^p\partial_sH_s(x-y)\,dx\,dy\\
 &=\frac12\iint_{\R^{2N}}|u(x)-u(y)|^pK_{s,p}(x-y)\,dx\,dy=Q_{s,p}(u).
\end{align*}
Applying the same theorem to the weak pairing gives
\begin{multline*}
 \partial_s\left[\frac12\iint_{\R^{2N}}g_p(u(x)-u(y))(\varphi(x)-\varphi(y))H_s(x-y)\,dx\,dy\right]\\
 =\frac12\iint_{\R^{2N}}g_p(u(x)-u(y))(\varphi(x)-\varphi(y))K_{s,p}(x-y)\,dx\,dy.
\end{multline*}
This proves the asserted weak differentiation identity.

Finally, to establish the claimed $C^\infty$ regularity, let $m\ge1$ be an integer. The product rule gives
\[
 \partial_s^mH_s(z)=|z|^{-N-sp}\sum_{j=0}^m\binom mj\bigl(\partial_s^{m-j}C_{N,s,p}\bigr)(-p\ln|z|)^j.
\]
All derivatives of $C_{N,s,p}$ are bounded on $[a,b]$. The preceding domination argument therefore applies at every order, with $1+|\ln r|^m$ in place of $1+|\ln r|$. The corresponding radial integrals remain finite. Repeated differentiation under the integral sign proves that $s\mapsto F_{s,p}(u)$ is $C^\infty$ on $(0,1/2)$ and on $(1/2,1)$.
\end{proof}

\section{Functional setting and preliminary tools}\label{S:3}\label{sec:3}
Now, we introduce the energy space and establish the compactness and differentiability properties needed for the variational formulation of the eigenvalue problem.

We denote $K^+_{s,p}=\max(K_{s,p},0)$, $K^-_{s,p}=\max(-K_{s,p},0)$ and $R_{s,p}:=\exp(B_{N,s,p}/p)$. Then $K^+_{s,p}(z)=0$ for $|z|\ge R_{s,p}$, whereas $K^-_{s,p}(z)=0$ for $0<|z|\le R_{s,p}$. In particular, $K^-$ is integrable. Moreover, let us define
\begin{equation}
\begin{aligned}
 P_{s,p}(u)&:=\frac12\iint_{\R^{2N}}|u(x)-u(y)|^pK^+_{s,p}(x-y)\,dx\,dy,\\
 T_{s,p}(u)&:=\frac12\iint_{\R^{2N}}|u(x)-u(y)|^pK^-_{s,p}(x-y)\,dx\,dy.
\end{aligned}\label{e:3.1}
\end{equation}
Thus, we have $Q_{s,p}=P_{s,p}-T_{s,p}$.

\begin{definition}\label{o:3.1}
The zero-exterior energy space is
\[
 X_{s,p}(\Omega):=\{u\in L^p(\R^N):u=0\text{ a.e.\ in }\Omega^c,\ P_{s,p}(u)<\infty\},
\]
endowed with
\[
 \|u\|_{X_{s,p}}:=\bigl(\|u\|_p^p+P_{s,p}(u)\bigr)^{1/p}.
\]
\end{definition}

\begin{lemma}\label{o:3.2}
The functional $T_{s,p}$ is $C^1$ on $L^p(\R^N)$, and
\begin{equation}
 0\le T_{s,p}(u)\le\beta_{s,p}\|u\|_p^p,\qquad\beta_{s,p}:=\frac{2^{p-1}C_{N,s,p}|\mathbb S^{N-1}|}{ps^2}\,e^{-sB_{N,s,p}}.\label{e:3.2}
\end{equation}
Consequently,
\begin{equation}
 P_{s,p}(u)-\beta_{s,p}\|u\|_p^p\le Q_{s,p}(u)\le P_{s,p}(u).\label{e:3.3}
\end{equation}
\end{lemma}
\begin{proof}
Using $|a-b|^p\le2^{p-1}(|a|^p+|b|^p)$ gives $T_{s,p}(u)\le2^{p-1}\|K^-_{s,p}\|_1\|u\|_p^p$. A radial integration yields
\[
 \|K^-_{s,p}\|_1=C_{N,s,p}|\mathbb S^{N-1}|\int_{R_{s,p}}^{\infty}(p\ln r-B)r^{-1-sp}\,dr=\frac{C_{N,s,p}|\mathbb S^{N-1}|}{ps^2}e^{-sB}.
\]
The linear difference map $u\mapsto u(x)-u(y)$ is bounded from $L^p(\R^N)$ to $L^p(K^-_{s,p}(x-y)\,dx\,dy)$. The standard $C^1$ differentiability of the $p$-th power of the $L^p$ norm proves the remaining assertion. Its derivative is obtained by replacing $|u(x)-u(y)|^p$ with $pg_p(u(x)-u(y))(v(x)-v(y))$ in \eqref{e:3.1}.
\end{proof}

\begin{lemma}\label{o:3.3}
The space $X_{s,p}(\Omega)$ is a separable uniformly convex Banach space. It embeds continuously into $W^{s,p}(\R^N)$ and compactly into $L^p(\Omega)$. Moreover, $C_c^\infty(\Omega)$ is dense in $X_{s,p}(\Omega)$.
\end{lemma}
\begin{proof}
Throughout the proof, $s$ and $p$ are fixed, and we write $B=B_{N,s,p}$.

Let us choose $0<\rho<\min(1,R_{s,p})$ such that $B-p\ln\rho\ge1$. For $0<|z|<\rho$, we have
\[
 K^+_{s,p}(z)\ge C_{N,s,p}|z|^{-N-sp}.
\]
Consequently,
\[
 \iint_{|x-y|<\rho}\frac{|u(x)-u(y)|^p}{|x-y|^{N+sp}}\,dx\,dy\le\frac2{C_{N,s,p}}P_{s,p}(u).
\]
For the remaining part, the inequality $|a-b|^p\le2^{p-1}(|a|^p+|b|^p)$ gives
\[
 \iint_{|x-y|\ge\rho}\frac{|u(x)-u(y)|^p}{|x-y|^{N+sp}}\,dx\,dy\le2^p\|u\|_p^p\int_{|z|\ge\rho}|z|^{-N-sp}\,dz
 =\frac{2^p|\mathbb S^{N-1}|}{sp}\rho^{-sp}\|u\|_p^p.
\]
Thus
\begin{equation}
 [u]^p_{W^{s,p}(\R^N)}\le C_1\bigl(P_{s,p}(u)+\|u\|_p^p\bigr),\label{e:3.4}
\end{equation}
which proves the continuous embedding into $W^{s,p}(\R^N)$.

Let $D$ be a ball containing $\overline\Omega$. Every bounded sequence in $X_{s,p}(\Omega)$ is bounded in $W^{s,p}(D)$ by \eqref{e:3.4}. By \cite[Theorem 7.1]{dpv}, applied on the ball $D$ with $q=p$, a subsequence converges strongly in $L^p(D)$, and hence in $L^p(\Omega)$.

Next, we prove the asserted properties of the energy space. To do so, let us define the measure
\[
 d\mu(x,y):=K^+_{s,p}(x-y)\,dx\,dy
\]
and equip $E:=L^p(\R^N)\times L^p(\R^{2N},\mu)$ with the norm
\[
 \|(v,w)\|_E:=\bigl(\|v\|_p^p+\|w\|^p_{L^p(\mu)}\bigr)^{1/p}.
\]
The linear map
\[
 T:X_{s,p}(\Omega)\longrightarrow E,\qquad Tu:=\bigl(u,2^{-1/p}(u(x)-u(y))\bigr),
\]
is an isometry. Its image is closed. Indeed, suppose that $Tu_n\to(v,w)$ in $E$. After extracting a subsequence, $u_n\to v$ almost everywhere in $\R^N$ and
\[
 2^{-1/p}(u_n(x)-u_n(y))\to w(x,y)\quad\text{for $\mu$-almost every }(x,y).
\]
Since $\mu$ is absolutely continuous with respect to Lebesgue measure, these limits imply
\[
 w(x,y)=2^{-1/p}(v(x)-v(y))\quad\text{for $\mu$-almost every }(x,y).
\]
Moreover, $v=0$ almost everywhere in $\Omega^c$, since $u_n=0$ there and $u_n\to v$ in $L^p(\R^N)$. It follows that $v\in X_{s,p}(\Omega)$ and $Tv=(v,w)$.

The measure $\mu$ is $\sigma$-finite, and the space $E$ is a separable uniformly convex Banach space for $1<p<\infty$. Therefore, the same properties hold for its closed linear subspace $T(X_{s,p}(\Omega))$, and hence for $X_{s,p}(\Omega)$.

Finally, to prove density, we set
\[
 \nu(z):=K^+_{s,p}(z)+e^{-|z|}.
\]
This kernel is symmetric, has full support, and satisfies
\[
 \int_{\R^N}\min(1,|z|^p)\nu(z)\,dz<\infty.
\]
Indeed, near the origin, the relevant radial integral is bounded by a constant times
\[
 \int_0^\rho r^{p(1-s)-1}(1+|\ln r|)\,dr<\infty,
\]
whereas $K^+_{s,p}$ is integrable away from the origin and has bounded support.

Furthermore, we have
\[
 \iint_{\R^{2N}}|u(x)-u(y)|^pe^{-|x-y|}\,dx\,dy\le2^p\|e^{-|\cdot|}\|_{L^1(\R^N)}\|u\|_p^p.
\]
Thus the zero-exterior energy space associated with $\nu$ coincides with $X_{s,p}(\Omega)$, with equivalent norms. Since $\Omega$ has Lipschitz boundary, the density of $C_c^\infty(\Omega)$ follows from \cite[Theorem 3.11 (iii)]{foghem}.
\end{proof}

\begin{lemma}\label{o:3.4}
The functional $Q_{s,p}$ is $C^1$ on $X_{s,p}(\Omega)$ and is sequentially weakly lower semicontinuous. Its derivative is $p$ times \eqref{e:2.6}. On the sphere $\|u\|_p=1$, its sublevels are bounded in $X_{s,p}(\Omega)$.
\end{lemma}
\begin{proof}
The linear map $u\longmapsto u(x)-u(y)$ is bounded from $X_{s,p}(\Omega)$ into $L^p(\R^{2N},K^+_{s,p}(x-y)\,dx\,dy)$. Since the $p$-th power of the norm on an $L^p$ space is $C^1$ for $p>1$, the functional $P_{s,p}$ is $C^1$. Together with Lemma~\ref{o:3.2}, this implies that $Q_{s,p}=P_{s,p}-T_{s,p}$ is $C^1$, with
\[
 Q'_{s,p}(u)[v]=\frac p2\iint_{\R^{2N}}g_p(u(x)-u(y))(v(x)-v(y))K_{s,p}(x-y)\,dx\,dy.
\]
Let $u_n\rightharpoonup u$ in $X_{s,p}(\Omega)$. The compact embedding into $L^p(\Omega)$ and uniqueness of the weak limit imply that $u_n\to u$ strongly in $L^p(\Omega)$. Hence
\[
 T_{s,p}(u_n)\longrightarrow T_{s,p}(u).
\]
Since $P_{s,p}$ is convex and continuous, it is weakly lower semicontinuous. Therefore
\[
 Q_{s,p}(u)\le\liminf_{n\to\infty}P_{s,p}(u_n)-T_{s,p}(u)=\liminf_{n\to\infty}Q_{s,p}(u_n).
\]
Finally, if $\|u\|_p=1$ and $Q_{s,p}(u)\le M$, then \eqref{e:3.3} gives
\[
 P_{s,p}(u)\le M+\beta_{s,p},\qquad\|u\|^p_{X_{s,p}}\le1+M+\beta_{s,p}.
\]
Thus, for any $M\in\R$, the set $\{u\in X_{s,p}(\Omega):\|u\|_p=1,\ Q_{s,p}(u)\le M\}$ is bounded in $X_{s,p}(\Omega)$.
\end{proof}

\begin{vadd}
\subsection{Translations and the inward push}\label{sec:tools}
We collect two preliminary tools that we use throughout the paper.
We denote by $G_u$ the function defined by
$G_u(z)=\norm{u(\cdot+z)-u}_p^p$.

\medskip
{\color{blue}
\noindent\textbf{Besov spaces.}
We recall the characterization of the Besov spaces used below.
For $0<\alpha<1$ and $1<q<\infty$, we set
$$
B^\alpha_{q,\infty}(\R^N)
=
\left\{
f\in L^q(\R^N):
[f]_{B^\alpha_{q,\infty}(\R^N)}<\infty
\right\},
$$
where
$$
[f]_{B^\alpha_{q,\infty}(\R^N)}
:=
\sup_{0<|h|\le1}
\frac{\norm{f(\cdot+h)-f}_{L^q(\R^N)}}{|h|^\alpha}.
$$
The corresponding norm is given by
$$
\norm{f}_{B^\alpha_{q,\infty}(\R^N)}
=
\norm{f}_{L^q(\R^N)}
+[f]_{B^\alpha_{q,\infty}(\R^N)}.
$$
For vector-valued functions, we use the Euclidean norm in the
target space. Moreover, for $0<\alpha<1$, we use the characterization
$$
B^{1+\alpha}_{q,\infty}(\R^N)
=
\left\{
u\in W^{1,q}(\R^N):
\nabla u\in B^\alpha_{q,\infty}(\R^N;\R^N)
\right\}.
$$
}
\medskip

\textbf{(M1) Translations.} For $u\in W^{s,p}(\mathbb R^N)$, $r>0$, $|y|\le r$:
\begin{equation} G_u(y)\le K_1r^{sp}\Fsp(u)/C_{N,s,p},\qquad K_1=K_1(N,s,p).\label{e:A.1}\end{equation}
\emph{Proof.} For any $z$, $\|u(\cdot+y)-u\|_p\le\|u(\cdot+y)-u(\cdot+z)\|_p+\|u(\cdot+z)-u\|_p= G_u(y-z)^{1/p}+ G_u(z)^{1/p}$, so $G_u(y)\le2^{p-1}( G_u(y-z)+ G_u(z))$. Average over $z\in\mathcal A=\{2r\le|z|\le4r\}$, $|\mathcal A|=a_Nr^N$. Then $y-z$ ranges in $\{r\le|w|\le5r\}$ and
\[\int_{\mathcal A} G_u(z)dz\le(4r)^{N+sp}\!\int G_u|z|^{-N-sp}=\tfrac{2(4r)^{N+sp}}{C_{N,s,p}}\Fsp(u),\quad \int_{\mathcal A} G_u(y-z)dz\le\tfrac{2(5r)^{N+sp}}{C_{N,s,p}}\Fsp(u).\]
Hence \eqref{e:A.1} with $K_1=2^p(4^{N+sp}+5^{N+sp})/a_N$. \qed

\textbf{(M2) Pushing the domain inward.} (Standard fact on Lipschitz domains, e.g.\ Hofmann--Mitrea--Taylor \cite{hmt} on transversal vector fields{\color{newgreen}; we include a short proof}.) There are $X\in C_c^\infty(\mathbb R^N;\mathbb R^N)$ and $\kappa,t_1>0$ such that $B(x+tX(x),\kappa t)\subset\Omega$ for all $x\in\overline\Omega$, $0<t\le t_1$.
{\color{newgreen}

\emph{Proof.} Since $\partial\Omega$ is compact, it is covered by finitely many bounded open sets $U_1,\dots,U_m$ with the following property. There are unit vectors $e_i$ and $L\ge1$ such that, in orthonormal coordinates $x=(x',x_N)$ with last axis $e_i$, $\Omega\cap U_i=\{x\in U_i:x_N>\varphi_i(x')\}$ with an $L$-Lipschitz function $\varphi_i$, and $\overline\Omega\cap U_i=\{x\in U_i:x_N\ge\varphi_i(x')\}$. For $N=1$ the $\varphi_i$ are constants. We choose $\psi_i\in C_c^\infty(U_i)$ with $\psi_i\ge0$, $\sum_i\psi_i\le1$, and $\sum_i\psi_i=1$ in a neighborhood of $\partial\Omega$, and define
\begin{equation}
 X=\sum_{i=1}^m\psi_ie_i .\tag{M2a}\label{e:fieldX}
\end{equation}
Let $c=\frac1{2(1+L)}$, and let $\delta>0$ be such that the $2\delta$-neighborhood of $\operatorname{supp}\psi_i$ lies in $U_i$ for every $i$. Let $y$ have distance at most $\delta$ from $\operatorname{supp}\psi_i$, and let $0<\tau\le\frac\delta2$. (a) If $y\in\overline\Omega$, then $B(y+\tau e_i,c\tau)\subset\Omega$, because for $|b|<c\tau$ we have
\[
 y_N+\tau+b_N\ge\varphi_i(y')+\tau-c\tau>\varphi_i(y')+Lc\tau\ge\varphi_i(y'+b').
\]
(b) If $y\in\Omega$, then $y+\tau e_i\in\Omega$.

Let $x\in\overline\Omega$ and $0<t\le t_1$. If $\sum_i\psi_i(x)<1$, then $x$ has at least some fixed distance $\delta'>0$ from $\partial\Omega$. As $|X|\le1$, the ball $B(x+tX(x),t)$ lies in $\Omega$ if $2t_1\le\delta'$. If $\sum_i\psi_i(x)=1$, then $\psi_{i_0}(x)\ge\frac1m$ for some $i_0$. By (a), $B(x+t\psi_{i_0}(x)e_{i_0},\frac{ct}m)\subset\Omega$. We translate this ball successively by the vectors $t\psi_i(x)e_i$ with $i\ne i_0$ and $\psi_i(x)>0$. All its points stay within distance $2t$ of $x\in\operatorname{supp}\psi_i$, so for $2t_1\le\frac\delta2$ the ball stays in $\Omega$, by (b). The last ball is $B(x+tX(x),\frac{ct}m)$. This proves (M2) with $\kappa=\frac cm$. \qed}

We set $\eta=\|\nabla X\|_\infty$, $\Phi_t=\mathrm{id}+tX$. For $\eta t<\frac12$, $\Phi_t$ is a $C^1$-diffeomorphism of $\mathbb R^N$ with
\[(1-\eta t)|x-x'|\le|\Phi_t(x)-\Phi_t(x')|,\qquad(1-\eta t)^N\le\det D\Phi_t\le(1+\eta t)^N,\]
and $\Phi_t(\overline\Omega)+\overline{B_r}\subset\Omega$ for every $r<\kappa t$. For $u\in W^{s,p}$ with $u=0$ outside $\Omega$, we set $\tilde u=u\circ\Phi_t^{-1}$ (zero outside $\Phi_t(\Omega)$). Change of variables gives
\begin{equation}(1-\eta t)^N\|u\|_p^p\le\|\tilde u\|_p^p\le(1+\eta t)^N\|u\|_p^p,\qquad\Fsp(\tilde u)\le\gamma_t\Fsp(u),\quad\gamma_t=\tfrac{(1+\eta t)^{2N}}{(1-\eta t)^{N+sp}}\to1.\label{e:A.3}\end{equation}
The map $u\mapsto\tilde u$ is a linear homeomorphism of the corresponding $W^{s,p}$ spaces (the same computation applies to $\Phi_t^{-1}$).
\end{vadd}

\section{Variational eigenvalues and two-sided estimates}\label{S:4}\label{sec:4}
In this section, we construct the variational eigenvalues by means of the Krasnosel'skii genus and establish two-sided estimates for their growth and for their partial sums. In addition, we study their dependence on the geometry of the domain.

\subsection{Minimax construction}\label{S:4.1}
Let $S_{s,p}:=\{u\in X_{s,p}(\Omega):\|u\|_p=1\}$. For a nonempty compact symmetric set $A$ not containing $0$, its Krasnosel'skii genus $\operatorname{gen}(A)$ is the least integer $m\ge1$ for which there is an odd continuous map from $A$ to $\R^m\setminus\{0\}$, and is $+\infty$ if no such integer exists. We set
\begin{equation}
\begin{aligned}
 \mathcal A_{k,s,p}&:=\{A\subset S_{s,p}:A\text{ compact and symmetric in }X_{s,p},\ \operatorname{gen}(A)\ge k\},\\
 \lambda^{s+\log}_{k,p}(\Omega)&:=\inf_{A\in\mathcal A_{k,s,p}}\ \sup_{u\in A}Q_{s,p}(u).
\end{aligned}\label{e:4.1}
\end{equation}
For $p\ne2$, our results concern the sequence defined by \eqref{e:4.1}. Whether this sequence exhausts the weak eigenvalues is a separate question.

We use the standard genus facts that the sphere in a $k$-dimensional real vector space has genus $k$, and that an odd continuous map $A\to\R^m$ must vanish if $\operatorname{gen}(A)>m$. For the underlying even minimax principle, we refer to \cite{rabinowitz}.

\begin{proposition}\label{o:4.1}
The restriction of $Q_{s,p}$ to $S_{s,p}$ satisfies the Palais--Smale condition. Each finite level \eqref{e:4.1} is a critical value and hence a weak eigenvalue. The first one is the minimum of $Q_{s,p}$ on $S_{s,p}$.
\end{proposition}
\begin{proof}
Let $(u_j)\subset S_{s,p}$ be a Palais--Smale sequence. By \eqref{e:3.3}, $(u_j)$ is bounded in $X_{s,p}(\Omega)$. Reflexivity and compactness therefore yield, after extraction,
\[
 u_j\rightharpoonup u\quad\text{in }X_{s,p}(\Omega),\qquad u_j\to u\quad\text{in }L^p(\Omega),\qquad\|u\|_p=1.
\]
Let us set $\mathcal N_p(v):=\|v\|_p^p$. By homogeneity,
\[
 Q'_{s,p}(u_j)[u_j]=pQ_{s,p}(u_j),\qquad\mathcal N'_p(u_j)[u_j]=p.
\]
The tangent projections
\[
 \Pi_jv:=v-\frac{\mathcal N'_p(u_j)[v]}p\,u_j
\]
are uniformly bounded on $X_{s,p}(\Omega)$. Indeed, H\"older's inequality and $\|u_j\|_p=1$ give
\[
 \|\Pi_jv\|_{X_{s,p}}\le\bigl(1+\|u_j\|_{X_{s,p}}\bigr)\|v\|_{X_{s,p}},
\]
and $(u_j)$ is bounded in $X_{s,p}(\Omega)$. The vanishing constrained derivative therefore implies
\[
 Q'_{s,p}(u_j)-Q_{s,p}(u_j)\mathcal N'_p(u_j)\longrightarrow0\quad\text{in }X_{s,p}(\Omega)^*.
\]
Testing with $u_j-u$ and using the boundedness of $Q_{s,p}(u_j)$ and the strong convergence in $L^p$ gives
\[
 Q'_{s,p}(u_j)[u_j-u]\longrightarrow0.
\]
Moreover, since $T_{s,p}$ is $C^1$ on $L^p$, $T'_{s,p}(u_j)[u_j-u]\longrightarrow0$. Thus, we have $P'_{s,p}(u_j)[u_j-u]\longrightarrow0$. By convexity of $P_{s,p}$, we get
\[
 P_{s,p}(u_j)-P_{s,p}(u)\le P'_{s,p}(u_j)[u_j-u].
\]
Combining this inequality with weak lower semicontinuity yields $P_{s,p}(u_j)\longrightarrow P_{s,p}(u)$. Together with convergence in $L^p$, this implies
\[
 \|u_j\|_{X_{s,p}}\longrightarrow\|u\|_{X_{s,p}}.
\]
Since $X_{s,p}(\Omega)$ is uniformly convex, weak convergence and convergence of norms imply $u_j\to u$ strongly in $X_{s,p}(\Omega)$. This proves the Palais--Smale condition.

The set $S_{s,p}$ is a closed symmetric $C^1$ submanifold of $X_{s,p}(\Omega)$, not containing $0$. Indeed, $\mathcal N_p$ is $C^1$ and $\mathcal N'_p(u)[u]=p$ for every $u\in S_{s,p}$, so $1$ is a regular value of $\mathcal N_p$. The restriction of $Q_{s,p}$ to $S_{s,p}$ is even, $C^1$, bounded below, and satisfies the Palais--Smale condition proved above. Therefore, the genus minimax argument on $C^1$ manifolds in \cite[Corollary 4.1 and its proof]{szulkin} shows that every finite level in \eqref{e:4.1} is a critical value.

At a critical point $u\in S_{s,p}$, there exists $\lambda\in\R$ such that
\[
 Q'_{s,p}(u)=\lambda\mathcal N'_p(u).
\]
Testing with $u$ gives $\lambda=Q_{s,p}(u)$. Dividing the variational identity by $p$, we obtain
\begin{equation}
 \frac12\iint_{\R^{2N}}g_p(u(x)-u(y))(v(x)-v(y))K_{s,p}(x-y)\,dx\,dy=\lambda\int_\Omega|u|^{p-2}uv\,dx\label{e:4.2}
\end{equation}
for any $v\in X_{s,p}(\Omega)$. Hence each finite minimax level is a weak eigenvalue.

Finally, since $\{u,-u\}$ has genus $1$ for any $u\in S_{s,p}$ and $Q_{s,p}$ is even,
\[
 \lambda^{s+\log}_{1,p}=\inf_{u\in S_{s,p}}Q_{s,p}(u).
\]
A minimizing sequence is bounded in $X_{s,p}(\Omega)$. Its weak limit belongs to $S_{s,p}$ by compactness in $L^p$, and attains the infimum by weak lower semicontinuity of $Q_{s,p}$.
\end{proof}

\subsection{Lower bound}\label{S:4.2}
In this subsection, we first compare the logarithmic energy $Q_{s,p}$ with the fractional energy $F_{s,p}$ defined in \eqref{e:2.4}. Then, we combine this comparison with the genus constraint and local estimates on cubes to derive lower bounds for the variational eigenvalues.

\begin{proposition}[Logarithmic lower bound for the energy]\label{o:4.2}
Let $\sigma_{N-1}=|\mathbb S^{N-1}|$ and set
\[
 D_{N,s,p}:=\frac{2^{p-1}C_{N,s,p}\sigma_{N-1}}{sp}\exp(1-sB_{N,s,p}).
\]
For any $u\in X_{s,p}(\Omega)$ with $\|u\|_{L^p(\R^N)}=1$, we have
\begin{equation}
 Q_{s,p}(u)\ge\frac{F_{s,p}(u)}s\ln\left(\frac{F_{s,p}(u)}{D_{N,s,p}}\right).\label{e:4.3}
\end{equation}
In particular, $Q_{s,p}(u)\ge-D_{N,s,p}/(es)$.
\end{proposition}
\begin{proof}
For $z\in\R^N$, we set
\[
  G_u(z):=\int_{\R^N}|u(x+z)-u(x)|^p\,dx,\qquad I:=\int_{\R^N}\frac{ G_u(z)}{|z|^{N+sp}}\,dz=\frac{2F_{s,p}(u)}{C_{N,s,p}}.
\]
The normalization of $u$ gives $0\le G_u(z)\le2^p$. Moreover, $I$ is finite by \eqref{e:3.4} and strictly positive, since a function with zero fractional seminorm is constant almost everywhere and $u$ has unit $L^p$-norm.

We choose $R>0$ so that
\[
 I=\frac{2^p\sigma_{N-1}}{sp}R^{-sp},
\]
and set $\tau_0(z)=2^p\mathbf 1_{\{|z|\ge R\}}$. Then $G_u$ and $\tau_0$ have the same integral with respect to $|z|^{-N-sp}\,dz$. For $0<|z|<R$, both $\ln(R/|z|)$ and $G_u(z)-\tau_0(z)$ are nonnegative. For $|z|>R$, both are nonpositive. Hence, we have
\[
 \int_{\R^N}\ln\left(\frac R{|z|}\right)\frac{ G_u(z)-\tau_0(z)}{|z|^{N+sp}}\,dz\ge0.
\]
The logarithmic integrals are finite by the definition of $X_{s,p}(\Omega)$ near the origin and the bound $G_u\le2^p$ at infinity. Cancelling the terms containing $\ln R$ by equality of the weighted integrals gives
\[
 \int_{\R^N}\ln(1/|z|)\frac{ G_u(z)}{|z|^{N+sp}}\,dz\ge2^p\sigma_{N-1}\int_R^{\infty}r^{-1-sp}\ln(1/r)\,dr=I\left(-\ln R-\frac1{sp}\right).
\]
Using \eqref{e:2.3} and \eqref{e:2.5}, we obtain
\[
 Q_{s,p}(u)\ge F_{s,p}(u)\left(B_{N,s,p}-p\ln R-\frac1s\right).
\]
Since $R^{-sp}=spI/(2^p\sigma_{N-1})$, substitution of $I=2F_{s,p}(u)/C_{N,s,p}$ yields \eqref{e:4.3}. The last assertion follows by minimizing $t\mapsto(t/s)\ln(t/D_{N,s,p})$ over $t>0$.
\end{proof}
To pass to the variational eigenvalues, let us define the nondecreasing function
\begin{equation}
 g_{N,s,p}(t):=\begin{cases}-D_{N,s,p}/(es),&0\le t\le D_{N,s,p}/e,\\[4pt]\dfrac ts\ln\left(\dfrac t{D_{N,s,p}}\right),&t>D_{N,s,p}/e.\end{cases}\label{e:4.4}
\end{equation}
Let $\mu_{k,s,p}(\Omega)$ denote the $k$-th genus minimax level of $F_{s,p}$ on the unit $L^p$-sphere of
\[
 \{u\in W^{s,p}(\R^N):u=0\text{ a.e.\ in }\Omega^c\},
\]
with compactness taken in the $W^{s,p}(\R^N)$-topology. Then, we get
\begin{equation}
 \lambda^{s+\log}_{k,p}(\Omega)\ge g_{N,s,p}\bigl(\mu_{k,s,p}(\Omega)\bigr),\qquad k\ge1.\label{e:4.5}
\end{equation}
Indeed, by \eqref{e:3.4}, the inclusion of $X_{s,p}(\Omega)$ into the fractional space is continuous and odd. Thus the image of each compact symmetric set admissible in \eqref{e:4.1} is compact in the fractional topology and has genus at least $k$. For every such set $A$, \eqref{e:4.3} and the monotonicity of $g_{N,s,p}$ give
\[
 \sup_{u\in A}Q_{s,p}(u)\ge g_{N,s,p}\left(\sup_{u\in A}F_{s,p}(u)\right)\ge g_{N,s,p}\bigl(\mu_{k,s,p}(\Omega)\bigr).
\]
Taking the infimum over $A$ yields \eqref{e:4.5}.

Next, we derive a lower bound directly from averages over cubes. To do so, we fix a cube $Q_0$ of side length $L$ containing $\overline\Omega$ and divide it into $M^N$ cubes $Q_\alpha$ of side length $h=L/M$.

\begin{lemma}\label{o:4.3}
If $u\in X_{s,p}$ has zero average on every $Q_\alpha$ and $d=\sqrt Nh<R_{s,p}$, then
\begin{equation}
 Q_{s,p}(u)\ge\left\{\frac{C_{N,s,p}}{2N^{(N+sp)/2}}h^{-sp}\bigl(B_{N,s,p}-p\ln(\sqrt Nh)\bigr)-\beta_{s,p}\right\}\|u\|_p^p.\label{e:4.6}
\end{equation}
\end{lemma}
\begin{proof}[Proof of Lemma~\ref{o:4.3}]
For simplicity, we write $B=B_{N,s,p}$. On $(0,R_{s,p})$ the function
$(B-p\ln r)r^{-N-sp}$ is positive and decreasing, since its derivative is
$-r^{-N-sp-1}[(N+sp)(B-p\ln r)+p]<0$.
Jensen's inequality and the zero-average condition give
\[
 |u(x)|^p=\left|h^{-N}\int_{Q_\alpha}(u(x)-u(y))\,dy\right|^p
 \le h^{-N}\int_{Q_\alpha}|u(x)-u(y)|^p\,dy.
\]
After integration and summation,
$\sum_\alpha\iint_{Q_\alpha\times Q_\alpha}|u(x)-u(y)|^p\,dx\,dy
\ge h^N\norm u_p^p$. On these pairs $|x-y|\le d$.
We restrict the positive energy to these pairs and use the
monotonicity of the kernel. Subtracting the negative-tail
bound \eqref{e:3.2}, we obtain \eqref{e:4.6}.
\end{proof}
\begin{proposition}[An explicit lower estimate]\label{o:4.4}
For $M\ge1$ with $\sqrt N L/M<R_{s,p}$ and $k>M^N$,
\begin{equation}
 \lambda^{s+\log}_{k,p}(\Omega)\ge
 \frac{C_{N,s,p}}{2N^{(N+sp)/2}}\left(\frac ML\right)^{sp}
 \left(B_{N,s,p}+p\ln\frac M{\sqrt N L}\right)-\beta_{s,p}.
 \label{e:4.7}
\end{equation}
\end{proposition}
\begin{proof}
For an admissible set $A\in\mathcal A_{k,s,p}$, the odd continuous map
$u\mapsto(\int_{Q_\alpha}u)_{\alpha=1}^{M^N}$ must vanish because
$\operatorname{gen}(A)\ge k>M^N$. We apply Lemma~\ref{o:4.3} to the resulting normalized
function and then minimize over $A$.
\end{proof}
\begin{rev}
The next argument counts only heavily occupied cells and uses the zero
exterior condition on all others. It removes boundary-counting limits
and gives a volume lower bound for every index.
\begin{proposition}[Universal volume lower bound]\label{o:4.5}
Let $V=|\Omega|$ and $g=g_{N,s,p}$ be defined in \eqref{e:4.4}. Then for every $k\ge1$,
\begin{equation}
 \lambda^{s+\log}_{k,p}(\Omega)\ge g(L_k),\qquad
 L_k=\frac{C_{N,s,p}}{2N^{(N+sp)/2}}\left(\frac{k}{2V}\right)^{sp/N}.
 \label{e:4.8}
\end{equation}
There are positive constants $c_*,C_*,c_{**},C_{**}$ depending only on
$N,s,p$ such that, for every $k\ge1$,
\begin{align}
 \lambda^{s+\log}_{k,p}(\Omega)&\ge
 c_*(k/V)^{sp/N}\ln(1+k/V)-C_*,\label{e:4.8a}\\
 \sum_{j=1}^k\lambda^{s+\log}_{j,p}(\Omega)&\ge\sum_{j=1}^kg(L_j)
 \ge c_{**}V^{-sp/N}k^{1+sp/N}\ln(1+k/V)-C_{**}k.
 \label{e:4.8b}
\end{align}
\end{proposition}
\begin{proof}
We partition $\R^N$ into half-open cubes of side length
$h=(2V/k)^{1/N}$. We say that a cube $Q$ is heavily occupied
if $|Q\cap\Omega|>h^N/2$.
Their number $m$ is less than $k$: if $m>0$, then
$mh^N/2<\sum_{Q\text{ heavy}}|Q\cap\Omega|\le V$.
Let us fix an admissible genus-$k$ set $A$. The odd continuous map consisting of
the $m$ integrals $\int_Q u$ on the heavy cubes vanishes at some $u\in A$.
If $m=0$, we choose any $u\in A$. In either case $\norm u_p=1$.

On every heavy cube, the zero mean and Jensen's inequality give
\[
 \iint_{Q\times Q}|u(x)-u(y)|^p\,dx\,dy\ge h^N\int_Q|u|^p\,dx.
\]
On every other cube let $Z=Q\setminus\Omega$. The function vanishes on $Z$
and $|Z|\ge h^N/2$. The two disjoint occupied--zero cross sets give
\[
 \iint_{Q\times Q}|u(x)-u(y)|^p\,dx\,dy
 \ge2|Z|\int_Q|u|^p\,dx\ge h^N\int_Q|u|^p\,dx.
\]
Summing over all cubes and using $|x-y|\le\sqrt N h$ on each cube yields
\[
 1\le h^{-N}\sum_Q\iint_{Q\times Q}|u(x)-u(y)|^p\,dx\,dy
 \le\frac{2N^{(N+sp)/2}}{C_{N,s,p}}h^{sp}F_{s,p}(u).
\]
Hence $F_{s,p}(u)\ge L_k$, and Proposition~\ref{o:4.2} gives
$\sup_AQ_{s,p}\ge g(L_k)$. Then, we take the infimum over all admissible sets $A$.
For $L_k=b(k/V)^{sp/N}$, comparison of the large-argument logarithms gives
$g(bx^{sp/N})\ge c_*x^{sp/N}\ln(1+x)-C_*$; the remaining bounded interval
is absorbed in $C_*$. We obtain the first inequality for the sums by summing the
corresponding bounds. For the second inequality, we retain only
the positive terms with $j\ge\lceil k/2\rceil$, use
$\ln(1+x/2)\ge\tfrac12\ln(1+x)$, and keep the linear negative
error term.
\end{proof}
The constants in Lemma~\ref{o:3.2} and Proposition~\ref{o:4.2} obey the useful identity
\[
 D_{N,s,p}=es\,\beta_{s,p},\qquad -D_{N,s,p}/(es)=-\beta_{s,p}.
\]
Thus Proposition~\ref{o:4.2} improves the energy-dependent comparison, with the
same constant lower floor. For comparison, \cite[equation (1.5)]{hasanov} proves the
all-index fractional bound of order $V^{-sp/N}k^{sp/N}$. Its energy is the
unnormalized double integral, so its levels must be multiplied by
$C_{N,s,p}/2$ to match $F_{s,p}$. Formula \eqref{e:4.5} transfers such bounds through
the logarithmic envelope, whereas the argument above gives an explicit
direct construction. {\color{newgreen}No proof in this paper uses \cite{hasanov}. In fact the last display of the preceding proof gives, with an explicit constant, the bound for the unnormalized energy: every admissible set of genus at least $k$, and in the same way every symmetric set of genus at least $k$ that is compact in $W^{s,p}(\R^N)$ and consists of functions with $\norm u_p=1$ and $u=0$ outside $\Omega$, contains a function $u$ with
\[
 \iint_{\R^{2N}}\frac{|u(x)-u(y)|^p}{|x-y|^{N+sp}}\,dx\,dy\ge N^{-(N+sp)/2}\Bigl(\frac k{2V}\Bigr)^{sp/N},\qquad\norm u_p=1 .
\]}
\end{rev}

\subsection{Upper bound}\label{S:4.3}
Let us choose an interior cube of side length $\ell\le1/2$ with closure in $\Omega$,
and $\varphi\in C_c^\infty((0,1)^N)$ with $\norm\varphi_p=1$. We set
\[
 J_{s,p}(\varphi)=\iint_{\R^{2N}}\frac{|\varphi(x)-\varphi(y)|^p}{|x-y|^{N+sp}}\,dx\,dy,
 \qquad
 L_{s,p}(\varphi)=\iint_{\R^{2N}}\frac{|\varphi(x)-\varphi(y)|^p|\ln|x-y||}{|x-y|^{N+sp}}\,dx\,dy.
\]
Both are finite.
\begin{proposition}[An explicit upper estimate]\label{o:4.6}
Let $M=\lceil k^{1/N}\rceil$ and $h=\ell/M$. Then
\begin{equation}
 \lambda^{s+\log}_{k,p}(\Omega)\le2^{p-2}C_{N,s,p}h^{-sp}
 [(|B_{N,s,p}|+p\ln(1/h))J_{s,p}(\varphi)+pL_{s,p}(\varphi)].\label{e:4.9}
\end{equation}
\end{proposition}
\begin{proof}
We divide the interior cube into $M^N$ cells of side $h$ and select $k$ of them. If $x_i$ is the lower corner of the $i$-th selected cell, we set
\[
 \varphi_i(x):=h^{-N/p}\varphi((x-x_i)/h),\qquad i=1,\dots,k.
\]
These functions have disjoint supports and unit $L^p$ norm. Therefore $u=\sum_ia_i\varphi_i$ satisfies $\|u\|_p^p=\sum_i|a_i|^p$. For each pair $(x,y)$, at most two of the numbers $a_i(\varphi_i(x)-\varphi_i(y))$ are nonzero. Hence, we get
\begin{equation}
 |u(x)-u(y)|^p\le2^{p-1}\sum_i|a_i|^p|\varphi_i(x)-\varphi_i(y)|^p.\label{e:4.10}
\end{equation}
This factor is independent of $k$.

Since $K^+_{s,p}(z)\le C_{N,s,p}(|B|+p|\ln|z||)|z|^{-N-sp}$, a change of variables yields
\[
 P_{s,p}(\varphi_i)\le\frac{C_{N,s,p}}2h^{-sp}\bigl[(|B|+p\ln(1/h))J_{s,p}(\varphi)+pL_{s,p}(\varphi)\bigr].
\]
We multiply both sides of \eqref{e:4.10} by $K^+_{s,p}(x-y)$, integrate over $\R^{2N}$, and use the inequality $Q_{s,p}\le P_{s,p}$. On the sphere $\sum|a_i|^p=1$, this gives \eqref{e:4.9}. That sphere is compact in the finite-dimensional space spanned by the $\varphi_i$, is symmetric, and has genus $k$. It is therefore an admissible set in \eqref{e:4.1}.
\end{proof}

\begin{proof}[Proof of Theorem~\ref{o:1.1}\vnewt{: first assertions and part (i)}]
The upper bound proves that all minimax levels are finite; the universal lower bound $-\beta_{s,p}$ follows from \eqref{e:3.3}. Proposition~\ref{o:4.1} makes them eigenvalues. Their monotonicity follows from the inclusion $\mathcal A_{k+1,s,p}\subset\mathcal A_{k,s,p}$. For large $k$, we put $M=\lfloor(k-1)^{1/N}\rfloor$ in \eqref{e:4.7}. Then $M^N<k$, $M$ is comparable to $k^{1/N}$, and the positive expression there is bounded below by a constant times $k^{sp/N}\ln k$. Similarly, \eqref{e:4.9}, with $M=\lceil k^{1/N}\rceil$, is bounded above by a constant times the same quantity. Enlarging $D$ covers the finitely many remaining $k$. This gives \eqref{e:1.3} and divergence to infinity.

For the upper sum bound, we use $\sum_{j\le k}j^{sp/N}\ln(1+j)\le k^{1+sp/N}\ln(1+k)$. For the lower one, we restrict this sum to $\lceil k/2\rceil\le j\le k$, where each summand is bounded below by a fixed positive multiple of $k^{sp/N}\ln(1+k)$. Summing the $-D$ terms gives $-Dk$. Adjusting the constants for $k=1$ completes the proof of \eqref{e:1.4}. The dependence on the volume is made explicit in Proposition~\ref{o:4.9}.
\end{proof}

Now, we give an upper bound with explicit constants by choosing a product of one-dimensional tent functions as a trial function. We write $\sigma_{N-1}=|\mathbb S^{N-1}|$ and $a_+=\max\{a,0\}$.

\begin{proposition}[An explicit interior-cube bound]\label{o:4.7}
Assume that $\Omega$ contains an open cube of side $\ell>0$. In addition, we set
\[
 M_{N,p}:=(p+1)N^{\max\{1,p/2\}},\qquad A_{N,s,p}:=\frac{C_{N,s,p}\sigma_{N-1}2^{p-1}M^s_{N,p}}p.
\]
For $q>0$, we define
\begin{equation}
 U_{s,p}(q):=A_{N,s,p}q^{sp}\left[\frac{(B_{N,s,p}+\ln M_{N,p}+p\ln q)_+}{s(1-s)}+\frac1{(1-s)^2}\right].\label{e:4.11}
\end{equation}
Then, with $q_j=\lceil j^{1/N}\rceil/\ell$, we have
\begin{equation}
 \lambda^{s+\log}_{k,p}(\Omega)\le U_{s,p}(q_k),\qquad\sum_{j=1}^k\lambda^{s+\log}_{j,p}(\Omega)\le\sum_{j=1}^kU_{s,p}(q_j)\le kU_{s,p}(q_k)\label{e:4.12}
\end{equation}
for every $k\ge1$.
\end{proposition}
\noindent\textit{Proof.} On the unit cube centered at the origin, let us take the function
\[
 \phi(x)=(p+1)^{N/p}\prod_{i=1}^N(1-2|x_i|)_+,
\]
extended by zero to $\R^N$. Direct integration gives
\[
 \|\phi\|_p=1,\qquad\|\partial_i\phi\|_p^p=2^p(p+1),\qquad\|\nabla\phi\|_p^p\le2^pM_{N,p}.
\]
The last inequality follows from $|v|_2^p\le N^{\max\{p/2-1,0\}}\sum_i|v_i|^p$ for $v\in\R^N$.

We divide the interior cube into $\lceil k^{1/N}\rceil^N$ cells of side $h=1/q_k$. Further, we choose $k$ distinct cells with centers $x_1,\dots,x_k$ and define
\[
 \phi_i(x)=h^{-N/p}\phi((x-x_i)/h),\qquad i=1,\dots,k.
\]
For $u=\sum_{i=1}^ka_i\phi_i$ with $\sum_i|a_i|^p=1$, disjointness of the cell interiors yields
\[
 \|u\|_p=1,\qquad\|\nabla u\|_p^p\le2^pM_{N,p}h^{-p}.
\]
Consequently, we obtain
\[
  G_u(z):=\|u(\cdot+z)-u\|_p^p\le2^p\min\{M_{N,p}h^{-p}|z|^p,1\}.
\]
This estimate gives finite positive-part energy since $s<1$. The trial functions vanish almost everywhere outside $\Omega$, so they belong to $X_{s,p}(\Omega)$.

Keeping the positive part of the kernel and using polar coordinates gives
\[
 Q_{s,p}(u)\le C_{N,s,p}\sigma_{N-1}2^{p-1}\int_0^{\infty}\min\{M_{N,p}h^{-p}r^p,1\}(B_{N,s,p}-p\ln r)_+\,r^{-1-sp}\,dr.
\]
We put $R=hM_{N,p}^{-1/p}$ and substitute $r=Rt$. Since
\[
 (B_{N,s,p}-p\ln R-p\ln t)_+\le(B_{N,s,p}-p\ln R)_++p(-\ln t)_+,
\]
the integral splits into two terms.

The two remaining integrals are
\[
 \int_0^\infty\min\{t^p,1\}t^{-1-sp}\,dt=\frac1{ps(1-s)},\qquad
 \int_0^1t^{p-1-sp}(-\ln t)\,dt=\frac1{p^2(1-s)^2}.
\]
Substitution gives $Q_{s,p}(u)\le U_{s,p}(1/h)$. The normalized sphere
has genus $k$, giving the individual bound. Summation and monotonicity of
$U_{s,p}$ prove the rest of Proposition~\ref{o:4.7}.\hfill$\square$
\begin{rev}
\begin{corollary}[Universal upper bounds in terms of the inradius]\label{o:4.8}
Let $\rho=\rho_\Omega$ be the inradius and $V=|\Omega|$. For every $j\ge1$,
\eqref{e:4.12} holds with $q_j=\sqrt N\lceil j^{1/N}\rceil/(2\rho)$.
There is $A=A(N,s,p)>0$ such that for every $k\ge1$,
\begin{align}
 \lambda^{s+\log}_{k,p}(\Omega)&\le A\rho^{-sp}k^{sp/N}
 [1+\ln k+(\ln(1/\rho))_+],\label{e:4.12a}\\
 \sum_{j=1}^k\lambda^{s+\log}_{j,p}(\Omega)&\le A\rho^{-sp}k^{1+sp/N}
 [1+\ln k+(\ln(1/\rho))_+].\label{e:4.12b}
\end{align}
If $\rho\ge\theta V^{1/N}$ for some fixed $\theta>0$, then
\begin{equation}
 \lambda^{s+\log}_{k,p}(\Omega)\le A_\theta V^{-sp/N}k^{sp/N}
 [1+\ln k+(\ln(V^{-1/N}))_+],\label{e:4.12c}
\end{equation}
and its sum version holds with $k^{1+sp/N}$ in place of $k^{sp/N}$.
The constant $A_\theta$ depends only on $N,s,p,\theta$.
\end{corollary}
\begin{proof}
For $r<\rho$, an interior ball contains an open cube of side $2r/\sqrt N$.
We apply Proposition~\ref{o:4.7} and let $r\uparrow\rho$.
In \eqref{e:4.11}, we bound the positive part by a constant
times $1+(\ln q_k)_+$ and use
$q_k\le\sqrt N k^{1/N}/\rho$.
This yields \eqref{e:4.12a}, while \eqref{e:4.12b} follows
from the monotonicity of the levels. Finally, we use
$\rho^{-1}\le\theta^{-1}V^{-1/N}$ and
$(\ln(1/\rho))_+\le(\ln(1/\theta))_++(\ln(V^{-1/N}))_+$.
\end{proof}
\end{rev}

\subsection{Volume dependence of the eigenvalues and their sums}\label{S:4.4}
\begin{rev}
{\color{newgreen}The lower bounds above} hold at every index, and their eventual positive
thresholds depend only on the volume. The following upper bounds use a
starting index that may depend on the shape of the domain.
\end{rev}
\begin{proposition}\label{o:4.9}
Let $V=|\Omega|$ and $\alpha=sp/N$. There are $c_1,c_2>0$, depending only on
$N,s,p$, such that for all sufficiently large $k$,
\begin{equation}
 c_1V^{-\alpha}k^\alpha\ln k\le\lambda^{s+\log}_{k,p}(\Omega)
 \le c_2V^{-\alpha}k^\alpha\ln k.\label{e:4.13}
\end{equation}
After possibly changing constants,
\begin{equation}
 c_1V^{-\alpha}k^{1+\alpha}\ln k\le\sum_{j=1}^k\lambda^{s+\log}_{j,p}(\Omega)
 \le c_2V^{-\alpha}k^{1+\alpha}\ln k.\label{e:4.14}
\end{equation}
\begin{rev}The lower thresholds depend only on $N,s,p,V$; the upper
thresholds may depend on the shape of $\Omega$.\end{rev}
\end{proposition}
\begin{proof}
\begin{rev}
We put $D=D_{N,s,p}$ and let $L_j$ be as in \eqref{e:4.8}. Moreover, we choose
$k_0=k_0(N,s,p,V)\ge2$ such that $L_j\ge D/e$ for $j\ge k_0$.
For $k\ge k_0$, Proposition~\ref{o:4.5} gives
\begin{equation}
 \sum_{j=1}^k\lambda^{s+\log}_{j,p}(\Omega)
 \ge-\frac{(k_0-1)D}{es}+\frac1s\sum_{j=k_0}^kL_j\ln(L_j/D).
 \label{e:4.15}
\end{equation}
Since $L_j$ is a fixed multiple of $V^{-\alpha}j^\alpha$, for sufficiently
large $j$, we have $\ln(L_j/D)\ge(\alpha/2)\ln j$, with a threshold depending
only on $N,s,p,V$. This proves the lower bound in \eqref{e:4.13}. We sum over the upper
half of the indices and bound the earlier levels below by $-D/(es)$ to
obtain the lower bound in \eqref{e:4.14}.
\end{rev}
For the upper bound, we consider a grid of side $h=(V/(2k))^{1/N}$ and count the
cells whose closures lie in $\Omega$. Their union contains every point of
$\Omega$ at distance more than $\sqrt N h$ from the boundary. Thus
$n(h)h^N\to V$ and $n(h)\ge k$ for large $k$. The tent construction from
Proposition~\ref{o:4.7} gives
\[
 \lambda^{s+\log}_{k,p}(\Omega)\le U_{s,p}((2k/V)^{1/N})
 \le c_2V^{-\alpha}k^\alpha\ln k
\]
for sufficiently large $k$. The constant is independent of $\Omega$, but
the starting index need not be. Monotonicity gives the upper sum bound.
\end{proof}
\begin{remark}[The leading coefficient]\label{o:4.10}
These estimates determine the growth order. An exact nonlinear Weyl
coefficient would require existence and domain independence of
\[
 \lim_{k\to\infty}\frac{V^{sp/N}\lambda^{s+\log}_{k,p}(\Omega)}{k^{sp/N}\ln k}
 =W_{N,s,p}.
\]
If this holds, the coefficient for the normalized sums is
$NW_{N,s,p}/(N+sp)$. For the linear symbol $|\xi|^{2s}\ln|\xi|^2$, the known
leading term is
\[
 \sum_{j=1}^k\lambda^{s+\log}_{j,2}(\Omega)\sim
 \frac2{N+2s}\left(\frac{(2\pi)^N}{\omega_NV}\right)^{2s/N}
 k^{1+2s/N}\ln k,\qquad\omega_N=|B_1(0)|;
\]
see \cite{cch,dh}.
\vcorr{For the fractional $p$-Laplacian without the logarithm, see \cite{hasanov,is}.}
\vnewt{For $p\ne2$ we prove here only the order of growth.}
\end{remark}

\subsection{Domain inclusion and scaling}\label{S:4.5}
Next, we study changes under domain inclusion and dilation, deriving the
energy scaling identity and its consequences for the variational levels.

\begin{proposition}\label{o:4.11}
If $\Omega_1\subset\Omega_2$ are bounded Lipschitz domains, then
\[
 \lambda^{s+\log}_{k,p}(\Omega_2)\le\lambda^{s+\log}_{k,p}(\Omega_1).
\]
For $t>0$ and $u_t(x)=t^{-N/p}u(x/t)$, we have $\|u_t\|_p=\|u\|_p$ and
\begin{align}
 F_{s,p}(u_t)&=t^{-sp}F_{s,p}(u),\label{e:4.16}\\
 Q_{s,p}(u_t)&=t^{-sp}\bigl(Q_{s,p}(u)-p\ln t\,F_{s,p}(u)\bigr).\label{e:4.17}
\end{align}
\end{proposition}
\begin{proof}
Zero extension embeds $X_{s,p}(\Omega_1)$ into $X_{s,p}(\Omega_2)$ without changing the energy or norm. Every admissible compact set remains admissible, which proves domain monotonicity. Formula \eqref{e:4.16} is a change of variables, and differentiation in $s$ gives \eqref{e:4.17} on smooth functions. Alternatively, \eqref{e:4.17} follows directly from $\ln(t|x-y|)=\ln t+\ln|x-y|$. Density and continuity extend the identity to $X_{s,p}$; dilation preserves that space on the dilated domain because the extra unweighted fractional seminorm is controlled by \eqref{e:3.4}.
\end{proof}

\begin{proposition}[Dependence on the fractional coefficient]\label{o:4.12}
Let $N,s,p,\Omega$ and $C=C_{N,s,p}$ be fixed. For $b\in\R$, let $\lambda_k(b)$ be the genus levels associated with the kernel
\[
 K_b(z)=C|z|^{-N-sp}(b-p\ln|z|).
\]
Both the lower and upper limits, as $k\to\infty$, of
\[
 \frac{|\Omega|^{sp/N}\lambda_k(b)}{k^{sp/N}\ln k}
\]
are independent of $b$. Multiplying $C$ by a positive factor multiplies all the levels and both limits by that factor.
\end{proposition}
\begin{proof}
For two fixed coefficients $b_1,b_2$, the positive kernels are comparable near zero and integrable away from zero. Therefore, their form spaces coincide with equivalent norms, so the admissible minimax sets are the same. Denoting the corresponding energies by $Q_b$, we have
\[
 Q_{b_2}(u)-Q_{b_1}(u)=(b_2-b_1)F_{s,p}(u).
\]
The proof of Proposition~\ref{o:4.2} applies with $b_1$ in place of $B_{N,s,p}$. Since $t\ln t$ grows faster than $t$, for every $\delta>0$ there is a constant $H_\delta$ such that, on the unit $L^p$-sphere,
\[
 F_{s,p}(u)\le\delta Q_{b_1}(u)+H_\delta.
\]
With $a=|b_2-b_1|$, the minimax formula gives
\[
 \lambda_k(b_2)\le(1+a\delta)\lambda_k(b_1)+aH_\delta.
\]
The reverse comparison follows by interchanging $b_1,b_2$. The large-index lower and upper estimates apply to each fixed $b$ by the same proofs, so the normalized levels have finite positive lower and upper limits. We divide the two comparisons by $|\Omega|^{-sp/N}k^{sp/N}\ln k$, take lower or upper limits, and then let $\delta\downarrow0$. The assertion about $C$ follows directly from the minimax formula.
\end{proof}

\begin{proposition}[Thin domains of fixed volume]\label{o:4.13}
Let $N\ge2$. For every $V>0$ and every fixed $k\ge1$,
\[
 \sup_{\substack{D\subset\R^N\text{ bounded, connected, Lipschitz}\\|D|=V}}\ \sum_{j=1}^k\lambda^{s+\log}_{j,p}(D)=+\infty.
\]
\end{proposition}
\begin{proof}
Let us take
\[
 \Omega_\varepsilon=(0,\varepsilon)\times(0,L_\varepsilon)^{N-1},\qquad L_\varepsilon=(V/\varepsilon)^{1/(N-1)}.
\]
For $x\in\Omega_\varepsilon$ and $z\in Z_\varepsilon:=(2\varepsilon,3\varepsilon)\times(-\varepsilon,\varepsilon)^{N-1}$, we have $x+z\notin\Omega_\varepsilon$ and $|z|\le\sqrt{N+8}\,\varepsilon$. Restricting the integral in \eqref{e:2.4} to these pairs gives, for each normalized $u\in X_{s,p}(\Omega_\varepsilon)$,
\[
 F_{s,p}(u)\ge a_0\varepsilon^{-sp},\qquad a_0=\frac{C_{N,s,p}}2\,2^{N-1}(N+8)^{-(N+sp)/2}.
\]
By \eqref{e:4.3} and the monotonicity of $g_{N,s,p}$,
\[
 \lambda^{s+\log}_{1,p}(\Omega_\varepsilon)\ge g_{N,s,p}(a_0\varepsilon^{-sp})\longrightarrow\infty.
\]
The sum of the first $k$ levels is at least $k$ times the first level, which proves the claim.
\end{proof}
Proposition~\ref{o:4.13} shows why the threshold in Proposition~\ref{o:4.9} must depend on the domain. Indeed, a threshold uniform over all domains of a given volume would give a uniform upper bound at a fixed index, contradicting Proposition~\ref{o:4.13}.

\section{Continuity in the parameters and the limit \texorpdfstring{$s\downarrow0$}{s to 0}}\label{S:5}\label{sec:5}
\vnewt{First, we prove that $\lambda^{s+\log}_{k,p}\to\lambda^{s+\log}_{k,2}$ as $p\to2$, then continuity at every $p$ and in $(s,p)$, then the limit $s\downarrow0$, and finally, in Section~\ref{sec:lip}, the Lipschitz bound \eqref{e:1.5} and first-order terms.} Until Section~\ref{S:5.1}, $s\in(0,1)\setminus\{1/2\}$ is fixed. Both $C_{N,s,p}$ and
$B_{N,s,p}$ are continuous in $p$ near $2$. Consequently,
$K_{s,p}(z)\to K_{s,2}(z)$ for any $z\ne0$. Nevertheless, the spaces depend on
$p$, so this pointwise convergence of kernels is not by itself a spectral
convergence result.
\begin{lemma}[Uniform compactness and lower bound]\label{o:5.1}
Let $p_j\to2$, $u_j\in X_{s,p_j}(\Omega)$, and assume
\begin{equation}
 \sup_j Q_{s,p_j}(u_j)<\infty,\qquad\sup_j\|u_j\|_{p_j}^{p_j}<\infty.\label{e:5.1}
\end{equation}
Then, after extraction, $u_j\to u$ strongly in $L^2(\Omega)$ and almost
everywhere, where $u\in X_{s,2}(\Omega)$, and
\begin{equation}
  Q_{s,2}(u)\le\liminf_j Q_{s,p_j}(u_j).\label{e:5.2}
\end{equation}
Moreover, we have
\begin{equation}
 \int_\Omega|u_j|^{p_j}\,dx\longrightarrow\int_\Omega|u|^2\,dx.\label{e:5.3}
\end{equation}
\end{lemma}
\noindent\textit{Proof.} We extend all functions by zero outside $\Omega$.
First, we pass to a subsequence along which the energies converge to their
original lower limit. All subsequent extractions are taken from this
subsequence.

Since $p_j\to2$, we may discard finitely many terms and assume that $p_j$
belongs to a fixed compact interval $I=[p_-,p_+]\subset(1,\infty)$ containing
$2$. Throughout the proof, $C$ denotes a positive constant independent of $j$,
which may change from line to line.

By Lemma~\ref{o:3.2} and the continuity of $\beta_{s,p}$ in $p$,
\[
 P_{s,p_j}(u_j)\le Q_{s,p_j}(u_j)+\beta_{s,p_j}\|u_j\|_{p_j}^{p_j}\le C.
\]
The continuity of $C_{N,s,p}$ and $B_{N,s,p}$ on $I$, together with the
positivity of $C_{N,s,p}$, allows us to choose $\rho\in(0,1)$ and $c>0$ such that
\[
 K^+_{s,p}(z)\ge c|z|^{-N-sp},\qquad0<|z|<\rho,\quad p\in I.
\]
For the remaining part of the fractional seminorm,
\[
 \iint_{|x-y|\ge\rho}\frac{|u_j(x)-u_j(y)|^{p_j}}{|x-y|^{N+sp_j}}\,dx\,dy\le2^{p_j}\|u_j\|_{p_j}^{p_j}\int_{|z|\ge\rho}|z|^{-N-sp_j}\,dz\le C\|u_j\|_{p_j}^{p_j}.
\]
Consequently, we get
\[
 \sup_j\left(\|u_j\|_{p_j}^{p_j}+[u_j]^{p_j}_{W^{s,p_j}(\R^N)}\right)<\infty.
\]
We choose $0<t<s$ and $1<q<2$ such that
\[
 t>N\left(\frac1q-\frac12\right).
\]
Such a choice is possible by taking $q$ sufficiently close to $2$. For all sufficiently large $j$, we have $p_j>q$, with $p_j-q$ bounded away from zero.

We claim that $(u_j)$ is bounded in $W^{t,q}(\R^N)$. Let
\[
 D:=\{x\in\R^N:\operatorname{dist}(x,\Omega)<1\}.
\]
When $|x-y|<1$, the difference $u_j(x)-u_j(y)$ vanishes unless $x\in D$. By writing
\[
 \frac{|u_j(x)-u_j(y)|^q}{|x-y|^{N+tq}}=\left(\frac{|u_j(x)-u_j(y)|^{p_j}}{|x-y|^{N+sp_j}}\right)^{q/p_j}|x-y|^{-N-tq+(N+sp_j)q/p_j},
\]
and applying H\"older's inequality, we obtain
\[
 \iint_{|x-y|<1}\frac{|u_j(x)-u_j(y)|^q}{|x-y|^{N+tq}}\,dx\,dy\le C[u_j]^q_{W^{s,p_j}(\R^N)}.
\]
Indeed, the integral in the second H\"older factor is
\[
 |D|\,|\mathbb S^{N-1}|\int_0^1r^{-1+q(s-t)p_j/(p_j-q)}\,dr,
\]
which is uniformly bounded in $j$. For $|x-y|\ge1$, the corresponding integral is bounded by $C\|u_j\|_q^q$. Moreover, we have
\[
 \|u_j\|_q\le|\Omega|^{1/q-1/p_j}\|u_j\|_{p_j}\le C.
\]
This yields
\[
 \sup_j\|u_j\|_{W^{t,q}(\R^N)}<\infty.
\]
Our choice of $t$ and $q$ ensures that the fractional Sobolev embedding on $\Omega$ is compact into $L^2(\Omega)$ and continuous into $L^r(\Omega)$ for some finite $r>2$. Thus, after extraction,
\[
 u_j\to u\quad\text{strongly in }L^2(\Omega)\text{ and almost everywhere},\qquad\sup_j\|u_j\|_{L^r(\Omega)}<\infty.
\]
Moreover, we extend $u$ by zero outside $\Omega$.

Now, we choose $\delta>0$ such that $2(1+\delta)<r$. For sufficiently large $j$, we have $p_j(1+\delta)\le r$, and hence
\[
 \sup_j\int_\Omega|u_j|^{p_j(1+\delta)}\,dx<\infty.
\]
Therefore, $(|u_j|^{p_j})$ is uniformly integrable. Since $|u_j|^{p_j}\to|u|^2$ almost everywhere, Vitali's theorem gives
\[
 \int_\Omega|u_j|^{p_j}\,dx\longrightarrow\int_\Omega|u|^2\,dx.
\]
Next, we prove convergence of the negative energies. Since $R_{s,p}=\exp(B_{N,s,p}/p)$ is positive and continuous on $I$, there exist $\rho_0>0$ and $C>0$ such that
\[
 K^-_{s,p}(z)\le H(z):=C\mathbf 1_{\{|z|\ge\rho_0\}}(1+|\ln|z||)|z|^{-N-sp_-},\qquad p\in I.
\]
In particular, $H\in L^1(\R^N)$.

For fixed $z\in\R^N$, we set
\[
 f_j(z):=\int_{\R^N}|u_j(x)-u_j(x-z)|^{p_j}\,dx.
\]
The integrands converge almost everywhere to $|u(x)-u(x-z)|^2$ and are supported in $\Omega\cup(\Omega+z)$. The uniform $L^r$ bound and the inequality $p_j(1+\delta)\le r$ give uniform integrability on this set. Another application of Vitali's theorem yields
\[
 f_j(z)\longrightarrow f(z):=\int_{\R^N}|u(x)-u(x-z)|^2\,dx.
\]
Furthermore, we have $f_j(z)\le2^{p_j}\|u_j\|_{p_j}^{p_j}\le C$. Since $K^-_{s,p_j}(z)\to K^-_{s,2}(z)$ for $z\ne0$, dominated convergence now gives
\[
 T_{s,p_j}(u_j)=\frac12\int_{\R^N}K^-_{s,p_j}(z)f_j(z)\,dz\longrightarrow T_{s,2}(u).
\]
Finally, by Fatou's lemma applied to the positive energies, we get
\[
 P_{s,2}(u)\le\liminf_{j\to\infty}P_{s,p_j}(u_j)<\infty.
\]
Thus $u\in X_{s,2}(\Omega)$, and
\[
 Q_{s,2}(u)=P_{s,2}(u)-T_{s,2}(u)\le\liminf_{j\to\infty}\bigl(P_{s,p_j}(u_j)-T_{s,p_j}(u_j)\bigr)=\liminf_{j\to\infty}Q_{s,p_j}(u_j).
\]
By the initial choice of subsequence, this is also the lower limit of the original sequence of energies.\hfill$\square$

\begin{lemma}[Smooth finite-dimensional convergence]\label{o:5.2}
If $V\subset C_c^\infty(\Omega)$ is finite dimensional, then $Q_{s,p}\to Q_{s,2}$ and $\|\cdot\|_p^p\to\|\cdot\|_2^2$ uniformly on bounded subsets of $V$ as $p\to2$. For fixed $u,\varphi\in C_c^\infty(\R^N)$,
\[
 \bigl\langle(-\Delta)^{s+\log}_pu,\varphi\bigr\rangle\longrightarrow\bigl\langle(-\Delta)^{s+\log}u,\varphi\bigr\rangle.
\]
\end{lemma}
\begin{proof}
Let us fix a compact interval $I=[p_-,p_+]\subset(1,\infty)$ containing $2$ in its interior. Since $s$ is fixed, $C_{N,s,p}$ and $B_{N,s,p}$ are bounded on $I$. Consequently,
\[
 |K_{s,p}(z)|\le\begin{cases}C|z|^{-N-sp}(1+|\ln|z||),&0<|z|<1,\\C|z|^{-N-sp_-}(1+\ln|z|),&|z|\ge1,\end{cases}\qquad p\in I.
\]
Let $V\subset C_c^\infty(\Omega)$ be finite dimensional, and let $B$ be a bounded subset of $V$. By choosing a basis of $V$, we see that all $v\in B$ have support in a common compact set $D\subset\Omega$ and satisfy
\[
 \sup_{v\in B}\bigl(\|v\|_\infty+\|\nabla v\|_\infty\bigr)<\infty.
\]
By writing $\delta_zv(x):=v(x)-v(x-z)$, we have
\[
 |\delta_zv(x)|^p|K_{s,p}(z)|\le\begin{cases}C|z|^{-N+p_-(1-s)}(1+|\ln|z||),&0<|z|<1,\\C|z|^{-N-sp_-}(1+\ln|z|),&|z|\ge1,\end{cases}
\]
uniformly for $v\in B$ and $p\in I$. The integrand vanishes unless $x\in D\cup(D+z)$, whose measure is at most $2|D|$. Thus, these estimates provide an integrable majorant in $(x,z)$, since $p_-(1-s)>0$ and $sp_->0$.

Consequently, the map
\[
 (p,v)\longmapsto Q_{s,p}(v)=\frac12\iint_{\R^{2N}}|\delta_zv(x)|^pK_{s,p}(z)\,dx\,dz
\]
is jointly continuous on $I\times V$, by dominated convergence. The same argument, using the common compact support, shows that $(p,v)\mapsto\|v\|_p^p$ is jointly continuous. Since the closure of $B$ is compact in $V$, uniform continuity on $I\times\overline B$ yields
\[
 \sup_{v\in B}|Q_{s,p}(v)-Q_{s,2}(v)|\longrightarrow0,\qquad\sup_{v\in B}\bigl|\|v\|_p^p-\|v\|_2^2\bigr|\longrightarrow0
\]
as $p\to2$.

Finally, let $u,\varphi\in C_c^\infty(\R^N)$ be fixed. For $|z|<1$,
\[
 |g_p(\delta_zu(x))\,\delta_z\varphi(x)|\le C|z|^p,\qquad p\in I,
\]
whereas for $|z|\ge1$ this expression is uniformly bounded. The compact supports and the preceding kernel estimates again give an integrable majorant. Since $g_p(a)\to a$ for every $a\in\R$ and $K_{s,p}(z)\to K_{s,2}(z)$ for $z\ne0$, dominated convergence gives
\begin{multline*}
 \frac12\iint_{\R^{2N}}g_p(u(x)-u(y))(\varphi(x)-\varphi(y))K_{s,p}(x-y)\,dx\,dy\\
 \longrightarrow\frac12\iint_{\R^{2N}}(u(x)-u(y))(\varphi(x)-\varphi(y))K_{s,2}(x-y)\,dx\,dy.
\end{multline*}
This is the asserted convergence of the weak pairings.
\end{proof}

\noindent\textit{Proof that $\lambda^{s+\log}_{k,p}\to\lambda^{s+\log}_{k,2}$ as $p\to2$.} Throughout the proof, $s$ and $k$ are fixed, and we write
\[
 Q_p:=Q_{s,p},\qquad X_p:=X_{s,p}(\Omega),\qquad\lambda_{k,p}:=\lambda^{s+\log}_{k,p}(\Omega).
\]
For $p=2$, $Q_2$ is a lower bounded quadratic form on $X_2$. Moreover,
\[
 \|u\|_{X_2}^2\le Q_2(u)+(\beta_{s,2}+1)\|u\|_2^2\le(\beta_{s,2}+1)\|u\|_{X_2}^2.
\]
Thus the form is closed. Since $X_2$ is dense in $L^2(\Omega)$ and compactly embedded into it, the associated self-adjoint operator has an $L^2$-orthonormal eigenbasis $(e_i)_{i\ge1}$. Its eigenvalues, counted with multiplicity and arranged in nondecreasing order, coincide with the genus levels $\lambda_{i,2}$. Indeed, the unit sphere in the span of the first $i$ eigenfunctions gives one inequality, while the odd map of the first $i-1$ Fourier coefficients gives the reverse inequality. In particular,
\[
 Q_2\left(\sum_{i=1}^ka_ie_i\right)=\sum_{i=1}^k\lambda_{i,2}a_i^2,
\]
and
\[
 \lambda_{k,2}=\inf\bigl\{Q_2(v):v\in X_2,\ \|v\|_2=1,\ (v,e_i)_{L^2(\Omega)}=0\text{ for }1\le i<k\bigr\}.
\]
First, we prove
\[
 \limsup_{p\to2}\lambda_{k,p}\le\lambda_{k,2}.
\]
We fix $\varepsilon>0$. By the density of $C_c^\infty(\Omega)$ in $X_2$, there exists a $k$-dimensional space $V_\varepsilon\subset C_c^\infty(\Omega)$ such that
\[
 \sup_{v\in V_\varepsilon\setminus\{0\}}\frac{Q_2(v)}{\|v\|_2^2}\le\lambda_{k,2}+\varepsilon.
\]
To see this, approximate $e_1,\dots,e_k$ in $X_2$ by smooth compactly supported functions. Their $L^2$ Gram matrices converge to the identity, and their energy matrices converge to $\operatorname{diag}(\lambda_{1,2},\dots,\lambda_{k,2})$. For sufficiently accurate approximations, the functions are linearly independent and satisfy the stated estimate.

For $p$ close to $2$, the set
\[
 A_{p,\varepsilon}:=\{v\in V_\varepsilon:\|v\|_p=1\}
\]
is compact in $X_p$, symmetric, and has genus $k$. Hence, we get
\[
 \lambda_{k,p}\le\sup_{v\in V_\varepsilon\setminus\{0\}}\frac{Q_p(v)}{\|v\|_p^p}=\sup_{\substack{v\in V_\varepsilon\\\|v\|_2=1}}\frac{Q_p(v)}{\|v\|_p^p}.
\]
By Lemma~\ref{o:5.2}, the numerator converges uniformly to $Q_2(v)$ on this fixed sphere, while the denominator converges uniformly to $1$. Therefore, we obtain
\[
 \limsup_{p\to2}\lambda_{k,p}\le\lambda_{k,2}+\varepsilon.
\]
Letting $\varepsilon\downarrow0$ proves the upper bound.

In the following, we prove
\[
 \lambda_{k,2}\le\liminf_{p\to2}\lambda_{k,p}.
\]
We choose $p_j\to2$ such that
\[
 \lambda_{k,p_j}\longrightarrow L:=\liminf_{p\to2}\lambda_{k,p}.
\]
The lower bound $\lambda_{k,p}\ge-\beta_{s,p}$, the continuity of $\beta_{s,p}$
near $2$, and the upper bound just proved imply that $L$ is finite. Further, we
choose $A_j\in\mathcal A_{k,s,p_j}$ such that
\[
 \sup_{v\in A_j}Q_{p_j}(v)\le\lambda_{k,p_j}+\frac1j.
\]

For sufficiently large $j$, the embedding $X_{p_j}\hookrightarrow L^2(\Omega)$
is continuous. Indeed, the estimates in the proof of Lemma~\ref{o:5.1} give a
continuous embedding into $W^{t,q}(\Omega)$ for fixed $0<t<s$ and $1<q<2$
satisfying $t>N(1/q-1/2)$, followed by the Sobolev embedding into $L^2(\Omega)$.

For $k\ge2$, let us consider the odd continuous map
\[
 F_j:A_j\longrightarrow\R^{k-1},\qquad
 F_j(v):=\bigl((v,e_1)_{L^2(\Omega)},\dots,(v,e_{k-1})_{L^2(\Omega)}\bigr).
\]
Since $\operatorname{gen}(A_j)\ge k$, this map vanishes at some $u_j\in A_j$.
For $k=1$, we choose any $u_j\in A_j$. In either case, we have
\[
 \|u_j\|_{p_j}=1,\qquad Q_{p_j}(u_j)\le\lambda_{k,p_j}+\frac1j,
\]
and
\[
 (u_j,e_i)_{L^2(\Omega)}=0,\qquad1\le i<k.
\]
Lemma~\ref{o:5.1} yields, after extraction,
\[
 u_j\to u\quad\text{strongly in }L^2(\Omega),\qquad u\in X_2,\qquad\|u\|_2=1,
\]
and
\[
 Q_2(u)\le\liminf_{j\to\infty}Q_{p_j}(u_j)\le L.
\]
The orthogonality conditions pass to the limit. Therefore, the quadratic
spectral characterization gives
\[
 \lambda_{k,2}\le Q_2(u)\le L=\liminf_{p\to2}\lambda_{k,p}.
\]
Combining the lower and upper bounds yields
\[
 \lim_{p\to2}\lambda^{s+\log}_{k,p}(\Omega)=\lambda^{s+\log}_{k,2}(\Omega).
\]
\hfill$\square$
\begin{vadd}

\subsection{\texorpdfstring{Continuity in $p$ at every $p_0$ and joint continuity in $(s,p)$}{Continuity in p and joint continuity in (s,p)}}\label{S:5.1}\label{sec:contp}

Let us fix $s\in(0,1)\setminus\{\frac12\}$ and a bounded
Lipschitz domain $\Omega$. Following the notation introduced
above for the case $p\to2$, we write $X_p=X_{s,p}(\Omega)$, $Q_p=Q_{s,p}$, $\lambda_{k,p}=\lambda^{s+\log}_{k,p}(\Omega)$, and $Q_p=P_p-T_p$ with $\displaystyle P_p=\frac12\int G_uK^+_{s,p}$, $\displaystyle T_p=\frac12\int G_uK^-_{s,p}$, $\displaystyle G_u(z)=\|u(\cdot+z)-u\|_p^p$.

\begin{theorem}\label{o:5.3}\label{v:5.3}
For every $k\ge1$ the map $p\mapsto\lambda_{k,p}$ is continuous on $(1,\infty)$.
\end{theorem}

The limit $p\to2$ is the case $p_0=2$, where the linear structure of $Q_2$ allowed a shorter proof. For $p_0\ne2$ the missing ingredient is the following lemma, which also removes the need to compare compactness in $X_p$ with compactness in $L^p$.

\begin{lemma}[$L^p$-compact sets suffice]\label{o:5.4}\label{v:5.4}
For a fixed $p>1$, let $\tilde\lambda_{k,p}$ be defined as $\lambda_{k,p}$ but with admissible sets $A\subset X_p\cap\{\|u\|_p=1\}$ symmetric, \emph{compact in $L^p(\Omega)$}, of genus $\ge k$ for the $L^p$ topology, and the same $\sup_AQ_p$. Then $\tilde\lambda_{k,p}=\lambda_{k,p}$.
\end{lemma}

\emph{Proof.} An $X_p$-compact set is $L^p$-compact and the two topologies coincide on it (the identity $X_p\to L^p$ is continuous and injective), so $\tilde\lambda\le\lambda$. Conversely, let $A$ be admissible for $\tilde\lambda$ with $\sup_AQ_p\le c$. Since $Q_p\ge P_p-C\|u\|_p^p$ with $T_p\le C\|u\|_p^p$, $A$ is bounded in $X_p$; let $M=\sup_A(P_p+\|u\|_p^p)$. Let $\Phi_\tau=\mathrm{id}+\tau X$ be the inward push of (M2) in Section~\ref{sec:tools}, $\varepsilon=c'\tau$ small enough that $\Phi_\tau(\overline\Omega)+\overline{B_\varepsilon}\subset\Omega$, $\eta_\varepsilon$ a mollifier, and
\[G(u)=\frac{\eta_\varepsilon*(u\circ\Phi_\tau^{-1})}{\|\eta_\varepsilon*(u\circ\Phi_\tau^{-1})\|_p}.\]
$G$ is odd and continuous from $(A,L^p)$ into $W^{1,p}$, with values in functions supported in a fixed compact subset of $\Omega$. On such functions $X_p$ is dominated by $W^{1,p}$: $G_v(z)\le|z|^p\|\nabla v\|_p^p$ for $|z|<1$ and $G_v\le2^p\|v\|_p^p$ for $|z|\ge1$, and $r^{p(1-s)-1}(1+|\ln r|)$ is integrable on $(0,1)$. So $G(A)$ is compact in $X_p$, has genus $\ge k$, and lies in $C_c^\infty(\Omega)$. It remains to compare energies.

(i) \emph{Mollification:} $G_{\eta_\varepsilon*w}\le G_w$ pointwise by Minkowski, hence $P_p(\eta_\varepsilon*w)\le P_p(w)$.

(ii) \emph{Push:} for $w=u\circ\Phi_\tau^{-1}$, with $|\Phi_\tau a-\Phi_\tau b|=\rho|a-b|$, $|\rho-1|\le C\tau$, and $(B-p\ln|z|-p\ln\rho)^+\le(B-p\ln|z|)^++p|\ln\rho|$, a change of variables gives
\[P_p(w)\le(1+C\tau)P_p(u)+C\tau\,\mathcal F(u),\qquad\mathcal F(u)=\tfrac12C_{N,s,p}\int G_u|z|^{-N-sp}dz\le C'(P_p(u)+\|u\|_p^p),\]
where the last inequality holds since $K^+_{s,p}\ge c|z|^{-N-sp}$ near $0$ and $G_u\le2^p\|u\|_p^p$ far away.

(iii) \emph{Negative part:} $K^-_{s,p}\in L^1(\mathbb R^N)$ (supported in $|z|\ge R_{s,p}$ with decay $|z|^{-N-sp}(1+\ln|z|)$) and $G_u\le2^p\|u\|_p^p$, so $T_p$ is continuous on $L^p$. As $\tau,\varepsilon\to0$, $u\circ\Phi_\tau^{-1}\to u$ and $\eta_\varepsilon*(\cdot)\to\mathrm{id}$ in $L^p$ uniformly on the compact set $A$, hence $T_p(G(u))\to T_p(u)$ and $\|\,\cdot\,\|_p\to1$ uniformly on $A$.

Combining (i)--(iii), $\sup_AQ_p(G(u))\le\sup_AQ_p(u)+C\tau M+o(1)$ and, after normalization, $\sup_{G(A)}Q_p\le c+o(1)$ as $\tau\to0$. Hence, $\lambda_{k,p}\le c$ for every admissible $c$ of $\tilde\lambda$, i.e.\ $\lambda_{k,p}\le\tilde\lambda_{k,p}$. \hfill$\square$

\begin{lemma}[Lemmas~\ref{o:5.1} and \ref{o:5.2} at a general $p_0$]\label{o:5.5}\label{v:5.5}
Let $s\in(0,1)\setminus\{\frac12\}$, $p_0\in(1,\infty)$, $p_j\to p_0$ and $I\subset(1,\infty)$ a compact interval with $p_0$ in its interior. (a) If $u_j\in X_{s,p_j}(\Omega)$ satisfy \eqref{e:5.1}, then, after extraction, $u_j\to u$ in $L^{p_0}(\Omega)$ and a.e., $\sup_j\|u_j\|_{L^r}<\infty$ for some $r>p_0$, $u\in X_{s,p_0}(\Omega)$, $Q_{s,p_0}(u)\le\liminf_jQ_{s,p_j}(u_j)$ and $\int|u_j|^{p_j}\to\int|u|^{p_0}$. Moreover $\|v\|_{L^{p_0}}\le C(\|v\|_{p}^p+P_{s,p}(v))^{1/p}$ for all $v\in X_{s,p}(\Omega)$, $p\in I$, if $I$ is a sufficiently small neighbourhood of $p_0$, with $C$ independent of $p$. (b) For every finite-dimensional $V\subset C_c^\infty(\Omega)$ the maps $(p,v)\mapsto Q_{s,p}(v)$ and $(p,v)\mapsto\|v\|_p^p$ are jointly continuous on $I\times V$.
\end{lemma}

\emph{Proof.} (a) We follow the proof of Lemma~\ref{o:5.1} andidentify where we use the assumption $p_0=2$.
\emph{Constants.} By \eqref{e:2.1}, for fixed $s\ne\frac12$ the constant $C_{N,s,p}$ is a smooth positive function of $p\in(1,\infty)$, $B_{N,s,p}$ is smooth by \eqref{e:2.2}, and so is $R_{s,p}=e^{B_{N,s,p}/p}>0$. Hence $\beta_{s,p}$ is bounded on $I$; there are $\rho,c>0$ with $K^+_{s,p}\ge c|z|^{-N-sp}$ for $0<|z|<\rho$, $p\in I$ (we choose $\rho<\min_IR_{s,p}$, then $B-p\ln|z|\ge p\ln(R_{s,p}/\rho)>0$); and $K^-_{s,p}\le H\in L^1$ uniformly on $I$. These facts replace ``continuous near $2$'' and give $\sup_j[u_j]_{W^{s,p_j}}^{p_j}<\infty$ exactly as before.
\emph{Choice of exponents.} We choose $q\in(1,p_0)$ close to $p_0$ and $t\in(0,s)$ with $t>N(\frac1q-\frac1{p_0})$; this is possible since the right side tends to $0$ as $q\uparrow p_0$. For large $j$, $p_j-q$ is bounded away from $0$, and the Hölder computation gives $\sup_j\|u_j\|_{W^{t,q}}<\infty$ with the same radial integral $\int_0^1r^{-1+q(s-t)p_j/(p_j-q)}dr$. Since $\frac1q-\frac tN<\frac1{p_0}$, $W^{t,q}$ embeds continuously into $L^r$ for some $r>p_0$ and compactly into $L^{p_0}$ on functions supported in $\overline\Omega$; this gives the convergence in $L^{p_0}$, the $L^r$ bound, and the embedding inequality in the last assertion (the same Hölder estimate gives $[v]_{W^{t,q}}\le C[v]_{W^{s,p}}$ uniformly for $p\in I$ if $I\subset(q',\infty)$ for some $q'>q$, which holds when $I$ is a small neighbourhood of $p_0$).
\emph{Vitali.} We choose $\delta>0$ with $p_0(1+\delta)<r$; then $p_j(1+\delta)\le r$ for large $j$, so $|u_j|^{p_j}$ and $|u_j(x)-u_j(x-z)|^{p_j}$ are uniformly integrable on $\Omega\cup(\Omega+z)$ and converge a.e. to $|u|^{p_0}$, resp.\ $|u(x)-u(x-z)|^{p_0}$. The rest of the proof (convergence of $T_{s,p_j}(u_j)$ by dominated convergence with $f_j\le2^{p_j}\|u_j\|_{p_j}^{p_j}$ and $K^-_{s,p_j}\to K^-_{s,p_0}$ pointwise, and Fatou for $P_{s,p_j}$) uses nothing else.
(b) The proof of Lemma~\ref{o:5.2} uses only the majorants $C|z|^{-N+p_-(1-s)}(1+|\ln|z||)$ for $|z|<1$ and $C|z|^{-N-sp_-}(1+\ln|z|)$ for $|z|\ge1$, valid uniformly for $v$ in a bounded subset of $V$ and $p\in I$, together with pointwise continuity of the integrand in $p$; none depends on $p_0=2$. \hfill$\square$

\textbf{Proof of Theorem \ref{v:5.3}.} Let u fix $p_0>1$, a compact interval $I\subset(1,\infty)$ with $p_0$ in its interior, and $p_j\to p_0$ in $I$. As $s\ne\frac12$ is fixed, $C_{N,s,p}$, $B_{N,s,p}$, $\beta_{s,p}$ are continuous on $I$. Lemma \ref{v:5.5} takes the place of Lemmas~\ref{o:5.1} and \ref{o:5.2}.

\emph{Step 1: $\limsup_j\lambda_{k,p_j}\le\lambda_{k,p_0}$.} We fix $\varepsilon>0$ and choose $A$ admissible for $\lambda_{k,p_0}$ with $\sup_AQ_{p_0}\le\lambda_{k,p_0}+\varepsilon$. We choose a finite symmetric $\eta$-net $\{\pm a_i\}$ of $A$ in $X_{p_0}$ and $\varphi_i\in C_c^\infty(\Omega)$ with $\|\varphi_i-a_i\|_{X_{p_0}}<\eta$, $\varphi_{-i}=-\varphi_i$. Setting $\theta_i(u)=(\eta-\|u-a_i\|_{X_{p_0}})_+$, we define $\Pi(u)=\sum_i\theta_i(u)\varphi_i/\sum_i\theta_i(u)$. $\Pi$ is odd, continuous, $\|\Pi u-u\|_{X_{p_0}}\le2\eta$, and takes values in $V=\operatorname{span}\{\varphi_i\}\subset C_c^\infty(\Omega)$. For $\eta$ small $0\notin\Pi(A)$, so $\Pi(A)$ is compact, symmetric, with $\operatorname{gen}\Pi(A)\ge\operatorname{gen}A\ge k$. $Q_{p_0}$ is continuous on $X_{p_0}$ ($P_{p_0}^{1/p_0}$ is a norm equivalent to the weighted $L^p$-norm of $z\mapsto\|\delta_zu\|_p$, and $T_{p_0}$ is continuous on $L^{p_0}$), hence uniformly continuous near the compact $A$, and for $\eta$ small $\sup_{v\in\Pi(A)}Q_{p_0}(v)/\|v\|_{p_0}^{p_0}\le\lambda_{k,p_0}+2\varepsilon$. By Lemma \ref{v:5.5}(b), $(p,v)\mapsto Q_p(v)$ and $(p,v)\mapsto\|v\|_p^p$ are jointly continuous on $I\times V$; on the compact set $\Pi(A)$, where $\|v\|_p$ is bounded below, $Q_p(v)/\|v\|_p^p\to Q_{p_0}(v)/\|v\|_{p_0}^{p_0}$ uniformly. The sets $\{v/\|v\|_p:v\in\Pi(A)\}$ are admissible for $\lambda_{k,p_j}$ (compact in $V$, odd image of $A$), so $\limsup\lambda_{k,p_j}\le\lambda_{k,p_0}+3\varepsilon$.

\emph{Step 2: $\liminf_j\lambda_{k,p_j}\ge\lambda_{k,p_0}$.} We pass to a subsequence such that $\lambda_{k,p_j}\to L$ ($L$ finite by Step 1 and $\lambda_{k,p}\ge-\beta_{s,p}$). We choose $A_j$ admissible for $\lambda_{k,p_j}$ with $\sup_{A_j}Q_{p_j}\le\lambda_{k,p_j}+\frac1j$. By Lemma \ref{v:5.5}(a), $\bigcup_jA_j$ is precompact in $L^{p_0}(\Omega)$, and limits $u=\lim u_j$ ($u_j\in A_j$) satisfy $\|u\|_{p_0}=1$, $u\in X_{p_0}$, $Q_{p_0}(u)\le\liminf Q_{p_j}(u_j)\le L$. We extract a further subsequence such that $A_j\to A_\infty$ in the Hausdorff distance of $L^{p_0}$. Then $A_\infty$ is compact, symmetric, contained in $X_{p_0}\cap\{\|u\|_{p_0}=1\}$, and $\sup_{A_\infty}Q_{p_0}\le L$. It has genus $\ge k$: if $\operatorname{gen}A_\infty=m<k$ there is an $L^{p_0}$-neighbourhood $\mathcal N$ of $A_\infty$ and an odd continuous $h:\overline{\mathcal N}\to\mathbb R^m\setminus\{0\}$; for $j$ large $A_j\subset\mathcal N$, and $h$ restricted to $A_j$ is continuous for the $X_{p_j}$ topology (for large $j$ the embedding $X_{p_j}\hookrightarrow L^{p_0}$ is continuous by Lemma \ref{v:5.5}(a)), so $\operatorname{gen}A_j\le m$, a contradiction (this is the argument of Section~\ref{S:6.6}). Hence $A_\infty$ is admissible for $\tilde\lambda_{k,p_0}$ and $\lambda_{k,p_0}=\tilde\lambda_{k,p_0}\le L$ by Lemma \ref{v:5.4}. \hfill$\square$

\begin{theorem}[Joint continuity]\label{o:5.6}\label{v:5.6}
Let $U=\bigl((0,\frac12)\cup(\frac12,1)\bigr)\times(1,\infty)$. Then $(s,p)\mapsto\lambda^{s+\log}_{k,p}(\Omega)$ is continuous on $U$.
\end{theorem}

\emph{Proof.} Let $(s_j,p_j)\to(s_0,p_0)\in U$. We follow the proof of
Theorem~\ref{v:5.3} with $Q_j=Q_{s_j,p_j}$. The changes are: (i) by \eqref{e:2.1}--\eqref{e:2.2}, $C_{N,s,p}$, $B_{N,s,p}$, $R_{s,p}=e^{B_{N,s,p}/p}$ and $\beta_{s,p}$ are continuous on each of the two components of $U$, with $C_{N,s,p},R_{s,p},\beta_{s,p}>0$, so all uniform kernel bounds hold on a compact neighbourhood $J\times I$ of $(s_0,p_0)$ ($s_\pm$ the endpoints of $J$, $p_\pm$ those of $I$). (ii) In Lemma \ref{v:5.5}(a), we choose $t<s_0$ and take $J\times I$ so small that $s_->t$ and that the embedding into $L^{p_0}$ in the last assertion holds uniformly for $(s,p)\in J\times I$, so that $t<s_j$ for large $j$; the radial integral $\int_0^1r^{-1+q(s_j-t)p_j/(p_j-q)}dr$ is then bounded uniformly, and the remaining steps (embedding into $L^r$, Vitali, Fatou for $P$, dominated convergence for $T$ with $K^-_{s_j,p_j}\to K^-_{s_0,p_0}$ pointwise) are unchanged. (iii) In Lemma \ref{v:5.5}(b) the majorant for $|z|<1$ is $C|z|^{-N+p_-(1-s_+)}(1+|\ln|z||)$ with $s_+<1$, which is integrable; joint continuity is now in $(s,p,v)$. (iv) We apply Lemma~\ref{v:5.4} at the fixed pair $(s_0,p_0)$. Step 1 of Theorem \ref{v:5.3} (smooth finite-dimensional approximation of a fixed admissible set at $(s_0,p_0)$, then joint continuity on $J\times I\times V$) gives $\limsup\lambda^{s_j+\log}_{k,p_j}\le\lambda^{s_0+\log}_{k,p_0}$, and Step 2 gives the reverse inequality. \hfill$\square$

\textbf{Remark.} Lemma \ref{v:5.4} is where the Lipschitz hypothesis enters, through the push-in; it closes the gap between the $L^p$-compact and the $X_p$-compact minimax values.

\begin{rev}
\paragraph{One-sided limits at $s=1/2$.}
Let $C^-_{N,s,p}$ and $C^+_{N,s,p}$ denote the smooth extensions of the
first and second formulas in \eqref{e:2.1} to a neighborhood of $1/2$.
There $C^+_{N,s,p}=\mathfrak r_p C^-_{N,s,p}$, with $\mathfrak r_p>0$
independent of $s$. The weak differentiation in Proposition~\ref{o:2.1}
therefore gives $K^+_{\mathrm{br},s,p}=\mathfrak r_p K^-_{\mathrm{br},s,p}$,
where the superscripts here label branches. The two energies differ
by this same positive factor. The branches define the same energy space
with equivalent norms, since their positive-part energies also differ
by $\mathfrak r_p$. Their admissible genus sets thus coincide, and their
levels satisfy $\lambda^+_{k,p}(s)=\mathfrak r_p\lambda^-_{k,p}(s)$.

For the extended first branch, a compact parameter rectangle about
$(1/2,p_0)$ lies in $0<s<1$, $p>1$. On that rectangle its normalization
is smooth and bounded away from zero, and its logarithmic derivative is
bounded. The near-field lower bound and the integrable negative-tail
majorant in the proof of Theorem~\ref{v:5.6} are consequently uniform
there. The smooth-competitor majorants hold on the same rectangle, so the
upper- and lower-limit arguments of that theorem give continuity of
$\lambda^-_{k,p}(s)$ at $(1/2,p_0)$. Thus
\begin{align*}
 \lim_{\substack{(s,p)\to(1/2,p_0)\\s<1/2}}
 \lambda^{s+\log}_{k,p}(\Omega)
 &=\lambda^-_{k,p_0}(1/2),\\
 \lim_{\substack{(s,p)\to(1/2,p_0)\\s>1/2}}
 \lambda^{s+\log}_{k,p}(\Omega)
 &=\mathfrak r_{p_0}\lambda^-_{k,p_0}(1/2).
\end{align*}
The two limits coincide exactly when either $p_0\in\{2,p_\circ\}$
or $\lambda^-_{k,p_0}(1/2)=0$.
\end{rev}
\end{vadd}

\begin{vadd}
\subsection{\texorpdfstring{The limit $s\downarrow0$ and the logarithmic $p$-Laplacian}{The limit s to 0 and the logarithmic p-Laplacian}}\label{S:5.2}\label{sec:smallorder}
\begin{rev}
{\color{blue}	Now, we investigate the asymptotic behavior of the eigenvalues as $s\downarrow0$ and their connection with the logarithmic $p$-Laplacian. The complementary regime $s\uparrow1$ will be addressed in Section~\ref{S:6}.}
 For smooth functions the operators converge as $s\downarrow0$ to the logarithmic $p$-Laplacian \cite{bgho}, whose Dirichlet problem was studied by Dyda, Jarohs and Sk \cite{djs}; for $p=2$ it is the logarithmic Laplacian of Chen and Weth \cite{chenweth}, with symbol $\ln|\xi|^2$. Sharp embeddings of the energy space, critical problems and the limit $s\downarrow0$ of fractional $p$-Laplacian problems are treated in \cite{aghv}. We prove a rate of convergence for all genus levels and subsequential strong convergence of normalized eigenfunctions in the logarithmic energy space. For $p=2$ we obtain the first-order expansion at every index. \vnewt{For any $p>1$ we obtain it for the first level.} The tail cancellation is captured by the explicit constant $\varrho_s$ below. The limit levels are weak eigenvalues for every $p$ and $k$.

Let us fix $p>1$ and a bounded Lipschitz domain $\Omega$. All functions vanish a.e.\ outside $\Omega$. Moreover, we put $\sigma=|\sph|$, $g_p(t)=|t|^{p-2}t$, $\mathfrak a=\dfrac{p\,\Gamma(N/2)}{2\pi^{N/2}}=\dfrac p\sigma$, $\varrho=2\ln2-\gamma_E+\frac p2\psi(\frac N2)$ and $K_0(z)=\mathfrak a|z|^{-N}$. For $0<s<\frac12$ let $\varrho_s=\int_{|z|\ge1}K_{s,p}\,dz$, and put $\varrho_0=\varrho$. For $0\le s<\frac12$, with $K_{0,p}=K_0$, let
\begin{align*}
 P_s^{\rm near}(u)&=\tfrac12\iint_{|x-y|<1}|u(x)-u(y)|^pK_{s,p}(x-y)\,dx\,dy,\\
 T_s^{\rm far}(u)&=\tfrac12\iint_{\Omega\times\Omega,\ |x-y|\ge1}\bigl(|u(x)-u(y)|^p-|u(x)|^p-|u(y)|^p\bigr)K_{s,p}(x-y)\,dx\,dy .
\end{align*}
The energy of the logarithmic $p$-Laplacian \cite{djs} is
\begin{equation}
 Q_{0,p}(u)=P_0^{\rm near}(u)+T_0^{\rm far}(u)+\varrho\norm u_p^p,\quad X_{0,p}(\Omega)=\{u\in L^p:\ u=0\text{ outside }\Omega,\ P_0^{\rm near}(u)<\infty\},\label{e:5.4}
\end{equation}
with the norm $(\norm u_p^p+P_0^{\rm near}(u))^{1/p}$. Let $\lambda^{\log}_{k,p}(\Omega)$ be the genus levels of $Q_{0,p}$ on the unit $L^p$ sphere of $X_{0,p}(\Omega)$, defined as in \eqref{e:4.1}.
\begin{vadd}
The far term can be absorbed in the near one. Let $R=1+\operatorname{diam}\Omega$. For $u=0$ outside $\Omega$ we have $\norm{u(\cdot+z)-u}_p^p=2\norm u_p^p$ if $|z|\ge\operatorname{diam}\Omega$, and $\int_{1<|z|<R}K_0\,dz=p\ln R$, so
\begin{equation}
 Q_{0,p}(u)=E_R(u)-(p\ln R-\varrho)\norm u_p^p,\qquad E_R(u)=\tfrac12\iint_{|x-y|<R}|u(x)-u(y)|^pK_0(x-y)\,dx\,dy .\label{e:cutR}
\end{equation}
\end{vadd}

\begin{theorem}[The limit $s\downarrow0$]\label{o:5.7}\label{v:5.7}
Let $p>1$ and let $\Omega$ be a bounded Lipschitz domain. For every $k\ge1$:
\begin{enumerate}
\item[(i)] There are $C>0$ and $s_0\in(0,1/2)$, depending only on
$N,p,\Omega,k$, such that for $0<s<s_0$,
\begin{equation}\label{eq:small-order-rate}
 -Cs\le \lambda^{s+\log}_{k,p}(\Omega)-\lambda^{\log}_{k,p}(\Omega)
 \le C
 \begin{cases}
  \vnewt{s^{4/((2-p)(6-p))}},&\vnewt{1<p<p_*},\\
  s\ln(1/s),&\vnewt{p=p_*}\text{ or }p=4,\\
  s,&\vnewt{p_*<p<4},\\
  \vnewt{s^{\theta_p}\bigl(\ln\frac1s\bigr)^{1-\theta_p}},&p>4 ,
 \end{cases}
\end{equation}
\vnewt{where $p_*=4-2\sqrt2=1.171\ldots$ and $\theta_p=\frac p{2(p-2)}\in(\frac12,1)$ for $p>4$. For $k=1$ the upper bound $Cs$ holds for every $p>1$, by Theorem~\ref{v:zero-law}.}
\item[(ii)] If $s_n\downarrow0$ and $u_n$ are eigenfunctions for
$\lambda^{s_n+\log}_{k,p}(\Omega)$ with $\norm{u_n}_p=1$, then a
subsequence converges strongly in $X_{0,p}(\Omega)$ to a function $u$
with $\norm u_p=1$ that satisfies, for every $v\in X_{0,p}(\Omega)$,
\begin{multline}
 \tfrac12\iint_{|x-y|<1}g_p(u(x)-u(y))(v(x)-v(y))K_0(x-y)\,dx\,dy+\varrho\int_\Omega g_p(u)v\,dx\\
 +\tfrac12\iint\limits_{\Omega\times\Omega,\,|x-y|\ge1}\bigl[g_p(u(x)-u(y))(v(x)-v(y))-g_p(u(x))v(x)-g_p(u(y))v(y)\bigr]K_0(x-y)\,dx\,dy\\
 =\lambda^{\log}_{k,p}(\Omega)\int_\Omega g_p(u)v\,dx .\label{e:5.5}
\end{multline}
In particular every $\lambda^{\log}_{k,p}(\Omega)$ is a weak eigenvalue of the logarithmic $p$-Laplacian;
\item[(iii)] for $p=2$ the convergence is monotone, and for $0<s<1$
\[
 \lambda^{\log}_{k,2}(\Omega)\le\lambda^{s+\log}_{k,2}(\Omega)\le\Lambda_{k,2}(\Omega),
\]
with $\lambda^{s+\log}_{k,2}(\Omega)$ nondecreasing in $s$, decreasing to the left side as $s\downarrow0$ and increasing to the right side as $s\uparrow1$. Proposition~\ref{v:zero-linear} gives the first-order coefficient at $s=0$\vnewt{, which is positive, so that the order $s$ is exact}.
\end{enumerate}
\end{theorem}

\begin{lemma}[Kernels]\label{o:5.8}\label{v:5.8}
(a) For $0<s<\frac12$ and $u\in X_{s,p}(\Omega)$, $Q_{s,p}(u)=P_s^{\rm near}(u)+T^{\rm far}_s(u)+\varrho_s\norm u_p^p$, and $\varrho_s\to\varrho$ as $s\downarrow0$. (b) $K_{s,p}\to K_0$ pointwise on $z\ne0$, and uniformly on $1\le|z|\le\operatorname{diam}\Omega$ if $\operatorname{diam}\Omega\ge1$. (c) There are $s_0\in(0,\frac12)$ and $c_0,C>0$ with $c_0|z|^{-N}\le K_{s,p}(z)\le C|z|^{-N-sp}(1+\ln\frac1{|z|})$ for $0<|z|<1$, $0<s\le s_0$.
\end{lemma}
\begin{proof}
By \eqref{e:2.1}, $C_{N,s,p}=sA(s)$ on $(0,\frac12)$ with $A(s)=p\,2^{2s-1}\Gamma(\frac{N+sp}2)\pi^{-N/2}\Gamma(1-s)^{-1}$, which is smooth up to $s=0$, and $A(0)=\mathfrak a$. As $C_{N,s,p}B_{N,s,p}=\partial_sC_{N,s,p}=A+sA'$,
\[
 K_{s,p}(z)=|z|^{-N-sp}\bigl(A(s)+sA'(s)-p\,sA(s)\ln|z|\bigr).
\]
This gives (b) and (c). In polar coordinates, with $\int_1^\infty r^{-1-sp}dr=\frac1{sp}$ and $\int_1^\infty r^{-1-sp}\ln r\,dr=\frac1{(sp)^2}$,
\[
 \varrho_s=\sigma\Bigl(\frac{A+sA'}{sp}-\frac{psA}{(sp)^2}\Bigr)=\frac{\sigma A'(s)}p\longrightarrow\frac{\sigma A(0)}p\,\frac{A'(0)}{A(0)}=2\ln2+\tfrac p2\psi(\tfrac N2)+\psi(1)=\varrho .
\]
For (a), $K_{s,p}$ is integrable on $\{|z|\ge1\}$, so there $|u(x)|^p$ and $|u(y)|^p$ may be subtracted and added back, which gives $\varrho_s\norm u_p^p$. The remaining integrand vanishes unless $x,y\in\Omega$.
\end{proof}

\begin{lemma}[Compactness and lower bound]\label{o:5.9}\label{v:5.9}
Let $s_n\downarrow0$ and let $u_n\in X_{s_n,p}(\Omega)$ have $\norm{u_n}_p$ and $Q_{s_n,p}(u_n)$ bounded above. Then a subsequence converges in $L^p(\Omega)$ to some $u\in X_{0,p}(\Omega)$, and $Q_{0,p}(u)\le\liminf Q_{s_n,p}(u_n)$. The same holds with $s_n=0$ for all $n$.
\end{lemma}
\begin{proof}
On $|x-y|\ge1$, $x,y\in\Omega$, the kernels are bounded uniformly in $n$, so $|T^{\rm far}_{s_n}(u_n)|\le C\norm{u_n}_p^p$, and $P^{\rm near}_{s_n}(u_n)$ is bounded. By Lemma \ref{v:5.8}(c), with $G_u(z)=\norm{u(\cdot+z)-u}_p^p$, $\int_{|z|<1} G_{u_n}(z)|z|^{-N}dz\le C_1$. As in (M1) of Section~\ref{sec:tools}, for $|y|\le r$
\[
  G_{u_n}(y)\le Cr^{-N}\int_{r\le|w|\le5r} G_{u_n}(w)\,dw\le C\int_{r\le|w|\le5r} G_{u_n}(w)|w|^{-N}dw .
\]
Let us take $r=6^{-j}$, $j=1,\dots,m$. The shells are disjoint and lie in the unit ball, so for some $j\le m$ the last integral is at most $C_1/m$. Hence $G_{u_n}(y)\le CC_1/m$ for $|y|\le6^{-m}$ and all $n$. By the Kolmogorov--Riesz theorem $(u_n)$ is precompact in $L^p$. We extract a subsequence that converges in $L^p$ and a.e.\ to $u$ and along which the energies tend to their lower limit. Fatou's lemma gives $P_0^{\rm near}(u)\le\liminf P^{\rm near}_{s_n}(u_n)$. By the uniform convergence of the kernels and the convergence in $L^p$, $T_{s_n}^{\rm far}(u_n)\to T_0^{\rm far}(u)$ and $\varrho_{s_n}\norm{u_n}_p^p\to\varrho\norm u_p^p$.
\end{proof}

\begin{lemma}[Quantitative smooth competitors]\label{o:5.10}\label{v:5.10}
For every $M<\infty$ and sufficiently small $\tau>0$ there is an odd map
$G_\tau$, continuous from $L^p$ to $W^{1,p}(\R^N)$ on
$\{\|u\|_p=1,\ P_0^{\rm near}(u)\le M\}$, whose values are smooth,
normalized and supported in a fixed compact subset of $\Omega$ for each
$\tau$. We set $\ell_\tau=\ln(1/\tau)$, $q=\min(p,2)$, $t=\max(p,2)$ and \vnewt{$\rho=2/|p-2|$}.
For $p\ne2$,
\begin{equation}\label{eq:small-order-smoothing}
 \norm{\nabla G_\tau(u)}_p\le C\tau^{-1},\qquad
 Q_{0,p}(G_\tau(u))\le Q_{0,p}(u)+C\ell_\tau^{-\rho} .
\end{equation}
More precisely, using the inward deformation and convolution described below, we define
\[
 D_\tau=\iint\|w(\cdot-y)-w(\cdot-y')\|_p^t\,d\mu(y)\,d\mu(y').
\]
Then for all $p>1$,
\begin{equation}\label{eq:smoothing-net-loss}
 Q_{0,p}(G_\tau(u))-Q_{0,p}(u)
 \le C\bigl(\tau+\epsilon^{t/2}+D_\tau^{q/t}\bigr)-c\ell_\tau D_\tau .
\end{equation}
\vnewt{If $p<2$, then moreover, with $\mathcal B(a,b)=(|a|+|b|)^{p-2}|a-b|^2$ and $\mathcal B(0,0)=0$,
\begin{equation}
 E_R(G_\tau(u))-E_R(u)+C\int_{\R^N}\mathcal B(u,G_\tau(u))\,dx\le C'\bigl(\tau^{p/2}+\ell_\tau^{-\rho}\bigr)-c\,\ell_\tau D_\tau ,\label{e:netsmall}
\end{equation}
where $C$ is any given constant and $C',c>0$ depend on it.}
With $\omega_u(r)=\sup_{|h|\le r}\|u(\cdot+h)-u\|_p$, one also has
\begin{equation}\label{eq:smoothing-translation}
 \|G_\tau(u)-u\|_p+\omega_u(\tau)\le C D_\tau^{1/t}.
\end{equation}
The constants are uniform on the sublevel.
\end{lemma}
\begin{proof}
We use the inward push $\Phi_\tau$ from (M2), and take
$d\mu(y)=\eta_\epsilon(y)\,dy$ with $\epsilon=c'\tau$, $0<c'<\kappa$.
The mollifier is smooth, nonnegative, supported in $B_\epsilon$,
and positive on $B_{\epsilon/2}$. We set $w=u\circ\Phi_\tau^{-1}$,
$v=\eta_\epsilon*w$ and $G_\tau(u)=v/\|v\|_p$. The support property
follows from (M2). At fixed $\tau$, the push is continuous on $L^p$
and convolution maps $L^p$ continuously into $W^{1,p}$.

\emph{Push.} Changes of variables give
$\bigl|\|w\|_p^p-1\bigr|\le C\tau$ and
$P_0^{\rm near}(w)\le(1+C\tau)P_0^{\rm near}(u)+C\tau$.
The Jacobians and the kernel change by relative errors of order $\tau$,
and the altered near cutoff adds only a shell of width $O(\tau)$ at
radius $1$. For the far term the renormalized integrand vanishes if
either argument is zero and is bounded by $C(|u(x)|^p+|u(y)|^p)$.
The same change of variables and shell estimate therefore give
$|T_0^{\rm far}(w)-T_0^{\rm far}(u)|\le C\tau$. In particular
$Q_{0,p}(w)\le Q_{0,p}(u)+C\tau$.

\emph{Mollification.} For $f\in L^p$ let $f_y=f(\cdot-y)$ and
$\bar f=\int f_y\,d\mu(y)$. Its deficit
$\mathcal J(f)=\|f\|_p^p-\|\bar f\|_p^p$ is the integral in $x,y$
of the Taylor remainder of $|f_y|^p$ about $\bar f$, since the
linear term averages to zero. For bounded $\|f\|_p$,
\begin{equation}\label{eq:smoothing-jensen}
 c\iint\|f_y-f_{y'}\|_p^t\,d\mu(y)d\mu(y')
 \le \mathcal J(f)
 \le C\iint\|f_y-f_{y'}\|_p^q\,d\mu(y)d\mu(y').
\end{equation}
Indeed, the scalar Taylor remainder is comparable to
$(|a|+|b|)^{p-2}|a-b|^2$, with value zero when both vanish.
For $p\ge2$ it bounds $c|a-b|^p$ from below. For $p>2$,
H\"older's inequality with exponents $p/(p-2)$ and $p/2$ gives
the upper bound $C\|f_y-\bar f\|_p^2$ after integration in $x$,
and for $p=2$ this follows directly. For $p<2$ it is bounded
above by $C|a-b|^p$. Setting $W=|f_y|+|\bar f|$,
H\"older's inequality gives
$\|f_y-\bar f\|_p^2\le \|W\|_p^{2-p}
\int W^{p-2}|f_y-\bar f|^2$, which gives the lower bound. The upper estimate in
\eqref{eq:smoothing-jensen} follows by Jensen's inequality in
$y'$. The lower one follows by applying the triangle inequality
through $\bar f$ to $f_y-f_{y'}$.

Now, we apply the upper estimate to $f=w$ and $f=w(\cdot+z)-w$.
In the latter case the corresponding $y,y'$ difference has
norm at most $2\|w_y-w_{y'}\|_p$. Thus both deficits are at most
$CD_\tau^{q/t}$ uniformly in $z$. This controls the mass loss
and the far energy change, since for $a=w,v$ and
$D>\max(1,\operatorname{diam}\Omega)$,
\[
 T_0^{\rm far}(a)=\tfrac12\int_{1\le |z|\le D}
     \bigl(\|a(\cdot+z)-a\|_p^p-2\|a\|_p^p\bigr)K_0(z)\,dz .
\]
The shell estimate of Lemma~\ref{v:5.9} applied to $w$ gives
$D_\tau^{q/t}\le C\ell_\tau^{-q/p}$, so $\|v\|_p^p=1+o(1)$
uniformly. In particular the normalization is well defined and
the gradient bound follows from Young's inequality.

\emph{Near-energy decrease.} For $e=w_y-w_{y'}$, the lower
estimate in \eqref{eq:smoothing-jensen} gives
\[
 P_0^{\rm near}(w)-P_0^{\rm near}(v)
 \ge c\iint\int_{|z|<1}\|e(\cdot+z)-e\|_p^t
          \frac{dz}{|z|^N}\,d\mu(y)d\mu(y').
\]
We choose a smooth, even probability density supported in $1<|z|<2$
and denote its dilation to $h<|z|<2h$ by $\psi_h$. Jensen's
inequality bounds the integral on this annulus from below by
$c\|e-\psi_h*e\|_p^t$. Since $|y-y'|\le2\epsilon$, Young's
inequality applied to the difference of the translated kernels
gives $\|\psi_h*e\|_p\le C\epsilon/h$. Thus, the annular integral
is at least $c'\|e\|_p^t-C(\epsilon/h)^t$. In addition, we sum over dyadic $h$
with $\sqrt{\epsilon}\le h\le1/4$. There are at least
$c\ell_\tau$ disjoint annuli, and the errors sum to
$O(\epsilon^{t/2})$. This yields a near-energy decrease of at
least $c\ell_\tau D_\tau-C\epsilon^{t/2}$.

Combining these estimates and dividing by $\|v\|_p^p$ proves
\eqref{eq:smoothing-net-loss}, since $Q_{0,p}(u)$ is uniformly
bounded and $|\|v\|_p^p-1|\le C(\tau+D_\tau^{q/t})$.
For \vnewt{$p>2$}, maximizing $CD^{q/t}-c\ell_\tau D$ over $D\ge0$
gives \vnewt{$C'\ell_\tau^{-2/(p-2)}$}, yielding
\eqref{eq:small-order-smoothing}. \vnewt{For $p<2$ it follows from \eqref{e:netsmall}, which is proved at the end, and \eqref{e:cutR}.}

\emph{Translation bounds.} We write
$\omega_f(r)=\sup_{|h|\le r}\|f(\cdot+h)-f\|_p$.
For each fixed $L$, $\omega_w(L\epsilon)\le C_LD_\tau^{1/t}$.
In fact the density of $y-y'$ under $d\mu(y)d\mu(y')$ is bounded
below by $c\epsilon^{-N}$ on a ball of radius $c_0\epsilon$.
For $|h|\le c_0\epsilon/2$, we average the inequality
$\|\delta_h w\|_p^t\le 2^{t-1}(\|\delta_z w\|_p^t+
\|\delta_{h-z}w\|_p^t)$ over $|z|\le c_0\epsilon/2$, where
$\delta_z w=w(\cdot+z)-w$. Both averages are bounded by $CD_\tau$.
Subdividing a longer translation gives the bound for $L\epsilon$.
In particular $\|v-w\|_p+\epsilon\|\nabla v\|_p\le CD_\tau^{1/t}$,
using $\int\nabla\eta_\epsilon=0$ for the gradient. Since
$u=w\circ\Phi_\tau$, comparison with $v$ gives
\[
 \|u-w\|_p\le C\|w-v\|_p+C\tau\|\nabla v\|_p.
\]
Here $\|v\circ\Phi_\tau-v\|_p\le C\tau\|\nabla v\|_p$ follows by
integrating the derivative along $\Phi_{\theta\tau}$, whose Jacobians
are uniformly bounded above and below for $0\le\theta\le1$.
Normalization then gives
\eqref{eq:smoothing-translation}, by using the bound also for
$\omega_w(\tau)$.

\begin{vadd}
\emph{The case $p<2$: a pointwise comparison.} The loss in \eqref{eq:smoothing-net-loss} comes from points where $|w|$ is small. We show that at such points the energy density is large, so that they are rare. We put $\gamma=(2-p)/p\in(0,1)$ and
\[
 \Lambda_\tau=\iint\!\int_{\R^N}\mathcal B(w_y,w_{y'})\,dx\,d\mu(y)\,d\mu(y') .
\]
For $f\in L^p$, we have
\begin{equation}
 c\iint\!\int\mathcal B(f_y,f_{y'})\,dx\,d\mu\,d\mu\le\mathcal J(f)\le C\iint\!\int\mathcal B(f_y,f_{y'})\,dx\,d\mu\,d\mu .\label{e:JB}
\end{equation}
To establish the left-hand inequality, we use the fact that the mean of $|(f_y+f_{y'})/2|^p$ is at least $|\bar f|^p$, and that $\frac12|a|^p+\frac12|b|^p-|\frac{a+b}2|^p\ge c\mathcal B(a,b)$. To establish the right-hand inequality, we average over
$y,y'$ the inequality $|\bar f|^p\ge|f_{y'}|^p+pg_p(f_{y'})(\bar f-f_{y'})$, and use that the Taylor remainder of $|\cdot|^p$ is at most $C\mathcal B$. In particular $\mathcal J(w)\le C\Lambda_\tau$. By \eqref{e:JB} for the functions $w(\cdot+z)-w$ and convexity for $|z|\ge1$,
\[
 E_R(w)-E_R(v)\ge\mathcal G_\tau:=c\iint\!\iint_{|z|<1}\mathcal B(\delta_zw_y,\delta_zw_{y'})\,\frac{dx\,dz}{|z|^N}\,d\mu\,d\mu ,\qquad\delta_zf=f(\cdot+z)-f .
\]
We claim that for every $\eta>0$ and small $\tau$
\begin{equation}
 \Lambda_\tau\le\eta\,\mathcal G_\tau+C_\eta\bigl(\ell_\tau^{-\rho}+\tau^{p/2}\bigr),\qquad\rho=\frac2{2-p} .\label{e:claimsmall}
\end{equation}
Let us fix $y,y'$ in the support of $\mu$ and put $e=w_y-w_{y'}$, $W=|w_y|+|w_{y'}|$. Let $I$ be the set of the integers $i$ with $\sqrt\epsilon\le2^{-i}\le\frac14$, whose number $n$ is at least $c\ell_\tau$, and let $\psi_i$ be the dilates of a fixed smooth probability density, supported in $2^{-i-1}<|z|<2^{-i}$, so $\psi_i\le C|z|^{-N}$. Furthermore, we put
\begin{align*}
 m_i(x)&=\int\psi_i(z)e(x+z)\,dz,\qquad U_i(x)=\int\psi_i(z)\bigl(|\delta_zw_y(x)|^p+|\delta_zw_{y'}(x)|^p\bigr)dz,\\
 \Gamma_i(x)&=\int\psi_i(z)\,\mathcal B(\delta_zw_y,\delta_zw_{y'})(x)\,dz .
\end{align*}
Since $e$ is a difference of two translates of $w$ by at most $2\epsilon$, moving the translation to $\psi_i$ gives $\norm{m_i}_p\le C\epsilon2^i\le C\sqrt\epsilon$. As $|\delta_zw_y|+|\delta_zw_{y'}|\le W(x)+W(x+z)$ and $p<2$, the Cauchy--Schwarz inequality yields
\[
 |e(x)|\le|m_i(x)|+\int\psi_i|\delta_ze(x)|\,dz\le|m_i(x)|+\Gamma_i(x)^{1/2}\Bigl(\int\psi_i(z)\bigl(W(x)+W(x+z)\bigr)^{2-p}dz\Bigr)^{1/2}.
\]
Since $2-p<p$ and $W(x+z)\le W(x)+|\delta_zw_y(x)|+|\delta_zw_{y'}(x)|$, Jensen's inequality bounds the last integral by $C(W^p+U_i)^\gamma$. Let $L=W^{p-2}e^2$ and note that $L\le|e|^p\le W^p$, because $|e|\le W$. At a point $x$ with $e(x)\ne0$ there are two cases. If $|m_i|\ge|e|/2$ for at least half of the $i\in I$, then $L\le\frac Cn\sum_i|m_i|^p$. If not, then $L\le C\Gamma_i(1+U_iW^{-p})^\gamma$ for at least half of the $i\in I$. With $U=\sum_iU_i$ and $\Gamma=\sum_i\Gamma_i$, Jensen's inequality for the convex function $(1+\,\cdot\,)^{-\gamma}$ gives
\[
 \Gamma\ge cLn\Bigl(1+\frac{2U}{nW^p}\Bigr)^{-\gamma}.
\]
Either this implies $L\le\eta\Gamma$, or $U/(nW^p)\ge c_\eta n^{1/\gamma}$, and then $L\le W^p\le C_\eta n^{-1-1/\gamma}U=C_\eta n^{-\rho}U$. In all cases
\[
 L\le\eta\Gamma+C_\eta n^{-\rho}U+\frac Cn\sum_{i\in I}|m_i|^p .
\]
Now, we integrate over $x$, $y$ and $y'$. The integral of $U$ is at most $CE_R(w)\le C$, and that of the last term is at most $C\epsilon^{p/2}$. This proves \eqref{e:claimsmall}.

\emph{The case $p<2$: conclusion.} Let $V(a)=|a|^{(p-2)/2}a$, so that $c\,\mathcal B(a,b)\le|V(a)-V(b)|^2\le C\,\mathcal B(a,b)$, and put $\phi=V(w)\in L^2$. Then $\iint\norm{\phi_y-\phi_{y'}}_2^2d\mu\,d\mu\le C\Lambda_\tau$, and the argument for the translation bounds above, applied to $\phi$ in $L^2$, gives $\norm{\phi(\cdot+h)-\phi}_2^2\le C_L\Lambda_\tau$ for $|h|\le L\epsilon$. Since $V(u)=\phi\circ\Phi_\tau$, comparison of $\phi$ with $\eta_\epsilon*\phi$ as above gives $\norm{V(u)-V(w)}_2^2\le C\Lambda_\tau$. The Taylor remainder about $\bar f$ and the upper bound for $\mathcal J(w)$ give $\int\norm{V(w_y)-V(v)}_2^2d\mu(y)\le C\Lambda_\tau$. Hence $\norm{V(u)-V(v)}_2^2\le C\Lambda_\tau$. As $|\norm v_p^p-1|\le C(\tau+\Lambda_\tau)$ and $\Lambda_\tau$ is bounded, normalization changes this only by $C(\tau+\Lambda_\tau)$, and
\[
 \int\mathcal B(u,G_\tau(u))\,dx\le C(\tau+\Lambda_\tau),\qquad E_R(G_\tau(u))-E_R(u)\le C(\tau+\Lambda_\tau)-c\,\mathcal G_\tau .
\]
In the second estimate we used $E_R(w)\le E_R(u)+C\tau$. The decrease of the near energy proved above gives $\mathcal G_\tau\ge c\ell_\tau D_\tau-C\epsilon$, because its proof uses only the lower bound in \eqref{eq:smoothing-jensen}, which follows from the one in \eqref{e:JB}. With \eqref{e:claimsmall} for small $\eta$ this proves \eqref{e:netsmall}.
\end{vadd}
\end{proof}

\begin{lemma}[Multiscale competitors for $p\ne2$]\label{v:5.multiscale}
Let us fix $p>1$, $p\ne2$, and an upper bound for $Q_{0,p}$
on the unit $L^p$ sphere. We set $q=\min(p,2)$, $t=\max(p,2)$,
\vnewt{$\rho=2/|p-2|$ and $\beta=p(1+\rho)/t$, that is, $\beta=p/(p-2)$ for $p>2$ and $\beta=p(4-p)/(2(2-p))$ for $p<2$}. There is $L_0>0$ such that
for $\ell=2^J L_0$, $J\ge0$, we can assign to each $u$ in this
sublevel a smooth normalized competitor $a$ by an odd map
continuous from $L^p$ to $W^{1,p}(\R^N)$. Its support lies in a fixed
compact subset of $\Omega$ for each $J$, and uniformly on the sublevel,
\begin{equation}\label{eq:small-order-multiscale}
 Q_{0,p}(a)\le Q_{0,p}(u)+C\ell^{-\rho},\qquad
 \|\nabla a\|_p\le Ce^\ell,\qquad
 \omega_a(r)^p\le C(1+\ln(1/r))^{-\beta}
 \quad(e^{-2\ell}\le r<1).
\end{equation}
\end{lemma}
\begin{proof}
We apply Lemma~\ref{v:5.10} with a near-energy bound large enough to
contain the given sublevel even after increasing its energy upper
bound by one. Such a bound exists by boundedness of the far and
mass terms on the unit sphere.

\emph{A single step.} We set $g=G_\tau(u)$ and
$f=(1-\theta)u+\theta g$ for $0\le\theta\le1$. 

\vnewt{\emph{The case $p>2$.}} For any pair of
functions of bounded $L^p$ norm, the Jensen gap for the $p$th
power of the norm at their convex combination is bounded by
$C\theta$ times the $q$th power of their distance. This follows
from the Taylor upper estimate used in \eqref{eq:smoothing-jensen},
by expanding both terms about the convex combination and using
$(1-\theta)\theta^q+\theta(1-\theta)^q\le2\theta$.
Applying this to the mass and to the increments in the far term
bounds their deviations from affine interpolation by
$C\theta\|g-u\|_p^q$. For the near term convexity gives the upper
bound by affine interpolation. Using the energy decrease term
in \eqref{eq:smoothing-net-loss} and dividing by $\|f\|_p^p$ gives
\[
 Q_{0,p}(f/\|f\|_p)-Q_{0,p}(u)
 \le \frac{\theta}{\|f\|_p^p}
       \bigl[C(\tau+\epsilon^{t/2}+D_\tau^{q/t})-c\ell_\tau D_\tau\bigr],
\]
where we used \eqref{eq:smoothing-translation} and the uniform
bound on $|Q_{0,p}(u)|$. We choose $A$ large and then $L_0$ large
so the bracket is nonpositive whenever
\vnewt{$D_\tau\ge A\ell_\tau^{-1-\rho}$} and $\ell_\tau\ge L_0$.
Indeed $D_\tau^{q/t}/(\ell_\tau D_\tau)
\le A^{-(t-q)/t}$ there, and
$\tau+\epsilon^{t/2}=o(\ell_\tau^{-\rho})$.

\begin{vadd}
\emph{The case $p<2$.} By convexity $|f|^p\ge|u|^p+\theta pg_p(u)(g-u)$, so $(1-\theta)|u|^p+\theta|g|^p-|f|^p\le C\theta\mathcal B(u,g)$. As $\norm u_p=\norm g_p=1$ and $E_R$ is convex, we get
\[
 E_R(f)-E_R(u)\norm f_p^p\le\theta\Bigl[E_R(g)-E_R(u)+CE_R(u)\int\mathcal B(u,g)\,dx\Bigr]\le\theta\bigl[C'(\tau^{p/2}+\ell_\tau^{-\rho})-c\ell_\tau D_\tau\bigr],
\]
by \eqref{e:netsmall}. For $A$ and $L_0$ large the bracket is nonpositive whenever $D_\tau\ge A\ell_\tau^{-1-\rho}$ and $\ell_\tau\ge L_0$, and then $Q_{0,p}(f/\norm f_p)\le Q_{0,p}(u)$ by \eqref{e:cutR}.
\end{vadd}

\vnewt{In both cases} let $\theta$ be a continuous piecewise affine function of
\vnewt{$D_\tau/(A\ell_\tau^{-1-\rho})$}, equal to $0$ up to $1$ and
equal to $1$ from $2$ onward. We define $F_\tau(u)=f/\|f\|_p$.
The map is odd because $D_\tau$ is even. By
\eqref{eq:smoothing-translation} and the shell estimate for
$D_\tau$, we may take $\|g-u\|_p\le1/2$. Thus
$\|f\|_p\ge1-\theta/2$, the coefficient of $u$ in $F_\tau(u)$
is at most one, and the preceding energy bound shows
$Q_{0,p}(F_\tau(u))\le Q_{0,p}(u)$. If $u$ is smooth,
\begin{equation}\label{eq:coarse-step}
 \omega_{F_\tau(u)}(r)\le\omega_u(r)+Cr/\tau,\qquad
 \|\nabla F_\tau(u)\|_p\le\|\nabla u\|_p+C/\tau .
\end{equation}
At $r=\tau^2$, the output also satisfies
\vnewt{$\omega_{F_\tau(u)}(\tau^2)\le C\ell_\tau^{-(1+\rho)/t}$}.
If $\theta=1$ this follows from the gradient bound for $g$.
If $\theta<1$, then \vnewt{$D_\tau\le 2A\ell_\tau^{-1-\rho}$} and
\eqref{eq:smoothing-translation} bounds both
$\omega_u(\tau^2)$ and $\|g-u\|_p$. Normalizing $f$ changes its
distance to $u$ by at most a factor of two.

\emph{Composition.} We set $\ell_i=2^iL_0$, $\tau_i=e^{-\ell_i}$
and $r_i=\tau_i^2$. We start with $G_{\tau_J}(u)$ and successively apply
$F_{\tau_i}$ in order $i=J-1,\ldots,0$. The initial energy
cost is $C\ell_J^{-\rho}$, at most one for $L_0$ large,
and subsequent steps do not increase the energy.
Each step preserves smooth compact support, and the union of the
finitely many support sets is compact in $\Omega$. Continuity follows
from the $L^p$ continuity of $D_\tau$ and from the continuity of
convolution, normalization and the affine combinations on smooth
inputs in $W^{1,p}$. The gradient increments in
\eqref{eq:coarse-step} sum to at most $Ce^{\ell_J}$.

When the step at $\tau_i$ has just been applied, the modulus at
$r_i$ is bounded by \vnewt{$C\ell_i^{-(1+\rho)/t}$}, including the initial
step at $i=J$ by its gradient bound. All later steps together add
at most $Cr_i\sum_{j<i}e^{\ell_j}\le C e^{-\ell_i}$ at that
radius by \eqref{eq:coarse-step}. On each interval
$[r_{i+1},r_i]$, we use the bound at $r_i$ and
$\ln(1/r)\le 2\ln(1/r_i)$. For $r\ge r_0$, we use the normalization condition.
This gives \eqref{eq:small-order-multiscale}.
\end{proof}

\begin{proof}[Proof of Theorem \ref{v:5.7}]
(i) The formula for $K_{s,p}$ in the proof of Lemma~\ref{v:5.8} and
smoothness of $A$ give, for small $s$ and $0<|z|<1$,
\begin{equation}\label{eq:small-order-kernel}
 (1-Cs)K_0(z)\le K_{s,p}(z)
 \le C|z|^{-N-sp}\bigl(1+s|\ln|z||\bigr).
\end{equation}
Also $\varrho_s-\varrho=O(s)$ and the kernels differ by $O(s)$ uniformly
on $1\le|z|\le\operatorname{diam}\Omega$, with the far integral empty
if $\operatorname{diam}\Omega<1$. Thus on the unit sphere,
$Q_{s,p}\ge(1-Cs)Q_{0,p}-Cs$, where we have used boundedness of the
far and mass terms. The inclusion $X_{s,p}\hookrightarrow X_{0,p}$
is continuous by \eqref{eq:small-order-kernel}. On compact admissible
sets the two topologies coincide, so minimax yields the lower bound in
\eqref{eq:small-order-rate}.

For $p=2$ the upper bound follows from Proposition~\ref{v:zero-linear}.
For $p\ne2$, we take an admissible set for $\lambda^{\log}_{k,p}$
with supremum at most $\lambda^{\log}_{k,p}+\varepsilon$,
$0<\varepsilon\le1$. We apply Lemma~\ref{v:5.multiscale} on the
fixed sublevel with upper bound $\lambda^{\log}_{k,p}+1$.
We choose $J$ to be the largest nonnegative integer such that
$\ell=2^J L_0$ satisfies \vnewt{$\ell\le s^{-2/(6-p)}$ for $p<p_*$
and $\ell\le s^{-1}$ for $p\ge p_*$}. In each case $\ell$ is at least
half the corresponding bound for small $s$. We set $\tau=e^{-\ell}$.
The image is compact in $W^{1,p}$ and has genus at least $k$
by oddness, so it is admissible in $X_{s,p}$ by the continuous
embedding of $W^{1,p}$ for fixed $s<1$ on the zero-exterior subspace.

For $\tau^2\le |z|<1$, the formula for $K_{s,p}$ and $s\ell\le1$
give $K_{s,p}(z)-K_0(z)\le Cs(1+\ln(1/|z|))K_0(z)$.
Thus the modulus bound in \eqref{eq:small-order-multiscale}
bounds the near-energy increase on this annulus by
$Cs\int_0^{2\ell}(1+h)^{1-\beta}\,dh$.
For $|z|<\tau^2$ the $K_{s,p}$ energy of each image function
is at most
\[
 C\tau^{-p}\int_0^{\tau^2}
        r^{p(1-s)-1}(1+s\ln(1/r))\,dr\le C'\tau^p.
\]
Here $p(1-s)\ge p/2$ and $e^{2ps\ell}\le e^{2p}$.
The far and mass errors are $O(s)$. Therefore, minimax bounds
the upper error by
\[
 \varepsilon+C\left(\ell^{-\rho}+\tau^p+s+
                          s\int_0^{2\ell}(1+h)^{1-\beta}\,dh\right).
\]
The integral is bounded for $\beta>2$, is $O(\ln\ell)$ for
$\beta=2$, and is $O(\ell^{2-\beta})$ for $\beta<2$. \vnewt{For $p>2$ we have $\beta>2$ exactly if $p<4$. For $p<2$ we have $\beta>2$ exactly if $p^2-8p+8<0$, that is, $p>p_*$; then $\ell^{-\rho}\le Cs^2$. For $p<p_*$ we have $\rho+2-\beta=(6-p)/2$, so both $\ell^{-\rho}$ and $s\ell^{2-\beta}$ are of order $s^{2\rho/(6-p)}=s^{4/((2-p)(6-p))}$.} Substituting
the two choices of $\ell$ gives \eqref{eq:small-order-rate} \vnewt{for $p\le4$}
after letting $\varepsilon\downarrow0$.

\begin{vadd}
\emph{The case $p>4$ of the upper bound.} The estimate just given yields only $s^{2/(p-2)}$, because mollification destroys the small oscillations of $u$ around a large value, and this costs mass. We do not remove these oscillations. We move them to a coarser scale by rearranging $u$ in each cell of a grid. This keeps the distribution of the values in the cell, and so the mass. To obtain an odd map we use an increasing rearrangement where $u$ is mostly positive and a decreasing one where it is mostly negative. Let $R$ and $E_R$ be as in \eqref{e:cutR}, and let $\beta=\frac p{p-2}\in(1,2)$.

\emph{Truncation.} Given $M$ there is $K$ such that, for $\norm u_p=1$ and $Q_{0,p}(u)\le M$, the function $u_K=\max(-K,\min(u,K))$ satisfies $\norm{u_K}_p\ge\frac12$ and $Q_{0,p}(u_K/\norm{u_K}_p)\le Q_{0,p}(u)$. Indeed, $|u_K(x)-u_K(y)|\le|u(x)-u(y)|$, and if $|u(x)|>K$ and $|u(y)|\le K/2$, then
\[
 |u(x)-u(y)|^p-|u_K(x)-u(y)|^p\ge2^{1-p}\bigl(|u(x)|^p-K^p\bigr).
\]
As $\{|u|>K/2\}$ has measure at most $CK^{-p}$, the integral of $K_0(x-y)$ over the $y$ with $|x-y|<R$ and $|u(y)|\le K/2$ is at least $c\ln K$ for large $K$. With $m_K=\norm u_p^p-\norm{u_K}_p^p$ this gives $E_R(u_K)\le E_R(u)-c\ln K\,m_K$. Since $E_R(u)\le C$, we get $m_K\le C/\ln K$ and, for large $K$, $E_R(u_K)\le(1-m_K)E_R(u)$. The desired conclusion now follows from \eqref{e:cutR}.

\emph{Rearrangement in cells.} Let us fix $K$. For $0<\eta\le\eta_0$ we construct an odd map $T_\eta$, continuous in $L^p$, from the functions that vanish outside $\Omega$ to functions supported in a fixed compact subset of $\Omega$. For $\norm a_p=1$, $|a|\le K$, $w=T_\eta a$ and $\delta=\omega_a(\eta)^p$ it has the following properties, in which $C$ may depend on $K$ and $d=4\sqrt N$:
\begin{gather}
 |w|\le K,\qquad\bigl|\norm w_p^p-1\bigr|\le C(\delta+\eta),\label{e:Ta}\\
 G_w(z)\le C\min\bigl(\delta+\eta,\ |z|/\eta\bigr)\qquad(|z|\le d\eta),\label{e:Tb}\\
 \iint_{d\eta<|x-y|<R}|w(x)-w(y)|^p\frac{h(|x-y|)}{|x-y|^N}\,dx\,dy\le\int_{\eta<|z|<R+C\eta}\Bigl(1+\frac{C\eta}{|z|}\Bigr)G_a(z)\frac{h(|z|)}{|z|^N}\,dz\label{e:Tc}
\end{gather}
for $h=1$ and for $h(r)=1+\ln_+\frac1r$.

Let $\Phi=\mathrm{id}+C'\eta X$ be the push of (M2) in Section~\ref{sec:tools}, with $C'$ so large that the support of $\tilde a=a\circ\Phi^{-1}$ has distance at least $2\sqrt N\eta$ from the complement of $\Omega$. Then $|\tilde a|\le K$, $\norm{\tilde a}_p^p=1+O(\eta)$, and $\Phi$ changes distances and volumes by factors $1+O(\eta)$. In a cell $Q=\eta(j+[0,1)^N)$, $j\in\mathbb Z^N$, let $m$ be the mean of $\tilde a$ and $\varsigma^p$ the mean of $|\tilde a-m|^p$. Let $a^\uparrow$ and $a^\downarrow$ be the functions on $Q$ of $x_1$ alone that are equimeasurable with $\tilde a|_Q$ and are, respectively, nondecreasing and nonincreasing in $x_1$. We set
\[
 w=\frac{1+\chi}2\,a^\uparrow+\frac{1-\chi}2\,a^\downarrow\ \text{ on }Q,\qquad\chi=\max\bigl(-1,\min(m/\varsigma,1)\bigr),
\]
and $w=m$ if $\varsigma=0$. For $-a$ the functions $a^\uparrow,a^\downarrow$ become $-a^\downarrow,-a^\uparrow$ and $\chi$ changes sign, so $T_\eta$ is odd. By convexity, for every convex $f$,
\begin{equation}
 \int_Qf(w)\,dx\le\frac{1+\chi}2\int_Qf(a^\uparrow)\,dx+\frac{1-\chi}2\int_Qf(a^\downarrow)\,dx=\int_Qf(\tilde a)\,dx .\label{e:Td}
\end{equation}
In particular $\int_Q|w-m|^p\le\varsigma^p|Q|$. Since monotone rearrangement is nonexpansive in $L^p(Q)$, $T_\eta$ is continuous, also where $\varsigma=0$; only finitely many cells matter.

If $|m|\ge\varsigma$, then $\chi=\pm1$ and $\int_Q|w|^p=\int_Q|\tilde a|^p$. If $|m|<\varsigma$, both integrals are at most $C\varsigma^p|Q|$. By Jensen's inequality and after undoing the push,
\[
 \sum_Q\varsigma^p|Q|\le C\eta^{-N}\iint_{|x-y|\le C\eta}|a(x)-a(y)|^p\,dx\,dy+C\eta\le C(\delta+\eta).
\]
This gives \eqref{e:Ta}. The means of $\tilde a$ over cells at distance at most $C\eta$ differ by quantities whose $p$th powers are summed in the same way, and this gives the first bound in \eqref{e:Tb}. For the second one, $w$ is in each cell the sum of two monotone functions of $x_1$ with values in $[-K,K]$. For such a function $g$ on an interval of length $\eta$, $\displaystyle\int|g(t+\tau)-g(t)|^pdt\le(2K)^p\tau$. The points $x$ in a fixed bounded set for which $x$ and $x+z$ lie in different cells have measure at most $C|z|/\eta$. For \eqref{e:Tc} let $Q,Q'$ be cells that contain points at distance greater than $d\eta$. All distances between points of $Q$ and $Q'$ are then greater than $2\sqrt N\eta$, and on $Q\times Q'$ the kernel $h(|x-y|)|x-y|^{-N}$ varies by a factor $1+O(\eta/|x-y|)$. As $\displaystyle\tau\mapsto\int_{Q'}|\tau-w(y)|^pdy$ is convex, \eqref{e:Td}, used first in $x$ and then in $y$, gives
\[
 \int_Q\int_{Q'}|w(x)-w(y)|^p\,dy\,dx\le\int_Q\int_{Q'}|\tilde a(x)-\tilde a(y)|^p\,dy\,dx .
\]
We sum over these pairs of cells and undo the push.

\emph{The competitor.} Let $A$ be admissible for $\lambda^{\log}_{k,p}(\Omega)$ with $Q_{0,p}\le\lambda^{\log}_{k,p}(\Omega)+s$ on $A$. Lemma~\ref{v:5.multiscale} with $2^JL_0\ge s^{-p}$, followed by the truncation, replaces each $u\in A$ in an odd and continuous way by a normalized function $a$ with $|a|\le C$ and
\[
 Q_{0,p}(a)\le\lambda^{\log}_{k,p}(\Omega)+Cs,\qquad\omega_a(r)^p\le C\bigl(1+\ln\tfrac1r\bigr)^{-\beta}\quad(e^{-2/s}\le r<1).
\]
Let us put $\ell=(\frac1s\ln\frac1s)^{1/2}$, $\eta=e^{-\ell}$ and $w=T_\eta a$. Then $s\ell\to0$ and $\delta+\eta\le C\ell^{-\beta}$.

\emph{Energy at $s=0$.} By \eqref{e:Tc} with $h=1$ the pairs with $|x-y|>d\eta$ contribute to $E_R(w)$ at most
\[
 E_R(a)+C\eta+C\int_\eta^R\frac\eta r\bigl(1+\ln_+\tfrac1r\bigr)^{-\beta}\frac{dr}r\le E_R(a)+C\ell^{-\beta},
\]
and by \eqref{e:Tb} the others contribute at most $C\int_0^{d\eta}\min(\ell^{-\beta},r/\eta)\frac{dr}r\le C\ell^{-\beta}\ln\ell$. With \eqref{e:Ta} and \eqref{e:cutR}, $Q_{0,p}(w/\norm w_p)\le Q_{0,p}(a)+C\ell^{-\beta}\ln\ell$.

\emph{From $0$ to $s$.} The far and mass terms change by $O(s)$. For $d\eta<|z|<1$ we have $s\ln\frac1{|z|}\le1$, hence $K_{s,p}-K_0\le Cs(1+\ln\frac1{|z|})K_0$, and by \eqref{e:Tc} with $h=1+\ln_+\frac1r$ these pairs contribute at most $Cs\int_0^\ell(1+x)^{1-\beta}dx+Cs\le Cs\,\ell^{2-\beta}$. For $|z|=\eta\rho\le d\eta$ the formula for $K_{s,p}$ in the proof of Lemma~\ref{v:5.8} and $s\ell\le1$ give $K_{s,p}\le C\rho^{-sp}(1+s\ln\frac{2d}\rho)K_0$, so by \eqref{e:Tb} these pairs contribute at most
\[
 C\int_0^d\min(\ell^{-\beta},\rho)\,\rho^{-sp}\Bigl(1+s\ln\frac{2d}\rho\Bigr)\frac{d\rho}\rho\le C\ell^{-\beta}\ln\ell ,
\]
because $\ell^{\beta sp}\le C$. Hence, we obtain
\[
 Q_{s,p}\Bigl(\frac w{\norm w_p}\Bigr)\le\lambda^{\log}_{k,p}(\Omega)+C\bigl(s+\ell^{-\beta}\ln\ell+s\,\ell^{2-\beta}\bigr)\le\lambda^{\log}_{k,p}(\Omega)+C\,s^{\theta_p}\bigl(\ln\tfrac1s\bigr)^{1-\theta_p},
\]
since $\frac\beta2=\theta_p$ and $\ell^{-\beta}(\ln\ell+s\ell^2)\le C\ell^{-\beta}\ln\frac1s$. The map $u\mapsto w/\norm w_p$ is odd and continuous on $A$ with values in $L^p$, and its image has bounded energy $Q_{s,p}$. So the image is a symmetric $L^p$-compact set of genus at least $k$, and Lemma~\ref{v:5.4} gives the upper bound for $p>4$.
\end{vadd}

(ii) Since $Q_{s_n,p}(u_n)=\lambda^{s_n+\log}_{k,p}$ is bounded, Lemma \ref{v:5.9} gives $u_n\to u$ in $L^p$ and a.e.\ along a subsequence, $u\in X_{0,p}(\Omega)$ and $\norm u_p=1$. Let $v\in C_c^\infty(\Omega)$. We split the weak equation \eqref{e:4.2} as in
Lemma~\ref{v:5.8}(a). On $\{|x-y|<1\}$, we write $\delta w=w(x)-w(y)$ and $p'=p/(p-1)$. The functions $K_{s_n,p}^{1/p'}g_p(\delta u_n)$ are bounded in $L^{p'}$ and converge a.e.\ to $K_0^{1/p'}g_p(\delta u)$, hence converge weakly in $L^{p'}$. The functions $K_{s_n,p}^{1/p}\delta v$ converge in $L^p$ to $K_0^{1/p}\delta v$ by dominated convergence, using \eqref{eq:small-order-kernel} and the smooth, compactly supported test function. So the product integrals converge. On $\Omega\times\Omega\cap\{|x-y|\ge1\}$ the kernels converge uniformly and $g_p(u_n)\to g_p(u)$, $g_p(\delta u_n)\to g_p(\delta u)$ in $L^{p'}$. With $\varrho_{s_n}\to\varrho$ and (i) this gives \eqref{e:5.5} for smooth tests. The near pairing is continuous in the test function on $X_{0,p}$ by H\"older's inequality and the remaining pairings are continuous in $L^p$. Density \cite[Proposition 4.3]{djs} extends the identity to $X_{0,p}(\Omega)$. Testing with $u$ shows that $Q_{0,p}(u)=\lambda^{\log}_{k,p}$.

By convergence of the levels and of the far and mass terms,
$P_{s_n}^{\rm near}(u_n)\to P_0^{\rm near}(u)$. The lower comparison
in \eqref{eq:small-order-kernel} implies
$\limsup_nP_0^{\rm near}(u_n)\le P_0^{\rm near}(u)$, and Fatou's lemma
gives the matching lower bound. Thus the $X_{0,p}$ norms converge.
This space is isometric to a closed subspace of a product of $L^p$ spaces
by the map taking a function to itself and its increments with measure
$K_0(x-y)\,dx\,dy/2$ on $|x-y|<1$. It is reflexive and uniformly convex.
The bounded sequence therefore converges weakly in $X_{0,p}$ along a
subsequence to the same $L^p$ limit, and convergence of the norms gives
strong convergence. We obtain every $\lambda^{\log}_{k,p}$ in this way
because Proposition~\ref{o:4.1} gives eigenfunctions at every positive
order.

(iii) For $p=2$, $Q_{s,2}(u)=\int m_s(|\xi|^2)|\hat u|^2d\xi$ with $m_s(r)=r^s\ln r$ nondecreasing in $s$, so the levels are nondecreasing in $s$ (Proposition \ref{v:9.2}). By (i) they decrease to $\lambda^{\log}_{k,2}$ as $s\downarrow0$, and by Theorem~\ref{o:1.5} they increase to $\Lambda_{k,2}$ as $s\uparrow1$.
\end{proof}

\begin{proposition}[First-order expansion at $s=0$ for $p=2$]\label{v:zero-linear}
Let $\Omega$ be bounded and Lipschitz. Suppose that $\Lambda$ is an
eigenvalue of the Dirichlet logarithmic Laplacian with eigenspace $E$
and indices $m,\ldots,m+d-1$. We define
\[
 B(u,v)=\int_{\R^N}\ln^2(|\xi|^2)\,\hat u(\xi)\overline{\hat v(\xi)}\,d\xi ,
\]
using zero extensions. This form is finite on $E$. If
$b_1\le\cdots\le b_d$ are the eigenvalues of $B|_E$ relative to
the $L^2(\Omega)$ inner product, then for $j=1,\ldots,d$,
\[
 \lambda^{s+\log}_{m+j-1,2}(\Omega)=\Lambda+s b_j+o(s)
 \qquad(s\downarrow0).
\]
In particular the error is $O(s)$ at every index. Each $b_j$ is
positive, so the \vnewt{error is exactly of order $s$ on every domain}. The coefficients are counted
with multiplicity.
\end{proposition}

\begin{proof}
We write $Q_s=Q_{s,2}$ and $r=|\xi|^2$. The quadratic forms have
Fourier multipliers $r^s\ln r$ for $s>0$ and $\ln r$ for $s=0$.
The forms have compact resolvent by Section~\ref{S:6.7} for $s>0$
and by the Dirichlet spectral theory of Chen and Weth
\cite[Section 3]{chenweth} for $s=0$. Their genus levels agree with
the linear minmax levels. The unit sphere in the span of the first $k$
eigenvectors gives one bound, and a set of genus at least $k$ must
meet the orthogonal
complement of the first $k-1$ eigenvectors, giving the other.

\emph{A global squared logarithmic moment.}
For an endpoint eigenfunction $u$ with eigenvalue $\lambda$, the
whole-space distribution $g$ with Fourier transform $(\ln r)\hat u$
equals $\lambda u$ in $\Omega$ by the weak eigenvalue equation.
If $\varphi\in C_c^\infty(\R^N\setminus\overline\Omega)$, we pair $u$
with the logarithmic Laplacian of $\varphi$. The Fourier identity
and the kernel formula for $\varphi$ \cite[Theorem 1.1]{chenweth}
give, by Fubini on the separated supports,
\[
 g(x)=-c_N\int_\Omega |x-y|^{-N}u(y)\,dy
 \quad\text{in }\R^N\setminus\overline\Omega .
\]
The exterior integral defines a bounded map
$L^2(\Omega)\to L^2(\R^N\setminus\overline\Omega)$.
For $|x-y|\ge\delta>0$ the kernel is square integrable, since
$\Omega$ is bounded and $|z|^{-2N}$ is integrable on $|z|\ge\delta$.
Let us choose finitely many smaller chart neighborhoods covering the
boundary whose closures lie in larger Lipschitz graph charts.
For $\delta$ less than the minimum of the distances from the smaller
neighborhoods to the complements of their larger charts, every
pair on opposite sides with $|x-y|<\delta$ lies in one larger chart.
Indeed, the segment between the two points meets the boundary
in a smaller neighborhood. The near kernel is thus dominated by
the sum of the positive kernels restricted to opposite sides in
each larger chart.

After flattening a chart by a bi-Lipschitz shear of Jacobian one,
the kernel at normal heights $a,b>0$ on opposite sides is bounded
by $C(|x'-y'|^2+(a+b)^2)^{-N/2}$. We extend the chart data by zero.
The $L^2$ norm in $x'$ at height $a$ is bounded by
$C\int_0^\infty \|u_{\rm flat}(\cdot,b)\|_2/(a+b)\,db$ by Young's
and Minkowski's inequalities, where $u_{\rm flat}$ is the interior
chart data. The Schur test with weight $a^{-1/2}$ bounds this
operator on $L^2(0,\infty)$, since
$\int_0^\infty b^{-1/2}/(a+b)\,db=\pi a^{-1/2}$.
For $N=1$ the estimate uses just the normal kernel $1/(a+b)$.

The distribution $g$ belongs to $H^{-\theta}(\R^N)$ for any
$\theta>0$: at low frequencies $\hat u$ is bounded because $u$
has bounded support, and at high frequencies
$(1+r)^{-\theta}\ln^2 r$ is bounded. Its difference from the
piecewise $L^2$ function just identified is supported on
$\partial\Omega$. For $0<\theta<1/2$ this difference vanishes.
Indeed, mollify the indicator of the $2\delta$-collar at scale
$\delta$ to obtain $\chi_\delta=1$ on the $\delta$-collar,
supported in the $3\delta$-collar, with gradient bounded by
$C/\delta$. These collars have volume $O(\delta)$ by the graph
charts. For a fixed smooth test $\varphi$, the product
$\chi_\delta\varphi$ has $L^2$ norm $O(\delta^{1/2})$ and
$H^1$ norm $O(\delta^{-1/2})$, so its $H^\theta$ norm is
$O(\delta^{1/2-\theta})$ by interpolation. Pairing the difference
with $\varphi$ equals pairing it with $\chi_\delta\varphi$ and
therefore vanishes as $\delta\downarrow0$. Thus
$g\in L^2(\R^N)$, so $B(u,u)<\infty$ by Plancherel.

\emph{Uniform competitors on finite spectral subspaces.}
We use the norm
\[
 \|u\|_{\mathcal Y}^2=\int_{\R^N}
    (1+\ln^2(2+r))|\hat u|^2\,d\xi .
\]
By Plancherel, this norm squared is equivalent to
\[
 \|u\|_2^2+\int_{|z|<1}(1+\ln(1/|z|))
      \frac{\|u(\cdot+z)-u\|_2^2}{|z|^N}\,dz .
\]
For the upper bound on the multiplier, we use
$1-\cos(\xi\cdot z)\le C\min\{|\xi|^2|z|^2,1\}$. For the lower
bound, on each dyadic annulus $h<|z|<2h$ with
$|\xi|^{-1}\le h\le 1/4$, the average of $1-\cos(\xi\cdot z)$
is bounded below by a positive constant. This follows by scaling,
continuity and positivity at every nonzero frequency, and the
Riemann--Lebesgue lemma at infinity. Summation gives the squared
logarithm at high frequencies.

For a unit vector $u$ in a fixed finite span of endpoint
eigenfunctions, we set $w=u\circ\Phi_\tau^{-1}$,
$v=\eta_\epsilon*w$ as in Lemma~\ref{v:5.10}, and take
$\tau=e^{-1/s}$ and $\epsilon=c'\tau$.
The equivalent increment norm gives uniform boundedness of
$u\mapsto w$ on $\mathcal Y$ by the bi-Lipschitz change of
variables and boundedness of the kernel in a shell about $|z|=1$.
The push converges strongly to the identity in $\mathcal Y$:
it does so in $H^1$ on Schwartz functions and these are dense
in $\mathcal Y$. On the fixed finite-dimensional sphere the
convergence is uniform. For $|y|\le 2\epsilon$, splitting the Fourier
integral at $|\xi|=\epsilon^{-1/2}$ gives
\[
 \|w(\cdot+y)-w\|_2^2
 \le C\|w\|_{\mathcal Y}^2
       \bigl(\epsilon+\ln^{-2}(1/\epsilon)\bigr).
\]
Therefore, the quadratic Jensen deficits in \eqref{eq:smoothing-jensen}, for
$w$ and for $w(\cdot+z)-w$ uniformly in $z$, are $O(s^2)$.
The push costs $O(\tau)$ in the upper energy bound and in the
mass. Since the near term decreases under convolution, the far
and mass estimates of that lemma yield, uniformly on the sphere,
\[
 \|v\|_2^2=1+O(s^2),\qquad Q_0(v)\le Q_0(u)+O(s^2).
\]
Let us put $h_s(r)=(r^s-1)\ln r/s$. It is nonnegative, tends to
$\ln^2 r$, and satisfies $h_s(r)\le\max(1,r^s)\ln^2 r$.
Writing $\hat v=M(\epsilon\xi)\hat w$, the mollifier multiplier
$M$ is Schwartz, $|M|\le1$, and $M(0)=1$. On $r\ge1$,
$r^s|M(\epsilon\xi)|^2\le C\epsilon^{-2s}\le C'$.
For $K>1$, the integral of $h_s|\hat v|^2$ over $|\xi|>K$ is
bounded by $C\|w-u\|_{\mathcal Y}^2+
C\int_{|\xi|>K}\ln^2 r\,|\hat u|^2\,d\xi$. The first term tends
to zero uniformly on the sphere. The second tends to zero as
$K\to\infty$, uniformly by finite dimensionality. At low frequencies
$h_s|\hat v|^2\le C\ln^2 r$ since $w$ has bounded support and bounded
$L^2$ norm.
On compact frequency annuli the multipliers converge uniformly
and $w\to u$ in $L^2$. Consequently, we get
\[
 \frac{Q_s(v)-Q_0(v)}s=B(u,u)+o(1),\qquad
 \frac{Q_s(v)}{\|v\|_2^2}\le Q_0(u)+sB(u,u)+o(s)
\]
uniformly on that sphere.

\emph{Minmax at a cluster.}
For the upper bound, we take as the trial subspace the push and
mollification of the span of the lower eigenspaces and the first
$j$ eigenvectors of $B|_E$. This linear map is injective by the
uniform mass bound. For a unit vector $u=x+y$ in the original
span, with $x$ in the lower eigenspaces and $y\in E$, the
spectral gap gives $Q_0(u)\le\Lambda-\delta\|x\|_2^2$ for some
$\delta>0$ (any $\delta>0$ suffices when there are no lower
eigenvalues). Since $B(y,y)\le b_j\|y\|_2^2$ and $B$ is bounded
on this finite-dimensional span,
\[
 Q_0(u)+sB(u,u)\le
 \Lambda+s b_j-\tfrac{\delta}{2}\|x\|_2^2+C s\|x\|_2
 \le\Lambda+s b_j+C's^2
\]
for small $s$. This gives the upper bound $\Lambda+s b_j+o(s)$.

For the lower bound, let $B_R$ be the bounded form obtained
from $B$ by restricting the integral to $|\ln r|\le R$.
On this region $h_s(r)=(\ln r)^2\int_0^1 r^{ts}\,dt$ differs
from $\ln^2 r$ by at most $C_R s$, and elsewhere $h_s\ge0$.
Thus $Q_s\ge Q_0+sB_R-C_Rs^2\|\cdot\|_2^2$ on its domain,
which is contained in that of $Q_0$. We denote by $b_j^R$ the $j$th
eigenvalue of $B_R|_E$ in increasing order. In the dual
Courant--Fischer formula, we impose orthogonality to all lower
endpoint eigenvectors and the first $j-1$ eigenvectors of $B_R|_E$.
These are $m+j-2$ orthogonality conditions. A unit vector in
the resulting complement has the decomposition $u=y+z$, with
$y\in E$ and $z$ in the higher endpoint spectral subspace.
The next endpoint gap $\gamma>0$ gives
$Q_0(u)\ge\Lambda+\gamma\|z\|_2^2$.
Since $B_R(y,y)\ge b_j^R\|y\|_2^2$, $B_R(z,z)\ge0$, and
$|B_R(y,z)|\le R^2\|z\|_2$, for fixed $R$ and small $s$ we get
\[
 Q_s(u)\ge \Lambda+s b_j^R+\tfrac{\gamma}{2}\|z\|_2^2
                 -2sR^2\|z\|_2-C_Rs^2
 \ge \Lambda+s b_j^R-C'_R s^2.
\]
Hence the lower limit of
$(\lambda^{s+\log}_{m+j-1,2}-\Lambda)/s$ is at least $b_j^R$.
Letting $R\to\infty$ gives $b_j^R\to b_j$ by the squared
logarithmic moment and finite-dimensional norm convergence.
This proves the expansion. Finally $B(u,u)>0$ for $u\ne0$,
since $\ln r$ vanishes only on a sphere of measure zero.
\end{proof}
\end{rev}
\begin{vadd}
For every $p>1$ there is a first-order law for the first level, which corresponds to Theorem~\ref{v:rate}. Let
\[
 \mathcal M_{0,p}=\{u\in X_{0,p}(\Omega):\norm u_p=1,\ Q_{0,p}(u)=\lambda^{\log}_{1,p}(\Omega)\},
\]
which is nonempty by Lemma~\ref{v:5.9}, let $G_u(z)=\norm{u(\cdot+z)-u}_p^p$, and for $u\in X_{0,p}(\Omega)$, we put
\begin{multline}
 S_0(u)=\Bigl(\varrho^2+\frac{p^2}4\psi'\bigl(\tfrac N2\bigr)-\frac{\pi^2}6\Bigr)\norm u_p^p
 +\int_{|z|<1}(\varrho-p\ln|z|)\,G_u(z)K_0(z)\,dz\\
 +\int_{|z|\ge1}(\varrho-p\ln|z|)\bigl(G_u(z)-2\norm u_p^p\bigr)K_0(z)\,dz .\label{e:S0}
\end{multline}
The last integral is over a bounded set, since $G_u(z)=2\norm u_p^p$ for $|z|>\operatorname{diam}\Omega$. Therefore $S_0(u)\in(-\infty,\infty]$.

\begin{theorem}[First-order law at $s=0$]\label{v:zero-law}
Let $p>1$ and let $\Omega$ be a bounded Lipschitz domain.
\begin{enumerate}
\item[(i)] There is a nonnegative function $\varphi$ with $\mathcal M_{0,p}=\{\varphi,-\varphi\}$. It is bounded, and $\omega_\varphi(r)\le Cr^{\alpha_p}$ for $0<r\le1$, with ${\alpha_p}=1/p$ if $p\ge2$ and ${\alpha_p}=p/4$ if $p<2$. In particular $S_0(\varphi)<\infty$.
\item[(ii)] We have
\begin{equation}
 \lim_{s\downarrow0}\frac{\lambda^{s+\log}_{1,p}(\Omega)-\lambda^{\log}_{1,p}(\Omega)}s=S_0(\varphi).\label{e:zerolaw}
\end{equation}
In particular $|\lambda^{s+\log}_{1,p}(\Omega)-\lambda^{\log}_{1,p}(\Omega)|\le Cs$ for small $s$.
\item[(iii)] If $\vartheta(\Omega)$ denotes the limit \eqref{e:zerolaw}, then for every $t>0$
\begin{equation}
 \vartheta(t\Omega)-\lambda^{\log}_{1,p}(t\Omega)^2=\vartheta(\Omega)-\lambda^{\log}_{1,p}(\Omega)^2,\qquad
 \lambda^{\log}_{1,p}(t\Omega)=\lambda^{\log}_{1,p}(\Omega)-p\ln t .\label{e:zeroscale}
\end{equation}
In particular $\vartheta(t\Omega)\ne0$, and the error is exactly of order $s$, for all $t>0$ with at most two exceptions.
\end{enumerate}
\end{theorem}
\begin{proof}
\emph{The derivative of the kernel.} With $A$ as in the proof of Lemma~\ref{v:5.8}, $K_{s,p}(z)=|z|^{-N-sp}(A+sA'-psA\ln|z|)$, so
$\partial_sK_{s,p}(z)|_{s=0}=2(\varrho-p\ln|z|)K_0(z)$, because $A(0)=\mathfrak a$ and $A'(0)=\mathfrak a\varrho$. As $\varrho_s=\sigma A'(s)/p$ and
$(\ln A)'(s)=2\ln2+\frac p2\psi(\frac{N+sp}2)+\psi(1-s)$, we have
$\partial_s\varrho_s|_{s=0}=\varrho^2+\frac{p^2}4\psi'(\frac N2)-\frac{\pi^2}6$. Hence we obtain $S_0(u)$ from the formula for $Q_{s,p}(u)$ in Lemma~\ref{v:5.8}(a) by replacing the kernels and
$\varrho_s$ by their derivatives at $s=0$.

\emph{Lower bound, for any $p>1$.} Let $s_n\downarrow0$ and let $u_n$ be normalized first eigenfunctions of order $s_n$. By Theorem~\ref{v:5.7}(ii) and its proof, along a subsequence
$u_n\to u\in\mathcal M_{0,p}$ in $L^p$ and $P_0^{\rm near}(u_n)\to P_0^{\rm near}(u)$. Since $Q_{0,p}(u_n)\ge\lambda^{\log}_{1,p}(\Omega)$,
\[
 \frac{\lambda^{s_n+\log}_{1,p}(\Omega)-\lambda^{\log}_{1,p}(\Omega)}{s_n}\ge\frac{Q_{s_n,p}(u_n)-Q_{0,p}(u_n)}{s_n}.
\]
On $|z|<1$ the quotient $(K_{s_n,p}-K_0)/s_n$ converges pointwise to $2(\varrho-p\ln|z|)K_0$ and is at least $-CK_0$ by \eqref{eq:small-order-kernel}. After adding $CP^{\rm near}_0(u_n)$, which converges, Fatou's lemma applies. The far and mass terms converge by uniform convergence of the kernels. So
the lower limit of the right side is at least $S_0(u)$.

The sign, the uniqueness and the boundedness of first eigenfunctions are known \cite{djs}. We include short proofs, because the same formulas give the modulus of continuity.

\emph{Boundedness and sign.} Let $u\in\mathcal M_{0,p}$, let $E_R$ be as in \eqref{e:cutR}, and put $\mu_0=\lambda^{\log}_{1,p}(\Omega)+p\ln R-\varrho$. By \eqref{e:cutR}
\begin{equation}
 E_R(v)\ge\mu_0\norm v_p^p\quad\text{for all }v\in X_{0,p}(\Omega),\qquad E_R(u)=\mu_0>0 .\label{e:muR}
\end{equation}
As $E_R(|u|)\le E_R(u)$, equality holds, so $u(x)u(y)\ge0$ for almost all $x,y\in\Omega$, and $u$ has one sign. Let $u\ge0$, $K>0$ and $v=\min(u,K)$. The set $\{u>K/2\}$ has measure at most $(2/K)^p$. Let $\rho_K$ be the radius of the ball of this measure. If $u(x)>K$ and $u(y)\le K/2$, then
\[
 (u(x)-u(y))^p-(K-u(y))^p\ge p\int_K^{u(x)}(a/2)^{p-1}da=2^{1-p}\bigl(u(x)^p-K^p\bigr),
\]
and the integral of $K_0(x-y)$ over the $y$ with $|x-y|<R$ and $u(y)\le K/2$ is at least $\int_{\rho_K<|z|<R}K_0\,dz=p\ln(R/\rho_K)$. All other pairs contribute a nonnegative amount to $E_R(u)-E_R(v)$. With \eqref{e:muR} we get
\[
 2^{1-p}p\ln(R/\rho_K)\int(u^p-K^p)_+dx\le E_R(u)-E_R(v)\le\mu_0\int(u^p-K^p)_+dx .
\]
For $K$ large, depending only on $N,p,\Omega$, this forces $u\le K$.

\emph{An averaging that keeps the mass.} Let $u\in\mathcal M_{0,p}$ be nonnegative. In the notation of the proof of Lemma~\ref{v:5.10} let $w=u\circ\Phi_\tau^{-1}$, $w_y=w(\cdot-y)$ and, instead of the convolution $\int w_yd\mu(y)$,
\[
 {\mathsf w}(x)=\Bigl(\int w_y(x)^pd\mu(y)\Bigr)^{1/p}=\norm{w_\cdot(x)}_{L^p(\mu)} .
\]
Then $\norm{\mathsf w}_p=\norm w_p$, and ${\mathsf w}$ vanishes outside $\Omega$. By the triangle inequality in $L^p(\mu)$,
\[
 \Delta(x,x'):=\int|w_y(x)-w_y(x')|^pd\mu(y)-|{\mathsf w}(x)-{\mathsf w}(x')|^p\ge0 .
\]
Hence ${\mathsf w}\in X_{0,p}(\Omega)$. The usual convolution loses a part of the mass that, for large $p$, the energy does not control. Here nothing is lost. Since $E_R(w)\le E_R(u)+C\tau$ and $\norm w_p^p\ge1-C\tau$, \eqref{e:muR} for ${\mathsf w}$ gives
\begin{equation}
 \tfrac12\iint_{|x-x'|<R}\Delta(x,x')K_0(x-x')\,dx\,dx'=E_R(w)-E_R({\mathsf w})\le C\tau .\label{e:sigmagain}
\end{equation}

\emph{A lower bound for $\Delta$.} Let $t=\max(p,2)$. We claim that for $f,g\in L^p(\mu)$ with norms $\alpha\ge\beta>0$ and $\theta=\norm{f/\alpha-g/\beta}$,
\begin{equation}
 \norm{f-g}^p-(\alpha-\beta)^p\ge c\,\beta^p\theta^t ,\qquad c=c(p)>0 .\label{e:ratio}
\end{equation}
Let $a=f/\alpha$, $b=g/\beta$, $D=\norm{f-g}$ and $e=D-(\alpha-\beta)\ge0$; we may assume $\theta>0$, so $D>0$. Let $x_0=(f-g)/D$. From $\alpha a=Dx_0+\beta b$ and $\norm b=1$ we get $\alpha(a-b)=D(x_0-b)+eb$, so $\alpha\theta\le D\norm{x_0-b}+e$. If $e\ge\alpha\theta/2$, then $D^p-(\alpha-\beta)^p\ge e^p\ge2^{-p}\beta^p\theta^p$, and \eqref{e:ratio} holds because $\theta\le2$ and $p\le t$. Otherwise $\norm{x_0-b}\ge\alpha\theta/(2D)$. The modulus of convexity of $L^p$ is at least $c\,\varepsilon^t$, so $\norm{(1-\nu)x_0+\nu b}\le1-c\min(\nu,1-\nu)\norm{x_0-b}^t$ for $0\le\nu\le1$. For $\nu=\beta/(D+\beta)$ this reads $\alpha\le D+\beta-c\min(D,\beta)\norm{x_0-b}^t$, that is, $e\ge c\min(D,\beta)\norm{x_0-b}^t$. Therefore
\[
 D^p-(\alpha-\beta)^p\ge D^{p-1}e\ge c\,D^{p-1}\min(D,\beta)\Bigl(\frac{\alpha\theta}{2D}\Bigr)^t .
\]
If $D\ge\beta$, we use $D\le2\alpha$ to bound the right side from below by $c\beta^p\theta^t$. If $D<\beta\le\alpha$, it equals $c2^{-t}D^{p-t}\alpha^t\theta^t\ge c2^{-t}\alpha^p\theta^t$, because $p\le t$. This proves \eqref{e:ratio}.

\emph{Regularity.} Since $K_0\ge\mathfrak aR^{-N}$ on $|z|<R$ and any two points of $\Omega$ have distance less than $R$, \eqref{e:sigmagain} and \eqref{e:ratio} give, with $a_x(y)=w_y(x)/{\mathsf w}(x)$ where ${\mathsf w}(x)>0$,
\begin{equation}
 \iint_{\{{\mathsf w}>0\}^2}\min({\mathsf w}(x),{\mathsf w}(x'))^p\norm{a_x-a_{x'}}_{L^p(\mu)}^t\,dx\,dx'\le C\tau .\label{e:proportional}
\end{equation}
By the previous step ${\mathsf w}\le K$. As $\norm{\mathsf w}_p^p\ge\frac12$ for small $\tau$, there are $c_1,c_2>0$ independent of $\tau$ such that $Z=\{{\mathsf w}\ge c_1\}$ has measure at least $c_2$. For $x'\in Z$ we have $\min({\mathsf w}(x),{\mathsf w}(x'))\ge c\,{\mathsf w}(x)$. Let $b=|Z|^{-1}\int_Za_{x'}dx'\in L^p(\mu)$. By Jensen's inequality \eqref{e:proportional} gives $\int{\mathsf w}^p\norm{a_x-b}^tdx\le C\tau$, and by H\"older's inequality, we have
\[
 \int\norm{w_y-b(y){\mathsf w}}_p^p\,d\mu(y)=\int{\mathsf w}^p\norm{a_x-b}_{L^p(\mu)}^p\,dx\le C\tau^{p/t} .
\]
So up to a small error the translates of $w$ are multiples of one function. The factor must be close to $1$, because they all have the same norm: from $\norm{w_y}_p=\norm w_p=\norm{\mathsf w}_p$ and $b\ge0$ we get $\norm w_p|1-b(y)|\le\norm{w_y-b(y){\mathsf w}}_p$, hence $\norm{w_y-{\mathsf w}}_p\le2\norm{w_y-b(y){\mathsf w}}_p$. It follows that $\iint\norm{w_y-w_{y'}}_p^pd\mu\,d\mu\le C\tau^{p/t}$. Therefore the quantity $D_\tau$ of Lemma~\ref{v:5.10} is at most $C\tau$ if $p\ge2$ and at most $C\tau^{p/2}$ if $p<2$, and \eqref{eq:smoothing-translation} gives $\omega_u(\tau)\le CD_\tau^{1/t}\le C\tau^{\alpha_p}$. Since $G_u(z)\le\omega_u(|z|)^p$, all integrals in \eqref{e:S0} converge and $S_0(u)<\infty$.

\emph{Uniqueness.} Let $u,v\in\mathcal M_{0,p}$ be nonnegative. The argument for ${\mathsf w}$ with $\tau=0$ and the pair $u,v$ in place of the family $w_y$ shows for ${\mathsf w}=((u^p+v^p)/2)^{1/p}$ that $\norm{\mathsf w}_p=1$ and $E_R({\mathsf w})\le\frac12(E_R(u)+E_R(v))=\mu_0$. By \eqref{e:muR} equality holds, and \eqref{e:ratio} shows that $(u(x),v(x))/{\mathsf w}(x)$ is the same vector for almost all $x$ with ${\mathsf w}(x)>0$. As $\norm u_p=\norm v_p$, $u=v$. This proves (i). For the fractional $p$-Laplacian this argument is in \cite{fp}.

\emph{Upper bound.} Let $\varphi$ be as in (i). For $sp<{\alpha_p} p/2$ the bound $G_\varphi(z)\le C|z|^{{\alpha_p} p}$ gives $\varphi\in X_{s,p}(\Omega)$, so $\lambda^{s+\log}_{1,p}(\Omega)\le Q_{s,p}(\varphi)$. For $|z|<1$,
\[
 \frac{|K_{s,p}(z)-K_0(z)|}s\,G_\varphi(z)\le C|z|^{-N-sp}\bigl(1+\ln\tfrac1{|z|}\bigr)|z|^{{\alpha_p} p}\le C|z|^{-N+{\alpha_p} p/2}\bigl(1+\ln\tfrac1{|z|}\bigr),
\]
which is integrable. The far and mass terms converge by uniform convergence of the kernels. Hence $(Q_{s,p}(\varphi)-Q_{0,p}(\varphi))/s\to S_0(\varphi)$, and the upper limit of the quotient in \eqref{e:zerolaw} is at most $S_0(\varphi)$. With the lower bound, in which $u=\pm\varphi$, this proves (ii).

\emph{Dilations.} Let $u_t(x)=t^{-N/p}u(x/t)$. Changing the cutoff in \eqref{e:5.4} from $1$ to $t$ gives $Q_{0,p}(u_t)=Q_{0,p}(u)-p\ln t\,\norm u_p^p$, because $K_0$ is homogeneous of degree $-N$ and $\frac12\int_{1<|z|<t}2K_0\,dz=p\ln t$ (for $t<1$ with the sign reversed). This proves the second identity in \eqref{e:zeroscale} and that
$u\mapsto u_t$ maps the minimizers for $\Omega$ onto those for $t\Omega$. The same change of cutoff in \eqref{e:S0}, or differentiation of \eqref{e:4.17} at $s=0$, gives for $\norm u_p=1$
\[
 S_0(u_t)=S_0(u)-2p\ln t\,Q_{0,p}(u)+p^2\ln^2t .
\]
For $u=\varphi$ the right side is $S_0(\varphi)-\lambda^{\log}_{1,p}(\Omega)^2+\lambda^{\log}_{1,p}(t\Omega)^2$. This proves (iii). The resulting quadratic polynomial in $\ln t$ has at most two zeros.
\end{proof}

\begin{proposition}[No better rate than $s$ in general]\label{v:zero-sharp}
Let $p>1$, $k\ge1$ and let $\Omega$ be a bounded Lipschitz domain. There is $C=C(N,p,\Omega,k)$ such that for every $t\ge1$
\begin{equation}
 \liminf_{s\downarrow0}\frac{\lambda^{s+\log}_{k,p}(t\Omega)-\lambda^{\log}_{k,p}(t\Omega)}s\ge p^2\ln^2t-2p\,\lambda^{\log}_{k,p}(\Omega)\ln t-C .\label{e:zerosharp}
\end{equation}
Hence there is $t_0$ such that for each $t\ge t_0$ the error on $t\Omega$ is at least $c\,s$ for small $s$, with $c>0$. If $k=1$ or $p_*<p<4$, it is exactly of order $s$ on these domains.
\end{proposition}
\begin{proof}
\emph{Step 1.} For $M<\infty$ there are $C_M,s_M$ such that for $0<s<s_M$ and all $u\in X_{s,p}(\Omega)$ with $\norm u_p=1$ and $Q_{s,p}(u)\le M$,
\begin{equation}
 F_{s,p}(u)\le1+s\,Q_{s,p}(u)+C_Ms^2 .\label{e:Fs}
\end{equation}
To see this, we split $F_{s,p}$ as in Lemma~\ref{v:5.8}(a). Its kernel is $sA(s)|z|^{-N-sp}$, and its mass term is $m(s)=\sigma A(s)/p$, with $m(0)=1$ and $m'(s)=\varrho_s$, so $m(s)=1+s\varrho_s+O(s^2)$. For $|z|<1$,
\[
 sA|z|^{-N-sp}-sK_{s,p}(z)=s^2|z|^{-N-sp}\bigl(-A'+pA\ln|z|\bigr)\le Cs^2|z|^{-N-sp}\le C's^2K_{s,p}(z),
\]
and the near energy $P_s^{\rm near}(u)$ is bounded in terms of $M$. On $1\le|z|\le\operatorname{diam}\Omega$ the two kernels differ by $O(s^2)$. This gives \eqref{e:Fs}.

\emph{Step 2.} Let $t>1$ and $\theta=\ln t$. By \eqref{e:4.17}, $u\mapsto u_t$ maps the admissible sets for $\Omega$ onto those for $t\Omega$, and
$Q_{s,p}(u_t)=t^{-sp}(Q_{s,p}(u)-p\theta F_{s,p}(u))$. Let us take an admissible set $A_s$ for $\Omega$ such that $\sup_{u\in A_s}Q_{s,p}(u_t)\le\lambda^{s+\log}_{k,p}(t\Omega)+s^2$. The right side is bounded as $s\downarrow0$ by Theorem~\ref{v:5.7}. By \eqref{e:Fs} on $t\Omega$, $F_{s,p}(u_t)$ is bounded, hence so are $F_{s,p}(u)$ and $Q_{s,p}(u)$, uniformly for $u\in A_s$.
So \eqref{e:Fs} holds on $A_s$ with one constant, and
\[
 \lambda^{s+\log}_{k,p}(t\Omega)+s^2\ge t^{-sp}\Bigl[(1-p\theta s)\sup_{A_s}Q_{s,p}-p\theta-Cs^2\Bigr]\ge t^{-sp}\bigl[(1-p\theta s)\lambda^{s+\log}_{k,p}(\Omega)-p\theta-Cs^2\bigr].
\]
As $t^{-sp}=1-p\theta s+O(s^2)$ and $\lambda^{s+\log}_{k,p}(\Omega)=\lambda^{\log}_{k,p}(\Omega)+o(1)$, the right side equals
\[
 \lambda^{s+\log}_{k,p}(\Omega)-p\theta+s\bigl(p^2\theta^2-2p\theta\lambda^{\log}_{k,p}(\Omega)\bigr)+o(s).
\]
Now $\lambda^{\log}_{k,p}(t\Omega)=\lambda^{\log}_{k,p}(\Omega)-p\theta$, by the identity for $Q_{0,p}(u_t)$ in the previous proof, and $\lambda^{s+\log}_{k,p}(\Omega)\ge\lambda^{\log}_{k,p}(\Omega)-Cs$ by Theorem~\ref{v:5.7}(i). This proves \eqref{e:zerosharp}. The rest follows from \eqref{e:zerosharp}, Theorem~\ref{v:5.7}(i) and Theorem~\ref{v:zero-law}(ii).
\end{proof}
\end{vadd}

\begin{remark}\label{v:5.12}
(a) For $k=1$, Dyda, Jarohs and Sk \cite{djs} proved that $\lambda^{\log}_{1,p}(\Omega)$ is the derivative at $s=0$ of the first eigenvalue of the fractional $p$-Laplacian. \vnewt{For $p=2$ this holds for every eigenvalue, by Feulefack, Jarohs and Weth \cite{fjw}. For general $p$, minimax eigenvalues of the logarithmic $p$-Laplacian defined with the cohomological index are constructed in \cite{ahp}; Theorem~\ref{v:5.7}(ii) concerns the genus levels and obtains them as limits.} {\color{revisiongreen}For the minimization of $\lambda^{\log}_{1,p}$ at fixed volume see \cite[Theorem 1.2]{hlz}.} \vnewt{Theorem~\ref{v:zero-law} is the next term, for the derivative.} (b) The exact growth of $\lambda^{\log}_{k,p}(\Omega)$ in $k$ is not studied here for $p\ne2$.
\end{remark}
\end{vadd}

\begin{vadd}
\subsection{\texorpdfstring{Lipschitz dependence on $(s,p)$ and the first-order term at $p=2$}{Lipschitz dependence on (s,p) and the first-order term at p=2}}\label{sec:lip}
Having established the continuity of the variational levels in Theorem~\ref{v:5.6}, we now investigate their quantitative dependence on the parameters $(s,p)$. More precisely, we establish the local Lipschitz continuity of every level, prove the convergence of eigenfunctions in the energy norm, and derive a first-order expansion at $p=2$. Let $U$ be as in Theorem~\ref{v:5.6}. We write $a=(s,p)$ for the points of $U$, and $s_a,p_a$ for their coordinates, and put $Q_a=Q_{s_a,p_a}$, and similarly $P_a$, $T_a$, $K_a$, $X_a=X_{s_a,p_a}(\Omega)$ and $\lambda_{k,a}=\lambda^{s_a+\log}_{k,p_a}(\Omega)$,
\[
 \mathcal R_a(u)=\frac{Q_a(u)}{\norm u_{p_a}^{p_a}}\quad(u\ne0),\qquad \omega_{u,q}(r)=\sup_{|h|\le r}\norm{u(\cdot+h)-u}_q ,\qquad \delta_hu=u(\cdot+h)-u .
\]
In this subsection $\mathcal K=J\times I$ is a compact rectangle in $U$, and constants $C,c>0$ depend only on $N,\Omega,\mathcal K$ and on the bounds named in the statements. As in the proof of Theorem~\ref{v:5.6}, there are $\rho,c>0$ and $H\in L^1(\R^N)$ with $K_a^+(z)\ge c|z|^{-N-s_ap_a}$ for $|z|<\rho$ and $K_a^-\le H$, for all $a\in\mathcal K$.

The difficulty is that the derivative of $\mathcal R_a(u)$ in $p$ contains $|\delta_hu|^p\ln|\delta_hu|$ against the kernel, together with $|\delta_hu|^p\ln^2|h|\,|h|^{-N-sp}$. A bound for $Q_a(u)$ controls only one logarithm. An almost optimal genus set therefore has to be replaced by a set of more regular functions, and the energy lost in this step enters the rate. The next lemma does this without any loss.

\begin{lemma}[Regularization without loss of energy]\label{v:noloss}
Let $M_0<\infty$. There is $M=M(N,\Omega,\mathcal K,M_0)$ with the following property. For $a\in\mathcal K$ and $u\in X_a$ with $\norm u_{p_a}=1$ and $Q_a(u)\le M_0$, the functional
\[
 v\longmapsto P_a(v)+M\norm{v-u}_{p_a}
\]
has exactly one minimizer $\mathcal S_a(u)$ on $X_a$. The map $\mathcal S_a$ is odd, and continuous for the $L^{p_a}$ topology on $\{u\in X_a:\norm u_{p_a}=1,\ Q_a(u)\le M_0\}$. The function $v=\mathcal S_a(u)$ satisfies $\norm{v-u}_{p_a}\le\frac12$,
\begin{equation}
 \mathcal R_a(v)\le \mathcal R_a(u),\label{e:noloss}
\end{equation}
\begin{equation}
 P_a(v)\le C,\qquad P_a(w)\ge P_a(v)-M\norm{w-v}_{p_a}\quad\text{for all }w\in X_a .\label{e:quasimin}
\end{equation}
\end{lemma}
\begin{proof}
We omit the index $a$. By \eqref{e:3.3}, $P(u)\le M_1$ and $|Q(u)|\le M_1$ with $M_1$ depending only on $M_0$ and $\mathcal K$.

\emph{Existence, uniqueness, continuity.} Minimizing sequences are bounded in $X_a$, hence precompact in $L^p(\Omega)$ by Lemma~\ref{o:3.3}, and $P$ is lower semicontinuous on $L^p$ by Fatou's lemma. So a minimizer exists. The functional is convex. If $v,v'$ are two minimizers, equality must hold in the convexity inequality for $P$, and by strict convexity of $|\cdot|^p$ the increments $\delta_zv$ and $\delta_zv'$ agree for almost every $z$ with $|z|<\rho$. Then $v-v'$ is constant, and it vanishes outside $\Omega$, so $v=v'$. Oddness follows from uniqueness. Let $u_j\to u$ in $L^p$ in the set of the statement. The functions $v_j=\mathcal S(u_j)$ are bounded in $X_a$, and along a subsequence $v_j\to v$ in $L^p$. For every $w\in X_a$,
\begin{align*}
 P(v)+M\norm{v-u}_p&\le\liminf_j\bigl(P(v_j)+M\norm{v_j-u_j}_p\bigr)\\
 &\le\lim_j\bigl(P(w)+M\norm{w-u_j}_p\bigr)=P(w)+M\norm{w-u}_p .
\end{align*}
So $v=\mathcal S(u)$, and the whole sequence converges.

\emph{Energy.} Let $d=\norm{v-u}_p$. Comparison with $w=u$ gives $P(v)+Md\le P(u)\le M_1$. Hence $d\le M_1/M\le\frac12$ if $M\ge2M_1$. Since $T^{1/p}$ is a seminorm bounded by $C\norm\cdot_p$, $|T(v)-T(u)|\le C_1d$. Also $|\norm v_p^p-1|\le C_2d$. Therefore
\[
 Q(v)=P(v)-T(v)\le P(u)-Md-T(u)+C_1d=Q(u)-(M-C_1)d ,
\]
while $Q(u)\norm v_p^p\ge Q(u)-C_2M_1d$. If $M\ge C_1+C_2M_1$, then $Q(v)\le Q(u)\norm v_p^p$, which is \eqref{e:noloss}. The constants $C_1,C_2$ do not depend on $M$. Finally, minimality gives $P(w)\ge P(v)+M\norm{v-u}_p-M\norm{w-u}_p\ge P(v)-M\norm{w-v}_p$.
\end{proof}
The first power of the norm is essential here. A penalty $\norm{v-u}_p^p$ is of higher order for small $d$ and would not pay for the change of $T$ and of the norm, which is of order $d$.

\begin{lemma}[Regularity of quasi-minimizers]\label{v:quasireg}
Let $a=(s,p)\in\mathcal K$, $t=\max(p,2)$ and let $v\in X_a$ satisfy $\norm v_p\le M_2$, $P_a(v)\le M_2$ and
\begin{equation}
 P_a(w)\ge P_a(v)-M_2\norm{w-v}_p\qquad\text{for all }w\in X_a .\label{e:quasi2}
\end{equation}
Then for some $\kappa>0$ depending only on $\mathcal K$, and $C$ depending also on $M_2$,
\begin{equation}
 \omega_{v,p}(r)\le Cr^{s+\kappa},\qquad0<r\le1 .\label{e:quasireg}
\end{equation}
Every normalized weak eigenfunction $v$ of $Q_a$ whose eigenvalue $\lambda$ satisfies $|\lambda|\le M_0$ has these properties, with $M_2$ depending only on $M_0$ and $\mathcal K$.
\end{lemma}
\begin{proof}
\emph{Eigenfunctions.} $P_a$ is convex, so $P_a(w)\ge P_a(v)+P_a'(v)(w-v)$, and by the equation $P_a'(v)\varphi=T_a'(v)\varphi+\lambda p\int g_p(v)\varphi\,dx$ for $\varphi\in X_a$. Both terms are at most $C\norm\varphi_p$ in absolute value, because $K_a^-\in L^1$.

\emph{Competitor.} We fix $\kappa>0$ with $\kappa\le s/t$ and $s+\kappa<1$ for all $(s,p)\in\mathcal K$. We write $P,K$ for $P_a,K_a$ and $\omega_v$ for $\omega_{v,p}$. By (M1) of Section~\ref{sec:tools}, $\omega_v(r)\le Cr^s$. Let $\Phi_\tau=\mathrm{id}+\tau X$ be the push of (M2), $\epsilon=c'\tau$ with $c'<\kappa_\Omega$, where $\kappa_\Omega$ is the constant $\kappa$ of (M2), and let $d\mu=\eta_\epsilon\,dy$ be the mollifier of Lemma~\ref{v:5.10}. Moreover, we put
\[
 w=v\circ\Phi_\tau^{-1},\qquad z=\eta_\epsilon*w ,\qquad w_y=w(\cdot-y).
\]
Then $z\in X_a$. We use the following elementary fact. If $\Psi,\Psi'$ are $C^1$ diffeomorphisms of $\R^N$ with $|\Psi-\Psi'|\le\theta\le1$ such that all $(1-\vartheta)\Psi+\vartheta\Psi'$, $0\le\vartheta\le1$, are diffeomorphisms with Jacobians in $[\frac12,2]$, then
\begin{equation}
 \norm{f\circ\Psi-f\circ\Psi'}_p\le C\omega_f(\theta) .\label{e:twodiff}
\end{equation}
To see this, we replace $f$ by $f*\eta_\theta$ at the cost $C\omega_f(\theta)$ and use $\norm{\nabla(f*\eta_\theta)}_p\le C\theta^{-1}\omega_f(\theta)$. For small $\tau$, \eqref{e:twodiff} gives $\norm{w-v}_p\le C\omega_v(\tau)$ and, for $r\le1$, $\omega_w(r)\le C\omega_v(r)\le Cr^s$. Hence
\begin{equation}
 \norm{z-v}_p\le C\tau^s .\label{e:zv}
\end{equation}

\emph{Gain and loss.} By (ii) in the proof of Lemma~\ref{v:5.4}, $P(w)\le P(v)+C\tau$. The lower bound in \eqref{eq:smoothing-jensen} was proved by a pointwise inequality and H\"older's inequality, so it holds in $L^p$ of any $\sigma$-finite measure space. We apply it to the functions $(x,\zeta)\mapsto\delta_\zeta w_y(x)$ with the measure $\frac12K^+(\zeta)\,dx\,d\zeta$. Since $P(w)\le C$,
\[
 P(w)-P(z)\ge c\iint P(w_y-w_{y'})^{t/p}\,d\mu(y)\,d\mu(y') .
\]
By \eqref{e:quasi2} and \eqref{e:zv}, $P(z)\ge P(v)-C\tau^s$. Together, we have
\begin{equation}
 \iint P(w_y-w_{y'})^{t/p}\,d\mu(y)\,d\mu(y')\le C\tau+C\tau^s\le C\tau^s .\label{e:gain}
\end{equation}

\emph{Second differences.} As in (M1), averaging over $|\zeta|<\tau$ only, $\norm{\delta_{h'}e}_p^p\le C\tau^{sp}P(e)$ for $|h'|\le\tau\le\rho/2$ and $e\in W^{s,p}(\R^N)$. With $e=w_y-w_{y'}$ and \eqref{e:gain},
\[
 \iint\norm{\delta_{h'}(w_y-w_{y'})}_p^t\,d\mu(y)\,d\mu(y')\le C\tau^{st+s},\qquad|h'|\le\tau .
\]
The norm on the left is $\norm{\delta_{y'-y}\delta_{h'}w}_p$. The averaging at the end of the proof of Lemma~\ref{v:5.10}, applied to $\delta_{h'}w$, turns this mean over $y,y'$ into a bound for every translation:
\[
 \norm{\delta_h\delta_{h'}w}_p\le C\tau^{s+s/t}\qquad\text{for }|h|\le c_1\tau,\ |h'|\le\tau .
\]
Now $v=w\circ\Phi_\tau$, and for $|h|\le c_1\tau$ and $j=1,2$ we have $\Phi_\tau(x+jh)=\Phi_\tau(x)+jh+O(\tau^2)$. By \eqref{e:twodiff}, we get
\[
 \norm{\delta_h\delta_hv}_p\le C\norm{\delta_h\delta_hw}_p+C\omega_w(C\tau^2)\le C\tau^{s+s/t}+C\tau^{2s}\le C\tau^{s+\kappa} .
\]
This holds for all small $\tau$ and $|h|\le c_1\tau$, so $\norm{\delta_h\delta_hv}_p\le C|h|^{s+\kappa}$ for $|h|\le1$. From $2\delta_hv=\delta_{2h}v-\delta_h\delta_hv$ we get $\omega_v(r)\le\frac12\omega_v(2r)+Cr^{s+\kappa}$. Iteration up to $2^nr\sim1$ gives \eqref{e:quasireg}, since $s+\kappa<1$.
\end{proof}

\begin{lemma}[Differentiability on regular functions]\label{v:regdiff}
Let $a\in\mathcal K$, $\kappa,A>0$, and let $\mathcal C$ be the set of $v\in L^{p_a}(\R^N)$ that vanish outside $\Omega$ and satisfy $\omega_{v,p_a}(r)\le Ar^{s_a+\kappa}$ for $0<r\le1$ and $A^{-1}\le\norm v_{p_a}\le A$. There are $\theta_0,\kappa'>0$ and $C$, depending only on $N,\Omega,\mathcal K,\kappa,A$, such that for $v\in\mathcal C$:
\begin{enumerate}
\item[(i)] $\norm{\delta_hv}_{q}^{q}\le C|h|^{s_ap_a+\kappa'}$ for $|h|\le1$ and $|q-p_a|\le\theta_0$, and $\norm v_{p_a+\theta_0}\le C$;
\item[(ii)] $b\mapsto\mathcal R_b(v)$ is twice continuously differentiable for $|b-a|\le\theta_0$, $b\in U$ in the component of $a$, with derivatives of order one and two bounded by $C$;
\item[(iii)] if $v_j\in\mathcal C$ and $v_j\to v$ in $L^{p_a}$, then $v\in\mathcal C$, $\mathcal R_a(v_j)\to\mathcal R_a(v)$, and the first derivatives of $\mathcal R_b(v_j)$ at $b=a$ converge to those of $\mathcal R_b(v)$.
\end{enumerate}
\end{lemma}
\begin{proof}
We write $a=(s,p)$. (i) The bound on $\omega_{v,p}$ gives $v\in W^{s+\kappa/2,p}(\R^N)$ with norm at most $C$, and Sobolev's embedding on functions vanishing outside $\Omega$ gives $\norm v_{q_1}\le C$ for some $q_1>p$ depending only on $\mathcal K,\kappa,N$. For $p\le q<q_1$, $\norm{\delta_hv}_q^q\le\norm{\delta_hv}_p^{(1-\vartheta)q}\norm{\delta_hv}_{q_1}^{\vartheta q}$ with $\vartheta\to0$ as $q\downarrow p$, and for $q<p$, $\norm{\delta_hv}_q\le C\norm{\delta_hv}_p$ because the support is bounded. The exponents of $|h|$ are $(1-\vartheta)q(s+\kappa)$ and $q(s+\kappa)$. Both are at least $sp+\kappa'$ for $q$ close to $p$.

(ii) For $b=(s',p')$, $|\partial_b^mK_b(h)|\le C|h|^{-N-s'p'}(1+|\ln|h||^{m+1})$, $m\le2$, and $|\delta_hv|^{p'}|\ln|\delta_hv||^m\le C(|\delta_hv|^{p'-\theta}+|\delta_hv|^{p'+\theta})$. By (i) all terms that arise from two differentiations of $|\delta_hv|^{p'}K_b(h)$ in $b$ have, for $|h|\le1$, integrals in $x$ at most $C|h|^{sp+\kappa'-N-s'p'}(1+|\ln|h||^3)$, which is integrable in $h$ if $|b-a|$ is small. For $|h|\ge1$ they are at most $C|h|^{-N-s'p'}(1+\ln^3|h|)$. So $Q_b(v)$ is twice continuously differentiable by dominated convergence, and so is $\norm v_{p'}^{p'}$, which is bounded below.

(iii) Fatou's lemma gives $v\in\mathcal C$. By interpolation $v_j\to v$ in $L^q$ for $q<q_1$, so for each $h$ the integrals in $x$ converge, and the majorants in (ii) allow the passage to the limit in $h$.
\end{proof}

We denote the derivatives of $\mathcal R$ on functions with $\norm u_p=1$ by
\begin{equation}
\begin{aligned}
 \dot{\mathcal R}_s(u)&=\frac12\int_{\R^N}\norm{\delta_hu}_p^p\,\partial_sK_{s,p}(h)\,dh,\\
 \dot{\mathcal R}_p(u)&=\frac12\iint_{\R^{2N}}|\delta_hu|^p\bigl(\ln|\delta_hu|\,K_{s,p}(h)+\partial_pK_{s,p}(h)\bigr)dx\,dh-Q_{s,p}(u)\int_{\R^N}|u|^p\ln|u|\,dx .
\end{aligned}\label{e:DsDp}
\end{equation}

\begin{theorem}[Local Lipschitz continuity]\label{v:lip}
For every $k\ge1$ the map $(s,p)\mapsto\lambda^{s+\log}_{k,p}(\Omega)$ is locally Lipschitz on $U$. In particular, for every $s\in(0,1)\setminus\{\frac12\}$ and $p_0\in(1,\infty)$ there are $C_k$ and $\theta>0$ with
\begin{equation}
 |\lambda^{s+\log}_{k,p}(\Omega)-\lambda^{s+\log}_{k,p_0}(\Omega)|\le C_k|p-p_0|,\qquad|p-p_0|\le\theta .\label{e:lip}
\end{equation}
\end{theorem}
\begin{proof}
Let $\mathcal K\subset U$ be a compact rectangle. By Theorem~\ref{v:5.6}, $\lambda_{k,a}\le M_0-1$ on $\mathcal K$ for some $M_0$. Let $a,b\in\mathcal K$ and $0<\varepsilon<1$. We choose a set $A$ admissible for $\lambda_{k,a}$ with $\sup_AQ_a\le\lambda_{k,a}+\varepsilon$, and put $A'=\mathcal S_a(A)$ with the map of Lemma~\ref{v:noloss}. By Lemmas~\ref{v:noloss} and \ref{v:quasireg}, $A'$ lies in a set $\mathcal C$ as in Lemma~\ref{v:regdiff}, with constants that depend only on $\mathcal K$ and $M_0$. It is symmetric, compact in $L^{p_a}$, does not contain $0$, and has genus at least $k$, as an odd continuous image of $A$. For $|a-b|\le\theta_0$, Lemma~\ref{v:regdiff}(i) gives a common bound in $L^{q}$ for some $q>\max(p_a,p_b)$. Hence the topologies of $L^{p_a}$ and $L^{p_b}$ agree on $A'$, and $A'\subset X_b$. The set $\{v/\norm v_{p_b}:v\in A'\}$ is admissible in Lemma~\ref{v:5.4} for the parameter $b$. By that lemma, Lemma~\ref{v:regdiff}(ii) and \eqref{e:noloss},
\[
 \lambda_{k,b}\le\sup_{v\in A'}\mathcal R_b(v)\le\sup_{v\in A'}\mathcal R_a(v)+C|a-b|\le\lambda_{k,a}+\varepsilon+C|a-b| .
\]
Let $\varepsilon\to0$ and exchange $a$ and $b$.
\end{proof}

\begin{theorem}[Stability of eigenfunctions]\label{v:stabef}
Let $a_j=(s_j,p_j)\to a_0=(s_0,p_0)$ in $U$, $k\ge1$, and let $u_j$ be eigenfunctions for $\lambda_{k,a_j}$ with $\norm{u_j}_{p_j}=1$.
\begin{enumerate}
\item[(i)] There is $\sigma>s_0$, depending only on $N$ and $a_0$, such that a subsequence converges strongly in $W^{\sigma,p_0}(\R^N)$, and hence in $X_{a_0}$, to an eigenfunction $u$ for $\lambda_{k,a_0}$ with $\norm u_{p_0}=1$.
\item[(ii)] Let $p_0=2$ and let $E$ be the eigenspace of $\lambda=\lambda^{s_0+\log}_{k,2}(\Omega)$. For large $j$ the distance of $u_j$ to $E$ in $X_{s_0,2}(\Omega)$ is at most $C(|s_j-s_0|+|p_j-2|)$.
\end{enumerate}
\end{theorem}
\begin{proof}
(i) By Theorem~\ref{v:5.6}, $\lambda_{k,a_j}\to\lambda_{k,a_0}$. By Lemmas~\ref{v:quasireg} and \ref{v:regdiff}(i), for large $j$ all $u_j$ lie in one set $\mathcal C$ of Lemma~\ref{v:regdiff} for $a=a_0$, so they are bounded in $W^{\sigma',p_0}(\R^N)$ for some $\sigma'>s_0$. A subsequence converges in $L^{p_0}$ and almost everywhere to some $u$, and by interpolation in $W^{\sigma,p_0}(\R^N)$ for $s_0<\sigma<\sigma'$. The norm of $X_{a_0}$ is weaker. The bound in $L^q$, $q>p_0$, gives $\norm u_{p_0}=1$. Let $\varphi\in C_c^\infty(\Omega)$. For fixed $h$ the integrals $\int g_{p_j}(\delta_hu_j)\delta_h\varphi\,dx$ converge, and for $|h|\le1$ their product with $|K_{a_j}(h)|$ is at most
\[
 C\norm{\delta_hu_j}_{p_j}^{p_j-1}|h|\,|h|^{-N-s_jp_j}(1+|\ln|h||)\le C|h|^{-N+(1-s_j)+\kappa(p_j-1)}(1+|\ln|h||),
\]
which is integrable uniformly in $j$. The part $|h|\ge1$ is dominated by $C|h|^{-N-s_jp_j}(1+\ln|h|)$. So the weak equation passes to the limit for $\varphi\in C_c^\infty(\Omega)$, and by Lemma~\ref{o:3.3} for all $\varphi\in X_{a_0}$.

(ii) We put $\theta_j=|s_j-s_0|+|p_j-2|$, $X=X_{s_0,2}(\Omega)$ and let $\mathcal B$ be the bilinear form of $Q_{s_0,2}$. We claim that
\begin{equation}
 \Bigl|\mathcal B(u_j,\varphi)-\lambda\int u_j\varphi\,dx\Bigr|\le C\theta_j\norm\varphi_X,\qquad\varphi\in X .\label{e:almosteq}
\end{equation}
By density let $\varphi\in C_c^\infty(\Omega)$, and subtract the equation of $u_j$. We have $|g_{p_j}(t)-t|\le C|p_j-2|(|t|^{1-\theta}+|t|^{1+\theta})$ and $|K_{a_j}(h)-K_{a_0}(h)|$ is at most $C\theta_j|h|^{-N-2s_0-\theta}(1+\ln^2|h|)$ for $|h|\le1$ and at most $C\theta_j|h|^{-N-2s_0+\theta}(1+\ln^2|h|)$ for $|h|\ge1$. By Lemma~\ref{v:regdiff}(i), $\bigl\||\delta_hu_j|^{1\pm\theta}\bigr\|_2\le C|h|^{s_0+\kappa''}$ for $|h|\le1$ and small $\theta$, with $\kappa''>0$ independent of $\theta$. The Cauchy--Schwarz inequality bounds the contribution of $|h|\le1$ to the difference of the two forms by
\[
 C\theta_j\int_{|h|\le1}|h|^{s_0+\kappa''-N-2s_0-\theta}(1+\ln^2|h|)\norm{\delta_h\varphi}_2\,dh
 \le C\theta_j\Bigl(\int_{|h|\le1}\norm{\delta_h\varphi}_2^2|h|^{-N-2s_0}dh\Bigr)^{1/2},
\]
if $\theta<\kappa''$. The part $|h|\ge1$ is at most $C\theta_j\norm\varphi_2$. The right-hand sides $\lambda_{k,a_j}g_{p_j}(u_j)$ and $\lambda u_j$ differ in $L^2$ by at most $C\theta_j$, by Theorem~\ref{v:lip}. This proves \eqref{e:almosteq}.

Let $e_j$ be $u_j$ minus its $L^2$ projection on $E$. It lies in $X$ and satisfies \eqref{e:almosteq} too. We split $e_j=e_j^-+e_j^+$ into the parts in the spans of the eigenfunctions with eigenvalues less than and greater than $\lambda$. The form $\mathcal B-\lambda\langle\cdot,\cdot\rangle$ is negative definite on the first span, which has finite dimension, and by the spectral gap it is at least $c\norm\cdot_X^2$ on the second. Testing with $\varphi=e_j^+-e_j^-$ gives $c\norm{e_j}_X^2\le C\theta_j\norm{e_j}_X$.
\end{proof}

\begin{theorem}[First-order terms]\label{v:firstp}
\begin{enumerate}
\item[(i)] Let $a_0\in U$, let $\mathcal M$ be the set of normalized first minimizers of $Q_{a_0}$, and let $e=(e_1,e_2)\in\R^2$. As $\vartheta\downarrow0$,
\[
 \lambda_{1,a_0+\vartheta e}=\lambda_{1,a_0}+\vartheta\min_{u\in\mathcal M}\bigl(e_1\dot{\mathcal R}_s(u)+e_2\dot{\mathcal R}_p(u)\bigr)+o(\vartheta) .
\]
If the first minimizer is unique up to sign, then $\lambda_{1,a}$ is differentiable at $a_0$ with gradient $(\dot{\mathcal R}_s,\dot{\mathcal R}_p)$ evaluated at it.
\item[(ii)] Let $a_0=(s,2)$ and let $\lambda=\lambda^{s+\log}_{m,2}(\Omega)=\dots=\lambda^{s+\log}_{m+d-1,2}(\Omega)$ have multiplicity exactly $d$, with eigenspace $E$ and $S(E)=\{u\in E:\norm u_2=1\}$. Then, as $p\downarrow2$,
\begin{equation}
\begin{aligned}
 \lambda^{s+\log}_{m,p}(\Omega)&=\lambda+(p-2)\min_{S(E)}\dot{\mathcal R}_p+o(p-2),\\
 \lambda^{s+\log}_{m+d-1,p}(\Omega)&=\lambda+(p-2)\max_{S(E)}\dot{\mathcal R}_p+o(p-2),
\end{aligned}\label{e:splitp}
\end{equation}
and as $p\uparrow2$ the same holds with $\min$ and $\max$ exchanged. The other levels of the group lie between these two. In particular, if $\lambda^{s+\log}_{k,2}(\Omega)$ is simple with normalized eigenfunction $\varphi_k$, then $(s',p)\mapsto\lambda^{s'+\log}_{k,p}(\Omega)$ is differentiable at $(s,2)$, and
\begin{equation}
 \lambda^{s+\log}_{k,p}(\Omega)=\lambda^{s+\log}_{k,2}(\Omega)+(p-2)\,\dot{\mathcal R}_p(\varphi_k)+o(|p-2|)\qquad(p\to2).\label{e:simplep}
\end{equation}
\end{enumerate}
\end{theorem}
\begin{proof}
We write $a_\vartheta=a_0+\vartheta e$ and, for $v$ in a set $\mathcal C$ of Lemma~\ref{v:regdiff} for $a_0$, let $\mathcal L(v)$ be the derivative of $\mathcal R_{a_\vartheta}(v)$ at $\vartheta=0$. It is homogeneous of degree $0$ and even, equals $e_1\dot{\mathcal R}_s+e_2\dot{\mathcal R}_p$ on normalized functions, and is continuous on $\mathcal C$ in $L^{p_{a_0}}$. Moreover
\begin{equation}
 |\mathcal R_{a_\vartheta}(v)-\mathcal R_{a_0}(v)-\vartheta\mathcal L(v)|\le C\vartheta^2,\qquad v\in\mathcal C .\label{e:taylor}
\end{equation}
The normalized eigenfunctions of $Q_{a_0}$ with bounded eigenvalue lie in one such set. So do, for small $\vartheta$, those of $Q_{a_\vartheta}$ and the functions $\mathcal S_{a_\vartheta}(u)$, by Lemmas~\ref{v:noloss}, \ref{v:quasireg} and \ref{v:regdiff}(i), if $\kappa$ is decreased.

(i) For $u\in\mathcal M$, $\lambda_{1,a_\vartheta}\le\mathcal R_{a_\vartheta}(u)\le\lambda_{1,a_0}+\vartheta\mathcal L(u)+C\vartheta^2$. Conversely let $u_\vartheta$ be a normalized first minimizer for $a_\vartheta$. Then
\[
 \lambda_{1,a_0}\le\mathcal R_{a_0}(u_\vartheta)\le\lambda_{1,a_\vartheta}-\vartheta\mathcal L(u_\vartheta)+C\vartheta^2 .
\]
By Theorem~\ref{v:stabef}(i), every sequence $\vartheta\downarrow0$ has a subsequence along which $u_\vartheta$ converges to an element of $\mathcal M$, so $\liminf\mathcal L(u_\vartheta)\ge\min_{\mathcal M}\mathcal L$. The minimum exists because $\mathcal M$ is compact. If $\mathcal M=\{\pm u\}$, the directional derivatives are linear in $e$, and a locally Lipschitz function on $\R^2$ with this property is differentiable. \textcolor{blue}{Indeed, the local Lipschitz estimate makes the directional difference quotients equicontinuous on the unit sphere. Therefore, their pointwise convergence to a linear functional is uniform by compactness.}

(ii) We prove the expansions along $a_\vartheta$ for every direction $e$, with $\mathcal L$ in place of $\dot{\mathcal R}_p$; $e=(0,1)$ and $e=(0,-1)$ give \eqref{e:splitp}. Let $W$ be the span of the eigenfunctions with eigenvalues less than $\lambda$, so $\dim W=m-1$.

\emph{Upper bounds.} Let $G$ be a subspace of $E$ of dimension $j$. The unit sphere of $W\oplus G$ has genus $m+j-1$ and lies in a set $\mathcal C$. For $u=w+y$ in it, $\mathcal R_{a_0}(u)\le\lambda-\gamma\norm w_2^2$ with $\gamma>0$. By \eqref{e:taylor}, if $\norm w_2^2\ge C'\vartheta$ with $C'$ large then $\mathcal R_{a_\vartheta}(u)\le\lambda-C\vartheta$ with $C\ge\max|\mathcal L|$; otherwise $u$ is close to $S(G)$, and continuity of $\mathcal L$ gives $\mathcal R_{a_\vartheta}(u)\le\lambda+\vartheta(\max_{S(G)}\mathcal L+o(1))$. By Lemma~\ref{v:5.4},
\begin{equation}
 \lambda_{m+j-1,a_\vartheta}\le\lambda+\vartheta\max_{S(G)}\mathcal L+o(\vartheta).\label{e:upG}
\end{equation}
We take for $G$ the line through a minimum point of $\mathcal L$ on $S(E)$ if $j=1$, and $G=E$ if $j=d$.

\emph{Lower bounds.} Let $G$ be a subspace of $E$ of dimension $d-j+1$, and let $A$ be admissible for $\lambda_{m+j-1,a_\vartheta}$ with $\sup_AQ_{a_\vartheta}\le\lambda_{m+j-1,a_\vartheta}+\vartheta^2$. The set $A'=\mathcal S_{a_\vartheta}(A)$ has genus at least $m+j-1$, so it contains a function $v$ that is orthogonal in $L^2$ to $W$ and to the orthogonal complement of $G$ in $E$, since these are $m-1+j-1$ conditions. We multiply $v$ by a constant so that $\norm v_2=1$, and write $v=y+v_+$ with $y\in G$ and $v_+$ in the closed span of the eigenfunctions with larger eigenvalues. By \eqref{e:taylor} and \eqref{e:noloss},
\[
 \lambda+\gamma\norm{v_+}_2^2+\vartheta\mathcal L(v)-C\vartheta^2\le\mathcal R_{a_\vartheta}(v)\le\lambda_{m+j-1,a_\vartheta}+\vartheta^2 .
\]
By \eqref{e:upG} with $G=E$ the right side is at most $\lambda+C\vartheta$. Hence $\norm{v_+}_2^2\le C\vartheta$, so $\mathcal L(v)\ge\min_{S(G)}\mathcal L-o(1)$ by Lemma~\ref{v:regdiff}(iii), and
\begin{equation}
 \lambda_{m+j-1,a_\vartheta}\ge\lambda+\vartheta\min_{S(G)}\mathcal L-o(\vartheta).\label{e:lowG}
\end{equation}
For $j=1$ we take $G=E$, and for $j=d$ the line through a maximum point of $\mathcal L$. This proves \eqref{e:splitp}. If $d=1$, the directional derivatives are $e_1\dot{\mathcal R}_s(\varphi_k)+e_2\dot{\mathcal R}_p(\varphi_k)$, and Theorem~\ref{v:lip} gives differentiability as in (i).
\end{proof}

\begin{remark}\label{v:remp}
(a) For the indices between $m$ and $m+d-1$, \eqref{e:upG} and \eqref{e:lowG} give upper and lower bounds by subspaces of dimension $j$ and of codimension $j-1$. In the direction $e=(\pm1,0)$, $\mathcal L$ is a quadratic form on $E$ and the best of these bounds coincide by the Courant--Fischer formula. In the direction of $p$, the formula for $\dot{\mathcal R}_p$ contains the terms $u^2\ln|u|$ and $|\delta_hu|^2\ln|\delta_hu|$, which are not quadratic, {\color{newgreen}and these bounds do not show whether the intermediate levels have a derivative. Theorem~\ref{fo:t-split} gives it for the second and the last but one level of the group, and bounds for the others.}
(b) If $\dot{\mathcal R}_p$ is not constant on $S(E)$, \eqref{e:splitp} shows that the multiple eigenvalue splits for $p\ne2$ near $2$.
(c) The constants depend on the compact set $\mathcal K$. No uniformity is claimed as $s\downarrow0$ or $s\uparrow1$. At $s=\frac12$ the same results hold for each of the two smooth branches, on both sides of $\frac12$, as in the paragraph after Theorem~\ref{v:5.6}. For $p=2$ and varying $s$ only, the levels are eigenvalues of quadratic forms, and Lipschitz bounds are standard perturbation theory.
\end{remark}
\end{vadd}

\section{The limit as \texorpdfstring{$s$}{s} tends to \texorpdfstring{$1$}{1}}\label{S:6}\label{sec:6}
In this section, we fix $p>1$ and study the limit $s\uparrow1$. First, we
identify the limiting energy on smooth functions. Then, we define it on its
natural finite-energy domain and establish variational convergence,
compactness, and convergence of the genus minimax levels, and discuss
their interpretation as weak eigenvalues. \vnewt{Finally, we prove the regularity and the weak equation of the first endpoint minimizers, the first-order law of Theorem~\ref{v:rate}, the existence of eigenvalues in symmetry classes, and in Section~\ref{sec:allrate} the rate $O(1-s)$ and the weak equation for every level.}
\subsection{The energy limit on smooth functions}\label{S:6.1}
We prove Theorem~\ref{o:1.4} by separating the leading contribution near the origin from an integrable remainder and expanding the normalization as $s\uparrow1$.

\begin{proof}[Proof of Theorem~\ref{o:1.4}]
Let $p>1$ and $u\in C_c^\infty(\R^N)$ be fixed. We write $t=1-s$ and set
\[
 A_p(u):=\int_{\mathbb S^{N-1}}\int_{\R^N}|\nabla u(x)\cdot\theta|^p\,dx\,d\theta.
\]
\emph{Step 1: Decomposition of the fractional energy.} Taylor's theorem and the inequality
\[
 \bigl||a|^p-|b|^p\bigr|\le C_p(|a|+|b|)^{p-1}|a-b|
\]
give, uniformly for $\theta\in\mathbb S^{N-1}$,
\begin{equation}
 G_u(r\theta)=r^p\int_{\R^N}|\nabla u(x)\cdot\theta|^p\,dx+O(r^{p+1})\qquad(r\downarrow0).\label{e:6.1}
\end{equation}
Indeed,
\[
 u(x+r\theta)-u(x)=r\nabla u(x)\cdot\theta+O(r^2)
\]
uniformly in $x$ and $\theta$. Both the increment and its linear approximation are bounded by $Cr$, and their supports lie in a fixed bounded set for $0<r<1$. The error after integration in $x$ is therefore $O(r^{p+1})$.

It follows that the first integral defining $H_p(u)$ is absolutely convergent. The second is absolutely convergent because
\[
 G_u(z)\le2^p\|u\|_p^p,\qquad\int_{|z|\ge1}|z|^{-N-p}\,dz<\infty.
\]
For $s<1$ close to $1$, we define
\[
 H_{s,p}(u):=\int_{|z|<1}\frac{G_u(z)-\int_{\R^N}|\nabla u(x)\cdot z|^p\,dx}{|z|^{N+sp}}\,dz+\int_{|z|\ge1}\frac{G_u(z)}{|z|^{N+sp}}\,dz.
\]
Polar coordinates give the exact identity
\begin{equation}
 \int_{\R^N}\frac{G_u(z)}{|z|^{N+sp}}\,dz=\frac{A_p(u)}{pt}+H_{s,p}(u),\label{e:6.2}
\end{equation}
since
\[
 \int_0^1r^{p(1-s)-1}\,dr=\frac1{p(1-s)}.
\]
By \eqref{e:6.1} and dominated convergence, we get
\begin{equation}
 H_{s,p}(u)\longrightarrow H_p(u),\qquad\sup_{s\in[s_0,1)}|\partial_sH_{s,p}(u)|<\infty\label{e:6.3}
\end{equation}
for any fixed $s_0\in(1/2,1)$. Indeed, differentiating the integrands with respect to $s$ introduces the factor $-p\ln|z|$. Near the origin, the radial bounds for the integrand and its derivative are respectively
\[
 Cr^{p(1-s)},\qquad Cr^{p(1-s)}|\ln r|,
\]
which are bounded by $C$ and $C|\ln r|$ on $(0,1)$. At infinity, for $s\in[s_0,1)$, the corresponding bounds are
\[
 Cr^{-1-ps_0},\qquad Cr^{-1-ps_0}\ln r.
\]
These integrable bounds justify both differentiation under the integral sign and \eqref{e:6.3}.

\emph{Step 2: Expansion of the normalization.} For $t=1-s$, the normalization reads
\[
 C_{N,1-t,p}=\frac{p(1-t)2^{-2t}\Gamma((N+p-pt)/2)}{\pi^{(N-1)/2}\Gamma(t)\Gamma((p+1)/2)}.
\]
By using
\begin{align*}
 \frac1{\Gamma(t)}&=t+\gamma_Et^2+O(t^3),\\
 2^{-2t}&=1-2t\ln2+O(t^2),\\
 \Gamma\left(\frac{N+p-pt}2\right)&=\Gamma\left(\frac{N+p}2\right)\left[1-\frac p2\psi\left(\frac{N+p}2\right)t+O(t^2)\right],
\end{align*}
we obtain
\begin{equation}
 C_{N,1-t,p}=c_{N,p}t\bigl(1-a_{N,p}t+O(t^2)\bigr).\label{e:6.4}
\end{equation}
The factors in this expression admit analytic extensions near $t=0$, with $1/\Gamma(t)$ extending analytically by zero at $t=0$. Therefore, their Taylor expansions can be differentiated. Since $\partial_s=-\partial_t$, we obtain
\begin{equation}
 \partial_sC_{N,s,p}=-c_{N,p}+2c_{N,p}a_{N,p}t+O(t^2).\label{e:6.5}
\end{equation}

\emph{Step 3: Passage to the limit.} By \eqref{e:6.2}, we have
\[
 F_{s,p}(u)=\frac{C_{N,s,p}}2\left[\frac{A_p(u)}{pt}+H_{s,p}(u)\right].
\]
Differentiating this exact identity gives
\begin{equation}
 Q_{s,p}(u)=\frac{A_p(u)}{2p}\left[\frac{\partial_sC_{N,s,p}}t+\frac{C_{N,s,p}}{t^2}\right]+\frac{\partial_sC_{N,s,p}}2H_{s,p}(u)+\frac{C_{N,s,p}}2\partial_sH_{s,p}(u).\label{e:6.6}
\end{equation}
The expansions \eqref{e:6.4} and \eqref{e:6.5} imply
\[
 \frac{\partial_sC_{N,s,p}}t+\frac{C_{N,s,p}}{t^2}=c_{N,p}a_{N,p}+O(t).
\]
Thus the singular terms cancel. Moreover, $C_{N,s,p}\to0$, $\partial_sC_{N,s,p}\to-c_{N,p}$, and \eqref{e:6.3} yields
\[
 \lim_{s\uparrow1}Q_{s,p}(u)=\frac{c_{N,p}a_{N,p}}{2p}A_p(u)-\frac{c_{N,p}}2H_p(u).
\]
Finally, for every unit vector $e\in\R^N$, we get
\[
 \int_{\mathbb S^{N-1}}|e\cdot\theta|^p\,d\theta=\frac{2\pi^{(N-1)/2}\Gamma((p+1)/2)}{\Gamma((N+p)/2)}.
\]
By rotational invariance and the definition of $c_{N,p}$, this gives
\[
 \frac{c_{N,p}}{2p}A_p(u)=\int_{\R^N}|\nabla u(x)|^p\,dx=E_p(u).
\]
Consequently, we obtain
\[
 \lim_{s\uparrow1}Q_{s,p}(u)=a_{N,p}E_p(u)-\frac{c_{N,p}}2H_p(u),
\]
as claimed.
\end{proof}

\subsection{Limits of the geometric bounds and the linear energy}\label{S:6.2}
Now, we examine the behavior of the geometric bounds under the parameter limits considered in this paper. In addition, we identify the limiting energy for $p=2$ through its Fourier representation.

\begin{remark}[Parameter limits of the geometric bounds]\label{o:6.1}
Let us fix $k$ and the geometric scale $q=q_k$ in Proposition~\ref{o:4.7} or Corollary~\ref{o:4.8}. For fixed $s\ne1/2$, continuity of the coefficients at $p=2$ and $M_{N,p}\to3N$ give
\[
 \lim_{p\to2}U_{s,p}(q)=C_{N,s,2}\sigma_{N-1}(3N)^sq^{2s}\left[\frac{(B_{N,s,2}+\ln(3N)+2\ln q)_+}{s(1-s)}+\frac1{(1-s)^2}\right].
\]
Here $C_{N,s,2}$ and $B_{N,s,2}$ are given by \eqref{e:2.1} and \eqref{e:2.2}. Finite sums of these upper bounds converge term by term. Convergence of the eigenvalues themselves was proved above.

For fixed $p>1$, the normalization satisfies
\[
 \frac{C_{N,s,p}}{1-s}\longrightarrow c_{N,p},\qquad B_{N,s,p}=-\frac1{1-s}+O(1)\qquad(s\uparrow1),
\]
where $c_{N,p}$ is the constant in Theorem~\ref{o:1.4}. Therefore, the positive-part term in \eqref{e:4.11} vanishes for $s$ close to one, and
\[
 \lim_{s\uparrow1}(1-s)U_{s,p}(q)=\frac{c_{N,p}\sigma_{N-1}2^{p-1}M_{N,p}}p\,q^p.
\]
For $p=2$, this limit equals $12N^2q^2$. The same value holds in the joint limit $(s,p)\to(1,2)$, since \eqref{e:2.1} and \eqref{e:2.2} give $C_{N,s,p}/(1-s)\to c_{N,2}$ and $B_{N,s,p}+1/(1-s)=O(1)$ uniformly near $(1,2)$ on the side $s<1$. The corresponding limits for finite sums follow term by term.

The upper estimate grows like $(1-s)^{-1}$ because its proof discards the negative part of the kernel. The lower comparison also loses uniformity, as $D_{N,s,p}$ grows exponentially in $1/(1-s)$. These geometric estimates alone do not yield an endpoint limit for the variational eigenvalues. We prove convergence of the levels below by retaining the cancellation in the signed kernel.
\end{remark}

\begin{remark}[The linear endpoint]\label{o:6.2}
For $u\in C_c^\infty(\R^N)$, the normalized fractional energy satisfies
\[
 \lim_{s\uparrow1}F_{s,p}(u)=\int_{\R^N}|\nabla u|^p\,dx.
\]
For the logarithmic energy at $p=2$, the unitary Fourier transform gives
\[
 Q_{s,2}(u)=\int_{\R^N}|\xi|^{2s}\ln|\xi|^2\,|\hat u(\xi)|^2\,d\xi,\qquad\lim_{s\uparrow1}Q_{s,2}(u)=\int_{\R^N}|\xi|^2\ln|\xi|^2\,|\hat u(\xi)|^2\,d\xi.
\]
The limit follows by dominated convergence, using rapid decay at infinity and local integrability at the origin. In the zero-exterior problem this formula applies to the whole-space zero extension of $u$.
\end{remark}

\subsection{The endpoint energy and its natural domain}\label{S:6.3}
Let $p>1$ be fixed. Throughout the remaining subsections, we use the zero extensions to $\R^N$, identify them with functions in $L^p(\Omega)$, and write
\[
 C_s=C_{N,s,p},\qquad B_s=B_{N,s,p},\qquad c=c_{N,p},\qquad a=a_{N,p},
\]
We extend $Q_{s,p}$ by $+\infty$ outside $X_{s,p}(\Omega)$. For $u\in L^p(\Omega)$, we retain the notation
\[
 G_u(z)=\int_{\R^N}|u(x+z)-u(x)|^p\,dx.
\]
For $u\in W^{1,p}_0(\Omega)$, we write $E_p(u)=\int_\Omega|\nabla u|^p\,dx$ and define
\begin{equation}
 D_p(u)=\int_{|z|<1}\frac{\int_{\R^N}|\nabla u(x)\cdot z|^p\,dx-G_u(z)}{|z|^{N+p}}\,dz.\label{e:6.7}
\end{equation}
The numerator is nonnegative by Jensen's inequality applied along line segments. We define
\begin{align}
 X_{1,p}(\Omega)&=\{u\in W^{1,p}_0(\Omega):D_p(u)<\infty\},\label{e:6.8}\\
 Q_{1,p}(u)&=aE_p(u)+\frac c2D_p(u)-\frac c2\int_{|z|\ge1}\frac{G_u(z)}{|z|^{N+p}}\,dz,\label{e:6.9}
\end{align}
and put $Q_{1,p}=+\infty$ outside $X_{1,p}(\Omega)$. Here $X_{1,p}(\Omega)$ denotes a finite-energy domain, not an assumed vector space. For smooth functions, $H_p(u)=-D_p(u)+\int_{|z|\ge1}G_u(z)|z|^{-N-p}\,dz$, so this definition agrees with Theorem~\ref{o:1.4}. The same expansion of the normalization gives
\begin{equation}
 F_{s,p}(u)=E_p(u)-(1-s)Q_{1,p}(u)+o(1-s),\qquad u\in C_c^\infty(\Omega).\label{e:6.10}
\end{equation}
Indeed, we insert \eqref{e:6.4} into the energy identity obtained from \eqref{e:6.2} and use \eqref{e:6.3}.

\begin{theorem}[Endpoint variational convergence]\label{o:6.3}
With these definitions, the following assertions hold.
\begin{enumerate}
\item[(i)] For every $u\in X_{1,p}(\Omega)$, $Q_{s,p}(u)\to Q_{1,p}(u)$. If $s_n\uparrow1$ and $u_n\to u$ in $L^p(\Omega)$, then
\[
 Q_{1,p}(u)\le\liminf_nQ_{s_n,p}(u_n).
\]
Thus the extended energies $\Gamma$-converge in the strong $L^p$ topology.
\item[(ii)] Uniformly for $s$ sufficiently close to $1$,
\[
 Q_{s,p}(u)\ge-C\|u\|_p^p,\qquad Q_{1,p}(u)\ge-C\|u\|_p^p.
\]
For each $0<\sigma<1$, when $s$ is sufficiently close to $1$,
\[
 [u]^p_{W^{\sigma,p}(\R^N)}\le C_\sigma\bigl(Q_{s,p}(u)+C\|u\|_p^p\bigr).
\]
Consequently, bounded energies and bounded $L^p$ norms along $s_n\uparrow1$ give precompactness in $L^p$. The sets $\{u:\|u\|_p\le R,\ Q_{1,p}(u)\le M\}$, for finite $R,M$, are compact in $W^{1,p}_0(\Omega)$.
\item[(iii)] Let $\mathcal A_{k,1,p}$ consist of the nonempty symmetric $L^p$-compact sets $A\subset X_{1,p}(\Omega)$ with $\|u\|_p=1$ for $u\in A$ and $\operatorname{gen}(A)\ge k$. We define
\[
 \Lambda_{k,p}(\Omega)=\inf_{A\in\mathcal A_{k,1,p}}\ \sup_{u\in A}Q_{1,p}(u).
\]
Then, for every $k\ge1$,
\[
 \lim_{s\uparrow1}\lambda^{s+\log}_{k,p}(\Omega)=\Lambda_{k,p}(\Omega).
\]
The endpoint levels are finite, nondecreasing, and tend to $\infty$. The first level is attained by a normalized minimizer. For every $k$, the infimum defining $\Lambda_{k,p}$ is attained by a compact symmetric set.
\item[(iv)] For $p=2$, with the unitary Fourier transform,
\[
 Q_{1,2}(u)=\int_{\R^N}|\xi|^2\ln|\xi|^2\,|\hat u(\xi)|^2\,d\xi.
\]
\vnewt{(For the domain of this form see also \cite{kpt}.)} This closed, lower-bounded quadratic form defines a self-adjoint operator on $L^2(\Omega)$ with compact resolvent and zero exterior condition. Its weak eigenvalues, counted with multiplicity, are exactly $\Lambda_{k,2}(\Omega)$.
\end{enumerate}
\end{theorem}

\subsection{Dyadic representation and the endpoint domain}\label{S:6.4}
We set
\[
 A_p(u)=\int_{\mathbb S^{N-1}}\int_{\R^N}|\nabla u(x)\cdot\theta|^p\,dx\,d\theta=\frac{2p}cE_p(u),\qquad u\in W^{1,p}_0(\Omega).
\]
For $u\in L^p(\R^N)$, we put
\[
 D_u(r)=\int_{\mathbb S^{N-1}}\int_{\R^N}\left|\frac{u(x+r\theta)-u(x)}r\right|^p\,dx\,d\theta.
\]
For $1/2<\rho<1$ and $j\ge0$, let
\[
 D_j(u,\rho)=D_u(2^{-j}\rho),\qquad\delta_j(u,\rho)=D_j(u,\rho)-D_{j-1}(u,\rho)\quad(j\ge1).
\]
The decomposition of a double increment into two single increments gives $G_u(2z)\le2^pG_u(z)$. Hence, we get
\begin{equation}
 \delta_j(u,\rho)\ge0.\label{e:6.11}
\end{equation}
For each fixed $j$, integration of $D_j$ or $\delta_j$ against bounded weights on $[1/2,1]$ gives an $L^p$-continuous functional. This follows from continuity of translations and the estimate
\[
 \bigl|\|f\|_p^p-\|g\|_p^p\bigr|\le C_p(\|f\|_p+\|g\|_p)^{p-1}\|f-g\|_p.
\]
We write $L=\ln2$, $q_s=p(1-s)$, $\alpha_s=2^{-q_s}$, and
\[
 f_s(\rho)=\frac{C_s\rho^{q_s-1}}{2(1-\alpha_s)}.
\]
Decomposing $r\in(0,1)$ into dyadic intervals and summing geometric tails gives
\begin{equation}
 \frac{C_s}2\int_0^1r^{q_s-1}D_u(r)\,dr=\int_{1/2}^1f_sD_0\,d\rho+\int_{1/2}^1\sum_{j\ge1}f_s\alpha_s^j\delta_j\,d\rho.\label{e:6.12}
\end{equation}
Therefore, the logarithmic energy has the representation
\begin{equation}
 Q_{s,p}(u)=V_s(u)+\int_{1/2}^1\partial_sf_sD_0\,d\rho+\int_{1/2}^1\sum_{j\ge1}w_{s,j}\delta_j\,d\rho,\label{e:6.13}
\end{equation}
where
\begin{align}
 w_{s,j}(\rho)&=\alpha_s^j\bigl(\partial_sf_s(\rho)+pjLf_s(\rho)\bigr),\label{e:6.14}\\
 V_s(u)&=\frac12\int_{|z|\ge1}G_u(z)\frac{C'_s-pC_s\ln|z|}{|z|^{N+sp}}\,dz.\label{e:6.15}
\end{align}
For nonsmooth $u\in X_{s,p}$, this identity follows directly by rearrangement of the kernel integral, without differentiating a function of $s$ at a possibly limiting domain exponent. Indeed, the coefficient of $D_n$ before summation is
\[
 \frac{C_s}2\rho^{q_s-1}\alpha_s^n\bigl(B_s-p\ln\rho+pnL\bigr).
\]
Its tail sum from $n=j$ to infinity is exactly $w_{s,j}$. Absolute integrability of the logarithmic energy justifies this rearrangement.

The expansions \eqref{e:6.4} and \eqref{e:6.5} imply, uniformly in $\rho\in[1/2,1]$,
\begin{align}
 f_s(\rho)&\to f_1(\rho)=\frac c{2pL\rho},\label{e:6.16}\\
 \partial_sf_s(\rho)&\to f_1(\rho)b(\rho),\qquad b(\rho)=a-\frac{pL}2-p\ln\rho.\label{e:6.17}
\end{align}
Thus, we obtain
\[
 w_{1,j}(\rho)=f_1(\rho)\bigl(b(\rho)+pjL\bigr).
\]
Now, we make the uniform estimates on these weights explicit.

\begin{lemma}[Uniform estimates on the dyadic weights]\label{o:6.4}
There exist $s_0\in(1/2,1)$ and an integer $J\ge1$, depending only on $N,p$, such that, for every $s\in(s_0,1)$, $\rho\in[1/2,1]$, and $j\ge J$,
\begin{equation}
 w_{s,j}(\rho)\ge c_0\frac{j\alpha_s^j}\rho,\qquad w_{1,j}(\rho)\ge c_0\frac j\rho,\qquad c_0=\frac c8.\label{e:6.18}
\end{equation}
Moreover, there exist numbers $\varepsilon_s\ge0$, with $\varepsilon_s\to0$ as $s\uparrow1$, such that
\begin{equation}
 w_{s,j}(\rho)\le(1+\varepsilon_s)w_{1,j}(\rho)\label{e:6.19}
\end{equation}
for the same ranges of $s,\rho,j$.
\end{lemma}
\begin{proof}
By the uniform convergence of $f_s$ and $\partial_sf_s$, we can choose $s_0\in(1/2,1)$ and $M>0$, depending only on $N,p$, such that
\[
 f_s(\rho)\ge\frac c{4pL\rho},\qquad\left|\frac{\partial_sf_s(\rho)}{f_s(\rho)}\right|\le M,\qquad|b(\rho)|\le M
\]
for $s\in(s_0,1)$ and $\rho\in[1/2,1]$. We fix an integer
\[
 J\ge\max\left\{1,\frac{2M}{pL}\right\}.
\]
Then, for $j\ge J$, we have
\[
 \partial_sf_s(\rho)+pjLf_s(\rho)\ge\frac{pjL}2f_s(\rho)\ge\frac{cj}{8\rho}.
\]
Similarly, we have
\[
 w_{1,j}(\rho)=f_1(\rho)\bigl(b(\rho)+pjL\bigr)\ge\frac{cj}{4\rho}.
\]
Together with \eqref{e:6.14}, these inequalities prove \eqref{e:6.18}.

To prove \eqref{e:6.19}, we set
\[
 d_0(s):=\sup_{\rho\in[1/2,1]}\rho\,|f_s(\rho)-f_1(\rho)|,\qquad d_1(s):=\sup_{\rho\in[1/2,1]}\rho\,|\partial_sf_s(\rho)-f_1(\rho)b(\rho)|.
\]
Both quantities tend to zero as $s\uparrow1$. For $j\ge J$, we obtain
\[
 |\partial_sf_s(\rho)+pjLf_s(\rho)-w_{1,j}(\rho)|\le\frac{d_1(s)+pjLd_0(s)}\rho\le\varepsilon_sw_{1,j}(\rho),
\]
where
\[
 \varepsilon_s:=\frac4c\left(\frac{d_1(s)}J+pLd_0(s)\right)\longrightarrow0.
\]
Since $0<\alpha_s^j\le1$ and $w_{1,j}(\rho)>0$, we conclude that
\[
 w_{s,j}(\rho)\le\alpha_s^j(1+\varepsilon_s)w_{1,j}(\rho)\le(1+\varepsilon_s)w_{1,j}(\rho).\qedhere
\]
\end{proof}

Now, we define the remainder explicitly and establish its uniform bounds.

\begin{lemma}[Uniform estimates on the remainder]\label{o:6.5}
Let $s_0$ and $J$ be as in Lemma~\ref{o:6.4}. For $s\in(s_0,1)$ and $u\in L^p(\Omega)$, extended by zero outside $\Omega$, we define
\[
 \mathcal R_s(u):=V_s(u)+\int_{1/2}^1\partial_sf_s(\rho)D_0(u,\rho)\,d\rho+\sum_{j=1}^{J-1}\int_{1/2}^1w_{s,j}(\rho)\delta_j(u,\rho)\,d\rho.
\]
At the endpoint, we set
\[
 V_1(u):=-\frac c2\int_{|z|\ge1}\frac{G_u(z)}{|z|^{N+p}}\,dz
\]
and
\[
 \mathcal R_1(u):=V_1(u)+\int_{1/2}^1f_1(\rho)b(\rho)D_0(u,\rho)\,d\rho+\sum_{j=1}^{J-1}\int_{1/2}^1w_{1,j}(\rho)\delta_j(u,\rho)\,d\rho.
\]
These functionals are continuous on $L^p(\Omega)$. There exist a constant $C>0$, depending only on $N,p$, and numbers $\eta_s\ge0$, with $\eta_s\to0$ as $s\uparrow1$, such that
\begin{equation}
 |\mathcal R_s(u)|+|\mathcal R_1(u)|\le C\|u\|_p^p,\qquad|\mathcal R_s(u)-\mathcal R_1(u)|\le\eta_s\|u\|_p^p\label{e:6.20}
\end{equation}
for all $s\in(s_0,1)$ and $u\in L^p(\Omega)$. Moreover, for $u\in X_{s,p}(\Omega)$, we have
\begin{equation}
 Q_{s,p}(u)=\mathcal R_s(u)+\int_{1/2}^1\sum_{j\ge J}w_{s,j}(\rho)\delta_j(u,\rho)\,d\rho.\label{e:6.21}
\end{equation}
\end{lemma}
\begin{proof}
First, we estimate the contribution of $V_s$. We define
\[
 k_s(z):=\frac{C'_s-pC_s\ln|z|}{|z|^{N+sp}},\qquad k_1(z):=-\frac c{|z|^{N+p}},\qquad|z|\ge1.
\]
The expansions \eqref{e:6.4} and \eqref{e:6.5} give $C_s\to0$ and $C'_s\to-c$. After increasing $s_0$ if necessary, we have
\[
 |k_s(z)|+|k_1(z)|\le C(1+\ln|z|)|z|^{-N-s_0p},\qquad|z|\ge1.
\]
The right-hand side is integrable. By dominated convergence, we have
\[
 \|k_s-k_1\|_{L^1(\{|z|\ge1\})}\longrightarrow0.
\]
Since $G_u(z)\le2^p\|u\|_p^p$, we obtain
\[
 |V_s(u)-V_1(u)|\le2^{p-1}\|k_s-k_1\|_{L^1(\{|z|\ge1\})}\|u\|_p^p.
\]
The same estimate gives uniform bounds for $V_s$ and $V_1$.

For each fixed $j\ge0$, we have
\[
 D_j(u,\rho)\le2^p|\mathbb S^{N-1}|(2^{-j}\rho)^{-p}\|u\|_p^p\le C_{j,N,p}\|u\|_p^p,\qquad C_{j,N,p}:=2^{p(j+2)}|\mathbb S^{N-1}|.
\]
Moreover, $0\le\delta_j(u,\rho)\le D_j(u,\rho)$ for $j\ge1$. Therefore, we get
\[
 |\mathcal R_s(u)-\mathcal R_1(u)|\le\eta_s\|u\|_p^p,
\]
where
\[
 \eta_s:=2^{p-1}\|k_s-k_1\|_{L^1(\{|z|\ge1\})}+C_{0,N,p}\|\partial_sf_s-f_1b\|_{L^1(1/2,1)}+\sum_{j=1}^{J-1}C_{j,N,p}\|w_{s,j}-w_{1,j}\|_{L^1(1/2,1)}.
\]
Because $J$ is fixed and the coefficients converge uniformly on $[1/2,1]$, we have $\eta_s\to0$. Their uniform boundedness also yields the first estimate in \eqref{e:6.20}.

Since the kernels are integrable on $\{|z|\ge1\}$, the functionals $V_s$ and $V_1$ are continuous on $L^p(\Omega)$. The remaining terms are continuous by the fixed-scale continuity established above. Finally, we obtain \eqref{e:6.21} by separating the finitely many terms with $j<J$ in \eqref{e:6.13}.
\end{proof}

For $u\in W^{1,p}(\R^N)$, difference quotients and \eqref{e:6.11} give $D_j(u,\rho)\uparrow A_p(u)$. In addition, Jensen's inequality along line segments gives $D_u(r)\le A_p(u)$. Therefore, we have
\begin{align}
 D_p(u)&=\int_0^1\bigl(A_p(u)-D_u(r)\bigr)\frac{dr}r\label{e:6.22}\\
 &=\int_{1/2}^1\sum_{j\ge1}j\delta_j(u,\rho)\frac{d\rho}\rho.\label{e:6.23}
\end{align}
The last equality is Tonelli's theorem applied to $A_p-D_n=\sum_{j>n}\delta_j$. Summing the endpoint coefficients yields
\begin{equation}
 Q_{1,p}(u)=\mathcal R_1(u)+\int_{1/2}^1\sum_{j\ge J}w_{1,j}\delta_j\,d\rho.\label{e:6.24}
\end{equation}
For clarity, the constant-gradient contribution is
\[
 \int_{1/2}^1f_1(\rho)b(\rho)A_p(u)\,d\rho=\frac{ca}{2p}A_p(u)=aE_p(u),
\]
and the increment contribution is $cD_p(u)/2$. For the contribution from $|z|\ge1$, we obtain
\[
 -\frac c2\int_{|z|\ge1}G_u(z)|z|^{-N-p}\,dz.
\]
Conversely, finiteness of the positive series in \eqref{e:6.24} for an $L^p$ function gives
\[
 \sup_{j\ge0}\int_{1/2}^1D_j(u,\rho)\frac{d\rho}\rho<\infty.
\]
Let $\varphi_\varepsilon$ be a standard nonnegative mollifier of integral one, and set $u_\varepsilon=\varphi_\varepsilon*u$ on $\R^N$. By Jensen's inequality and translation invariance, we have
\[
 D_j(u_\varepsilon,\rho)\le D_j(u,\rho).
\]
Consequently, the preceding uniform bound also holds for $u_\varepsilon$. For each fixed $\varepsilon>0$, we let $j\to\infty$ and apply Fatou's lemma to obtain
\[
 (\ln2)A_p(u_\varepsilon)\le\liminf_{j\to\infty}\int_{1/2}^1D_j(u_\varepsilon,\rho)\,\frac{d\rho}\rho.
\]
Since $A_p(u_\varepsilon)=\frac{2p}c\|\nabla u_\varepsilon\|^p_{L^p(\R^N)}$, we obtain a bound on the gradients independent of $\varepsilon$. Together with $\|u_\varepsilon\|_p\le\|u\|_p$ and $u_\varepsilon\to u$ in $L^p(\R^N)$, weak compactness gives $u\in W^{1,p}(\R^N)$.

We do not require $u_\varepsilon$ to vanish outside $\Omega$ in this argument. The original function $u$ vanishes almost everywhere outside $\Omega$; since $\Omega$ is Lipschitz, its restriction to $\Omega$ belongs to $W^{1,p}_0(\Omega)$. The assumed finiteness of the positive series and \eqref{e:6.18}, together with the finitely many terms with $j<J$, imply through \eqref{e:6.23} that $D_p(u)<\infty$. Thus \eqref{e:6.24} represents the extended functional defined in \eqref{e:6.9} on all of $L^p(\Omega)$.

\subsection{Variational convergence and compactness}\label{S:6.5}
In this subsection, we prove assertions (i) and (ii) of Theorem~\ref{o:6.3}. We suppose $s_n\uparrow1$ and $u_n\to u$ in $L^p$. If the lower limit of the energies is finite, we pass to a subsequence realizing it and with $u_n\in X_{s_n,p}(\Omega)$. If the lower limit is $+\infty$, the assertion is immediate. The uniform lower bound following from \eqref{e:6.21} and \eqref{e:6.20} excludes a lower limit of $-\infty$. In \eqref{e:6.21}, retain only terms $J\le j\le m$. Each retained integral converges by the fixed-scale continuity and uniform coefficient convergence. Also, $\mathcal R_{s_n}(u_n)\to\mathcal R_1(u)$ by \eqref{e:6.20}. Since all omitted terms are nonnegative, passage to $m=\infty$ proves
\[
 Q_{1,p}(u)\le\liminf_nQ_{s_n,p}(u_n).
\]
For $u\in X_{1,p}$, the estimate $G_u(z)\le|z|^p\|\nabla u\|_p^p$ for $|z|<1$, together with the $L^p$ bound at infinity, gives $u\in X_{s,p}$ for every $s<1$. Dominated convergence using \eqref{e:6.19} proves $Q_{s,p}(u)\to Q_{1,p}(u)$, giving constant recovery sequences. For infinite endpoint energy the recovery inequality is vacuous. This proves strong $L^p$ $\Gamma$-convergence. The same fixed-scale argument at the endpoint proves lower semicontinuity of $Q_{1,p}$ in $L^p$.

Equations \eqref{e:6.21}, \eqref{e:6.24} and \eqref{e:6.20} give the uniform lower bounds. Moreover, they give, for every finite-energy endpoint function,
\begin{equation}
 Q_{s,p}(u)\le Q_{1,p}(u)+\varepsilon_s\bigl(Q_{1,p}(u)+C\|u\|_p^p\bigr)+\eta_s\|u\|_p^p.\label{e:6.25}
\end{equation}
To prove compactness in $L^p(\Omega)$, we first establish a uniform bound in $W^{\sigma,p}(\R^N)$, where $0<\sigma<1$ is fixed and $\beta=2^{-p(1-\sigma)}$. Furthermore, we choose $s_*>\max(\sigma,1/2)$ sufficiently close to $1$. For $s>s_*$, we have $\beta<\alpha_s$ and
\[
 \sum_{n\ge0}\beta^nD_n=\frac{D_0+\sum_{j\ge1}\beta^j\delta_j}{1-\beta}.
\]
For $j\ge J$, we have $\beta^j\le j\alpha_s^j$ so \eqref{e:6.18} controls this sum by the energy plus $C\|u\|_p^p$. The finitely many smaller scales and the far field have the same $L^p$ bound. Hence, using polar coordinates, we obtain
\[
 [u]^p_{W^{\sigma,p}(\R^N)}\le C_\sigma\bigl(Q_{s,p}(u)+C\|u\|_p^p\bigr).
\]
The same argument with $\alpha_1=1$ applies to $Q_{1,p}$. Since the supports are contained in a fixed bounded set, Rellich compactness gives precompactness in $L^p$.

For stronger endpoint compactness, we consider an endpoint sublevel with $\|u\|_p\le R$ and $Q_{1,p}(u)\le M$. Equations \eqref{e:6.18} and \eqref{e:6.24} bound $\int\sum_{j\ge J}j\delta_j\,d\rho/\rho$ uniformly. Thus, for $n\ge J$,
\begin{equation}
 0\le A_p(u)-\frac1L\int_{1/2}^1D_n(u,\rho)\frac{d\rho}\rho\le\frac Cn.\label{e:6.26}
\end{equation}
This also bounds $A_p(u)$, since a fixed finite-scale average is bounded by $C_n\|u\|_p^p$. Given an $L^p$-convergent sequence in the sublevel, lower semicontinuity puts its limit in the same sublevel. First taking the sequence limit at fixed $n$ in \eqref{e:6.26}, and then letting $n\to\infty$, shows convergence of the gradient norms. Finally, weak convergence and uniform convexity give strong convergence in $W^{1,p}$. This proves compactness in that space.

\subsection{Convergence and attainment of the genus levels}\label{S:6.6}
Now, we prove assertion (iii) of Theorem~\ref{o:6.3}, which includes the convergence stated in Theorem~\ref{o:1.5}. Smooth finite-dimensional spheres have finite, bounded endpoint energy by the uniform smooth estimates in Section~\ref{S:6.1}. They have genus equal to their dimension, so every $\Lambda_{k,p}$ is finite. The lower bound gives $\Lambda_{k,p}>-\infty$.

For the upper limit, we choose $A\in\mathcal A_{k,1,p}$ with $\sup_AQ_{1,p}\le\Lambda_{k,p}+\varepsilon$. The preceding endpoint compactness shows that $A$ is compact in $W^{1,p}$. For fixed $s<1$, $W^{1,p}_0(\Omega)\hookrightarrow X_{s,p}(\Omega)$ continuously: near zero, we use $G_u(z)\le|z|^p\|\nabla u\|_p^p$ and integrate $r^{p(1-s)-1}(1+|\ln r|)$. Thus, $A$ is admissible for the original minimax construction, with the same genus. The continuous identity maps on this compact set identify its $L^p$ and $X_{s,p}$ topologies. By \eqref{e:6.25}, we have
\[
 \limsup_{s\uparrow1}\lambda^{s+\log}_{k,p}\le\sup_AQ_{1,p}\le\Lambda_{k,p}+\varepsilon.
\]
Let $\varepsilon\downarrow0$.

For the lower limit, we choose $s_n\uparrow1$ realizing it and admissible $A_n$ with
\[
 \sup_{A_n}Q_{s_n,p}\le\lambda^{s_n+\log}_{k,p}+1/n.
\]
The upper bound and compactness imply precompactness of $\bigcup_nA_n$ in $L^p$. For each fixed $n$, compactness of $A_n$ in $X_{s_n,p}$ and the continuous inclusion into $L^p$ identify these two topologies on $A_n$; its genus is therefore unchanged. To check the precompactness of the union, any sequence whose indices tend to infinity is covered by the uniform compactness estimate, while bounded indices reduce to finitely many compact sets. Then, the compact-set selection theorem gives a subsequence converging in Hausdorff distance to a nonempty compact symmetric set $A$ on the unit sphere.

The genus satisfies $\operatorname{gen}(A)\ge k$. This is immediate for $k=1$, since $A$ is nonempty and avoids zero. For $k\ge2$, we suppose instead that $\operatorname{gen}(A)<k$. Therefore, an odd nonvanishing map $f:A\to\R^{k-1}$ would extend to a symmetric neighborhood. To do so, we extend its coordinates continuously and replace the extension $g$ by $(g(u)-g(-u))/2$. It remains nonvanishing near $A$ by compactness. Hence, Hausdorff convergence contradicts $\operatorname{gen}(A_n)\ge k$. For $u\in A$, we choose $u_n\in A_n$ with $u_n\to u$. The liminf inequality gives
\[
 Q_{1,p}(u)\le\liminf_nQ_{s_n,p}(u_n)\le\liminf_n\lambda^{s_n+\log}_{k,p}.
\]
Thus, $A$ is endpoint admissible and $\Lambda_{k,p}\le\liminf_{s\uparrow1}\lambda^{s+\log}_{k,p}$. This proves the claimed convergence.

Let $K_M=\{u:\|u\|_p=1,\ Q_{1,p}(u)\le M\}$. It is compact. Every compact symmetric set avoiding zero has finite genus: finitely many continuous linear functionals separate its points from zero, and their joint map is odd and nonvanishing. If infinitely many levels were bounded by $M$, $K_{M+1}$ would have arbitrarily large genus, a contradiction. Therefore, the nondecreasing levels diverge.

A minimizing sequence and lower semicontinuity yield a normalized minimizer at $\Lambda_{1,p}$. For higher levels, each compact set $K_{\Lambda_{k,p}+1/n}$ has genus at least $k$. Their decreasing intersection is $K_{\Lambda_{k,p}}$ and still has genus at least $k$, by the same neighborhood extension argument and compactness. The minimax definition then gives
\[
 \sup_{K_{\Lambda_{k,p}}}Q_{1,p}=\Lambda_{k,p}.
\]
Finally, the infimum defining $\Lambda_{k,p}$ is attained by an admissible set. \vnewt{We prove that $\Lambda_{k,p}$ is a weak eigenvalue for $k\ge2$ in Theorem~\ref{v:allrate}.}

\subsection{Weak spectral identification for the quadratic case}\label{S:6.7}
Our next aim is to prove assertion (iv) of Theorem~\ref{o:6.3}. For $p=2$, the normalization is the usual fractional Laplacian normalization. Plancherel's identity gives
\[
 Q_{s,2}(u)=\int_{\R^N}|\xi|^{2s}\ln|\xi|^2\,|\hat u(\xi)|^2\,d\xi.
\]
The endpoint identity follows either from the finite-part formula and Plancherel, or by passing to the limit in this expression. On $|\xi|\ge1$ the weights increase to $|\xi|^2\ln|\xi|^2$, while the negative low-frequency part is bounded uniformly for $s$ near $1$ and converges by dominated convergence. This identifies both the value and the domain of the endpoint form. To make the domain identification explicit, let us write $m(\xi)=|\xi|^2\ln|\xi|^2$ and define
\[
 Y=\left\{u\in L^2(\R^N):u=0\text{ on }\Omega^c,\ \int_{\R^N}m_+(\xi)|\hat u(\xi)|^2\,d\xi<\infty\right\}.
\]
If $u\in Y$, the Fourier weight controls the $H^1$-norm, so the zero extension belongs to $H^1(\R^N)$, and $u\in H^1_0(\Omega)$. In particular, $u\in X_{s,2}(\Omega)$ for every $s<1$. Moreover, monotone convergence for the positive Fourier part and dominated convergence for the negative part give a finite limit for $Q_{s,2}(u)$. Then, the lower-limit inequality in Theorem~\ref{o:6.3} (i) gives $u\in X_{1,2}(\Omega)$. Conversely, for $u\in X_{1,2}(\Omega)$, the pointwise convergence already proved and the same Fourier argument yield $u\in Y$ and identify the energy. Hence, we get $Y=X_{1,2}(\Omega)$. The real symmetric form is
\[
 \mathfrak b(u,v)=\operatorname{Re}\int_{\R^N}m(\xi)\hat u(\xi)\overline{\hat v(\xi)}\,d\xi.
\]
Since $t\ln t\ge-1/e$, the form is lower bounded. The norm
\[
 \bigl(\mathfrak b(u,u)+(1+1/e)\|u\|_2^2\bigr)^{1/2}
\]
is a complete weighted Fourier norm on the closed zero-exterior subspace. It controls $H^1$ at high frequencies, so $Y\hookrightarrow L^2(\Omega)$ is compact. Therefore, the densely defined closed form produces a self-adjoint operator with compact resolvent. Its normalized eigenfunctions satisfy
\[
 \mathfrak b(u_k,v)=\mu_k\int_\Omega u_kv\,dx\qquad(v\in Y).
\]
The quadratic genus characterization gives $\mu_k=\Lambda_{k,2}$: the sphere in the span of the first $k$ eigenfunctions, counted with multiplicity, gives the upper bound; every genus-$k$ set contains an element orthogonal to the first $k-1$ eigenfunctions, giving the lower bound. Thus, all endpoint levels are weak eigenvalues in this case.

\subsection{An obstruction to smooth variations for general $p$}\label{S:6.8}
Next, we construct an example for $p=4$ in which adding a smooth function to a function of finite endpoint energy produces infinite energy. Thus, we cannot directly apply the $C^1$ critical-point argument used for $s<1$.

\begin{proposition}\label{o:6.6}
For $\Omega=(-3,3)$ and $p=4$, there exist $u\in X_{1,4}(\Omega)$ and $\varphi\in C_c^\infty(\Omega)$ such that
\[
 Q_{1,4}(u+t\varphi)=+\infty\qquad\text{for every }t\ne0.
\]
In particular, the natural finite-energy domain need not be a vector space or be stable under smooth additive variations.
\end{proposition}
\begingroup
\setlength{\abovedisplayskip}{7pt}
\setlength{\belowdisplayskip}{7pt}
\noindent\textit{Proof.}
For $q\in\{2,4\}$, $v\in W^{1,q}(\R)$ and $r>0$, we set
\[
 G_{v,q}(r)=\int_{\R}|v(x+r)-v(x)|^q\,dx,\qquad
 J_{q,r}(v)=\|v'\|_q^q-r^{-q}G_{v,q}(r)\ge0.
\]
The inequality follows from Jensen's inequality. In dimension one, \eqref{e:6.7} gives
\begin{equation}
 D_q(v)=2\int_0^1 J_{q,r}(v)\,\frac{dr}{r}.\label{e:6.27}
\end{equation}
For $n\ge16$, let
\[
 \ell_n=\frac{\kappa}{n(\ln n)^2},\qquad
 a_n=(\ln\ln n)^{-1/3},
 \qquad \kappa>0\ \text{chosen so that}\quad
 \sum_{n\ge16}\ell_n<1/8.
\]
Starting at $1/16$, place consecutive triangular tents $v_n$ of base length
$\ell_n$ and slopes $a_n,-a_n$, extended by zero. We set
$u(x)=\sum_{n\ge16}(v_n(x)+v_n(-x))$.
Then $u$ is even, nonnegative and Lipschitz, with support in
$(-3/16,3/16)$. In particular, $u\in W^{1,4}_0(\Omega)$.

We write $I_x=[x,x+r]$. The integrand in
\[
 J_{4,r}(u)=\int_{\R}\left(
 \frac1r\int_{I_x}|u'(y)|^4\,dy
 -\left|\frac1r\int_{I_x}u'(y)\,dy\right|^4\right)dx
\]
vanishes if $I_x$ lies in one half of a tent. Otherwise we bound it by
the first term. For each half-tent $S$, only $y\in S$ within distance
$r$ of $\partial S$ can then contribute, since $y\in I_x$ and
$I_x\not\subset S$. For each such $y$, the set of $x$ with $y\in I_x$
has length $r$. Thus Fubini's theorem bounds the contribution of $S$
by $a_n^4\min(2r,\ell_n/2)$. Summing over both halves and their reflections gives
\[
 J_{4,r}(u)\le C\sum_{n\ge16}a_n^4\min(r,\ell_n),\qquad
 D_4(u)\le C\sum_{n\ge16}a_n^4\ell_n(1+\ln(1/\ell_n))<\infty.
\]
Indeed, the summands in the last series are comparable for large $n$ to
$[n\ln n(\ln\ln n)^{4/3}]^{-1}$. Hence $u\in X_{1,4}(\Omega)$.

For each tent, $\|v_n'\|_2^2=a_n^2\ell_n$ and
$\|v_n\|_2^2=a_n^2\ell_n^3/12$. Nonnegativity gives
$G_{v_n,2}(r)\le2\|v_n\|_2^2$, so $J_{2,r}(v_n)\ge5a_n^2\ell_n/6$
for $r\ge\ell_n$. Disjoint interiors give
$\|u'\|_2^2=2\sum_n\|v_n'\|_2^2$. Since all cross-correlations are
nonnegative, expanding the squared increments gives
$G_{u,2}(r)\le2\sum_n G_{v_n,2}(r)$. Thus
$J_{2,r}(u)\ge2\sum_n J_{2,r}(v_n)$. For any fixed $0<r_0<1/2$,
Tonelli's theorem yields
\[
 \int_0^{r_0}J_{2,r}(u)\,\frac{dr}{r}
 \ge\frac53\sum_{\ell_n<r_0}a_n^2\ell_n\ln(r_0/\ell_n)=+\infty,
\]
because $\sum_{n\ge16}[n\ln n(\ln\ln n)^{2/3}]^{-1}$ diverges.
\par\endgroup
\begingroup\color{black}
Let us choose an odd $\varphi\in C_c^\infty(-2,2)$ equal to $x$ on $[-1,1]$. For small $r$, its derivative
equals one wherever $u'$ is nonzero, and its difference quotient equals one wherever the difference
quotient of $u$ is nonzero. Evenness of $u$ makes the first and third integrated moments of $u'$ and
of its difference quotient vanish. Furthermore, expanding fourth powers gives the exact identity
\[
 J_{4,r}(u+t\varphi)=J_{4,r}(u)+6t^2J_{2,r}(u)+t^4J_{4,r}(\varphi).
\]
All terms are nonnegative. The preceding divergence and \eqref{e:6.27} imply $D_4(u+t\varphi)=\infty$ for
every $t\ne0$, whereas $D_4(u)<\infty$. Since the gradient terms and the integrals over $\{|r|\ge1\}$
are finite, we obtain $Q_{1,4}(u+t\varphi)=+\infty$ for every $t\ne0$, which completes the proof.\hfill$\square$

\subsection{\texorpdfstring{\vnewt{Weak eigenfunctions at the endpoint}}{Weak eigenfunctions at the endpoint}}\label{S:6.9}
\begin{vadd}
For $p=2$ all levels $\Lambda_{k,2}(\Omega)$ are weak eigenvalues, by Section~\ref{S:6.7}. For $p\ne2$ the results up to this point give the convergence of the levels, a normalized first minimizer, and optimal compact genus sets, but no equation. By Proposition~\ref{o:6.6} smooth variations of a function of finite energy can have infinite energy, so critical point theory for $C^1$ functionals does not apply to $Q_{1,p}$ directly. The proposition does not exclude weak eigenfunctions at the levels $\Lambda_{k,p}(\Omega)$. It shows that additional regularity is needed to justify the first variation. We establish this regularity and derive the weak equation in Section~\ref{sec:weakend} for first minimizers, in Section~\ref{sec:sym} for minimizers in symmetry classes, and in Section~\ref{sec:allrate} at every level, always for all $p>1$.
\end{vadd}
\par\endgroup

\color{revisiongreen}

\subsection{Stronger endpoint convergence and first minimizers}\label{S:6.10}
\label{sec:strong-endpoint}
All functions are extended by zero outside $\Omega$. The energies and
finite-energy domains are those of Sections~\ref{S:2} and \ref{S:6}. We use sequential
Mosco convergence to mean a lower-limit inequality along weakly convergent
$L^p$ sequences together with recovery sequences converging strongly in
$L^p$; no convexity of the energies is asserted.

\begin{theorem}[Stronger endpoint convergence]\label{o:6.7}\label{thm:strong-endpoint}
Let us fix $p>1$. The following statements complete the proof of
Theorem~\ref{o:1.5} and strengthen Theorem~\ref{o:6.3}.

\textup{(i)} If $s_n\to1^-$ and $u_n\rightharpoonup u$ in $L^p(\Omega)$, then
\begin{equation}
 Q_{1,p}(u)\le\liminf_{n\to\infty}Q_{s_n,p}(u_n).
 \label{e:6.28}
\end{equation}
For $u\in X_{1,p}(\Omega)$, the constant recovery sequence satisfies
$Q_{s,p}(u)\to Q_{1,p}(u)$. Consequently the extended energies converge
sequentially in the Mosco sense on $L^p(\Omega)$.

\textup{(ii)} Suppose $s_n\to1^-$, $u_n\in X_{s_n,p}(\Omega)$, and
\[
 \sup_n\norm{u_n}_p<\infty,\qquad
 \sup_n Q_{s_n,p}(u_n)<\infty.
\]
There are a subsequence and $u\in X_{1,p}(\Omega)$ such that, along the
same subsequence,
\begin{equation}
 u_n\longrightarrow u\quad\hbox{strongly in }W^{\sigma,p}(\R^N)
 \quad\hbox{for every }0<\sigma<1,
 \qquad
 F_{s_n,p}(u_n)\longrightarrow E_p(u).
 \label{e:6.29}
\end{equation}
If the original sequence already converges to $u$ in $L^p$, the conclusions
in \eqref{e:6.29} hold without a further extraction.

\textup{(iii)} Let $u_s$ be any normalized first minimizers, so that
$\norm{u_s}_p=1$ and $Q_{s,p}(u_s)=\lambda_{1,p}^{s+\log}(\Omega)$.
Along every sequence $s_n\to1^-$ there is a subsequence and a normalized
endpoint first minimizer $u$ for which \eqref{e:6.29} holds and
\begin{equation}
 Q_{s_n,p}(u_{s_n})\longrightarrow Q_{1,p}(u)
 =\Lambda_{1,p}(\Omega),\qquad \norm u_p=1.
 \label{e:6.30}
\end{equation}
In particular, if
\[
 \mathcal M_{1,p}:=\{v\in X_{1,p}(\Omega):\norm v_p=1,
                \ Q_{1,p}(v)=\Lambda_{1,p}(\Omega)\},
\]
then, for every $0<\sigma<1$,
\begin{equation}
 \inf_{v\in\mathcal M_{1,p}}\norm{u_s-v}_{W^{\sigma,p}(\R^N)}
 \longrightarrow0\qquad(s\uparrow1).
 \label{e:6.31}
\end{equation}
If $\mathcal M_{1,p}=\{u,-u\}$, signs can be chosen so that the whole family
converges to $u$ in each of these spaces.
\end{theorem}

\begin{proof}
We first prove the compactness in (ii), then the convergence of the
fractional energies, and finally (i) and (iii). The uniform estimates in
Section~\ref{S:6} hold whenever $s$ is sufficiently close to one; their use does
not require that the sequence $s_n$ be monotone.

\emph{Step 1: compactness in every fractional Sobolev space below order one.}
Theorem~\ref{o:6.3} gives a subsequence with $u_n\to u$ in $L^p(\Omega)$.
Its lower-limit inequality, or the identical finite-truncation argument
in Section~\ref{S:6.5} for a nonmonotone sequence, shows $u\in X_{1,p}(\Omega)$.
For any fixed $0<\sigma<\tau<1$, that theorem also bounds the zero
extensions in $W^{\tau,p}(\R^N)$. The limit belongs to this space as well.
Writing $v_n=u_n-u$, splitting the difference-quotient integral at
$0<r<1$ gives
\[
 [v_n]_{W^{\sigma,p}(\R^N)}^p
 \le r^{(\tau-\sigma)p}[v_n]_{W^{\tau,p}(\R^N)}^p
       +C_{N,\sigma,p}r^{-\sigma p}\norm{v_n}_p^p.
\]
First let $n\to\infty$ at fixed $r$, and then let $r\downarrow0$.
This proves strong $W^{\sigma,p}$ convergence. This reasoning works for
every $\sigma<1$ along the same $L^p$-convergent subsequence.

\emph{Step 2: a uniform tail estimate for the fractional energy.}
We retain $c=c_{N,p}$, $L=\ln2$, $f_s$, $\alpha_s$, $D_j$, and $\delta_j$
from Section~\ref{S:6.4}. For an integer $m\ge J$, we set
\[
 T_{s,m}(v)=\int_{1/2}^1f_s(\rho)
 \left[D_0(v,\rho)+\sum_{j=1}^m\alpha_s^j\delta_j(v,\rho)\right]d\rho.
\]
The far-field contribution to $F_{s,p}$ is
\[
 Z_s(v)=\frac{C_{N,s,p}}2\int_{|z|\ge1}
          \frac{G_v(z)}{|z|^{N+sp}}\,dz,
 \qquad
 0\le Z_s(v)\le C(1-s)\norm v_p^p.
\]
The latter bound follows from $G_v(z)\le2^p\norm v_p^p$,
$C_{N,s,p}=O(1-s)$, and $s$ bounded away from zero.
By \eqref{e:6.12},
\[
 F_{s,p}(v)-T_{s,m}(v)
 =Z_s(v)+\int_{1/2}^1\sum_{j>m}
             f_s(\rho)\alpha_s^j\delta_j(v,\rho)\,d\rho.
\]
All terms in the series are nonnegative. Uniform convergence of $f_s$ in
\eqref{e:6.16} gives $f_s(\rho)\le C/\rho$. Together with \eqref{e:6.18}, this yields
\[
 f_s(\rho)\alpha_s^j\le\frac{C}{j}w_{s,j}(\rho)
 \qquad(j\ge J).
\]
Since $\sum_{j\ge J}\int w_{s,j}\delta_j=Q_{s,p}-\mathcal R_s$ and
$|\mathcal R_s(v)|\le C\norm v_p^p$ by Lemma~\ref{o:6.5}, we obtain
\begin{equation}
 0\le F_{s,p}(v)-T_{s,m}(v)
 \le C(1-s)\norm v_p^p+
       \frac{C}{m}\bigl(Q_{s,p}(v)+C\norm v_p^p\bigr).
 \label{e:6.32}
\end{equation}
The constants are independent of $s,m,v$ in the stated ranges. The
quantity in parentheses can be chosen nonnegative by increasing the
constant from the uniform lower energy bound.

\emph{Step 3: convergence of the fractional energies.}
For fixed $m$, fixed-scale $L^p$ continuity and coefficient convergence give
\[
 T_{s_n,m}(u_n)\longrightarrow T_{1,m}(u)
 :=\frac{c}{2pL}\int_{1/2}^1D_m(u,\rho)\,\frac{d\rho}{\rho}.
\]
Here we used $D_0+\sum_{j=1}^m\delta_j=D_m$.
Since $u\in W^{1,p}_0(\Omega)$, its difference quotients satisfy
$D_m(u,\rho)\uparrow A_p(u)$ as $m\to\infty$, and hence
\[
 T_{1,m}(u)\longrightarrow\frac{c}{2p}A_p(u)=E_p(u).
\]
On the bounded-energy sequence, \eqref{e:6.32} bounds the discarded tail by
$o_n(1)+C_*/m$. Thus
\[
 T_{1,m}(u)\le\liminf_nF_{s_n,p}(u_n)
 \le\limsup_nF_{s_n,p}(u_n)\le T_{1,m}(u)+C_*/m.
\]
Let $m\to\infty$ to prove \eqref{e:6.29}. If $u_n\to u$ in $L^p$ was assumed
for the whole sequence, Steps 1--3 apply directly to that sequence.

\emph{Step 4: the weak lower-limit inequality.}
We assume $u_n\rightharpoonup u$ in $L^p$. Their norms are bounded. If the
energy lower limit is $+\infty$, \eqref{e:6.28} is immediate; the uniform lower
bound rules out $-\infty$. Otherwise take a subsequence realizing the
finite lower limit. Its energies are bounded above, so compactness gives
a further subsequence converging strongly in $L^p$. Its limit must be $u$
by uniqueness of the weak limit. The strong lower-limit inequality in
Theorem~\ref{o:6.3} now proves \eqref{e:6.28}. Constant recovery sequences were proved in
that theorem, so sequential Mosco convergence follows. At points with
infinite endpoint energy the recovery upper inequality is vacuous.

\emph{Step 5: convergence of first minimizers.}
Theorem~\ref{o:6.3}(iii) bounds their energies and gives convergence of their energy
values to $\Lambda_{1,p}(\Omega)$. We apply (ii). The limit is normalized by
strong $L^p$ convergence, and
\[
 \Lambda_{1,p}(\Omega)\le Q_{1,p}(u)
 \le\liminf_n Q_{s_n,p}(u_{s_n})=\Lambda_{1,p}(\Omega).
\]
Thus it is an endpoint first minimizer and \eqref{e:6.30} holds.
If \eqref{e:6.31} failed, a sequence with distance bounded below by a positive
constant would have a subsequence converging in $W^{\sigma,p}$ to an
element of $\mathcal M_{1,p}$, a contradiction.
When $\mathcal M_{1,p}=\{u,-u\}$, we choose signs by selecting the member
closer to $u$ in $L^p$. Every subsequential limit is then $u$; compactness
upgrades this to full convergence in each $W^{\sigma,p}$.
\end{proof}

\begin{remark}\label{o:6.8}
The energy convergence in \eqref{e:6.29} concerns the normalized fractional
energies $F_{s,p}$ on varying domains of definition. It does not assert
that the approximating functions belong to $W^{1,p}$. The first-minimizer
limit is a variational conclusion and does not require an endpoint
Euler--Lagrange equation. \vnewt{For the weak equation see Theorem~\ref{v:6.10} (first level) and Theorem~\ref{v:allrate} (every level).}
\end{remark}

\begin{vadd}

\subsection{\texorpdfstring{Regularity and the weak equation for endpoint first minimizers}{Regularity and the weak equation for endpoint first minimizers}}\label{S:6.11}\label{sec:weakend}
To derive the weak equation satisfied by endpoint first minimizers, we need to justify the use of smooth variations. As shown in Proposition~\ref{o:6.6}, finiteness of the endpoint energy alone is not sufficient. Therefore, we establish additional regularity properties of first minimizers that allow us to justify these variations and derive the corresponding weak equation. \vnewt{As in Savar\'e's work \cite{savare} on Lipschitz domains, we compare $u$ with its translates into the domain; the energy is now nonlocal, contains a logarithm, and has a kernel without a sign.} Consequently $\Lambda_{1,p}(\Omega)$ is a weak eigenvalue, for every $p>1$ and $N\ge1$.
We write $V(\xi)=|\xi|^{\frac{p-2}2}\xi$, $J(\tau)=|\tau|^{p-2}\tau$, $q=\min(2,p)$, $c=c_{N,p}$, $a=a_{N,p}$, and for $u\in W^{1,p}(\R^N)$
\[
 \Theta_u(r)=\sup_{|y|\le r}\norm{V(\nabla u(\cdot+y))-V(\nabla u)}_{L^2(\R^N)}^2 .
\]
Then $\Theta_u(r)\le4E_p(u)$ and $\Theta_u(2r)\le4\Theta_u(r)$.

\begin{theorem}[Regularity of first minimizers]\label{o:6.9}\label{v:6.9}
Let $p>1$, $N\ge1$, and let $u\in X_{1,p}(\Omega)$ satisfy $\norm u_p=1$, $Q_{1,p}(u)=\Lambda_{1,p}(\Omega)$. There is $C$ with
\begin{equation}
 \norm{V(\nabla u(\cdot+y))-V(\nabla u)}_{L^2(\R^N)}^2\le C|y|,\qquad |y|\le1.\label{e:6.34}
\end{equation}
\textcolor{blue}{Since $\norm{V(\nabla u)}_2^2=\norm{\nabla u}_p^p$,
	estimate~\eqref{e:6.34} yields
	$$
	V(\nabla u)\in B^{1/2}_{2,\infty}(\R^N;\R^N).
	$$
	In particular, for $p\ge2$, we have
	$\norm{\nabla u(\cdot+y)-\nabla u}_p\le C|y|^{1/p}$,
	and hence $u\in B^{1+1/p}_{p,\infty}(\R^N)$.}
\end{theorem}

\begin{theorem}[Weak equation at the endpoint]\label{o:6.10}\label{v:6.10}
Let $p>1$, and let $u$ be as in Theorem \ref{v:6.9}. For every $v\in C_c^\infty(\Omega)$ the function $u+tv$ belongs to $ X_{1,p}(\Omega)$ for all $t\in\R$, the map $t\mapsto Q_{1,p}(u+tv)$ is $C^1$, and
\begin{multline}
 a\int_{\R^N}|\nabla u|^{p-2}\nabla u\cdot\nabla v\,dx
 +\frac c2\int_{|z|<1}\frac{\int_{\R^N}\bigl[J(\nabla u\cdot z)\,\nabla v\cdot z-J(\delta_zu)\,\delta_zv\bigr]dx}{|z|^{N+p}}\,dz\\
 -\frac c2\int_{|z|\ge1}\frac{\int_{\R^N}J(\delta_zu)\,\delta_zv\,dx}{|z|^{N+p}}\,dz
 =\Lambda_{1,p}(\Omega)\int_\Omega|u|^{p-2}uv\,dx,\label{e:6.35}
\end{multline}
where $\delta_zw(x)=w(x+z)-w(x)$ and both integrals in $z$ converge absolutely. Thus the first endpoint level is a weak eigenvalue, and every normalized first minimizer is a weak eigenfunction.
\end{theorem}

\begin{corollary}[One-sided rate]\label{o:6.11}\label{v:6.11}
For every $p>1$ there are $C,s_0$ with $\lambda^{s+\log}_{1,p}(\Omega)\le\Lambda_{1,p}(\Omega)+C(1-s)$ for $s_0\le s<1$.
\end{corollary}
We derive the exact first-order term and thereby obtain the bound from the other side in Theorem \ref{v:rate}.

\noindent\textbf{Elementary facts.} We set $\varphi_\alpha(t)=(\alpha+t)^{p-2}t^2$ for $\alpha,t\ge0$ ($\varphi_0(0)=0$). Constants below depend only on $N,p$.
\begin{enumerate}
\item[(V1)] $|V(\xi)-V(\zeta)|^2\simeq(|\xi|+|\zeta|)^{p-2}|\xi-\zeta|^2\simeq\varphi_{|\zeta|}(|\xi-\zeta|)$. For a probability measure $\nu$ with mean $m$ and any $\zeta$,
\[
 \int|\xi|^pd\nu-|m|^p\simeq\int|V(\xi)-V(m)|^2d\nu\le C\int|V(\xi)-V(\zeta)|^2d\nu .
\]
\item[(V2)] $\varphi_\alpha$ is increasing and comparable to a convex function, uniformly in $\alpha$; $\varphi_\alpha(2t)\le C\varphi_\alpha(t)$; and $\varphi_\alpha(\theta t)\le\theta^q\varphi_\alpha(t)$ for $0\le\theta\le1$.
\item[(V3)] If $f,\zeta_0\in\R$, $|f-\zeta_0|\le\gamma$ and $\beta\ge0$, then $\varphi_{|f|}(\beta)\le C\varphi_{|\zeta_0|}(\gamma+\beta)$.
\item[(V4)] For $\zeta\in\R^N$ and $\tau\ge0$, $\displaystyle\int_{\sph}\varphi_{|\zeta\cdot\theta|}(\tau)\,d\theta\le C\varphi_{|\zeta|}(\tau)$.
\end{enumerate}
(V1) and (V2) are standard; the last inequality in (V1) holds because $\zeta\mapsto\int[|\xi|^p-|\zeta|^p-pJ(\zeta)\cdot(\xi-\zeta)]\,d\nu(\xi)$, with $J(\zeta)=|\zeta|^{p-2}\zeta$, is smallest at $\zeta=m$. For (V3), if $p\ge2$, we use $|f|\le|\zeta_0|+\gamma$. If $p<2$, then either $|f|\ge|\zeta_0|/2$, and the claim is clear, or $\gamma\ge|\zeta_0|/2$, and then $\varphi_{|f|}(\beta)\le\beta^p\le C\varphi_{|\zeta_0|}(\gamma+\beta)$. For (V4), if $p\ge2$ or $N=1$, we use $|\zeta\cdot\theta|\le|\zeta|$, with equality for $N=1$. Let $p<2$ and $N\ge2$. If $\tau\ge|\zeta|$, then $(|\zeta\cdot\theta|+\tau)^{p-2}\le\tau^{p-2}\le C(|\zeta|+\tau)^{p-2}$. If $\tau<|\zeta|$, then the integral is at most $\tau^2|\zeta|^{p-2}\int_{\sph}|e\cdot\theta|^{p-2}d\theta$ with a unit vector $e$, and this integral is finite because $p-2>-1$.

For $p<2$ and $N\ge2$ a directional derivative $\zeta\cdot\theta$ can be much smaller than $\zeta$, and then $\varphi_{|\zeta\cdot\theta|}$ is not controlled by $\varphi_{|\zeta|}$ for that $\theta$. By (V4) it is controlled on average over $\theta$. To use this we must compare all increments with a vector that does not depend on $\theta$. This is the purpose of the point $x_0$ in the next lemma.

\begin{lemma}[Increments and directions]\label{v:incr}
Let $u\in W^{1,p}(\R^N)$, $p>1$. The constants $C$ depend only on $N,p$, and on $\phi$ in \textup{(iii)}.
\begin{enumerate}
\item[(i)] Let $r>0$ and let $y_\theta\in\R^N$ be measurable in $\theta\in\sph$ with $|y_\theta|\le3r$. Then
\[
 \int_{\sph}\int_{\R^N}\frac1{|B_r|}\int_{B_r(x)}\varphi_{|\nabla u(x_0)\cdot\theta|}\bigl(|\nabla u(x+y_\theta)-\nabla u(x_0)|\bigr)\,dx_0\,dx\,d\theta\le C\,\Theta_u(r).
\]
\item[(ii)] For $r>0$, we set $D_u(r)=r^{-p}\int_{\sph}G_u(r\theta)d\theta$ and $F_u(r)=\int_{\sph}\norm{\nabla u\cdot\theta}_p^pd\theta-D_u(r)$. Then $0\le F_u(r)\le C\,\Theta_u(r)$. For $|y|\le r$ and $f_\theta=r^{-1}\delta_{r\theta}u$,
\[
 \int_{\sph}\int_{\R^N}\varphi_{|f_\theta(x)|}\bigl(|f_\theta(x+y)-f_\theta(x)|\bigr)\,dx\,d\theta\le C\Bigl(\frac{|y|}r\Bigr)^q\Theta_u(r).
\]
\item[(iii)] Let $\phi\in C_c^\infty(B_1)$ be a mollifier, $\phi_\eta=\eta^{-N}\phi(\cdot/\eta)$ and $w=\phi_\eta*u$. Then
\[
 F_w(r)+\Theta_w(r)\le C\Bigl(\frac r\eta\Bigr)^q\Theta_u(\eta)\quad(0<r\le\eta),\qquad\Theta_w(r)\le C\,\Theta_u(r)\quad(r\ge\eta).
\]
\end{enumerate}
\end{lemma}
\begin{proof}
(i) We exchange the order of integration, fix $x_0$ and $\theta$, and substitute $x'=x+y_\theta$. Then $x'$ lies in $B_{4r}(x_0)$. Enlarging the domain of integration to this ball, which does not depend on $\theta$, and using (V4) for each $x'$ and $x_0$, we bound the left side by
\[
 \frac C{|B_r|}\int_{\R^N}\int_{B_{4r}(x_0)}\varphi_{|\nabla u(x_0)|}\bigl(|\nabla u(x')-\nabla u(x_0)|\bigr)dx'\,dx_0\le C\,\Theta_u(4r)\le C\,\Theta_u(r),
\]
where we used (V1) and the doubling property of $\Theta_u$.

(ii) We fix $\theta$ and $x$, and let $\zeta_\tau=\partial_\theta u(x+\tau\theta)$, with mean $m=f_\theta(x)$ over $0<\tau<r$. By (V1), for any $x_0\in B_r(x)$,
\[
 \frac1r\int_0^r|\zeta_\tau|^pd\tau-|m|^p\le\frac Cr\int_0^r\varphi_{|\nabla u(x_0)\cdot\theta|}\bigl(|\nabla u(x+\tau\theta)-\nabla u(x_0)|\bigr)d\tau .
\]
The left side is nonnegative and its integral over $x$ and $\theta$ is $F_u(r)$. We average over $x_0\in B_r(x)$ and use (i). For the second claim let $h(x)=\int_0^1\nabla u(x+ty)\cdot\frac y{|y|}dt$. Then
\begin{equation}
 f_\theta(x+y)-f_\theta(x)=\frac{|y|}r\bigl(h(x+r\theta)-h(x)\bigr).\label{e:incr}
\end{equation}
For $x_0\in B_r(x)$, we set $\zeta=\nabla u(x_0)$. Both $|h(x+r\theta)-h(x)|$ and $\gamma=|f_\theta(x)-\zeta\cdot\theta|$ are at most sums of averages over $t\in(0,1)$ of $|\nabla u(x+y'_t)-\zeta|$, where $y'_t$ is one of $r\theta+ty$, $ty$ and $tr\theta$, so that $|y'_t|\le2r$. By (V2), (V3) with $\zeta_0=\zeta\cdot\theta$, and Jensen's inequality,
\[
 \varphi_{|f_\theta(x)|}\bigl(|f_\theta(x+y)-f_\theta(x)|\bigr)\le C\Bigl(\frac{|y|}r\Bigr)^q\sum\int_0^1\varphi_{|\zeta\cdot\theta|}\bigl(|\nabla u(x+y'_t)-\zeta|\bigr)dt .
\]
Let us average over $x_0$ and use (i).

(iii) Let $|y|\le r\le\eta$ and $\zeta=\nabla w(x)$. As $\nabla w=\phi_\eta*\nabla u$ and $\int[\phi_\eta(\cdot+y)-\phi_\eta]=0$,
\[
 |\nabla w(x+y)-\zeta|\le C\frac r\eta M(x),\qquad M(x)=\frac1{|B_{2\eta}|}\int_{B_{2\eta}}|\nabla u(x+z)-\zeta|\,dz .
\]
By (V1), (V2) and Jensen's inequality, $|V(\nabla w(x+y))-V(\zeta)|^2$ is at most $C(r/\eta)^q$ times the average over $z\in B_{2\eta}$ of $|V(\nabla u(x+z))-V(\nabla w(x))|^2$. By (V1), $\int|V(\nabla w(x))-V(\nabla u(x))|^2dx\le C\Theta_u(\eta)$. This gives the bound for $\Theta_w(r)$. As $M(x)$ does not depend on $\theta$, (V1) and (V4) also give
\[
 F_w(r)\le C\int_{\R^N}\int_{\sph}\varphi_{|\zeta\cdot\theta|}\Bigl(\frac r\eta M(x)\Bigr)d\theta\,dx\le C\int_{\R^N}\varphi_{|\zeta|}\Bigl(\frac r\eta M(x)\Bigr)dx,
\]
which is bounded in the same way. For $r\ge\eta$, we compare $V(\nabla w(x+y))$ and $V(\nabla w(x))$ with $V(\nabla u(x))$ and use Jensen's inequality.
\end{proof}

\begin{proof}[Proof of Theorem \ref{v:6.9}]
For $w\in X_{1,p}(\Omega)$, let $D_w$ and $F_w$ be as in Lemma \ref{v:incr}, and put $A(w)=\int_{\sph}\norm{\nabla w\cdot\theta}_p^pd\theta=\frac{2p}cE_p(w)$, so that $F_w=A(w)-D_w\ge0$. By \eqref{e:6.9}, moving the cutoff from $1$ to $\eta\in(0,1)$ and writing $\ell=\ln(1/\eta)$,
\begin{equation}
 Q_{1,p}(w)=(a+p\ell)E_p(w)+\frac c2\int_0^\eta F_w(r)\frac{dr}r-\frac c2\int_\eta^\infty D_w(r)\frac{dr}r.\label{e:6.36}
\end{equation}

\emph{Step 1 (competitor).} Let $X,\kappa,t_1$ be as in (M2) in Section~\ref{sec:tools}, $\Phi=\mathrm{id}+\frac{2\eta}\kappa X$, $\tilde u=u\circ\Phi^{-1}$ and $w=\phi_\eta*\tilde u$, where $\phi\in C_c^\infty(B_1)$ is a radial mollifier, positive on $B_{1/2}$. For small $\eta$, $w\in C_c^\infty(\Omega)$. The constants $C$ may now depend on $u$ and $\Omega$, but not on $\eta$. We have
\begin{equation}
 \norm{u-w}_p\le C\eta,\qquad C^{-1}\Theta_u(r)-C\eta\le\Theta_{\tilde u}(r)\le C\Theta_u(r)+C\eta\quad(\eta\le r\le1).\label{e:6.37}
\end{equation}
The first estimate is clear. For the second, $\nabla\tilde u=(D\Phi^{-T}\nabla u)\circ\Phi^{-1}$, and replacing $D\Phi^{-T}\nabla u$ by $\nabla u$ changes $V$ by at most $C\eta|\nabla u|^{p/2}$. Moreover $\Phi^{-1}(x+y)=x'+y'(x')$ with $x'=\Phi^{-1}(x)$, $|y'(x')|\le2|y|$, and $x'\mapsto x'+y'(x')$ is bi-Lipschitz with constants close to one. With $g=V(\nabla u)$, we compare $g(x'+y'(x'))$ and $g(x')$ with $g(x'+z)$ and average over $|z|\le r$; a change of variables bounds the result by $C\Theta_u(3r)\le C\Theta_u(r)$. The lower bound follows by exchanging $u$ and $\tilde u$.

\emph{Step 2 (gain in the gradient term).} Changing variables, $E_p(\tilde u)\le(1+C\eta)E_p(u)$. By (V1) for the averages defining $\nabla w=\phi_\eta*\nabla\tilde u$,
\[
 E_p(\tilde u)-E_p(w)\ge c_0\int_{\R^N}\!\int\phi_\eta(y)\,|V(\nabla\tilde u(x-y))-V(\nabla w(x))|^2dy\,dx\ge c_1\Theta_{\tilde u}(\eta).
\]
For the last inequality, we compare two points of $B_{\eta/2}(x)$ through the common value $V(\nabla w(x))$ and use the doubling property. Hence $E_p(w)-E_p(u)\le-c_1\Theta_{\tilde u}(\eta)+C\eta$.

\emph{Step 3 (small scales).} By Lemma \ref{v:incr}(iii), $F_w(r)\le C(r/\eta)^q\Theta_{\tilde u}(\eta)$ for $r\le\eta$. Therefore
\begin{equation}
 \int_0^\eta F_w(r)\frac{dr}r\le C\,\Theta_{\tilde u}(\eta).\label{e:6.38}
\end{equation}

\emph{Step 4 (large scales).} We claim
\begin{equation}
 \int_\eta^\infty\bigl(D_u(r)-D_w(r)\bigr)\frac{dr}r\le C\int_\eta^1\Bigl(\frac\eta r\Bigr)^q\Theta_{\tilde u}(r)\frac{dr}r+C\eta(1+\ell).\label{e:6.39}
\end{equation}
For $r\ge1$, $r^p|D_u(r)-D_w(r)|\le C\norm{u-w}_p\le C\eta$, which is integrable against $r^{-p-1}dr$. Let $\eta\le r\le1$ and $z=r\theta$. First, $\delta_z\tilde u(\Phi(x'))=u(x'+z'(x'))-u(x')$ with $|z'-z|\le C\eta|z|$ and $|Dz'|\le C\eta$; integrating $\nabla u$ along the segment from $x'+z$ to $x'+z'(x')$ gives $|D_u(r)-D_{\tilde u}(r)|\le C\eta$, whose integral over $(\eta,1)$ is at most $C\eta\ell$. Secondly, let $f=\delta_{r\theta}\tilde u/r$. Then $\delta_{r\theta}w/r=\phi_\eta*f$, and by (V1)
\[
 \norm f_p^p-\norm{\phi_\eta*f}_p^p\le C\int_{B_\eta}\phi_\eta(y)\int_{\R^N}\varphi_{|f(x)|}\bigl(|f(x-y)-f(x)|\bigr)dx\,dy .
\]
We integrate over $\theta$ and use Lemma \ref{v:incr}(ii) for $\tilde u$. This gives $D_{\tilde u}(r)-D_w(r)\le C(\eta/r)^q\Theta_{\tilde u}(r)$ and proves \eqref{e:6.39}.

\emph{Step 5 (comparison).} By minimality and homogeneity, $Q_{1,p}(w)-Q_{1,p}(u)\ge\Lambda_{1,p}(\norm w_p^p-1)\ge-C\eta$. We insert \eqref{e:6.36} for $u$ and $w$, drop $-\frac c2\int_0^\eta F_u\frac{dr}r\le0$, and use Steps 2--4. For small $\eta$ we have $a+p\ell>0$ and
\[
 (a+p\ell)c_1\Theta_{\tilde u}(\eta)\le C\Theta_{\tilde u}(\eta)+C\int_\eta^1\Bigl(\frac\eta r\Bigr)^q\Theta_{\tilde u}(r)\frac{dr}r+C\eta(1+\ell).
\]
We absorb the first term on the right, use \eqref{e:6.37}, and divide by $\ell$. There are $C_1,\eta_0$ such that for $0<\eta\le\eta_0$
\begin{equation}
 \Theta_u(\eta)\le\frac{C_1}{\ln(1/\eta)}\int_\eta^1\Bigl(\frac\eta r\Bigr)^q\Theta_u(r)\frac{dr}r+C_1\eta.\label{e:6.40}
\end{equation}

\emph{Step 6 (iteration).} For $0<\varepsilon<\eta_0$ let $S(\varepsilon)=\sup_{\varepsilon\le r\le1}\Theta_u(r)/r$, which is finite. For $\varepsilon\le\eta\le\eta_0$ the integral in \eqref{e:6.40} is at most $S(\varepsilon)\eta^q\int_\eta^1r^{-q}dr\le\frac{\eta}{q-1}S(\varepsilon)$, since $q>1$. We decrease $\eta_0$ so that $C_1\le\frac{q-1}2\ln(1/\eta_0)$. Then $\Theta_u(\eta)/\eta\le\frac12S(\varepsilon)+C_1$ on $[\varepsilon,\eta_0]$, while $\Theta_u(r)/r\le4E_p(u)/\eta_0$ on $[\eta_0,1]$. So $S(\varepsilon)\le\frac12S(\varepsilon)+C$ with $C$ independent of $\varepsilon$, and $S(\varepsilon)\le2C$. This is \eqref{e:6.34}. For $p\ge2$, we use $|\xi-\zeta|^p\le C|V(\xi)-V(\zeta)|^2$.
\end{proof}

\begin{proof}[Proof of Theorem \ref{v:6.10}]
Let $v\in C_c^\infty(\Omega)$, $|t|\le T$, $u_t=u+tv$. By \eqref{e:6.34} there is $\sigma>0$ with $\norm{\nabla u(\cdot+y)-\nabla u}_p\le C|y|^\sigma$. We take $\sigma=\frac1p$ for $p\ge2$. For $p<2$, we take $\sigma=\frac12$, by H\"older's inequality and $|\xi-\zeta|^p\le C|V(\xi)-V(\zeta)|^p(|\xi|+|\zeta|)^{p(2-p)/2}$. The same holds for $u_t$, uniformly in $|t|\le T$. Let us fix $r\in(0,1)$, $\theta\in\sph$, let $\zeta_\tau=\partial_\theta u_t(x+\tau\theta)$, and let $m$ be the mean of $\zeta_\tau$ over $0<\tau<r$. Since $\delta_{r\theta}u_t/r=m$ and $J(m)$ does not depend on $\tau$,
\begin{equation}
 \frac d{dt}F_{u_t}(r)=p\int_{\sph}\int_{\R^N}\frac1r\int_0^r\bigl(J(\zeta_\tau)-J(m)\bigr)\partial_\theta v(x+\tau\theta)\,d\tau\,dx\,d\theta .\label{e:6.41}
\end{equation}
Now $|J(\zeta)-J(m)|\le C(|\zeta|+|m|)^{p-2}|\zeta-m|$ for $p\ge2$ and $|J(\zeta)-J(m)|\le C|\zeta-m|^{p-1}$ for $p<2$. H\"older's inequality on a bounded set containing the relevant $x$ gives $|\frac d{dt}F_{u_t}(r)|\le C_Tr^{\sigma'}$ with $\sigma'=\sigma\min(1,p-1)>0$. As $\int_0^1F_u\frac{dr}r<\infty$, also $\int_0^1F_{u_t}\frac{dr}r<\infty$, so $u_t\in X_{1,p}(\Omega)$. By dominated convergence $t\mapsto\int_0^1F_{u_t}\frac{dr}r$ is $C^1$. The gradient and far-field terms of \eqref{e:6.9} are $C^1$ on $W^{1,p}$. The function $t\mapsto Q_{1,p}(u_t)-\Lambda_{1,p}\norm{u_t}_p^p$ is nonnegative and vanishes at $t=0$, so its derivative there is zero. Dividing by $p$ gives \eqref{e:6.35}; the absolute convergence for $|z|<1$ is the bound on \eqref{e:6.41}, understood after integration in $\theta$ and $x$ for each $r$, and it holds for each $\theta$ separately by the same estimate.
\end{proof}

\begin{proof}[Proof of Corollary \ref{v:6.11}]
For a normalized first minimizer $u$, $F_u(r)\le C\Theta_u(r)\le Cr$ on $(0,1)$, by Lemma \ref{v:incr}(ii) and Theorem \ref{v:6.9}. With $\beta=p(1-s)$ and $k_s(r)=\frac{C_{N,s,p}}2(B_{N,s,p}-p\ln r)r^{\beta-1}$ we have
\[
 Q_{s,p}(u)=A(u)\int_0^1k_s\,dr-\int_0^1k_sF_u\,dr+\int_1^\infty k_sD_u\,dr,\qquad
 \int_0^1k_s\,dr=\frac{C_{N,s,p}}{2\beta}\Bigl(B_{N,s,p}+\frac1{1-s}\Bigr).
\]
The last quantity is smooth in $s$ up to $s=1$, and $|k_s(r)+\frac c{2r}|\le C(1-s)\frac{1+|\ln r|}r$ for $r\le1$. For $r\ge1$ the same difference is at most $C(1-s)(1+\ln r)^2r^{\beta-1}$, while $D_u(r)\le Cr^{-p}$. Hence $|Q_{s,p}(u)-Q_{1,p}(u)|\le C(1-s)$, and $\lambda^{s+\log}_{1,p}\le Q_{s,p}(u)$.
\end{proof}

\noindent\textbf{Higher levels.} We prove that $\Lambda_{k,p}(\Omega)$ is a weak eigenvalue for every $k$ in Theorem~\ref{v:allrate}, which does not use the next statement. The next statement gives a sufficient condition for the eigenfunctions of order $s<1$ themselves to converge strongly in $W^{1,p}$.

\begin{proposition}[A sufficient condition for strong convergence]\label{o:6.12}\label{v:6.12}
Let $p>1$, $k\ge1$, $s_n\uparrow1$, and let $u_n$ be weak eigenfunctions for $\lambda^{s_n+\log}_{k,p}(\Omega)$ with $\norm{u_n}_p=1$. Suppose that $u_n\in W^{1,p}(\R^N)$ and that
\begin{equation}
 \sup_n\norm{\nabla u_n(\cdot+y)-\nabla u_n}_p\le\omega(|y|),\qquad \int_0^1\omega(r)^{\min(1,p-1)}\frac{dr}r<\infty,\label{e:6.42}
\end{equation}
with $\omega$ nondecreasing. Then a subsequence converges strongly in $W^{1,p}_0(\Omega)$ to a function $u$ with $\norm u_p=1$ satisfying \eqref{e:6.35} with $\Lambda_{k,p}(\Omega)$ in place of $\Lambda_{1,p}(\Omega)$. In particular $\Lambda_{k,p}(\Omega)$ is a weak eigenvalue.
\end{proposition}
\begin{proof}
Testing the equation with $u_n$ gives $Q_{s_n,p}(u_n)=\lambda^{s_n+\log}_{k,p}$, which is bounded. By Theorem~\ref{o:6.3}(ii), $u_n\to u$ in $L^p$ along a subsequence. The difference quotients at a fixed small scale $h$ satisfy $\norm{\delta_{h\theta}u_n/h-\partial_\theta u_n}_p\le\omega(h)$, so $\nabla u_n$ is Cauchy in $L^p$. In the weak equation for $u_n$, we write the pairing over $|z|<1$ as $\int_0^1k_s(r)\,dr$ times the gradient pairing, minus $\int_0^1k_s(r)\mathcal F_n(r)\,dr$, where $\mathcal F_n$ is $1/p$ times the right side of \eqref{e:6.41} at $t=0$ with $u$ replaced by $u_n$. As in the previous proof $|\mathcal F_n(r)|\le C\omega(r)^{\min(1,p-1)}$. Also $|k_s(r)|\le C/r$ on $(0,1)$ uniformly in $s$ near $1$, and $k_s(r)\to-\frac c{2r}$. Dominated convergence, and the same argument for $|z|\ge1$, give \eqref{e:6.35}. The eigenvalues converge by Theorem~\ref{o:6.3}(iii).
\end{proof}

\begin{remark}\label{o:6.13}\label{v:6.13}
The proof of Theorem \ref{v:6.9} compares energies and therefore uses minimality. For a higher critical point we would test the equation with $u-w$ instead. At each scale $r<\eta$ this produces, besides nonnegative terms, the quantity $\int(\overline{J(\zeta)}-J(m))(m-m_w)$, where bars denote means over a segment and $m,m_w$ are the mean slopes of $u$ and $w$. Where $|\zeta_\tau|$ is much smaller than $|m_w|$ this is not controlled by the energy. It is the mechanism of Proposition~\ref{o:6.6}: oscillations of small slope are cheap at $u$ but expensive after a variation of larger slope. For $p=2$ the quantity vanishes, because $J$ is linear. In Section~\ref{sec:allrate} we treat $k\ge2$ by working with approximating functionals of class $C^1$. For their critical points this quantity is controlled by the regularity at the finer scale $r$, and the estimates at all scales are closed together.
\end{remark}

\begin{remark}[Sign of the ground state]\label{v:sign}
For $u\in X_{1,p}(\Omega)$ the gradient energies of $u$ and $|u|$ agree, and \eqref{e:6.9} gives
\[
 Q_{1,p}(|u|)-Q_{1,p}(u)=\frac c2\iint_{\R^{2N}}\frac{|u(x)-u(y)|^p-\bigl||u(x)|-|u(y)|\bigr|^p}{|x-y|^{N+p}}\,dx\,dy\in[0,\infty],
\]
with a strictly positive value if $u$ changes sign. So at the endpoint the replacement of $u$ by $|u|$ never lowers the energy, on any domain. For $s<1$ and $\operatorname{diam}\Omega\le R_{s,p}$ the inequality goes the other way, but $R_{s,p}\to0$ as $s\uparrow1$. Thus the usual proof that ground states have one sign is not available here, and neither are uniqueness proofs that start from positivity.
\end{remark}

\subsection{\texorpdfstring{The first-order law as $s\uparrow1$ for every $p>1$}{The first-order law as s tends to 1 for every p}}\label{sec:rateall}
Now, we determine the first-order term of $\lambda^{s+\log}_{1,p}(\Omega)$ at $s=1$. For $u\in X_{1,p}(\Omega)$ with $\int_0^1(1+|\ln r|)F_u(r)\frac{dr}r<\infty$, we set
\begin{equation}
 S(u)=b_{N,p}E_p(u)+c\int_0^1(a-p\ln r)F_u(r)\frac{dr}r-c\int_1^\infty(a-p\ln r)D_u(r)\frac{dr}r,\label{e:S}
\end{equation}
where $b_{N,p}=a^2+\frac{p^2}4\psi'\bigl(\frac{N+p}2\bigr)-1-\frac{\pi^2}6$. By Theorem \ref{v:6.9} and Lemma \ref{v:incr}(ii), $S$ is defined on the set $\mathcal M_{1,p}$ of normalized endpoint first minimizers.

\begin{theorem}[First-order law]\label{v:rate}
Let $p>1$ and let $\Omega$ be a bounded Lipschitz domain. Then $S$ attains its maximum on $\mathcal M_{1,p}$ and
\begin{equation}
 \lim_{s\uparrow1}\frac{\Lambda_{1,p}(\Omega)-\lambda^{s+\log}_{1,p}(\Omega)}{1-s}=\max_{u\in\mathcal M_{1,p}}S(u).\label{e:ratelaw}
\end{equation}
In particular $|\Lambda_{1,p}(\Omega)-\lambda^{s+\log}_{1,p}(\Omega)|\le C(1-s)$ for $s$ near $1$. If $s_n\uparrow1$, $u_n$ are normalized first eigenfunctions of order $s_n$, and $u_n\to u$ in $L^p(\Omega)$, then $u\in\mathcal M_{1,p}$ and $S(u)=\max_{\mathcal M_{1,p}}S$. For $p=2$, $S(u)=\int|\xi|^2\ln^2|\xi|^2\,|\hat u|^2d\xi$.
\end{theorem}

The bound for $\lambda^{s+\log}_{1,p}$ from above uses an endpoint minimizer as a competitor. For the reverse inequality, we need a competitor for $Q_{1,p}$ made from the minimizer $u_s$ of $Q_{s,p}$, hence a regularity estimate for $u_s$ that is uniform in $s$. {\color{revisiongreen}The available energy bound for $u_s$ does not provide an $L^p$ gradient, so we work with a mollification.} The kernel of $Q_{s,p}$ changes sign near the scale
\[
 R=e^{-1/(p(1-s))},
\]
and we prove the estimate for scales larger than $R$, for a mollification of $u_s$ at a scale slightly smaller than $R$. This suffices, since $R$ is smaller than every power of $1-s$.

\medskip
\noindent\textbf{Notation for the proof.} We put $t=1-s$, $\beta=pt$, $h=t^3R$ and $u=u_s$, a minimizer of $Q_{s,p}$ with $\norm u_p=1$. Constants $C,c_1,c_2$ do not depend on $s$ and $\eta$. Let $k_s(r)=\frac{C_{N,s,p}}2(B_{N,s,p}-p\ln r)r^{\beta-1}$, so that $Q_{s,p}(v)=\int_0^\infty k_sD_v\,dr$ for $v\in X_{s,p}(\Omega)$, and
\[
 W(r)=\sum_{i\ge0}\kappa_i(r),\qquad\kappa_i(r)=2^{-i}r\,k_s(2^{-i}r).
\]
As $rk_s(r)=\frac12\partial_s(C_{N,s,p}r^{\beta})$, summation of the geometric series gives
\[
 W(r)=r^\beta\Bigl(\mu_s+p\nu_s\ln\frac1r\Bigr),\qquad\nu_s=\frac{C_{N,s,p}}{2(1-2^{-\beta})}\to\frac c{2p\ln2},\qquad\mu_s=\partial_s\nu_s\ \text{bounded}.
\]

\begin{lemma}\label{v:W}
For $s$ close to $1$ and small $\eta_0>0$:
\textup{(i)} $|k_s(r)|\le C/r$ for $R/2\le r\le1$, and $|k_s(r)|\le C(1+\ln r)r^{\beta-1}$ for $r\ge1$; moreover $k_s>0$ on $(0,R)$.
\textup{(ii)} $c_2\ln\frac1r\le W(r)\le C\ln\frac1r$ for $R/2\le r\le\eta_0$.
\textup{(iii)} $W(\rho)\ge W(r)-1$ whenever $t^7R\le\rho\le r\le\eta_0$ and $r\ge R/2$.
\end{lemma}
\begin{proof}
We have $C_{N,s,p}\le Ct$ and $B_{N,s,p}=-\frac1t+O(1)$, and $p\ln\frac1r\le\frac1t+C$ for $r\ge R/2$. This gives the bounds in (i). More precisely $B_{N,s,p}+\frac1t\to a$, and $a>0$: as $\psi$ is increasing and $\psi(1)=-\gamma_E>-0.58$, $a\ge1+2\ln2-0.58\,(1+\frac p2)>0$ for $p\le2$, while for $p>2$ also $\psi(\frac{N+p}2)>0$. So for $s$ near $1$ and $r\le R$ we have $B_{N,s,p}-p\ln r\ge B_{N,s,p}+\frac1t>0$. In the variable $y=\beta\ln\frac1r$ we have $W=e^{-y}(\mu_s+\nu_sy/t)$, and $y\le1+C\beta$ for $r\ge R/2$, which gives (ii). As a function of $y$, $W$ increases up to $y_0=1-t\mu_s/\nu_s$ and decreases afterwards, and $|d^2W/dy^2|\le C/t$ for $0\le y\le2$. Let $y_r\le y_\rho$ belong to $r$ and $\rho$. If $y_\rho\le y_0$, then $W(\rho)\ge W(r)$. Otherwise $0\le y_\rho-y_0\le Ct\ln\frac1t$ and $W(r)-W(\rho)\le W|_{y_0}-W|_{y_\rho}\le\frac Ct(t\ln\frac1t)^2\le1$ for small $t$.
\end{proof}

\begin{proof}[Proof of Theorem \ref{v:rate}]
\begin{rev}
\emph{Step 1 (bounds at scales above $h$).} The numbers $\lambda^{s+\log}_{1,p}(\Omega)$ are bounded for $s$ near $1$. By \eqref{e:6.21}, \eqref{e:6.20} and \eqref{e:6.18}, $\int_{1/2}^1\sum_{j\ge J}2^{-j\beta}\delta_j(u,\rho)d\rho\le C$. If $2^{-j}\ge h/8$, then $2^{-j\beta}\ge(h/8)^\beta\ge c_1$. Telescoping $D_j=D_0+\sum_{i=1}^j\delta_i$, with the finitely many
initial terms bounded by $\norm u_p^p$, gives
$\int_{1/2}^1D_u(2^{-j}\rho)\,d\rho\le C$ on these scales.
In polar coordinates this bounds
$\int_{2^{-j-1}<|z|<2^{-j}} G_u(z)\,dz$ by $C2^{-j(N+p)}$.
If $h\le r\le1/8$, the annulus $r\le|z|\le5r$ is covered by a bounded
number of these shells, all with upper radii comparable to $r$.
Averaging as in (M1) in Section~\ref{sec:tools} gives
$G_u(y)\le Cr^p$ for $|y|\le r$. For $1/8<r\le1$, we use $\norm u_p=1$.
Thus
\begin{equation}
 \norm{u(\cdot+y)-u}_p\le C\,r\qquad(|y|\le r,\ h\le r\le1).\label{e:r1}
\end{equation}
\end{rev}
Let $\phi$ be a radial mollifier, supported in $B_1$ and positive on $B_{1/2}$, and $b=\phi_h*u$. By \eqref{e:r1}, $\norm{b-u}_p\le Ch$, $\norm{\nabla b}_p\le C$ and $\norm{D^2b}_p\le C/h$. Hence, as in the proof of \eqref{eq:deficit},
\begin{equation}
 D_b\le D_u,\qquad 0\le F_b(r)\le C\frac rh\ (r\le h),\qquad D_u(r)-D_b(r)\le C\frac hr\ (h\le r\le1).\label{e:r2}
\end{equation}
The first bound is Jensen's inequality. For the last one, let $f=\delta_{r\theta}u/r$. By \eqref{e:r1}, $\norm f_p\le C$ and $\norm{f-\phi_h*f}_p\le\sup_{|y|\le h}\frac2r\norm{u(\cdot+y)-u}_p\le Ch/r$.

\begin{rev}
\emph{Step 2 (comparison).} For $R\le\eta\le\eta_0$ let $\Phi_\eta=\mathrm{id}+\frac{4\eta}\kappa X$ with $X,\kappa$ from (M2) in Section \ref{sec:tools}, $b_\eta=b\circ\Phi_\eta^{-1}$ and $w_\eta=\phi_\eta*b_\eta$. The support of $b$ lies within distance $h$ of $\overline\Omega$.
By (M2), $\Phi_\eta(\overline\Omega)$ has distance at least $4\eta$
from the complement of $\Omega$. For small $\eta_0$ the Lipschitz constant
of $\Phi_\eta$ is at most $2$. The pushed support therefore has distance
at least $4\eta-2h\ge2\eta$ from that complement. Mollification at radius
$\eta$ yields $w_\eta\in C_c^\infty(\Omega)$. We claim that
\begin{equation}
 Q_{s,p}(w_\eta)-Q_{s,p}(u)\le-c_2\ln\tfrac1\eta\,\Theta_b(\eta)+C\Theta_b(\eta)+C\int_\eta^1\Bigl(\frac\eta r\Bigr)^q\Theta_b(r)\frac{dr}r+C(\eta+t^3)\ln\tfrac1\eta .\label{e:r3}
\end{equation}
\end{rev}
As $\norm{\nabla b}_p\le C$, the estimates of Steps 1, 2 and 4 in the proof of Theorem \ref{v:6.9} hold with $b,b_\eta$ in place of $u,\tilde u$ and with constants independent of $s$: $\norm{w_\eta-u}_p\le C\eta$; $\Theta_{b_\eta}(r)\le C\Theta_b(r)+C\eta$ and $\Theta_b(r)\le C\Theta_{b_\eta}(r)+C\eta$ for $\eta\le r\le1$; $|D_{b_\eta}(r)-D_b(r)|\le C\eta$; and
\begin{equation}
 A(b)-A(w_\eta)\ge c_1\Theta_b(\eta)-C\eta .\label{e:r4}
\end{equation}
We write
\[
 Q_{s,p}(w_\eta)-Q_{s,p}(u)=-\int_0^\eta k_sF_{w_\eta}dr-\int_0^\eta k_s\,e\,dr+\int_\eta^\infty k_s(D_{w_\eta}-D_u)\,dr,\qquad e=D_u-A(w_\eta).
\]

\emph{First integral.} Where $k_s>0$ it contributes a nonpositive amount. Where $k_s<0$ we have $r\ge R$, so $|k_s|\le C/r$, and Lemma \ref{v:incr}(iii) bounds the contribution by $C\Theta_{b_\eta}(\eta)\le C\Theta_b(\eta)+C\eta$.

\emph{Second integral.} {\color{revisiongreen}Its negative equals
$\int_{\eta/2}^\eta\sum_{i\ge0}\kappa_i(r)e_i(r)\frac{dr}r$,
where $e_i(r)=e(2^{-i}r)$.} By \eqref{e:6.11}, or directly from $G_u(2z)\le2^pG_u(z)$, $e_i$ is nondecreasing in $i$. Summation by parts gives
\[
 \sum_{i\ge0}\kappa_ie_i=W(r)e_0+\sum_{i\ge1}W(2^{-i}r)(e_i-e_{i-1}) .
\]
{\color{revisiongreen}The boundary terms $W(2^{-n-1}r)e_n$ tend to zero for almost every $r$.
If $(e_n)$ is bounded this follows from $W(2^{-n-1}r)\to0$.
Otherwise $e_n$ is eventually positive by monotonicity. Also $\kappa_i>0$
for large $i$, so
$0\le W(2^{-n-1}r)e_n\le\sum_{i>n}\kappa_ie_i\to0$.
The required absolute convergence follows from the finite energy of $u$
and $\int_0^\eta|k_s(r)|\,dr<\infty$ for fixed $s<1$.} We choose $i_*$ such that $\rho=2^{-i_*}r\in[t^6R/4,t^6R]$. By Lemma \ref{v:W}(iii), $W(2^{-i}r)\ge W(r)-1$ for $i\le i_*$, while $W>0$ on $(0,\rho)$. For small $\eta_0$ we have $W(r)>1$, so
\[
 \sum_{i\ge0}\kappa_ie_i\ge W(r)e(r)+(W(r)-1)(e(\rho)-e(r))=(W(r)-1)e(\rho)+e(r).
\]
By \eqref{e:r2} with $\rho\le t^3h$, $e(\rho)\ge D_b(\rho)-A(w_\eta)\ge A(b)-A(w_\eta)-Ct^3$. By Lemma \ref{v:incr}(ii), $e(r)\ge D_b(r)-A(w_\eta)\ge A(b)-A(w_\eta)-C\Theta_b(\eta)$. With \eqref{e:r4} and Lemma \ref{v:W}(ii),
\[
 \sum_{i\ge0}\kappa_ie_i\ge W(r)\bigl(A(b)-A(w_\eta)\bigr)-C\Theta_b(\eta)-Ct^3W(r)\ge c_2c_1\ln\tfrac1\eta\,\Theta_b(\eta)-C\Theta_b(\eta)-C(\eta+t^3)\ln\tfrac1\eta .
\]

\emph{Third integral.} On $(\eta,1)$, we write $D_{w_\eta}-D_u=(D_{w_\eta}-D_{b_\eta})+(D_{b_\eta}-D_b)+(D_b-D_u)$. The first and the last difference are nonpositive, the middle one is at most $C\eta$ in absolute value, and $|k_s|\le C/r$. As in Step 4 of the proof of Theorem \ref{v:6.9}, (V1) and Lemma \ref{v:incr}(ii) give $D_{b_\eta}(r)-D_{w_\eta}(r)\le C(\eta/r)^q\Theta_{b_\eta}(r)$. By \eqref{e:r2}, $\int_\eta^1(D_u-D_b)\frac{dr}r\le C\frac h\eta\le Ct^3$. For $r\ge1$, $|D_{w_\eta}(r)-D_u(r)|\le Cr^{-p}\norm{w_\eta-u}_p\le C\eta r^{-p}$. These bounds give the remaining terms, and we obtain \eqref{e:r3} (with a new $c_2$).

\emph{Step 3 (uniform regularity).} Since $u$ is a minimizer, $Q_{s,p}(w_\eta)-Q_{s,p}(u)\ge\lambda^{s+\log}_{1,p}(\norm{w_\eta}_p^p-1)\ge-C\eta$. By \eqref{e:r3}, for $R\le\eta\le\eta_0$ and small $\eta_0$,
\[
 \Theta_b(\eta)\le\frac C{\ln(1/\eta)}\int_\eta^1\Bigl(\frac\eta r\Bigr)^q\Theta_b(r)\frac{dr}r+C(\eta+t^3).
\]
Let $S_*=\sup_{R\le r\le1}\Theta_b(r)/(r+t^3)$, which is finite. The integral is at most $S_*\bigl(\frac\eta{q-1}+\frac{t^3}q\bigr)$. {\color{revisiongreen}For $r\ge\eta_0$ the quotient defining $S_*$ is bounded by
$4E_p(b)/\eta_0$, uniformly in $s$ by Step 1. On $[R,\eta_0]$, the integral
estimate gives a contribution at most $S_*/2$ after decreasing $\eta_0$.
Consequently $S_*\le\frac12S_*+C$.} Hence
\begin{equation}
 \Theta_b(r)\le C(r+t^3)\qquad(R\le r\le1).\label{e:r5}
\end{equation}

\emph{Step 4 (competitor for the endpoint).} Let $v_s=w_\eta$ with $\eta=R$. Then $\norm{v_s-u_s}_p\le CR$. As $\ln\frac1R=\frac1\beta$ and $R\le Ct^3$, \eqref{e:r3} and \eqref{e:r5} give
\begin{equation}
 Q_{s,p}(v_s)\le\lambda^{s+\log}_{1,p}(\Omega)+Ct^2 .\label{e:r6}
\end{equation}
By Lemma \ref{v:incr} and \eqref{e:r5}, we have
\begin{equation}
 F_{v_s}(r)+\Theta_{v_s}(r)\le C(r+t^3)\ \ (R\le r\le1),\qquad F_{v_s}(r)+\Theta_{v_s}(r)\le C(r/R)^qt^3\ \ (r\le R).\label{e:r7}
\end{equation}
Therefore, we get
\begin{equation}
 \int_0^1(1+|\ln r|)^2F_{v_s}(r)\frac{dr}r\le C.\label{e:r8}
\end{equation}
\begin{rev}
Indeed, the term $Cr$ from \eqref{e:r7} is integrable against
$(1+|\ln r|)^2\,dr/r$, and
$t^3\int_R^1(1+|\ln r|)^2\frac{dr}r\le Ct^3\beta^{-3}\le C$.
For $r\le R$, the substitution $r=Rz$ gives a bound
$Ct^3(1+\beta^{-2})$ because $q>0$.
\end{rev}
\emph{Step 5 (expansion of the energy).} Let $v\in X_{1,p}(\Omega)$ satisfy $\norm v_p\le2$, $E_p(v)\le C_0$ and $\int_0^1(1+|\ln r|)^2F_v\frac{dr}r\le C_0$. Then
\begin{equation}
 Q_{s,p}(v)=Q_{1,p}(v)-t\,S(v)+O(t^2),\label{e:r9}
\end{equation}
with a remainder that depends only on $C_0$, $N$ and $p$. Indeed
\[
 Q_{s,p}(v)=\frac12\partial_s\Bigl(\frac{C_{N,s,p}}\beta\Bigr)A(v)-\int_0^1k_sF_v\,dr+\int_1^\infty k_sD_v\,dr ,
\]
as in the proof of Corollary \ref{v:6.11}. From \eqref{e:6.4}, $C_{N,1-t,p}/(ct)=\exp\bigl(-at+\frac12a_2t^2+O(t^3)\bigr)$ with $a_2=-1+\frac{p^2}4\psi'(\frac{N+p}2)-\psi'(1)$, and $\psi'(1)=\frac{\pi^2}6$. So $\frac12\partial_s(C_{N,s,p}/\beta)=\frac c{2p}(a-b_{N,p}t+O(t^2))$ and $b_{N,p}=a^2+a_2$. Since $\frac c{2p}A(v)=E_p(v)$, this gives the terms with $E_p(v)$. Since $rk_s(r)=\frac12\partial_s(C_{N,s,p}r^\beta)$, Taylor's formula gives
\[
 rk_s(r)=-\frac c2+t\,c\,(a-p\ln r)+O\bigl(t^2(1+|\ln r|)^2\bigr)\max(1,r^{2\beta}).
\]
\begin{rev}
For $0<r<1$ the error is integrable against $F_v(r)\,dr/r$ by
the assumed logarithmic moment bound. For $r\ge1$, we use
$D_v(r)\le Cr^{-p}$ and take $s$ close enough to one that $2\beta\le p/2$.
Then the error is bounded by $Ct^2$ after integration against $D_v(r)\,dr/r$,
uniformly on the stated class. This proves \eqref{e:r9}.
\end{rev}
\emph{Step 6 (conclusion).} For $u\in\mathcal M_{1,p}$, \eqref{e:r9} applies by Theorem \ref{v:6.9}, and $\lambda^{s+\log}_{1,p}\le Q_{s,p}(u)=\Lambda_{1,p}-tS(u)+O(t^2)$. Hence
\begin{equation}
 \liminf_{s\uparrow1}\frac{\Lambda_{1,p}-\lambda^{s+\log}_{1,p}}{1-s}\ge\sup_{\mathcal M_{1,p}}S .\label{e:r10}
\end{equation}
\begin{rev}
For the reverse inequality, we choose $s_n\uparrow1$ along which the
quotient in \eqref{e:ratelaw} tends to its upper limit, possibly $+\infty$.
By \eqref{e:r7} and the inequalities between $V$ and the gradient used in the proof of Theorem \ref{v:6.10}, $\norm{\nabla v_{s_n}(\cdot+y)-\nabla v_{s_n}}_p\to0$ as $y\to0$, uniformly in $n$: for $|y|\le1$, \eqref{e:r7} bounds $\Theta_{v_{s_n}}(|y|)$ by $C(|y|+t_n^3)$ with $t_n=1-s_n\to0$, and each single $v_{s_n}$ is smooth with compact support. The sequence has bounded gradients by Step 2 and fixed bounded
support. The translation criterion therefore gives, after extraction,
$v_{s_n}\to u$ in $W^{1,p}(\R^N)$, with $\norm u_p=1$. By \eqref{e:r9} and \eqref{e:r6}, we have
\begin{align*}
 \Lambda_{1,p}\norm{v_{s_n}}_p^p\le Q_{1,p}(v_{s_n})&=Q_{s_n,p}(v_{s_n})+(1-s_n)S(v_{s_n})+O((1-s_n)^2)\\
 &\le\lambda^{s_n+\log}_{1,p}+(1-s_n)S(v_{s_n})+O((1-s_n)^2).
\end{align*}
The numbers $S(v_{s_n})$ are bounded, so lower semicontinuity gives $Q_{1,p}(u)\le\Lambda_{1,p}$, that is, $u\in\mathcal M_{1,p}$. Moreover $S(v_{s_n})\to S(u)$. Strong $W^{1,p}$ convergence gives
convergence of $E_p$, $F_v(r)$ and $D_v(r)$ at each fixed $r>0$.
For the small-scale integral in \eqref{e:S}, let $0<\varepsilon<1$
and take $n$ large enough that $R<\varepsilon$. By \eqref{e:r7},
the contribution on $(0,R)$ is at most $Ct^3(1+\beta^{-1})$,
while on $(R,\varepsilon)$ it is at most
$C\varepsilon(1+|\ln\varepsilon|)+Ct^3(1+\beta^{-2})$.
Taking the upper limit in $n$ and then letting $\varepsilon\downarrow0$
controls the singular integral. The remaining integrals converge by
dominated convergence, using $D_{v_{s_n}}(r)\le Cr^{-p}$ for $r\ge1$. As $\norm{v_{s_n}}_p^p=1+O(R)$,
\[
 \limsup_n\frac{\Lambda_{1,p}-\lambda^{s_n+\log}_{1,p}}{1-s_n}\le S(u)\le\sup_{\mathcal M_{1,p}}S .
\]
This upper bound is finite and, together with \eqref{e:r10}, proves
\eqref{e:ratelaw} and $S(u)=\sup_{\mathcal M_{1,p}}S$.
For any sequence of first eigenfunctions converging in $L^p$, its
competitors have the same $L^p$ limit because $\norm{v_s-u_s}_p\to0$.
The preceding compactness and comparison argument along that sequence
give $S(u)\ge\max_{\mathcal M_{1,p}}S$, since the quotient now has a limit.
This gives the asserted selection of limit points. For $p=2$ and $u\in\mathcal M_{1,2}$, \eqref{e:r9} identifies $S(u)$ with $\lim_{s\uparrow1}\int\frac{m_1-m_s}{1-s}(|\xi|^2)|\hat u|^2d\xi$, where $m_s(r)=r^s\ln r$, and this limit is $\int|\xi|^2\ln^2|\xi|^2|\hat u|^2d\xi$ by monotone convergence on $|\xi|\ge1$ and dominated convergence on $|\xi|<1$.
\end{rev}
\end{proof}

\textcolor{olive}{\begin{remark}
		(a) If $\mathcal M_{1,p}$ has more than two elements, \eqref{e:ratelaw} selects among them: only the minimizers with the largest $S$ are limits of first eigenfunctions as $s\uparrow1$. (b) For $p=2$ the maximum in \eqref{e:ratelaw} is the largest eigenvalue of the form in Theorem \ref{v:9.15}(iii) on the first eigenspace. (c) For $p\ne2$ we do not know the sign of the right side of \eqref{e:ratelaw}. \textcolor{magenta}{Our numerical results suggest that $S$ may take
			negative values on test functions. Indeed, we obtain $S(u)\approx-0.0225$ for $u(x)=e^{-x^2/2}$ on the line with $p=\frac32$; see Subsection~\ref{sec:numS}.} So for $p\ne2$ we have no analogue of the monotonicity in $s$ of Theorem \ref{v:1.11}(i) {\color{newgreen}up to $s=1$. For $p$ near $2$ and $s$ in compact intervals see Corollary~\ref{fo:c-mono}}.
\end{remark}}

\subsection{Endpoint eigenvalues in symmetry classes}\label{sec:sym}
 Now, we extend the preceding analysis to endpoint minimizers in symmetry classes. The proof of Theorem~\ref{v:6.9} relies on minimality only through comparison with $\phi_\eta*(u\circ\Phi^{-1})$. By suitably choosing these competitors within the prescribed symmetry class, we can extend the argument to this constrained setting.

Let $\mathcal G$ be a finite subgroup of the orthogonal group $O(N)$ with $g(\Omega)=\Omega$ for $g\in\mathcal G$, and let $\chi:\mathcal G\to\{1,-1\}$ be a homomorphism. We set
\[
 X_\chi=\{u\in X_{1,p}(\Omega):\ u\circ g=\chi(g)u\ \text{for all }g\in\mathcal G\},\qquad
 \Lambda_\chi=\inf\{Q_{1,p}(u):u\in X_\chi,\ \norm u_p=1\}.
\]

\begin{theorem}\label{v:sym}
Let $p>1$ and $X_\chi\ne\{0\}$. Then $\Lambda_\chi$ is attained. Every normalized minimizer $u$ satisfies \eqref{e:6.34} and solves \eqref{e:6.35} with $\Lambda_\chi$ in place of $\Lambda_{1,p}(\Omega)$, for every $v\in C_c^\infty(\Omega)$. In particular $\Lambda_\chi$ is a weak eigenvalue of the endpoint problem.
\end{theorem}
\begin{proof}
The class is closed in $L^p(\Omega)$, so Theorem \ref{o:6.3} gives a minimizer. {\color{newgreen}Let $X$ be the field \eqref{e:fieldX}, and replace it by
\[
 |\mathcal G|^{-1}\sum_{g\in\mathcal G}g^{-1}X(g\,\cdot)=\sum_{g\in\mathcal G}\sum_{i=1}^m\frac{\psi_i(g\,\cdot)}{|\mathcal G|}\,g^{-1}e_i .
\]
Since $g(\Omega)=\Omega$, the sets $g^{-1}U_i$ with the axes $g^{-1}e_i$ are again Lipschitz charts of $\Omega$ with the same constant $L$. The functions $\psi_i(g\,\cdot)/|\mathcal G|$ are supported in them, and their sum is at most $1$ and equals $1$ near $\partial\Omega$. So the new field has the form \eqref{e:fieldX}, and the proof of (M2) applies to it. Hence we may assume $X(gx)=gX(x)$ for $g\in\mathcal G$.} Then $\Phi$ commutes with $\mathcal G$. As $\phi$ is radial, the competitor $w=\phi_\eta*(u\circ\Phi^{-1})$ belongs to $X_\chi$, and $Q_{1,p}(w)\ge\Lambda_\chi\norm w_p^p$. The proof of Theorem \ref{v:6.9} applies without other changes.

As in the proof of Theorem \ref{v:6.10}, \eqref{e:6.34} implies that $t\mapsto Q_{1,p}(u+tv)$ is $C^1$ for every $v\in C_c^\infty(\Omega)$. Let $\mathcal B(u,v)$ be the left side of \eqref{e:6.35} minus $\Lambda_\chi\int_\Omega|u|^{p-2}uv$. {\color{revisiongreen}If $v\in C_c^\infty(\Omega)\cap X_\chi$, the admissible path $u+tv$ gives $\mathcal B(u,v)=0$ by minimality and homogeneity.} For general $v$ let $\bar v=|\mathcal G|^{-1}\sum_g\chi(g)\,v\circ g\in C_c^\infty(\Omega)\cap X_\chi$. Since $\mathcal B(u\circ g,v\circ g)=\mathcal B(u,v)$, $u\circ g=\chi(g)u$, and $\mathcal B$ is odd in $u$ and linear in $v$, we have $\mathcal B(u,v\circ g)=\chi(g)\mathcal B(u,v)$. Hence $\mathcal B(u,v)=\mathcal B(u,\bar v)=0$.
\end{proof}

\begin{corollary}\label{v:symc}
Let $p>1$, $N\ge2$, and let $\Omega$ be invariant under all rotations of the $(x_1,x_2)$-plane, for example a ball, a spherical shell or a cylinder over a disk. Then the endpoint problem has a sequence of weak eigenvalues that tends to $\infty$. If instead $\Omega$, $N\ge1$, is only symmetric under $x_1\mapsto-x_1$, the lowest value of $Q_{1,p}$ among the normalized functions that are odd in $x_1$ is a weak eigenvalue.
\end{corollary}
\begin{proof}
The orbits of these rotations are circles, so $\Omega$ is also invariant under the reflections of the plane. Let $\mathcal G_m$ be generated by the rotation by $2\pi/m$ and the reflection $\varrho:x_2\mapsto-x_2$, and let $\chi_m$ be $1$ on rotations and $-1$ on reflections. In polar coordinates $(\rho,\vartheta)$ of the plane, $\zeta(\rho,x_3,\dots,x_N)\sin(m\vartheta)$ belongs to $X_{\chi_m}$ for suitable $\zeta\ne0$ supported away from $\rho=0$. So Theorem \ref{v:sym} applies and gives weak eigenvalues $\Lambda_{\chi_m}$. If they did not tend to $\infty$, there would be $m_j\to\infty$ and normalized minimizers $u_j\in X_{\chi_{m_j}}$ with bounded energies. By Theorem \ref{o:6.3}(ii), $u_j\to u$ in $L^p$ along a subsequence, and $\norm u_p=1$. Every rotation of the plane is a limit of rotations by multiples of $2\pi/m_j$, so $u$ is invariant under all rotations of the plane. Such a function is invariant under $\varrho$, while $u\circ\varrho=-u$. Hence $u=0$, a contradiction. The last statement is Theorem \ref{v:sym} for $\mathcal G=\{1,g\}$, where $g$ is the reflection $x_1\mapsto-x_1$ and $\chi(g)=-1$.
\end{proof}
\end{vadd}

\begin{vadd}
\subsection{\texorpdfstring{The rate $O(1-s)$ and the weak equation for every level}{The rate O(1-s) and the weak equation for every level}}\label{sec:allrate}
Next, we extend the order $1-s$ from the first level to every level and show that every $\Lambda_{k,p}(\Omega)$ is a weak eigenvalue.

\begin{theorem}[Every level, every $p>1$]\label{v:allrate}
Let $p>1$, $k\ge1$ and let $\Omega$ be a bounded Lipschitz domain.
\begin{enumerate}
\item[(i)] There are $C$ and $s_0<1$, depending only on $N,p,\Omega,k$, such that
\begin{equation}
 |\lambda^{s+\log}_{k,p}(\Omega)-\Lambda_{k,p}(\Omega)|\le C(1-s),\qquad s_0\le s<1.\label{e:allrate}
\end{equation}
\item[(ii)] The order $1-s$ cannot be improved in general: there is $T_0>0$ such that for each $T\in(0,T_0]$ there is $c>0$ with $\Lambda_{k,p}(T\Omega)-\lambda^{s+\log}_{k,p}(T\Omega)\ge c(1-s)$ for $s$ close to $1$.
\item[(iii)] There is $u\in X_{1,p}(\Omega)$ with $\norm u_p=1$ and $Q_{1,p}(u)=\Lambda_{k,p}(\Omega)$ that satisfies \eqref{e:6.34} and solves \eqref{e:6.35} with $\Lambda_{k,p}(\Omega)$ in place of $\Lambda_{1,p}(\Omega)$ for every $v\in C_c^\infty(\Omega)$. In particular $\Lambda_{k,p}(\Omega)$ is a weak eigenvalue.
\end{enumerate}
\end{theorem}

For $k\ge2$ an almost optimal genus set contains functions about which nothing is known but their energy, and smoothing them at one scale gave us only weaker rates than \eqref{e:allrate}. We avoid this as follows. We use a path of functionals of class $C^1$ on $W^{1,p}_0(\Omega)$, whose levels at the parameters $0$ and $1-s$ are compared with those of $Q_{1,p}$ and $Q_{s,p}$ (Lemma~\ref{v:twoends}). The derivative of the $k$th level along the path is controlled by the critical points at that level alone (Lemma~\ref{v:envelope}), and critical points satisfy the estimate of Theorem~\ref{v:6.9}, uniformly along the path (Lemma~\ref{v:critreg}).

\medskip
\noindent\textbf{The functionals.} Let us write $A(u)=\int_{\sph}\norm{\nabla u\cdot\theta}_p^pd\theta=\frac{2p}cE_p(u)$, and $D_u$, $F_u=A(u)-D_u$, $\Theta_u$, $q$ as in Section~\ref{sec:weakend}. For $0<\epsilon<1$ and measurable $\omega:(0,1)\to[\frac12,1]$ let
\[
 \mathcal G_{\omega,\epsilon}(u)=aE_p(u)+\frac c2\int_\epsilon^1\omega(r)F_u(r)\frac{dr}r-\frac c2\int_1^\infty D_u(r)\frac{dr}r,\qquad u\in W^{1,p}_0(\Omega).
\]
As $F_u\ge0$, $\mathcal G_{\omega,\epsilon}$ increases as $\epsilon\downarrow0$, and $\mathcal G_{1,\epsilon}\le Q_{1,p}$. We recall that $a>0$ (see proof of Lemma~\ref{v:W}). Since $\int_1^\infty D_u\frac{dr}r\le C\norm u_p^p$,
\begin{equation}
 aE_p(u)+\frac c4\int_\epsilon^1F_u(r)\frac{dr}r\le\mathcal G_{\omega,\epsilon}(u)+C\norm u_p^p .\label{e:Gcoer}
\end{equation}
Moreover, we have
\begin{equation}
 \mathcal G_{\omega,\epsilon}(u)=\Bigl(a+p\int_\epsilon^1\omega\frac{dr}r\Bigr)E_p(u)-\mathcal H(u),\qquad\mathcal H(u)=\frac c2\int_\epsilon^1\omega D_u\frac{dr}r+\frac c2\int_1^\infty D_u\frac{dr}r ,\label{e:Gsplit}
\end{equation}
and $\mathcal H$ is of class $C^1$ on $L^p(\Omega)$. So $\mathcal G_{\omega,\epsilon}$ is an even $C^1$ functional on $W^{1,p}_0(\Omega)$. Its restriction to $\mathcal S=\{u\in W^{1,p}_0(\Omega):\norm u_p=1\}$ satisfies the Palais--Smale condition: a Palais--Smale sequence is bounded by \eqref{e:Gcoer}, converges in $L^p$ along a subsequence, and then converges in $W^{1,p}_0(\Omega)$, because $\mathcal H'(u_n)$ and the multiplier term tend to zero on $u_n-u$ and $E_p'$ is of type $(S_+)$. A \emph{critical point} $u\in\mathcal S$ with value $\lambda=\mathcal G_{\omega,\epsilon}(u)$ satisfies
\begin{equation}
 \mathcal G_{\omega,\epsilon}'(u)\varphi=p\lambda\int_\Omega J(u)\varphi\,dx,\qquad\varphi\in W^{1,p}_0(\Omega).\label{e:Gcrit}
\end{equation}

\begin{lemma}[Regularity of all critical points]\label{v:critreg}
For every $M_0$ there are $C$ and $\epsilon_0>0$, depending only on $N,p,\Omega,M_0$, such that for all $\epsilon\in(0,\epsilon_0)$, all measurable $\omega:(0,1)\to[\frac12,1]$ and all critical points $u\in\mathcal S$ of $\mathcal G_{\omega,\epsilon}$ with $|\mathcal G_{\omega,\epsilon}(u)|\le M_0$,
\begin{equation}
 \Theta_u(r)\le C\,r,\qquad0<r\le1.\label{e:critreg}
\end{equation}
\end{lemma}
\begin{proof}
By \eqref{e:Gcoer}, $E_p(u)\le C$. All constants below are independent of $\epsilon$, $\omega$ and $u$.

\emph{Step 1 (test function).} For small $\eta$ let $\Phi=\mathrm{id}+\frac{2\eta}\kappa X$, $\tilde u=u\circ\Phi^{-1}$ and $w=\phi_\eta*\tilde u\in C_c^\infty(\Omega)$ be as in the proof of Theorem~\ref{v:6.9}. Steps 1, 2 and 4 of that proof do not use minimality. They give $\norm{u-w}_p\le C\eta$, \eqref{e:6.37}, and
\begin{equation}
 A(u)-A(w)\ge c_1\Theta_{\tilde u}(\eta)-C\eta,\qquad D_u(r)-D_w(r)\le C\Bigl(\frac\eta r\Bigr)^q\Theta_u(r)+C\eta\quad(\eta\le r\le1).\label{e:cr1}
\end{equation}
We use \eqref{e:Gcrit} with $\varphi=u-w$. Let us put
\[
 \Pi_A=p\int_{\sph}\int_{\R^N}J(\partial_\theta u)\,\partial_\theta(u-w)\,dx\,d\theta,\qquad
 \Pi(r)=\frac p{r^p}\int_{\sph}\int_{\R^N}J(\delta_{r\theta}u)\,\delta_{r\theta}(u-w)\,dx\,d\theta .
\]
These are the derivatives of $A$ and $D_{\,\cdot}(r)$ at $u$ in the direction $u-w$. Let $m=\max(\eta,\epsilon)$. As $aE_p=\frac{ca}{2p}A$, \eqref{e:Gcrit} reads
\begin{equation}
 \Bigl(\frac{ca}{2p}+\frac c2\int_m^1\omega\frac{dr}r\Bigr)\Pi_A=\frac c2\int_m^1\omega\,\Pi\frac{dr}r-\frac c2\int_\epsilon^m\omega\,(\Pi_A-\Pi)\frac{dr}r+\frac c2\int_1^\infty\Pi\frac{dr}r+p\lambda\int_\Omega J(u)(u-w)\,dx .\label{e:cr2}
\end{equation}
The last two terms are at most $C\norm{u-w}_p\le C\eta$ in absolute value. By convexity and \eqref{e:cr1}, $\Pi_A\ge A(u)-A(w)\ge c_1\Theta_{\tilde u}(\eta)-C\eta$.

\emph{Step 2 (scales $r\ge m$).} We claim that
\begin{equation}
 \Pi(r)\le C\Bigl(\frac\eta r\Bigr)^q\Theta_u(r)+C\eta\qquad(\eta\le r\le1).\label{e:cr3}
\end{equation}
Let $f=\delta_{r\theta}u/r$, $\tilde f=\delta_{r\theta}\tilde u/r$ and $g=\delta_{r\theta}w/r=\phi_\eta*\tilde f$. Then $\Pi(r)$ equals $D_u(r)-D_w(r)$ plus the integral of the Taylor remainder $|g|^p-|f|^p-pJ(f)(g-f)$, which is at most $C|V(g)-V(f)|^2$ pointwise. In view of \eqref{e:cr1} it remains to bound the integrals of $|V(g)-V(\tilde f)|^2$ and $|V(\tilde f)-V(f)|^2$. The first one is at most $C(\eta/r)^q\Theta_{\tilde u}(r)$ by (V1), Jensen's inequality and Lemma~\ref{v:incr}(ii), and $\Theta_{\tilde u}(r)\le C\Theta_u(r)+C\eta$. For the second one substitute $\Phi(x)$ for $x$ and compare both functions with $f(x)$. We have $\tilde f(\Phi(x))-f(x)=r^{-1}[u(x+z')-u(x+r\theta)]$ with $|z'-r\theta|\le C\eta r$, so this difference is at most $C\eta M(x)$, where $M$ is an average of $|\nabla u|$ over a segment and $\norm M_p\le C$. By (V2) $|V(\tilde f(\Phi(x)))-V(f(x))|^2\le C\eta^q(|f(x)|+M(x))^p$, whose integral is at most $C\eta^q\le C\eta$. Finally $|\Phi(x)-x|\le C\eta$. We compare $V(f(\Phi(x)))$ and $V(f(x))$ with $V(f(x+y))$ and average over $|y|\le\eta$. After the change of variables $x\mapsto\Phi(x)$ all displacements are at most $C\eta$, and Lemma~\ref{v:incr}(ii), applied to displacements at most $\eta$ and iterated finitely often, gives the bound $C(\eta/r)^q\Theta_u(r)$. This proves \eqref{e:cr3}.

\emph{Step 3 (scales $r<\eta$).} Let $\epsilon<r<\eta$. For fixed $\theta$ and $x$ let $\zeta_\tau=\partial_\theta u(x+\tau\theta)$ and $\psi_\tau=\partial_\theta(u-w)(x+\tau\theta)$, $0<\tau<r$, and let $\bar\zeta=\delta_{r\theta}u(x)/r$ be the mean of $\zeta_\tau$. The mean of $\psi_\tau$ is $\delta_{r\theta}(u-w)(x)/r$, so
\begin{equation}
 \Pi_A-\Pi(r)=p\int_{\sph}\int_{\R^N}\frac1r\int_0^r\bigl(J(\zeta_\tau)-J(\bar\zeta)\bigr)\psi_\tau\,d\tau\,dx\,d\theta .\label{e:cr4}
\end{equation}
For $k\ge2$ this has no sign, see Remark~\ref{v:6.13}. It is small, however, if $\Theta_u(r)$ is small compared with $\Theta_u(\eta)$. We set
\[
 \mathsf a=(|\zeta_\tau|+|\bar\zeta|)^{p-2}|\zeta_\tau-\bar\zeta|^2,\qquad\mathsf b=(|\zeta_\tau|+|\psi_\tau|)^{p-2}|\psi_\tau|^2 .
\]
With $\alpha=\frac12$ if $p\ge2$ and $\alpha=\frac{p-1}2$ if $p<2$, we claim
\begin{equation}
 |J(\zeta_\tau)-J(\bar\zeta)|\,|\psi_\tau|\le C\bigl(\mathsf a^{1/2}\mathsf b^{1/2}+\mathsf a^{\alpha'}\mathsf b^{1-\alpha'}\bigr),\qquad \alpha'=\tfrac{p-1}p\ (p\ge2),\quad\alpha'=\alpha\ (p<2).\label{e:cr5}
\end{equation}
The left side is at most $C(|\zeta_\tau|+|\bar\zeta|)^{p-2}|\zeta_\tau-\bar\zeta||\psi_\tau|=C\mathsf a^{1/2}\bigl((|\zeta_\tau|+|\bar\zeta|)^{p-2}\psi_\tau^2\bigr)^{1/2}$. If $p\ge2$, then
$(|\zeta_\tau|+|\bar\zeta|)^{p-2}\psi_\tau^2\le C\mathsf b+C|\zeta_\tau-\bar\zeta|^{p-2}\psi_\tau^2\le C\mathsf b+C\mathsf a^{1-2/p}\mathsf b^{2/p}$, which gives \eqref{e:cr5}, since $\frac12+\frac12(1-\frac2p)=\frac{p-1}p$. Let $p<2$. If $|\psi_\tau|\le|\zeta_\tau|+|\bar\zeta|$, then $(|\zeta_\tau|+|\bar\zeta|)^{p-2}\le C(|\zeta_\tau|+|\psi_\tau|)^{p-2}$, and the left side of \eqref{e:cr5} is at most $C\mathsf a^{1/2}\mathsf b^{1/2}$. If $|\psi_\tau|>|\zeta_\tau|+|\bar\zeta|$, then $|\psi_\tau|^p\le C\mathsf b$ and
$|\zeta_\tau-\bar\zeta|=\mathsf a^{1/2}(|\zeta_\tau|+|\bar\zeta|)^{(2-p)/2}\le\mathsf a^{1/2}|\psi_\tau|^{(2-p)/2}$, so
\[
 |J(\zeta_\tau)-J(\bar\zeta)||\psi_\tau|\le C|\zeta_\tau-\bar\zeta|^{p-1}|\psi_\tau|\le C\mathsf a^{\frac{p-1}2}|\psi_\tau|^{1+\frac{(2-p)(p-1)}2}=C\mathsf a^{\frac{p-1}2}\bigl(|\psi_\tau|^p\bigr)^{\frac{3-p}2}\le C\mathsf a^{\alpha}\mathsf b^{1-\alpha}.
\]
This proves \eqref{e:cr5}. In \eqref{e:cr4} the integral of $\mathsf a$ is at most $CF_u(r)\le C\Theta_u(r)$, by (V1) and Lemma~\ref{v:incr}(ii). By (V2), (V4) and (V1) the integral of $\mathsf b$ is at most $C\norm{V(\nabla u)-V(\nabla w)}_2^2$. As in Step 1 of the proof of Theorem~\ref{v:6.9} this is at most $C(\Theta_u(\eta)+\eta)$: the passage from $\nabla u$ to $\nabla\tilde u$ costs $C\eta^2+C\Theta_u(\eta)$, and the convolution $C\Theta_{\tilde u}(\eta)$. By H\"older's inequality and $\Theta_u(r)\le\Theta_u(\eta)$, and since $\alpha\le\frac12$ and $\alpha\le\alpha'$,
\begin{equation}
 |\Pi_A-\Pi(r)|\le C\,\Theta_u(r)^{\alpha}\bigl(\Theta_u(\eta)+\eta\bigr)^{1-\alpha}\qquad(\epsilon<r<\eta).\label{e:cr6}
\end{equation}

\emph{Step 4 (conclusion).} Let $L=\ln(1/m)$, so $\int_m^1\omega\frac{dr}r\ge\frac L2$. {\color{newgreen}We insert} Steps 1--3 into \eqref{e:cr2}, {\color{newgreen}use} $\Theta_u(\eta)\le C\Theta_{\tilde u}(\eta)+C\eta$, and divide by $L$. For $0<\eta\le\eta_0$ and $\epsilon\le\eta_0$,
\begin{equation}
 \Theta_u(\eta)\le\frac CL\int_m^1\Bigl(\frac\eta r\Bigr)^q\Theta_u(r)\frac{dr}r+\frac CL\int_{(\epsilon,\,m)}\Theta_u(r)^\alpha\bigl(\Theta_u(\eta)+\eta\bigr)^{1-\alpha}\frac{dr}r+C\eta .\label{e:cr7}
\end{equation}
Let $\Sigma=\sup_{0<r\le1}\Theta_u(r)/r$. This is finite: for $\eta\le\epsilon$ the second integral is absent and \eqref{e:cr7} gives $\Theta_u(\eta)\le C_\epsilon(\eta^q+\eta)$, while $\Theta_u\le4E_p(u)$. By \eqref{e:cr7}, for $\eta\le\eta_0$,
\[
 \Theta_u(\eta)\le\frac CL\Bigl(\frac{\Sigma\,\eta}{q-1}+\Sigma^\alpha(\Sigma+1)^{1-\alpha}\eta^{1-\alpha}\int_0^\eta r^\alpha\frac{dr}r\Bigr)+C\eta\le\Bigl(\frac{C'(\Sigma+1)}{\ln(1/\eta_0)}+C\Bigr)\eta .
\]
We choose $\eta_0$ with $\ln(1/\eta_0)\ge2C'$ and let $\epsilon_0=\eta_0$. For $r\ge\eta_0$ we have $\Theta_u(r)/r\le4E_p(u)/\eta_0\le C$. Hence $\Sigma\le\frac12\Sigma+C$, and $\Sigma\le2C$.
\end{proof}

\noindent\textbf{The path.} Let us fix a smooth nonincreasing function $g:[0,\infty)\to[\frac12,1]$ with $g(x)=1-2x$ for $x\le\frac18$ that is constant for $x\ge1$. For $t\ge0$, we set
\[
 \omega_t(r)=g\bigl(pt\ln\tfrac1r\bigr),\qquad\mathcal G_{t,\epsilon}=\mathcal G_{\omega_t,\epsilon},\qquad
 \ell_\epsilon(t)=\inf_A\sup_{u\in A}\mathcal G_{t,\epsilon}(u),
\]
with the infimum over the compact symmetric sets $A\subset\mathcal S$ with $\operatorname{gen}(A)\ge k$. For $\epsilon=0$ we use the same notation for the functional on $X_{1,p}(\Omega)$. Since $\mathcal G_{t,\epsilon}\le Q_{1,p}$, comparison with a fixed set of smooth functions and \eqref{e:Gcoer} give $|\ell_\epsilon(t)|\le M_0$ for all $t,\epsilon$.

\begin{lemma}[Only critical points matter]\label{v:envelope}
Let $0<\epsilon<\epsilon_0$ and let $\ell=\ell_\epsilon$. Suppose that $|\partial_t\mathcal G_{t,\epsilon}(u)|\le C_0$ for every $t\in[0,1]$ and every critical point $u\in\mathcal S$ of $\mathcal G_{t,\epsilon}$ with value $\ell(t)$. Then $|\ell(t)-\ell(t')|\le C_0|t-t'|$ for $t,t'\in[0,1]$.
\textcolor{magenta}{The constant is the one in the hypothesis: if $C_0$ does not depend on $\epsilon$, neither does the Lipschitz constant of $\ell_\epsilon$.}
\end{lemma}
{\color{magenta}\begin{proof}
Let us fix $\epsilon$. We use the norm $\norm{\nabla u}_p$ on $W^{1,p}_0(\Omega)$, denote the dual norm by $\norm\cdot_*$, and let $C_P$ be the constant in $\norm u_p\le C_P\norm{\nabla u}_p$. Distances are taken in $W^{1,p}_0(\Omega)$, and the distance to the empty set is $+\infty$.

\emph{Step 1 (reduction).} By \eqref{e:Gcoer}, $\norm{\nabla u}_p\le M_1$ for all $u\in\mathcal S$ with $\mathcal G_{t,\epsilon}(u)\le M_0+1$ for some $t\in[0,1]$. On this set the functions $t\mapsto\mathcal G_{t,\epsilon}(u)$ have first and second derivatives bounded by some $C_\epsilon$, since $0\le F_u\le A(u)\le C$ and $r\ge\epsilon$. So $\ell$ is Lipschitz, with a constant that may depend on $\epsilon$, and it suffices to show $|\ell'(t)|\le C_0$ at each $t\in(0,1)$ where $\ell'(t)$ exists. We suppose that $|\ell'(t)|\ge C_0+4\delta$ for such a $t$ and some $\delta>0$. Then
\begin{equation}
 \ell(t+h)\ge\ell(t)+(C_0+3\delta)|h|\label{e:envcontra}
\end{equation}
for all small $h$ of one sign. From now on $t$ is fixed.

\emph{Step 2 (pseudo-gradient).} The functional
\[
 \mathcal I(v)=\frac{\mathcal G_{t,\epsilon}(v)}{\norm v_p^p},\qquad v\in W^{1,p}_0(\Omega)\setminus\{0\},
\]
is even, of class $C^1$ and constant on rays, because $\mathcal G_{t,\epsilon}$ is homogeneous of degree $p$. Hence $\mathcal I'(v/\rho)=\rho\,\mathcal I'(v)$ for $\rho>0$. For $u\in\mathcal S$ we have $\mathcal I(u)=\mathcal G_{t,\epsilon}(u)$ and
\[
 \mathcal I'(u)\varphi=\mathcal G_{t,\epsilon}'(u)\varphi-p\,\mathcal G_{t,\epsilon}(u)\int_\Omega J(u)\varphi\,dx,
\]
so by \eqref{e:Gcrit} the zeros of $\mathcal I'$ in $\mathcal S$ are the critical points of $\mathcal G_{t,\epsilon}|_{\mathcal S}$. We work with $\mathcal I$ on an open set and not with a flow on $\mathcal S$, because $\mathcal S$ is in general only of class $C^1$ when $p<2$.

Let $K$ be the set of critical points in $\mathcal S$ with value $\ell(t)$. It is symmetric, and compact by the Palais--Smale condition. Since $\partial_t\mathcal G_{t,\epsilon}$ is continuous on $W^{1,p}_0(\Omega)$ and at most $C_0$ in absolute value on $K$, there is $d>0$ with
\begin{equation}
 |\partial_t\mathcal G_{t,\epsilon}(u)|\le C_0+\delta\quad\text{on }\ \mathcal N=\{u\in\mathcal S:\operatorname{dist}(u,K)<4d\}.\label{e:envN}
\end{equation}
If $K=\emptyset$, then $\mathcal N=\emptyset$. Let $\mathcal O=\{v\in W^{1,p}_0(\Omega):\frac12<\norm v_p<\frac32\}$ and $\mathsf n(v)=v/\norm v_p$. We claim that there are $\sigma,\delta_1\in(0,1]$ with
\begin{equation}
 \norm{\mathcal I'(v)}_*\ge\sigma\quad\text{if }v\in\mathcal O,\ |\mathcal I(v)-\ell(t)|\le\delta_1,\ \operatorname{dist}(\mathsf n(v),K)\ge d.\label{e:envsigma}
\end{equation}
Otherwise there are $v_n\in\mathcal O$ with $\mathcal I(v_n)\to\ell(t)$, $\operatorname{dist}(\mathsf n(v_n),K)\ge d$ and $\mathcal I'(v_n)\to0$. Then $u_n=\mathsf n(v_n)\in\mathcal S$ satisfies $\mathcal G_{t,\epsilon}(u_n)=\mathcal I(v_n)\to\ell(t)$ and $\mathcal I'(u_n)=\norm{v_n}_p\,\mathcal I'(v_n)\to0$. By the Palais--Smale condition a subsequence converges to a point of $K$, which contradicts $\operatorname{dist}(u_n,K)\ge d$.

Let $\mathcal O'=\{v\in\mathcal O:\mathcal I'(v)\ne0\}$. For each $v\in\mathcal O'$, we choose $w_v$ with $\norm{\nabla w_v}_p\le1$ and $\mathcal I'(v)w_v>\frac12\norm{\mathcal I'(v)}_*$. As $\mathcal I'$ is continuous, $\mathcal I'(v')w_v>\frac12\norm{\mathcal I'(v')}_*$ for $v'$ in a neighborhood of $v$. These neighborhoods cover the metric space $\mathcal O'$, so there is a locally finite, locally Lipschitz partition of unity subordinate to them. The corresponding convex combinations of the $w_v$ define a locally Lipschitz map $Y_0:\mathcal O'\to W^{1,p}_0(\Omega)$. Since $\mathcal I'$ is odd, $Y(v)=\frac12(Y_0(v)-Y_0(-v))$ is odd and locally Lipschitz, and
\[
 \norm{\nabla Y(v)}_p\le1,\qquad\mathcal I'(v)Y(v)\ge\tfrac12\norm{\mathcal I'(v)}_*\qquad(v\in\mathcal O').
\]
Let $\chi:\mathcal O\to[0,1]$ be even and locally Lipschitz, with $\chi(v)=1$ if $|\mathcal I(v)-\ell(t)|\le\frac{\delta_1}2$ and $\operatorname{dist}(\mathsf n(v),K)\ge2d$, and $\chi(v)=0$ if $|\mathcal I(v)-\ell(t)|\ge\delta_1$ or $\operatorname{dist}(\mathsf n(v),K)\le d$. It exists because $\mathcal I$ and $\mathsf n$ are locally Lipschitz. By \eqref{e:envsigma}, $\chi=0$ near every zero of $\mathcal I'$ in $\mathcal O$. So $Z=-\chi Y$, extended by $0$, is an odd, locally Lipschitz vector field on $\mathcal O$ with $\norm{\nabla Z}_p\le1$.

\emph{Step 3 (deformation).} We set $C_1=2(1+M_1C_P)$ and
\[
 \tau_0=\min\Bigl(\frac1{4C_P},\frac d{C_1}\Bigr),\qquad\delta'=\min\Bigl(\frac{\delta_1}2,\frac{\sigma\tau_0}8\Bigr).
\]
Let $u\in\mathcal S$ with $\mathcal G_{t,\epsilon}(u)\le\ell(t)+\delta'$, and let $v(\tau)$ solve $v'=Z(v)$, $v(0)=u$. As the speed is at most one, $\norm{\nabla(v(\tau)-u)}_p\le\tau$ and $\norm{v(\tau)-u}_p\le C_P\tau\le\frac14$ for $\tau\le\tau_0$. So the solution stays in $\mathcal O$, away from $0$, and exists on $[0,\tau_0]$. It depends continuously on $u$, and it is odd in $u$. Moreover
\begin{equation}
 \norm{\nabla(\mathsf n(v(\tau))-u)}_p\le\frac{\norm{\nabla(v(\tau)-u)}_p+\norm{\nabla u}_p\,|1-\norm{v(\tau)}_p|}{\norm{v(\tau)}_p}\le C_1\tau\le d .\label{e:envmove}
\end{equation}
We set $\vartheta(u)=\mathsf n(v(\tau_0))\in\mathcal S$. The map $\vartheta$ is odd and continuous, and $\mathcal G_{t,\epsilon}(\vartheta(u))=\mathcal I(v(\tau_0))\le\mathcal I(u)=\mathcal G_{t,\epsilon}(u)$, because $\frac d{d\tau}\mathcal I(v)=-\chi(v)\mathcal I'(v)Y(v)\le0$. We claim that
\begin{equation}
 \vartheta(u)\in\mathcal N\qquad\text{or}\qquad\mathcal G_{t,\epsilon}(\vartheta(u))\le\ell(t)-\delta'.\label{e:envdef}
\end{equation}
We suppose that both fail. Then $\operatorname{dist}(\vartheta(u),K)\ge4d$, and by \eqref{e:envmove}, used at $\tau$ and at $\tau_0$, $\operatorname{dist}(\mathsf n(v(\tau)),K)\ge2d$ for all $\tau\in[0,\tau_0]$. Also $\ell(t)-\delta'<\mathcal I(v(\tau))\le\ell(t)+\delta'$, and $\delta'\le\frac{\delta_1}2$. Hence $\chi(v(\tau))=1$ on $[0,\tau_0]$, and \eqref{e:envsigma} gives $\frac d{d\tau}\mathcal I(v)\le-\frac\sigma2$. So $\mathcal I(v(\tau_0))\le\ell(t)+\delta'-\frac{\sigma\tau_0}2\le\ell(t)-3\delta'$, a contradiction.

\emph{Step 4 (conclusion, and the constant).} Let $h$ be small, of the sign in \eqref{e:envcontra}, with $h^2\le\delta'$, and let $A$ be admissible with $\sup_A\mathcal G_{t,\epsilon}\le\ell(t)+h^2$. Then $\vartheta(A)$ is compact and symmetric, and its genus is at least $k$, because $\vartheta$ is odd and continuous. By \eqref{e:envN} and Taylor's formula in $t$, $\mathcal G_{t+h,\epsilon}\le\ell(t)+h^2+(C_0+\delta)|h|+C_\epsilon h^2$ on $\vartheta(A)\cap\mathcal N$. By \eqref{e:envdef}, $\mathcal G_{t+h,\epsilon}\le\ell(t)-\delta'+C_\epsilon|h|$ on the rest of $\vartheta(A)$. Hence
\[
 \ell(t+h)\le\ell(t)+(C_0+2\delta)|h|\qquad\text{if}\quad(1+C_\epsilon)|h|\le\delta\ \text{ and }\ C_\epsilon|h|\le\delta',
\]
which contradicts \eqref{e:envcontra}. The numbers $C_\epsilon,d,\sigma,\delta_1,\tau_0,\delta'$ depend on $\epsilon$, $t$ and $\delta$, but they enter only through the restriction on $|h|$. They are fixed before $h\to0$ and do not appear in the slope $C_0+2\delta$. So $|\ell'(t)|\le C_0$ wherever $\ell'(t)$ exists, with the constant $C_0$ of the hypothesis, and integration gives the lemma.
\end{proof}}

\begin{lemma}[Comparison at the two ends of the path]\label{v:twoends}
Let $t=1-s$. There are $C$ and $s_0<1$ with
\begin{enumerate}
\item[(i)] $\ell_\epsilon(t)\le\lambda^{s+\log}_{k,p}(\Omega)+Ct$ for $s_0\le s<1$ and all $\epsilon\in(0,1)$;
\item[(ii)] $\ell_\epsilon(0)\le\Lambda_{k,p}(\Omega)\le\ell_\epsilon(0)+C/\ln(1/\epsilon)$ for small $\epsilon$;
\item[(iii)] $\lambda^{s+\log}_{k,p}(\Omega)\le\Lambda_{k,p}(\Omega)+Ct$ for $s_0\le s<1$.
\end{enumerate}
\end{lemma}
\begin{proof}
Let $\beta=pt$, $R=e^{-1/\beta}$ and $k_s$ be as in Section~\ref{sec:rateall}. For $v\in W^{1,p}_0(\Omega)$ we have, as in Step 5 there,
\begin{equation}
 Q_{s,p}(v)=\bigl(a+O(t)\bigr)E_p(v)-\int_0^1k_sF_v\,dr+\int_1^\infty k_sD_v\,dr .\label{e:Qs1}
\end{equation}
We set $x=\beta\ln\frac1r$. Since $rk_s(r)=\frac12\partial_s(C_{N,s,p}r^\beta)$, $C_{N,s,p}=ct+O(t^2)$ and $\partial_sC_{N,s,p}=-c+O(t)$,
\begin{equation}
 -rk_s(r)=\tfrac c2(1-x)e^{-x}+O(t),\qquad0<r\le1,\label{e:ksx}
\end{equation}
uniformly in $r$. Also $\int_1^\infty|k_s+\frac c{2r}|D_v\,dr\le Ct\norm v_p^p$.

(iii) As $(1-x)e^{-x}\le1$ for $x\ge0$, \eqref{e:Qs1} and \eqref{e:ksx} give for $v\in X_{1,p}(\Omega)$ with $\norm v_p=1$
\begin{equation}
 Q_{s,p}(v)\le Q_{1,p}(v)+Ct\Bigl(1+E_p(v)+\int_0^1F_v\frac{dr}r\Bigr).\label{e:Qs2}
\end{equation}
If $Q_{1,p}(v)\le M$, the bracket is bounded, by \eqref{e:Gcoer}. A set that is admissible for $\Lambda_{k,p}(\Omega)$ is admissible in Lemma~\ref{v:5.4}, and (iii) follows.

(i) Let $\norm u_p=1$ and $Q_{s,p}(u)\le M$. Steps 1 and 2 in the proof of Theorem~\ref{v:rate} use only these two properties of $u$. So \eqref{e:r3} holds for $R\le\eta\le\eta_0$, with $b$ and $w_\eta$ defined there. We have $\Theta_b\le4E_p(b)\le C$, and $Q_{s,p}(w_\eta)\ge-C$ by Theorem~\ref{o:6.3}(ii). Thus \eqref{e:r3} first gives $\Theta_b(r)\le C/\ln\frac1r$ for $R\le r\le\eta_0$. With this bound the integral in \eqref{e:r3} is at most $C/\ln\frac1\eta$. We take $\eta=R^{1/8}$, so that $\ln\frac1\eta=\frac1{8\beta}$. For small $t$
\begin{equation}
 Q_{s,p}(w_\eta)\le Q_{s,p}(u)-\frac{c_3}t\,\Theta_b(\eta)+Ct .\label{e:Qs3}
\end{equation}
On $(\eta,1)$ we have $x\le\frac18$ and $(1-x)e^{-x}\ge1-2x=\omega_t(r)$, so $-rk_s\ge\frac c2\omega_t-Ct$ by \eqref{e:ksx}. On $(0,\eta)$, $|rk_s|\le C$, and $\int_0^\eta F_{w_\eta}\frac{dr}r\le C\Theta_b(\eta)+C\eta$ as in the estimate of the first integral in the proof of \eqref{e:r3}. By \eqref{e:Qs1}, and since $E_p(w_\eta)\le C$,
\[
 \mathcal G_{t,0}(w_\eta)\le Q_{s,p}(w_\eta)+C\Theta_b(\eta)+Ct\Bigl(1+\int_0^1F_{w_\eta}\frac{dr}r\Bigr).
\]
With \eqref{e:Gcoer} for $\epsilon=0$ this shows first that $\int_0^1F_{w_\eta}\frac{dr}r\le C$ for small $t$, and then, with \eqref{e:Qs3}, that $\mathcal G_{t,0}(w_\eta)\le Q_{s,p}(u)+Ct$. As $\mathcal G_{t,\epsilon}\le\mathcal G_{t,0}$ and $\norm{w_\eta}_p^p=1+O(\eta)$ with $\eta\le Ct$, the function $w_\eta/\norm{w_\eta}_p$ satisfies the same bound for $\mathcal G_{t,\epsilon}$. The map $u\mapsto w_\eta/\norm{w_\eta}_p$ is odd and continuous from $L^p(\Omega)$ to $W^{1,p}_0(\Omega)$. We apply it to an admissible set for $\lambda^{s+\log}_{k,p}(\Omega)$ on which $Q_{s,p}\le\lambda^{s+\log}_{k,p}(\Omega)+t$. This gives (i).

(ii) The first inequality holds because $\mathcal G_{0,\epsilon}\le Q_{1,p}$ and because sublevel sets of $Q_{1,p}$ are compact in $W^{1,p}_0(\Omega)$, by Theorem~\ref{o:6.3}(ii), so that $L^p$-compact sets with bounded energy are compact in $\mathcal S$. For the second let $u\in\mathcal S$ with $\mathcal G_{0,\epsilon}(u)\le M$, so $E_p(u)\le C$. For $\sqrt\epsilon\le\eta\le\eta_0$ let $w$ be the function in Step 1 of the proof of Theorem~\ref{v:6.9} and $L=\ln\frac1\eta$. As $\epsilon<\eta$ and $F_u\ge0$, in the form \eqref{e:6.36}
\[
 \mathcal G_{0,\epsilon}(u)\ge(a+pL)E_p(u)-\frac c2\int_\eta^\infty D_u\frac{dr}r .
\]
Steps 2--4 of that proof, which do not use minimality, give with $c_4>0$
\[
 Q_{1,p}(w)-\mathcal G_{0,\epsilon}(u)\le-c_4L\,\Theta_{\tilde u}(\eta)+C\Theta_{\tilde u}(\eta)+C\int_\eta^1\Bigl(\frac\eta r\Bigr)^q\Theta_{\tilde u}(r)\frac{dr}r+C\eta(1+L).
\]
The left side is at least $-C$, so $\Theta_u(\eta)\le C/\ln\frac1\eta$ for $\sqrt\epsilon\le\eta\le\eta_0$, by \eqref{e:6.37}. Substituting this estimate at $\eta=\sqrt\epsilon$, we obtain $Q_{1,p}(w)\le\mathcal G_{0,\epsilon}(u)+C/\ln\frac1\epsilon$. As in (i), $u\mapsto w/\norm w_p$ maps admissible sets to admissible sets.
\end{proof}

\begin{proof}[Proof of Theorem~\ref{v:allrate}]
(i) Let $0<\epsilon<\epsilon_0$, $0\le t\le1$, and let $u\in\mathcal S$ be a critical point of $\mathcal G_{t,\epsilon}$ with value $\ell_\epsilon(t)\in[-M_0,M_0]$. As $|\partial_t\omega_t(r)|\le C\ln\frac1r$, Lemma~\ref{v:incr}(ii) and Lemma~\ref{v:critreg} give
\[
 |\partial_t\mathcal G_{t,\epsilon}(u)|\le C\int_0^1\ln\tfrac1r\,F_u(r)\frac{dr}r\le C\int_0^1\ln\tfrac1r\,dr\le C_0
\]
with $C_0$ independent of $t$ and $\epsilon$. By Lemma~\ref{v:envelope}, $\ell_\epsilon(0)\le\ell_\epsilon(t)+C_0t$. With $t=1-s$ and Lemma~\ref{v:twoends}(i), (ii),
\[
 \Lambda_{k,p}(\Omega)\le\ell_\epsilon(0)+\frac C{\ln(1/\epsilon)}\le\lambda^{s+\log}_{k,p}(\Omega)+(C+C_0)(1-s)+\frac C{\ln(1/\epsilon)} .
\]
Let $\epsilon\downarrow0$. The other inequality is Lemma~\ref{v:twoends}(iii).

(ii) Let $T=e^{-\theta}$ with $\theta\ge1$, and $u_T(x)=T^{-N/p}u(x/T)$. By \eqref{e:4.17} and its limit $s\uparrow1$ (see also \eqref{eq:scaling}),
\[
 T^{sp}Q_{s,p}(u_T)=Q_{s,p}(u)+p\theta F_{s,p}(u),\qquad T^pQ_{1,p}(u_T)=Q_{1,p}(u)+p\theta E_p(u)=:\mathcal Q_\theta(u).
\]
Let $\ell_\theta=T^p\Lambda_{k,p}(T\Omega)$ be the $k$th genus level of $\mathcal Q_\theta$ on the unit sphere of $X_{1,p}(\Omega)$. Constants $C,c$ do not depend on $\theta$. Comparison with a fixed set of smooth functions gives $\ell_\theta\le C\theta$. Since $Q_{1,p}\ge-C$ and $E_p\ge c$ on the unit sphere, $\ell_\theta\ge c\theta-C$. If $\norm u_p=1$ and $\mathcal Q_\theta(u)\le\ell_\theta+1$, then $E_p(u)\le C$ and $\int_0^1F_u\frac{dr}r\le C\theta$ by \eqref{e:Gcoer}. By \eqref{e:Qs2}, $Q_{s,p}(u)\le Q_{1,p}(u)+C\theta t$ with $t=1-s$. As $D_u\le A(u)$,
\[
 F_{s,p}(u)=\frac{C_{N,s,p}}2\int_0^\infty r^{\beta-1}D_u\,dr\le\frac{C_{N,s,p}}{2\beta}A(u)+Ct\le E_p(u)+Ct .
\]
Hence $T^pQ_{s,p}(u_T)\le e^{-p\theta t}\bigl(\mathcal Q_\theta(u)+C\theta t\bigr)$. Taking almost optimal sets for $\ell_\theta$, we get
\[
 T^p\lambda^{s+\log}_{k,p}(T\Omega)\le e^{-p\theta t}(\ell_\theta+C\theta t)\le\ell_\theta-t\bigl(p\theta\ell_\theta-C\theta\bigr)+C_\theta t^2 .
\]
For large $\theta$ the last bracket is at least $c\theta^2$. This proves (ii).

(iii) By the Palais--Smale condition $\ell_\epsilon(0)$ is a critical value of $\mathcal G_{0,\epsilon}|_{\mathcal S}$. Let $u_\epsilon$ be a critical point with this value. By Lemma~\ref{v:critreg}, $\Theta_{u_\epsilon}(r)\le Cr$ with $C$ independent of $\epsilon$, and $E_p(u_\epsilon)\le C$. As in the proof of Theorem~\ref{v:6.10}, $\norm{\nabla u_\epsilon(\cdot+y)-\nabla u_\epsilon}_p\le C|y|^\sigma$ for some $\sigma>0$. So along a sequence $\epsilon\downarrow0$ we have $u_\epsilon\to u$ in $W^{1,p}_0(\Omega)$, with $\norm u_p=1$, and $u$ satisfies \eqref{e:6.34}. As $F_{u_\epsilon}(r)\le Cr$, dominated convergence gives $\mathcal G_{0,\epsilon}(u_\epsilon)\to Q_{1,p}(u)$, and Lemma~\ref{v:twoends}(ii) shows $Q_{1,p}(u)=\Lambda_{k,p}(\Omega)$. Let $v\in C_c^\infty(\Omega)$. The derivative of $F$ at $u_\epsilon$ in the direction $v$ is given by \eqref{e:6.41}, is at most $Cr^{\sigma'}$ with $\sigma'>0$ by the estimate following it, and converges for each $r$. So \eqref{e:Gcrit} for $\mathcal G_{0,\epsilon}$, $u_\epsilon$ and $\varphi=v$ passes to the limit and gives \eqref{e:6.35} with $\Lambda_{k,p}(\Omega)$.
\end{proof}

\begin{remark}
(a) The proof gives a solution at the level $\Lambda_{k,p}(\Omega)$ as a limit of critical points of $\mathcal G_{0,\epsilon}$. We do not claim that eigenfunctions for $\lambda^{s+\log}_{k,p}(\Omega)$ converge strongly in $W^{1,p}$ to solutions of \eqref{e:6.35} when $k\ge2$ and $p\ne2$. (b) For $k\ge2$ and $p\ne2$ {\color{newgreen}Theorem~\ref{fo:t-one} bounds the lower and the upper limit of $(\Lambda_{k,p}-\lambda^{s+\log}_{k,p})/(1-s)$ as $s\uparrow1$ by the minimum and the maximum of $S$ over the solutions in (iii). They agree if this solution is unique up to sign.}
\end{remark}
\end{vadd}

\color{revisiongreen}

\section{Endpoint bounds and exact dilation}\label{S:7}\label{sec:7}
The energies and minimax levels retain the zero-exterior definitions of
Section~\ref{S:6}. Constants called universal depend only on $N,p$ here; in the
fixed-order statements they may also depend on $s$. The volume and inradius
are displayed explicitly. These assertions concern arbitrary bounded
Lipschitz domains, without a cube assumption.
\subsection{A logarithmic lower bound in terms of the gradient energy}\label{S:7.1}

Let us write $\sigma_{N-1}=|S^{N-1}|$, with
$c_{N,p}$ and $a_{N,p}$ as in Theorem~\ref{o:1.4}. Moreover, let us set
\[
 K_{N,p}=\frac{2^{p-1}c_{N,p}\sigma_{N-1}}{p},\qquad
 D^{\rm end}_{N,p}=K_{N,p}\exp(1-a_{N,p}).
\]

\begin{proposition}\label{o:7.1}\label{prop:gradient}
For every nonzero $u\in X_{1,p}(\Omega)$,
\begin{equation}\label{eq:gradient}
  Q_{1,p}(u)\ge
 \E(u)\ln\!\left(\frac{\E(u)}
 {D^{\rm end}_{N,p}\norm{u}_p^p}\right).
\end{equation}
Consequently,
\[
  Q_{1,p}(u)\ge-\frac{D^{\rm end}_{N,p}}{e}\norm{u}_p^p.
\]
The convention $0\ln0=0$ includes $u=0$.
\end{proposition}

\begin{proof}
By homogeneity it suffices to assume $\norm{u}_p=1$. We define
\[
 A_p(u)=\int_{S^{N-1}}\int_{\R^N}|\nabla u(x)\cdot\theta|^p\,dx\,d\theta
 =\frac{2p}{c_{N,p}}\E(u),\qquad M=2^p\sigma_{N-1},
\]
and let $D_u(r)$ be the spherical difference quotient in Section~\ref{S:6.4}.
Jensen's inequality along line segments and the translation estimate give
\[
 0\le D_u(r)\le \min\{A_p(u),Mr^{-p}\}\qquad(r>0).
\]
Here $A_p(u)>0$, since a nonzero zero-exterior $W^{1,p}$ function cannot have
zero gradient. We set
\[
 H_p(u)=\int_0^1(D_u(r)-A_p(u))\,\frac{dr}{r}
       +\int_1^\infty D_u(r)\,\frac{dr}{r}.
\]
Both integrals are finite for $u\in X_{1,p}$, and
$ Q_{1,p}(u)=a_{N,p}\E(u)-c_{N,p}H_p(u)/2$ by \eqref{e:6.9}. For any $R>0$, changing the
cutoff yields the exact identity
\[
 H_p(u)=\int_0^R(D_u(r)-A_p(u))\,\frac{dr}{r}
       +\int_R^\infty D_u(r)\,\frac{dr}{r}+A_p(u)\ln R.
\]
It follows that $H_p(u)\le M/(pR^p)+A_p(u)\ln R$.
We choose $R=(M/A_p(u))^{1/p}$ to obtain
\[
 H_p(u)\le\frac{A_p(u)}p\left(1+\ln\frac M{A_p(u)}\right).
\]
Substitution gives
$ Q_{1,p}(u)\ge\E(u)\ln(\E(u)/K_{N,p})+(a_{N,p}-1)\E(u)$,
which is \eqref{eq:gradient}. Minimizing $t\ln(t/D^{\rm end}_{N,p})$
over $t\ge0$ proves the second assertion.
\end{proof}

\subsection{Universal endpoint bounds at every index}\label{S:7.2}
Let $V=|\Omega|$, let $\rho_\Omega$ be the inradius, and let $C^P_{N,p}$
be a constant in the mean-zero Poincar\'e inequality on the unit cube. We set
\[
 \eta^{\rm end}_{N,p}=(2^{p/N}3\,2^{p-1}C^P_{N,p})^{-1},\qquad
 g^{\rm end}_{N,p}(t)=\begin{cases}
 -D^{\rm end}_{N,p}/e,&0\le t\le D^{\rm end}_{N,p}/e,\\
 t\ln(t/D^{\rm end}_{N,p}),&t>D^{\rm end}_{N,p}/e.
 \end{cases}
\]
\begin{proposition}\label{o:7.2}\label{prop:prior-uniform}\label{prop:universal}
For every $k\ge1$,
\begin{align}
 \Lambda_{k,p}(\Omega)&\ge
 g^{\rm end}_{N,p}\bigl(\eta^{\rm end}_{N,p}(k/V)^{p/N}\bigr)
 \ge c(k/V)^{p/N}\ln(1+k/V)-C,\label{eq:end-uniform-lower}\\
 \Lambda_{k,p}(\Omega)&\le
 A\rho_\Omega^{-p}k^{p/N}[1+\ln k+(\ln(1/\rho_\Omega))_+].
 \label{eq:end-uniform-upper}
\end{align}
Here $A,c,C>0$ are constants that depend only on $N,p$ ($c$ is not $c_{N,p}$). Summing the envelopes gives an explicit
lower bound for the sum, valid for every index; in particular, after changing constants,
\[
 cV^{-p/N}k^{1+p/N}\ln(1+k/V)-Ck
 \le\sum_{j=1}^k\Lambda_{j,p}(\Omega)
 \le A\rho_\Omega^{-p}k^{1+p/N}[1+\ln k+(\ln(1/\rho_\Omega))_+].
\]
If $\rho_\Omega\ge\theta V^{1/N}$, the individual upper bound is at most
$A_\theta V^{-p/N}k^{p/N}[1+\ln k+(\ln(V^{-1/N}))_+]$;
the analogous sum bound has $k^{1+p/N}$ in place of $k^{p/N}$.
The eventual positive lower-bound thresholds depend only on $N,p,V$.
\end{proposition}
\begin{proof}
We use the heavily occupied cubes in Proposition~\ref{o:4.5}, of side
$h=(2V/k)^{1/N}$. Their number is less than $k$, so the genus constraints
provide a normalized $u$ with zero mean on every such cube. On those cubes,
$\int_Q|u|^p\le C^P_{N,p}h^p\int_Q|\nabla u|^p$. On every other cube
$u$ vanishes on at least half of $Q$. If $u_Q$ is its average, then
$h^N|u_Q|^p\le2\int_Q|u-u_Q|^p$, and consequently
\[
 \int_Q|u|^p\le3\,2^{p-1}C^P_{N,p}h^p\int_Q|\nabla u|^p.
\]
The zero extension belongs to $W^{1,p}(\R^N)$, so summation proves
$E_p(u)\ge\eta^{\rm end}_{N,p}(k/V)^{p/N}$. We apply
Proposition~\ref{prop:gradient} and its nondecreasing envelope.
The simplified lower estimate follows by comparing the large-argument
logarithms and absorbing the remaining bounded interval in $C$.

For the upper bound, let us take an interior ball of radius $r<\rho_\Omega$,
inscribe an open cube of side $2r/\sqrt N$, subdivide into
$\lceil k^{1/N}\rceil^N$ cells, and put the smooth bumps used in
Theorem~\ref{thm:growth} in $k$ cells. Their size is
$h=2r/(\sqrt N\lceil k^{1/N}\rceil)$.
The derivative estimates in that proof, which do not use the present proposition, give
$ Q_{1,p}(u)\le Ch^{-p}[1+(\ln(1/h))_+]$ on the trial sphere for
$h\le1$. For $h>1$, we integrate
$A_p(u)-D_u(t)\le Cth^{-p-1}$ on $0<t<1$ to obtain the same bound.
We apply the minimax principle and let $r\uparrow\rho_\Omega$.
Summing the upper half of the positive lower estimates and retaining the
linear negative error proves the sum lower bound. Monotonicity gives its
upper bound. Substitution of the assumed inradius--volume relation proves
the last upper estimate. For large $k$ the logarithm in the envelope is at
least $(p/(2N))\ln k$, with a threshold depending only on $N,p,V$.
\end{proof}
\begin{proposition}[No universal volume-only upper bound]\label{o:7.3}
Let $N\ge2$, $V>0$, $k\ge1$, and let $\mathcal D_V$ be the bounded
connected Lipschitz domains of volume $V$. Then
\[
 \sup_{\Omega\in\mathcal D_V}\Lambda_{k,p}(\Omega)=+\infty,
 \qquad
 \sup_{\Omega\in\mathcal D_V}\sum_{j=1}^k\Lambda_{j,p}(\Omega)=+\infty.
\]
For $s<1$ the corresponding obstruction is Proposition~\ref{o:4.13}.
\end{proposition}
\begin{proof}
We take $\Omega_\varepsilon=(0,\varepsilon)\times(0,L_\varepsilon)^{N-1}$,
where $L_\varepsilon=(V/\varepsilon)^{1/(N-1)}$.
The fundamental theorem of calculus and H\"older's inequality on
each segment in the first coordinate give
$\norm{u}_p^p\le\varepsilon^p\norm{\partial_1u}_p^p
\le\varepsilon^p E_p(u)$ for $u\in W^{1,p}_0(\Omega_\varepsilon)$.
Proposition~\ref{prop:gradient} and its increasing envelope give,
for small $\varepsilon$,
\[
 \Lambda_{1,p}(\Omega_\varepsilon)\ge
 \varepsilon^{-p}\ln(\varepsilon^{-p}/D^{\rm end}_{N,p})\to\infty.
\]
The conclusion follows from the inequalities
$\Lambda_{k,p}\ge\Lambda_{1,p}$ and
$\sum_{j=1}^k\Lambda_{j,p}\ge k\Lambda_{1,p}$.
\end{proof}

\subsection{Two-sided growth of the endpoint levels}\label{S:7.3}

\begin{theorem}\label{o:7.4}\label{thm:growth}
There are constants $b_1,b_2>0$, depending only on $N,p$, and an integer
$k_0=k_0(N,p,\Omega)\ge2$ such that
\begin{equation}\label{eq:endgrowth}
 b_1|\Omega|^{-p/N}k^{p/N}\ln k
 \le\Lambda_{k,p}(\Omega)
 \le b_2|\Omega|^{-p/N}k^{p/N}\ln k
 \qquad(k\ge k_0).
\end{equation}
After changing the constants and increasing $k_0$ if necessary,
\begin{equation}\label{eq:endsum}
 b_1|\Omega|^{-p/N}k^{1+p/N}\ln k
 \le\sum_{j=1}^k\Lambda_{j,p}(\Omega)
 \le b_2|\Omega|^{-p/N}k^{1+p/N}\ln k.
\end{equation}
The lower-bound thresholds depend only on $N,p,V$. The upper-bound
threshold may depend on the shape of $\Omega$. These are growth
estimates; they do not determine the exact coefficient.
\end{theorem}

\begin{proof}
We write $V=|\Omega|$. Proposition~\ref{prop:prior-uniform} gives the lower estimate in \eqref{eq:endgrowth}, with
a threshold depending only on $N,p,V$.

For the upper bound, we set $h=(V/(2k))^{1/N}$. For all sufficiently large
$k$ there are at least $k$ grid cubes of side $h$ whose closures lie in
$\Omega$, by the interior cube counting argument of Proposition~\ref{o:4.9}.
Let us fix a nonzero $\varphi\in C_c^\infty((0,1)^N)$ with $\norm{\varphi}_p=1$,
depending only on $N,p$. We place scaled copies
\[
 \varphi_i(x)=h^{-N/p}\varphi((x-x_i)/h),\qquad 1\le i\le k,
\]
in these cubes. For $u=\sum_i a_i\varphi_i$ with $\sum_i|a_i|^p=1$,
disjointness gives
\[
 \norm{u}_p=1,\qquad
 \norm{\nabla u}_p\le C h^{-1},\qquad
 \norm{D^2u}_p\le C h^{-2},
\]
where $D^2u$ is the Hessian and $C$ depends only on the fixed bump,
$N,p$. If $A_p(u)=2p\E(u)/c_{N,p}$, comparison of a directional derivative
with its averaged translate gives
\begin{equation}\label{eq:deficit}
 0\le A_p(u)-D_u(r)\le C r h^{-p-1}\qquad(0<r<h).
\end{equation}
Indeed, for $\theta\in S^{N-1}$, we set $v=\partial_\theta u$ and
$v_r=\int_0^1v(\cdot+tr\theta)\,dt$. Then
\[
 \norm{v_r-v}_p\le\tfrac r2\norm{D^2u}_p,\qquad
 \norm{v_r}_p\le\norm{v}_p,
\]
and
$|\norm{v}_p^p-\norm{v_r}_p^p|
 \le p\norm{v}_p^{p-1}\norm{v-v_r}_p$.
Integrating in $\theta$ proves \eqref{eq:deficit} for every $p>1$.
For $h\le r<1$ we simply use
$0\le A_p(u)-D_u(r)\le A_p(u)\le C h^{-p}$.
Assuming $h<1$, integration yields
\[
 D_p(u)=\int_0^1(A_p(u)-D_u(r))\,\frac{dr}{r}
 \le C h^{-p}(1+\ln(1/h)).
\]
Therefore, dropping the nonpositive far-field term in \eqref{e:6.9} gives
\[
  Q_{1,p}(u)\le |a_{N,p}|\E(u)+\tfrac{c_{N,p}}2D_p(u)
 \le C h^{-p}(1+\ln(1/h)).
\]
The normalized sphere in this smooth $k$-dimensional trial space is
endpoint admissible and has genus $k$. Inserting the value of $h$ and
increasing the domain-dependent threshold proves the upper bound.

For the upper sum bound, we use
$\sum_{j\le k}\Lambda_{j,p}\le k\Lambda_{k,p}$.
For the lower bound, we sum the individual estimates over
$\lceil k/2\rceil\le j\le k$ and bound each earlier level below by
$-D^{\rm end}_{N,p}/e$, using Proposition~\ref{prop:gradient}.
The resulting linear error is absorbed for large $k$.
\end{proof}

\subsection{Exact endpoint dilation}\label{S:7.4}

\begin{proposition}\label{o:7.5}\label{prop:scaling}
Let $t>0$ and $u_t(x)=t^{-N/p}u(x/t)$. Dilation maps
$ X_{1,p}(\Omega)$ bijectively onto $ X_{1,p}(t\Omega)$ and
\begin{equation}\label{eq:scaling}
 \norm{u_t}_p=\norm{u}_p,\qquad
 \E(u_t)=t^{-p}\E(u),\qquad
  Q_{1,p}(u_t)=t^{-p}\bigl( Q_{1,p}(u)-p\ln t\,\E(u)\bigr).
\end{equation}
In particular, the endpoint levels have the exact characterization
\[
 \Lambda_{k,p}(t\Omega)=t^{-p}
 \inf_{A\in\mathcal A_{k,1,p}(\Omega)}\ 
 \sup_{u\in A}\bigl( Q_{1,p}(u)-p\ln t\,\E(u)\bigr).
\]
\end{proposition}

\begin{proof}
The norm and gradient identities follow by change of variables.
Also $G_{u_t}(z)=G_u(z/t)$, so
$D_{u_t}(r)=t^{-p}D_u(r/t)$ and $A_p(u_t)=t^{-p}A_p(u)$.
Using the finite-part expression $H_p$ from the proof of
Proposition~\ref{prop:gradient}, a change of cutoff gives
\[
 H_p(u_t)=t^{-p}\bigl(H_p(u)+A_p(u)\ln t\bigr).
\]
Changing the cutoff between $1$ and $1/t$ involves only an integral
over a compact interval away from zero. It is finite for every
$u\in W^{1,p}(\R^N)$. Thus finiteness of the endpoint deficit is
preserved in both directions. Inserting the identity for $H_p$ in
$ Q_{1,p}=a_{N,p}\E-c_{N,p}H_p/2$ proves \eqref{eq:scaling}.
Dilation and its inverse are odd continuous maps in $L^p$ and preserve
compactness and genus. Applying the minimax definition proves the last
formula. One should retain the minimax expression: the additional
gradient term is not constant on the unit $L^p$ sphere.
\end{proof}

\section{Small-domain limits and sign-change thresholds}\label{S:8}\label{sec:8}
In the fixed-order estimates below we use the constant from Proposition~\ref{o:4.5},
\[
 \eta_{N,s,p}=\frac{C_{N,s,p}}{2^{1+sp/N}N^{(N+sp)/2}},\qquad
 L_k=\eta_{N,s,p}(k/|\Omega|)^{sp/N}.
\]
\subsection{Recovery of the underlying spectrum under shrinking dilations}\label{S:8.1}

Let $\mu_{k,s,p}(\Omega)$ denote the genus levels of $F_{s,p}$ on the
unit $L^p$ sphere of the zero-exterior fractional space, as in Section~\ref{S:4.2}.
Let $\mu^{\rm loc}_{k,p}(\Omega)$ denote the corresponding genus levels
of $E_p$ on $W^{1,p}_0(\Omega)$. In both definitions the admissible sets
are compact in the respective Sobolev norm.

\begin{theorem}[Small-domain spectral limits]\label{o:8.1}\label{thm:small-domain}
For fixed $k\ge1$, $p>1$ and
$s\in(0,1)\setminus\{1/2\}$,
\begin{align}
 \lim_{t\downarrow0}
 \frac{t^{sp}\lambda^{s+\log}_{k,p}(t\Omega)}
 {p\ln(1/t)}
 &=\mu_{k,s,p}(\Omega),\label{eq:small-frac}\\
 \lim_{t\downarrow0}
 \frac{t^{p}\Lambda_{k,p}(t\Omega)}
 {p\ln(1/t)}
 &=\mu^{\rm loc}_{k,p}(\Omega).\label{eq:small-end}
\end{align}
For $k=1$, rescale any normalized minimizing functions on $t\Omega$
to the fixed domain $\Omega$. Along every sequence $t_n\downarrow0$
these rescaled functions have a subsequence converging strongly to a
normalized minimizer of the underlying energy: in $W^{s,p}(\R^N)$
for \eqref{eq:small-frac}, and in $W^{1,p}(\R^N)$ for
\eqref{eq:small-end}. All functions are extended by zero.
\end{theorem}

\begin{proof}
First, we record a compact approximation argument. Let $Z$ be either
the zero-exterior $W^{s,p}$ space or $W^{1,p}_0(\Omega)$, with its
Sobolev norm, and let $B$ be the associated energy $F_{s,p}$ or $E_p$.
For every compact symmetric $A$ in its unit $L^p$ sphere and every
$\delta>0$, there is an odd continuous map from $A$ into a
finite-dimensional subspace of $C_c^\infty(\Omega)$ whose normalized
image $\widetilde A$ satisfies
\[
 \sup_{\widetilde A}B\le\sup_A B+\delta,\qquad
 \operatorname{gen}(\widetilde A)\ge\operatorname{gen}(A).
\]
Indeed, we cover $A$ by finitely many small Sobolev balls in antipodal
pairs, approximate their centers by smooth functions in antipodal
pairs, and take a continuous partition of unity on this cover.
If $\chi_i$ is such a partition and $i\mapsto-i$ pairs the centers,
we replace it by
$\bigl(\chi_i(u)+\chi_{-i}(-u)\bigr)/2$.
The resulting weighted smooth approximants define an odd map uniformly
close to the identity in $Z$. For a sufficiently fine approximation
its $L^p$ norm stays away from zero. Normalization preserves uniform
approximation, and continuity of $B$ gives the asserted energy bound.
The image is compact in a fixed smooth finite-dimensional space,
and an odd map cannot decrease the genus of its image below that of
its source. In the fractional case, density follows by applying
the density theorem cited in Lemma~\ref{o:3.3} to the kernel
$|z|^{-N-sp}$; it is symmetric, has full support, and has finite
integral against $\min(1,|z|^p)$. In the local case, we use the
definition of $W^{1,p}_0$.

For $0<t<1$, we set $\varepsilon=(p\ln(1/t))^{-1}$.
The exact dilation identities identify the left sides before taking
limits with genus levels of
\[
 B(u)+\varepsilon Q(u),\qquad \norm{u}_p=1,
\]
where $(B,Q)=(F_{s,p}, Q_{s,p})$ or $(E_p, Q_{1,p})$.
On this sphere $Q\ge-C$, with $C=\beta_{s,p}$ or
$D^{\rm end}_{N,p}/e$, respectively. Consequently the perturbed level
is at least $\mu_k-\varepsilon C$.
For the endpoint, any competing compact set with bounded perturbed
energy has bounded $Q$, since $B\ge0$; Theorem~\ref{o:6.3}(ii) makes it
compact in $W^{1,p}_0$. Thus it is admissible for the local genus
construction, with the same genus. For the fractional case the
continuous inclusion into $W^{s,p}$ gives this assertion directly.

For the reverse inequality, we choose an underlying admissible set with
$\sup B\le\mu_k+\delta$ and apply the preceding compact approximation.
Its normalized smooth image is admissible for the logarithmic
problem; $Q$ is bounded there by finite-dimensional continuity.
It follows that the upper limit of the perturbed levels is at most
$\mu_k+2\delta$. Let $\delta\downarrow0$ to obtain
\eqref{eq:small-frac} and \eqref{eq:small-end}.

Finally let $v_t(x)=t^{N/p}u_t(tx)$, where $u_t$ is a normalized
minimizer on $t\Omega$. The first perturbed level converges to $\mu_1$,
and
\[
 \mu_1\le B(v_t)
 \le B(v_t)+\varepsilon Q(v_t)+\varepsilon C
 \longrightarrow\mu_1.
\]
The rescaled functions are bounded in the corresponding Sobolev
space. Weak compactness and the compact embedding into $L^p$ give a
subsequence with weak Sobolev and strong $L^p$ limit $v$, with
$\norm v_p=1$. Lower semicontinuity and minimality give
$B(v)=\mu_1$. Convergence of the Sobolev norms and uniform convexity
then give strong Sobolev convergence.
\end{proof}

\subsection{Unique sign-change scales and the nonpositive spectrum}\label{S:8.2}

\begin{theorem}[A unique dilation threshold at every endpoint index]\label{o:8.2}
\label{thm:crossing}
For each $k\ge1$ there is a unique $T_{k,p}(\Omega)>0$ such that
\[
 \Lambda_{k,p}(t\Omega)
 \begin{cases}
 >0,&0<t<T_{k,p}(\Omega),\\
 =0,&t=T_{k,p}(\Omega),\\
 <0,&t>T_{k,p}(\Omega).
 \end{cases}
\]
The thresholds are nondecreasing in $k$ and tend to infinity.
They satisfy $T_{k,p}(r\Omega)=r^{-1}T_{k,p}(\Omega)$ for $r>0$.
If $\Omega_1\subset\Omega_2$, then
$T_{k,p}(\Omega_2)\le T_{k,p}(\Omega_1)$.
If $V=|\Omega|$ and $\rho$ is its inradius, there are constants
$c_*,C_*>0$, depending only on $N,p$, such that for every $k\ge1$,
\begin{equation}\label{eq:crossing-bounds}
 c_*(k/V)^{1/N}\le T_{k,p}(\Omega)
 \le C_*\,k^{1/N}/\rho,\qquad
 c_*=(\eta^{\rm end}_{N,p}/D^{\rm end}_{N,p})^{1/p}.
\end{equation}
Moreover, for all sufficiently large $k$,
\[
 c_*(k/V)^{1/N}\le T_{k,p}(\Omega)\le C^*(k/V)^{1/N},
\]
where $C^*$ depends only on $N,p$ and the starting index may depend
on $\Omega$.
\end{theorem}

\begin{proof}
On the fixed unit $L^p$ sphere, we define
\[
 H_k(b)=\inf_{A\in\mathcal A_{k,1,p}(\Omega)}
       \sup_{u\in A}\bigl( Q_{1,p}(u)-bE_p(u)\bigr),
 \qquad b\in\R.
\]
The logarithmic gradient lower bound shows that these levels are
finite and that, for $|b|\le B$, bounded sublevels of
$ Q_{1,p}-bE_p$ have a uniform gradient bound. More explicitly, on
the sphere,
\[
  Q_{1,p}(u)-bE_p(u)
 \ge E_p(u)\ln(E_p(u)/D^{\rm end}_{N,p})-B E_p(u),
\]
whose right side tends to infinity with $E_p(u)$.
A single smooth trial sphere bounds $H_k(b)$ above uniformly on
each bounded interval of $b$. Hence the sets approaching its infimum
there have $E_p$ uniformly bounded. Comparing the same set at two
parameters proves
$|H_k(b)-H_k(d)|\le C_{B,k,\Omega}|b-d|$ for $b,d\in[-B,B]$.
Thus $H_k$ is locally Lipschitz continuous.

Since $E_p(u)\ge\mu^{\rm loc}_{1,p}(\Omega)>0$ on the sphere,
for $b_2>b_1$ we have
\[
 H_k(b_2)\le H_k(b_1)
       -(b_2-b_1)\mu^{\rm loc}_{1,p}(\Omega).
\]
Also $H_k(b)\to\infty$ as $b\to-\infty$, by the uniform lower
bound on $ Q_{1,p}$; a fixed smooth trial sphere gives
$H_k(b)\to-\infty$ as $b\to\infty$.
There is therefore exactly one zero $b_k$.
The dilation identity gives
$t^p\Lambda_{k,p}(t\Omega)=H_k(p\ln t)$, so
$T_{k,p}=\exp(b_k/p)$ and the sign assertions follow.
Monotonicity of $\Lambda_{k,p}$ in $k$ implies monotonicity of these
thresholds. For any fixed $t>0$, the levels on $t\Omega$ tend to
infinity, so their thresholds eventually exceed $t$.
The scaling rule follows by replacing $t\Omega$ with $tr\Omega$. {\color{newgreen}The levels do not increase when the domain is enlarged,} by zero extension,
which is an odd isometry in $L^p$ preserving the energy and admissible
compact sets. Their sign characterization then gives the asserted
domain monotonicity of $T_{k,p}$.

At a zero, the universal volume lower bound forces
\[
 \eta^{\rm end}_{N,p}
       \bigl(k/(T_{k,p}^{N}V)\bigr)^{p/N}
 \le D^{\rm end}_{N,p}.
\]
This proves the first inequality in \eqref{eq:crossing-bounds}.

For the upper inequality, we use the smooth bump trial sphere on $k$
disjoint cells of side $h$. Its gradient energy is exactly
$e_\varphi h^{-p}$, where $e_\varphi=\norm{\nabla\varphi}_p^p>0$.
The directional estimate in \eqref{eq:deficit} is valid for
all $0<r<h$, regardless of the size of $h$.
Using the finite-part identity with cutoff $h$ and discarding the
nonnegative far-field difference quotient gives, uniformly on this
sphere,
\[
 H_p(u)\ge-C h^{-p}+A_p(u)\ln h,\qquad
 \frac{ Q_{1,p}(u)}{E_p(u)}\le C_0-p\ln h.
\]
The constants depend only on $N,p$ and the fixed bump.
It follows that $H_k(b)<0$ when $b>C_0-p\ln h$,
and hence $T_{k,p}\le \exp(C_0/p)/h$.
For each $r<\rho$, we use cells in an interior cube with
$h=r/(\sqrt N\lceil k^{1/N}\rceil)$, and let $r\uparrow\rho$.
This proves the all-index upper estimate.
For large $k$, the interior cube count permits instead
$h=(V/(2k))^{1/N}$, giving the final volume-based upper estimate.
\end{proof}

\begin{corollary}[Dilation thresholds for the fractional logarithmic levels]\label{o:8.3}
\label{cor:frac-crossing}
For fixed $s\in(0,1)\setminus\{1/2\}$, every conclusion of
Theorem~\ref{thm:crossing} holds for $\lambda^{s+\log}_{k,p}$ with a
unique threshold $T_{k,s,p}(\Omega)$. The constants in its upper
bounds depend only on $N,s,p$, and the lower constant becomes
\[
 c_{*,s}=(\eta_{N,s,p}/D_{N,s,p})^{1/(sp)}.
\]
In particular, the thresholds have growth order $(k/V)^{1/N}$
for each fixed domain, with constants independent of its shape and
a possibly domain-dependent starting index.
\end{corollary}

\begin{proof}
We replace $( Q_{1,p},E_p)$ by $( Q_{s,p},F_{s,p})$ in the definition
of $H_k(b)$. Proposition~\ref{o:4.2} gives, on the unit sphere,
\[
  Q_{s,p}(u)-bF_{s,p}(u)
 \ge \frac{F_{s,p}(u)}s\ln(F_{s,p}(u)/D_{N,s,p})
       -bF_{s,p}(u).
\]
This controls $F_{s,p}$ on bounded sublevels for bounded $b$.
The preceding local Lipschitz and strict monotonicity arguments
therefore apply, using $\mu_{1,s,p}(\Omega)>0$ and
$t^{sp}\lambda^{s+\log}_{k,p}(t\Omega)=H_k(p\ln t)$.
The volume lower estimate gives $c_{*,s}$.

For the upper threshold estimate, we use the same smooth bumps, now
first in cells of unit side. We write $U=\sum_i a_i\varphi(\cdot-x_i)$
with $\sum_i|a_i|^p=1$. The disjoint-support estimate \eqref{e:4.10} gives
$ Q_{s,p}(U)\le P_{s,p}(U)\le2^{p-1}P_{s,p}(\varphi)$.
Restricting the fractional energy to pairs within each individual
cell gives
\[
 F_{s,p}(U)\ge\frac{C_{N,s,p}}2
 \int_{(0,1)^N\times(0,1)^N}
 \frac{|\varphi(x)-\varphi(y)|^p}{|x-y|^{N+sp}}\,dx\,dy>0.
\]
Both bounds are independent of $k$ and the coefficients.
After dilation to cells of side $h$, \eqref{e:4.16}--\eqref{e:4.17} imply
$ Q_{s,p}(u)/F_{s,p}(u)\le C_0-p\ln h$.
The inradius and interior-volume constructions in the preceding
proof now give the asserted upper bounds. Domain inclusion,
scaling, ordering and divergence of the thresholds follow in the
same way, using Theorem~\ref{o:1.1} for divergence of the levels.
\end{proof}

\begin{corollary}[A universal bound on nonpositive levels]\label{o:8.4}
\label{cor:nonpositive}
We count minimax indices, including repeated levels, and put
$n_{\le0}^{\rm end}(\Omega)=\#\{k\ge1:\Lambda_{k,p}(\Omega)\le0\}$.
Then
\[
 n_{\le0}^{\rm end}(\Omega)
 \le\left\lfloor
 V(D^{\rm end}_{N,p}/\eta^{\rm end}_{N,p})^{N/p}
 \right\rfloor.
\]
In particular, if
$V<(\eta^{\rm end}_{N,p}/D^{\rm end}_{N,p})^{N/p}$,
every endpoint level is strictly positive.
Likewise, for fixed $s<1$ as above,
\[
 \#\{k\ge1:\lambda^{s+\log}_{k,p}(\Omega)\le0\}
 \le\left\lfloor V(D_{N,s,p}/\eta_{N,s,p})^{N/(sp)}\right\rfloor.
\]
These estimates apply to all bounded Lipschitz domains and require
no diameter assumption.
\end{corollary}

\begin{proof}
The fixed-order envelope in \eqref{e:4.4} and the endpoint envelope in
Section~\ref{S:7} are strictly positive when their
argument exceeds the corresponding constant $D$. A nonpositive
level therefore forces
$\eta(k/V)^\alpha\le D$. We solve for $k$ and take the integer part.
If the bound is less than one there are no nonpositive indices.
\end{proof}
{\color{blue} \subsection{Stability and convergence rates of the critical dilation thresholds}
	\label{sec:threshold-stability}
	
	Now, we investigate the dependence of the critical dilation
	thresholds on the fractional order $s$. The quantitative
	convergence of the variational eigenvalues at both endpoints
	provides corresponding estimates for these thresholds.
	An additional feature is that the thresholds remain continuous
	across $s=1/2$, even when the normalization of the operator
	is discontinuous there.
	
	\begin{proposition}[Stability of the critical dilation thresholds]
		\label{prop:threshold-stability}
		Let $\Omega\subset\R^N$ be a bounded Lipschitz domain,
		$p>1$ and $k\ge1$. Let $T_{k,s,p}(\Omega)$ and
		$T_{k,p}(\Omega)$ be the critical dilation thresholds
		introduced in Corollary~\ref{o:8.3} and
		Theorem~\ref{o:8.2}, respectively. We set
		$$
		T_{k,0,p}(\Omega)
		:=
		\exp\left(\frac{\lambda^{\log}_{k,p}(\Omega)}{p}\right),
		\qquad
		T_{k,1,p}(\Omega):=T_{k,p}(\Omega).
		$$
		Then, the following assertions hold.
		
		\begin{enumerate}
			\item[(i)] As $s\uparrow1$, there exists a constant
			$C>0$, depending only on $N,p,\Omega$ and $k$, such that
			\begin{equation}
				\label{eq:threshold-one}
				\left|T_{k,s,p}(\Omega)-T_{k,1,p}(\Omega)\right|
				\le C(1-s)
			\end{equation}
			for $s$ sufficiently close to $1$.
			
			\item[(ii)] As $s\downarrow0$, we have
			\begin{equation}
				\label{eq:threshold-zero}
				\left|T_{k,s,p}(\Omega)-T_{k,0,p}(\Omega)\right|
				\le C\rho_{k,p}(s),
			\end{equation}
			where $\rho_{1,p}(s)=s$ for every $p>1$ and, for $k\ge2$,
			$$
			\rho_{k,p}(s)=
			\begin{cases}
				s^{4/((2-p)(6-p))}, & 1<p<p_*,\\
				s\ln(1/s), & p=p_*\text{ or }p=4,\\
				s, & p_*<p<4,\\
				s^{\theta_p}(\ln(1/s))^{1-\theta_p}, & p>4,
			\end{cases}
			$$
			with $p_*=4-2\sqrt2$ and $\theta_p=p/(2(p-2))$ for $p>4$.
			
			\item[(iii)] The map $s\mapsto T_{k,s,p}(\Omega)$ admits
			a continuous extension to $[0,1]$, including $s=1/2$.
			
			\item[(iv)] For $p=2$, the map
			$s\mapsto T_{k,s,2}(\Omega)$ is nondecreasing on $[0,1]$.
			In particular,
			\begin{equation}
				\label{eq:threshold-monotonicity}
				\exp\left(\frac{\lambda^{\log}_{k,2}(\Omega)}{2}\right)
				\le T_{k,s,2}(\Omega)
				\le T_{k,2}(\Omega).
			\end{equation}
		\end{enumerate}
	\end{proposition}
	
	\begin{proof}
		For simplicity, we write $T_s=T_{k,s,p}(\Omega)$
		for $0\le s\le1$ whenever the threshold is defined.
		
		\medskip
		\noindent\emph{Step 1. Identification of the threshold at $s=0$.}
		
		Let $a>0$ and set $u_a(x)=a^{-N/p}u(x/a)$.
		The identity~\eqref{e:cutR} holds for every
		$R>\operatorname{diam}\Omega$, as follows by integrating
		over the annulus between two admissible cutoffs.
		In particular, using the cutoffs $R$ and $aR$ on
		$\Omega$ and $a\Omega$, respectively, and the homogeneity
		of $K_0$, we obtain
		$$
		E_{aR}(u_a)=E_R(u).
		$$
		Consequently, we get
		$$
		Q_{0,p}(u_a)
		=
		Q_{0,p}(u)-p\ln a\,\norm{u}_p^p.
		$$
		The dilation $u\mapsto u_a$ is an odd homeomorphism
		between the corresponding unit energy spheres, with inverse
		given by dilation by $1/a$. Indeed, it preserves the $L^p$
		norm and the preceding cutoff identity gives continuity
		in both energy norms.
		Therefore, it preserves the admissible genus classes.
		Taking the minimax levels yields
		$$
		\lambda^{\log}_{k,p}(a\Omega)
		=
		\lambda^{\log}_{k,p}(\Omega)-p\ln a.
		$$
		Hence, the unique zero of
		$a\mapsto\lambda^{\log}_{k,p}(a\Omega)$ is
		$$
		T_0=\exp\left(\frac{\lambda^{\log}_{k,p}(\Omega)}{p}\right).
		$$
		
		\medskip
		\noindent\emph{Step 2. A uniform lower bound for the
			fractional energy.}
		
		We claim that there exists $c_0>0$, depending only on
		$N,p$ and $\Omega$, such that
		\begin{equation}
			\label{eq:uniform-fractional-threshold}
			F_{s,p}(u)\ge c_0
		\end{equation}
		for any $s\in(0,1)\setminus\{1/2\}$ and every
		$u\in X_{s,p}(\Omega)$ with $\norm{u}_p=1$.
		
		We set $D=1+\operatorname{diam}\Omega$.
		For $z\ne0$, let $n=\lceil D/|z|\rceil$.
		Since $n|z|\ge D$, the supports of $u$ and
		$u(\cdot+nz)$ are disjoint up to sets of measure zero.
		By telescoping and translation invariance of the $L^p$ norm,
		$$
		\begin{aligned}
			2^{1/p}
			&=\norm{u(\cdot+nz)-u}_p\\
			&\le\sum_{j=0}^{n-1}
			\norm{u(\cdot+(j+1)z)-u(\cdot+jz)}_p\\
			&=n\norm{u(\cdot+z)-u}_p.
		\end{aligned}
		$$
		Since $n\le1+D/|z|$, it follows that
		$$
		G_u(z)\ge c\min\{|z|^p,1\}
		$$
		for some $c>0$ independent of $s$ and $u$.
		Using~\eqref{e:2.4} and polar coordinates, we deduce
		$$
		\begin{aligned}
			F_{s,p}(u)
			&=\frac{C_{N,s,p}}2
			\int_{\R^N}\frac{G_u(z)}{|z|^{N+sp}}\,dz\\
			&\ge c C_{N,s,p}
			\left(
			\int_0^1 r^{p-sp-1}\,dr
			+\int_1^\infty r^{-sp-1}\,dr
			\right)\\
			&=c C_{N,s,p}
			\left(\frac1{p(1-s)}+\frac1{sp}\right)\\
			&=\frac{c C_{N,s,p}}{ps(1-s)}.
		\end{aligned}
		$$
		By~\eqref{e:2.1}, the quotient
		$C_{N,s,p}/(s(1-s))$ has positive finite limits
		at both endpoints and positive one-sided limits at $s=1/2$.
		It is continuous and strictly positive on each branch.
		This proves~\eqref{eq:uniform-fractional-threshold}.
		
		\medskip
		\noindent\emph{Step 3. A quantitative estimate for the zeros.}
		
		For $b\in\R$ and $s\in(0,1)\setminus\{1/2\}$, let us define
		$$
		H_{k,s,p}(b)
		=
		\inf_{A\in\mathcal A_{k,s,p}(\Omega)}
		\sup_{u\in A}
		\bigl(Q_{s,p}(u)-bF_{s,p}(u)\bigr),
		$$
		where $\mathcal A_{k,s,p}(\Omega)$ denotes the admissible
		genus class in~\eqref{e:4.1}.
		The dilation identity~\eqref{e:4.17} gives
		$$
		H_{k,s,p}(b)
		=
		e^{sb}\lambda^{s+\log}_{k,p}(e^{b/p}\Omega).
		$$
		In particular, we have
		$$
		H_{k,s,p}(p\ln T_s)=0.
		$$
		For $b_2>b_1$, estimate~\eqref{eq:uniform-fractional-threshold}
		implies
		$$
		Q_{s,p}(u)-b_2F_{s,p}(u)
		\le Q_{s,p}(u)-b_1F_{s,p}(u)-c_0(b_2-b_1)
		$$
		on the unit sphere. Taking the supremum and then the
		infimum yields
		$$
		H_{k,s,p}(b_2)
		\le H_{k,s,p}(b_1)-c_0(b_2-b_1).
		$$
		Applying this inequality to $p\ln T_s$ and $p\ln a$,
		in the appropriate order, gives for every $a>0$
		\begin{equation}
			\label{eq:threshold-residual}
			pc_0\left|\ln\frac{T_s}{a}\right|
			\le a^{sp}
			\left|\lambda^{s+\log}_{k,p}(a\Omega)\right|.
		\end{equation}
		
		\medskip
		\noindent\emph{Step 4. Convergence rates at both endpoints.}
		
		Taking $a=T_1$ in~\eqref{eq:threshold-residual}
		and using $\Lambda_{k,p}(T_1\Omega)=0$, we obtain
		from Theorem~\ref{v:allrate}
		$$
		\begin{aligned}
			pc_0\left|\ln\frac{T_s}{T_1}\right|
			&\le T_1^{sp}
			\left|\lambda^{s+\log}_{k,p}(T_1\Omega)
			-\Lambda_{k,p}(T_1\Omega)\right|\\
			&\le C(1-s).
		\end{aligned}
		$$
		Similarly, taking $a=T_0$ and using Step~1 together with
		Theorems~\ref{v:5.7} and~\ref{v:zero-law}, we get
		$$
		\begin{aligned}
			pc_0\left|\ln\frac{T_s}{T_0}\right|
			&\le T_0^{sp}
			\left|\lambda^{s+\log}_{k,p}(T_0\Omega)
			-\lambda^{\log}_{k,p}(T_0\Omega)\right|\\
			&\le C\rho_{k,p}(s).
		\end{aligned}
		$$
		Since both logarithmic errors tend to zero, the local
		Lipschitz continuity of the exponential function gives
		\eqref{eq:threshold-one} and~\eqref{eq:threshold-zero}.
		
		\medskip
		\noindent\emph{Step 5. Continuity at interior orders.}
		
		Let us fix $s_0\in(0,1)\setminus\{1/2\}$.
		Taking $a=T_{s_0}$ in~\eqref{eq:threshold-residual}
		and applying Theorem~\ref{o:5.6} to the fixed domain
		$T_{s_0}\Omega$ gives
		$$
		\lim_{s\to s_0}T_s=T_{s_0}.
		$$
		
		It remains to consider $s_0=1/2$.
		Let $T_{1/2}$ be the unique threshold associated with
		the smooth extension of the first branch of~\eqref{e:2.1}
		at $s=1/2$.
		The proof of Corollary~\ref{o:8.3} applies to this branch
		at the fixed order $1/2$, since its normalization is positive
		and the kernel retains the form~\eqref{e:2.3}.
		
		The two branches of the normalization differ by the positive
		factor $\mathfrak r_p$, which is independent of $s$.
		Their logarithmic energies are therefore proportional,
		and their variational eigenvalues have the same zeros.
		By the discussion following Theorem~\ref{o:5.6},
		$$
		\lim_{s\to(1/2)^-}
		\lambda^{s+\log}_{k,p}(T_{1/2}\Omega)
		=
		\lim_{s\to(1/2)^+}
		\lambda^{s+\log}_{k,p}(T_{1/2}\Omega)
		=0.
		$$
		Applying~\eqref{eq:threshold-residual} with $a=T_{1/2}$
		proves continuity at $s=1/2$.
		
		\medskip
		\noindent\emph{Step 6. Monotonicity in the quadratic case.}
		
		Let $p=2$ and $0<s<s'<1$.
		By Proposition~\ref{v:9.2},
		$$
		0=\lambda^{s+\log}_{k,2}(T_s\Omega)
		\le\lambda^{s'+\log}_{k,2}(T_s\Omega).
		$$
		The sign characterization of Corollary~\ref{o:8.3}
		then yields $T_s\le T_{s'}$, with the continuous extension
		understood at $1/2$.
		Passing to the limits at both endpoints proves
		\eqref{eq:threshold-monotonicity}.
\end{proof}}

\section{Norm resolvent convergence in the quadratic case}\label{S:9}\label{sec:quad}
\begin{vadd}
For $p=2$ this section proves norm resolvent convergence (Theorem \ref{thm:resolvent}),
monotonicity of the levels in $s$ (Proposition \ref{v:9.2}) and, for every bounded Lipschitz $\Omega$, the rate $O(1-s)$
with the exact first-order term (Theorems \ref{v:9.13}--\ref{v:9.15}){\color{newgreen} and a first-order expansion of the resolvents in operator norm with remainder $O((1-s)^2)$ (Proposition~\ref{prop:resolvent-expansion})}.
\end{vadd}
\par
Let $L_s$ be the self-adjoint zero-exterior operator associated with
$ Q_{s,2}$ and let $L_1$ be the operator associated with $ Q_{1,2}$ in
Theorem~\ref{o:6.3}(iv). Thus the whole-space symbol defining the latter
zero-exterior form is $|\xi|^2\ln|\xi|^2$.

\begin{theorem}\label{o:9.1}\label{thm:resolvent}
For every fixed $\zeta>1/e$, when $s$ is sufficiently close to one,

\begin{equation}\label{eq:resolvent}
 \norm{(L_s+\zeta I)^{-1}-(L_1+\zeta I)^{-1}}
 _{\mathcal L(L^2(\Omega))}\longrightarrow0\qquad(s\uparrow1).
\end{equation}
Consequently the spectral projections corresponding to any isolated
finite cluster of endpoint eigenvalues converge in operator norm.
For a simple endpoint eigenvalue, normalized real eigenfunctions can
be chosen to converge in $L^2$, after choosing their signs.
\end{theorem}

\begin{proof}
With $t=|\xi|^2$, the Fourier representation and
$\min_{t>0}t^s\ln t=-1/(es)$ give
\[
  Q_{s,2}(u)\ge-\frac1{es}\norm u_2^2,\qquad
  Q_{1,2}(u)\ge-\frac1e\norm u_2^2.
\]
We choose $s_0<1$ with $1/(es_0)<\zeta$, and put $C=1/(es_0)$.
These forms then have the common lower bound $-C$ for $s\ge s_0$ and
the endpoint, with $\zeta-C>0$.
We write $R_s=(L_s+\zeta I)^{-1}$. Let $s_n\uparrow1$, and suppose that
$f_n\rightharpoonup f$ in $L^2$. The vector $u_n=R_{s_n}f_n$ is the
unique minimizer of
\[
 J_n(v)= Q_{s_n,2}(v)+\zeta\norm{v}_2^2-2(f_n,v)_{L^2}.
\]
The inequality $J_n(u_n)\le J_n(0)=0$ and the common lower bound give
\[
 (\zeta-C)\norm{u_n}_2^2\le2\norm{f_n}_2\norm{u_n}_2.
\]
Hence the norms are bounded. The same inequality gives an upper bound
on $ Q_{s_n,2}(u_n)$. By Theorem~\ref{o:6.3}(ii), a subsequence converges
strongly in $L^2$ to some $u$.
The liminf inequality of Theorem~\ref{o:6.3}(i), together with
$(f_n,u_n)\to(f,u)$, gives
\[
  Q_{1,2}(u)+\zeta\norm{u}_2^2-2(f,u)
 \le\liminf_n J_n(u_n).
\]
For every $v\in X_{1,2}$ the constant recovery sequence gives
$J_n(v)\to J_1(v)$.  Therefore, minimality implies $J_1(u)\le J_1(v)$
for every such $v$. Strict convexity of the shifted quadratic form
identifies $u=R_1f$. Uniqueness shows that the entire sequence satisfies
$R_{s_n}f_n\to R_1f$ strongly.

If \eqref{eq:resolvent} failed, there would be unit vectors $f_n$ and
$s_n\uparrow1$ for which $\norm{(R_{s_n}-R_1)f_n}_2$ stays bounded
away from zero. We pass to a weakly convergent subsequence $f_n\rightharpoonup f$.
The preceding argument gives $R_{s_n}f_n\to R_1f$.
Compactness of $R_1$ gives $R_1f_n\to R_1f$, a contradiction.

Finally, isolated finite clusters of eigenvalues of $L_1$ correspond,
under $\lambda\mapsto(\lambda+\zeta)^{-1}$, to isolated nonzero
clusters of the compact self-adjoint operator $R_1$. The contour
formula for their projections and norm convergence of $R_s$ give
norm convergence of these projections, with the same finite rank for
$s$ close to one. Projecting a normalized eigenfunction onto a
converging one-dimensional spectral subspace and normalizing proves
the last assertion.
\end{proof}

\begin{vadd}
\subsection{\texorpdfstring{Monotone convergence in $s$ for $p=2$}{Monotone convergence in s for p=2}}\label{S:9.1}\label{sec:mono}

We write $r=|\xi|^2$ and $m_s(r)=r^s\ln r$ for $0<s\le1$, so that $Q_{s,2}(u)=\int m_s(|\xi|^2)|\hat u|^2d\xi$ (see Section~\ref{S:6.7}) and $Q_{1,2}$ is the endpoint form.

\begin{proposition}\label{o:9.2}\label{v:9.2}
Let $p=2$ and $0<s<s'\le1$. Then $X_{s',2}(\Omega)\subset X_{s,2}(\Omega)$, $Q_{s,2}\le Q_{s',2}$ on $X_{s',2}(\Omega)$, and for every $k$
\[\lambda^{s+\log}_{k,2}(\Omega)\ \le\ \lambda^{s'+\log}_{k,2}(\Omega)\ \le\ \Lambda_{k,2}(\Omega),\qquad \lambda^{s+\log}_{k,2}(\Omega)\uparrow\Lambda_{k,2}(\Omega)\ \ (s\uparrow1).\]
Moreover, for $\zeta>1/(es_0)$ the resolvents are ordered: $(L_s+\zeta)^{-1}\ge(L_{s'}+\zeta)^{-1}\ge(L_1+\zeta)^{-1}$ for $s_0\le s<s'\le1$.
\end{proposition}

\emph{Proof.} Since $\partial_s m_s(r)=r^s(\ln r)^2\ge0$, we have $m_s(r)\le m_{s'}(r)$ for every $r>0$, hence also $m_s^+\le m_{s'}^+$. The domain $X_{s,2}(\Omega)$ consists of the $u\in L^2$ vanishing off $\Omega$ with $\int m_s^+|\hat u|^2<\infty$; the negative part satisfies $m_s^-\le1/(es)$ and is harmless. So $X_{s'}\subset X_s$ and, integrating the pointwise inequality, $Q_s\le Q_{s'}$ on $X_{s'}$. In the Courant--Fischer form (valid because each form is closed, lower bounded and has compact resolvent, Section~\ref{S:6.7})
\[\lambda^{s+\log}_{k,2}=\min_{V\subset X_s,\ \dim V=k}\ \max_{u\in V,\ \|u\|_2=1}Q_s(u),\]
any $k$-dimensional $V\subset X_{s'}$ is admissible for $s$ and $\max_VQ_s\le\max_VQ_{s'}$; minimizing over $V$ gives $\lambda_k(s)\le\lambda_k(s')$. Letting $s'\uparrow1$ and using Theorem~\ref{o:1.5} gives $\lambda_k(s)\le\Lambda_k$ and the monotone limit. Form order $q_s\le q_{s'}$ with $D(q_{s'})\subset D(q_s)$ means $L_s\le L_{s'}$, which reverses for resolvents (Kato \cite[Thm.\ VI.2.21]{kato}); the shift $\zeta>1/(es_0)$ makes all operators involved positive. \hfill$\square$

\textbf{Consequences.} (a) Every lower bound proved for $\lambda_{k,2}^{s+\log}(\Omega)$ at a fixed $s<1$ (Theorem~\ref{o:1.1}, Proposition~\ref{o:4.5}) is automatically a lower bound for $\Lambda_{k,2}(\Omega)$, and $\Lambda_{k,2}=\sup_{s<1}\lambda_{k,2}^{s+\log}$. (b) The convergence in Theorem~\ref{o:1.5} for $p=2$ is monotone, and ``$s$ sufficiently close to one'' in Theorem~\ref{o:9.1} can be taken as any $s\ge s_0>1/(e\zeta)$, with a one-sided operator inequality in addition to norm convergence.

\begin{remark}[Comparison of the symbols]\label{o:9.3}\label{v:9.3}
Let $\tfrac12<s<1$, $t=1-s$. Then $m_1-m_s=r^s(r^t-1)\ln r\le t\,r(\ln r)^2$ for $r\ge1$ (we use $e^x-1\le xe^x$), and $m_1-m_s\le t\,r^s(\ln r)^2\le 16t/e^2$ for $r<1$. For $p\neq2$ there is no analogue of the pointwise order $m_s\le m_{s'}$ (the normalization $C_{N,s,p}$ and the sign-changing kernel interfere), so monotonicity is stated for $p=2$ only.
\end{remark}
\end{vadd}

\begin{vadd}
\subsection{\texorpdfstring{The rate $O(1-s)$ for $p=2$}{The rate O(1-s) for p=2}}\label{S:9.6}\label{sec:rate}

Let $p=2$, $\Omega$ bounded Lipschitz, $t=1-s$, $L_s$ the operator of the form $Q_{s,2}$ on $X_{s,2}(\Omega)$, $R_s=(L_s+1)^{-1}$, $r=|\xi|^2$, $W_s(r)=(m_s(r)+1)^{-1}$. By Proposition \ref{v:9.2}, $R_s\ge R_1$ for $\frac12\le s<1$.

The proof uses one regularity property of the single operator $L_1$: for some $\varepsilon'\in(0,\frac12)$ there is $C$ with $\|R_1f\|_{H^{1+\varepsilon'}(\mathbb R^N)}\le C\|f\|_{L^2(\Omega)}$ for all $f\in L^2(\Omega)$ (functions of $X_{1,2}$ extended by zero). This is Theorem~\ref{v:9.14}, whose proof does not use the present subsection.

\begin{theorem}\label{o:9.13}\label{v:9.13}
There are $C>0$ and $s_0\in(0,1)$ such that $\|R_s-R_1\|\le C(1-s)$ for $s\in[s_0,1)$. Consequently, for every $k$ (no simplicity assumption)
\[0\le\Lambda_{k,2}(\Omega)-\lambda_{k,2}^{s+\log}(\Omega)\le C\,(\Lambda_{k,2}+1)^2\,(1-s).\]
\end{theorem}

\emph{Proof.} \emph{Step 1 (duality).} Let $f\in L^2(\Omega)$ and $g$ a distribution on $\mathbb R^N$ with $g=f$ on $\Omega$ and $\int|\hat g|^2W_s<\infty$. Since $C_c^\infty(\Omega)$ is dense in $X_s$ for the form norm (see Lemma~\ref{o:3.3}), and $u\mapsto\int\hat g\,\bar{\hat u}$ is continuous in that norm, $\langle f,u\rangle=\int\hat g\,\overline{\hat u}$ for $u\in X_s$. With $u=R_sf$ we get $\langle R_sf,f\rangle=\int(m_s+1)|\hat u|^2=\langle f,u\rangle\le(\int|\hat g|^2W_s)^{1/2}\langle f,u\rangle^{1/2}$, i.e.
\[\langle R_sf,f\rangle\le\int|\hat g|^2W_s\,d\xi .\]
\emph{Step 2 (optimal extension at $s=1$).} Let $w=R_1f$ and $g^*:=(m_1(D)+1)w$, i.e.\ $\hat g^*=(m_1+1)\hat w$. Then $g^*=f$ on $\Omega$ (weak equation tested with $C_c^\infty(\Omega)$) and $\int|\hat g^*|^2W_1=\int(m_1+1)|\hat w|^2=\langle R_1f,f\rangle$.

\emph{Step 3 (symbol estimate).} Let $0<\varepsilon<\varepsilon'$ and $t\le\varepsilon$. Then $0\le W_s-W_1=\frac{m_1-m_s}{(m_s+1)(m_1+1)}\le C\,t\,(1+r)^{-1+\varepsilon}$ for all $r>0$. For $r<e$, we use $m_1-m_s\le Ct$ (Remark \ref{v:9.3}; for $1\le r<e$ also $r\ln^2r\le e$) and $m_{s},m_1\ge-\frac2e$, so the denominators are $\ge c>0$. For $e\le r\le e^{1/t}$: $m_1-m_s\le t\,r\ln^2r$, the denominator is $\ge r^s\ln r\cdot r\ln r$, so $W_s-W_1\le t\,r^{-s}=t\,r^{-1}r^t\le e\,t\,r^{-1}$. For $r>e^{1/t}$: $W_s-W_1\le W_s\le\frac1{r^s\ln r}\le t\,r^{-1+t}\le t\,r^{-1+\varepsilon}$.

\emph{Step 4.} By Steps 1--3, for $t\le\varepsilon$,
\begin{align*}
0\le\langle(R_s-R_1)f,f\rangle&\le\int|\hat g^*|^2(W_s-W_1)\le Ct\int(1+r)^{-1+\varepsilon}(m_1+1)^2|\hat w|^2\\
&\le C't\int(1+r)^{1+\varepsilon'}|\hat w|^2\le C''t\|f\|_2^2,
\end{align*}
using $(m_1+1)^2\le C(1+r)^2\ln^2(e+r)$ and $\varepsilon<\varepsilon'$. As $R_s-R_1\ge0$, $\|R_s-R_1\|\le C''t$. The eigenvalues of $R_s$ and $R_1$, in decreasing order, are $(\lambda_k(s)+1)^{-1}$ and $(\Lambda_k+1)^{-1}$, and by Weyl's inequality for compact self-adjoint operators $(\lambda_k(s)+1)^{-1}-(\Lambda_k+1)^{-1}\le\|R_s-R_1\|$. Multiplying by $(\lambda_k(s)+1)(\Lambda_k+1)\le(\Lambda_k+1)^2$ gives the claim. \hfill$\square$
\end{vadd}

\begin{vadd}
\subsection{\texorpdfstring{The rate and the exact first-order term on Lipschitz domains ($p=2$)}{The rate and the exact first-order term on Lipschitz domains (p=2)}}\label{S:9.7}\label{sec:rate2}

Throughout $\Omega$ is a bounded Lipschitz domain, $r=|\xi|^2$, $a(u,v)=\int(m_1(r)+1)\hat u\bar{\hat v}\,d\xi$ on $X=X_{1,2}(\Omega)$, and $H^1_{\log}=\{u\in L^2(\mathbb R^N):\int(1+r)\ln(e{+}r)|\hat u|^2<\infty\}$. We note that $m_1+1\ge r$, so $a(v)\ge\|\nabla v\|_2^2$ and $a(v)\ge c\|v\|_2^2$.

\begin{theorem}\label{o:9.14}\label{v:9.14}
For every $\varepsilon'\in(0,\frac12)$ there is $C$ with $\|R_1f\|_{H^{1+\varepsilon'}(\mathbb R^N)}\le C\|f\|_{L^2(\Omega)}$ for all $f\in L^2(\Omega)$.
\end{theorem}

\emph{Proof.} See Appendix~\ref{app:reg}. \vnewt{Difference quotients along translations into the domain were used for elliptic equations on Lipschitz domains by Savar\'e \cite{savare}; what is new here is the treatment of the logarithmic form.} In outline: the key estimate is $a(u\circ\Phi_\tau^{-1})\le(1+C\tau)a(u)$ for diffeomorphisms $\Phi_\tau=\mathrm{id}+\tau Y$ (Lemma \ref{v:A.1}); applied to translations in directions pointing into $\Omega$, which exist in every Lipschitz chart, it bounds the energy of the difference quotients of $R_1f$ by $C\tau\|f\|^2$, and a Fourier characterization of $H^{1+\gamma/2}$ finishes the proof. $\square$

\begin{theorem}\label{o:9.15}\label{v:9.15}
Let $p=2$ and $\Omega$ be a bounded Lipschitz domain. (i) There is $s_0<1$ such that for every $k$ there is $C_k$ with $0\le\Lambda_{k}-\lambda_k^{s+\log}\le C_k(1-s)$, $s\in[s_0,1)$. (ii) If $\Lambda_k$ is simple with normalized eigenfunction $\varphi_k$, then $c_k:=\int r\ln^2r\,|\hat\varphi_k|^2d\xi<\infty$ and
\[\Lambda_k-\lambda_k^{s+\log}=\bigl(c_k+o(1)\bigr)(1-s)\qquad(s\uparrow1).\]
(iii) If $\Lambda=\Lambda_m=\dots=\Lambda_k$ is a maximal cluster with eigenspace $E$ ($q=k-m+1$), then the numbers $(\Lambda-\lambda_j^{s+\log})/(1-s)$, $j=m,\dots,k$, converge as $s\uparrow1$ to the eigenvalues, {\color{revisiongreen}in decreasing order and with multiplicity}, of the quadratic form $\varphi\mapsto\int r\ln^2r|\hat\varphi|^2d\xi$ on $E$ with respect to the $L^2(\Omega)$ inner product.
\end{theorem}

\emph{Proof.} (i) is Theorems \ref{v:9.13} and \ref{v:9.14}. (ii) Let $f\in L^2(\Omega)$, $w=R_1f$, $t=1-s$. Testing $R_s$ with $w\in X_1\subset X_s$ gives $\langle(R_s-R_1)f,f\rangle\ge\int(m_1-m_s)|\hat w|^2$, and Steps 1--2 of Theorem \ref{v:9.13} give $\le\int(m_1-m_s)\frac{m_1+1}{m_s+1}|\hat w|^2$. After dividing by $t$, we see that both bounds converge to $\beta(f)=\int r\ln^2r|\hat w|^2$, by dominated convergence with the majorant $C(1+r)^{1+\varepsilon}|\hat w|^2\in L^1$ (Theorem \ref{v:9.14}). So $B_t=(R_s-R_1)/t$ is bounded uniformly, $\|B_t\|\le C$, and $\langle B_tf,f\rangle\to\beta(f)$. For a simple eigenvalue $\mu=(\Lambda_k+1)^{-1}$ of $R_1$ with eigenvector $\varphi_k$, perturbation theory (second-order Kato bound \cite{kato}, $\|B_t\|\le C$) gives the eigenvalue $(\lambda_k(s)+1)^{-1}=\mu+t\langle B_t\varphi_k,\varphi_k\rangle+O(t^2)=\mu+t\beta(\varphi_k)+o(t)$, and $\beta(\varphi_k)=c_k/(\Lambda_k+1)^2$ because $\hat w=\hat\varphi_k/(\Lambda_k+1)$. Solving for $\Lambda_k-\lambda_k$ gives (ii). (iii) The same argument with Kato's first-order formula for an isolated eigenvalue of multiplicity $q$ in place of the simple case: the $q$ eigenvalues of $R_1+tB_t$ near $\mu$ equal $\mu+t\,\sigma_i(PB_tP)+O(t^2)$, $P$ the spectral projection onto $E$, and $\langle B_t\varphi,\psi\rangle\to\beta(\varphi,\psi)$ on the finite-dimensional space $E$ (polarization), so $PB_tP\to\beta|_E$, and the conversion $\lambda=\mu^{-1}-1$ multiplies the first-order term by $(\Lambda+1)^2$. $\square$

\textbf{Remarks.} (a) {\color{revisiongreen}This gives the rate on bounded Lipschitz domains, the finite coefficient $c_k$, and the first-order splitting of multiple eigenvalues.} (b) Regularity of $\partial\Omega$ beyond Lipschitz is not used: Step 2 of the proof (Appendix~\ref{app:reg}) needs only the existence of $N$ independent inward directions in each chart, which the Lipschitz graph provides. (c) The proof is for $p=2$; it uses the Fourier representation of the form. For $p\ne2$, we obtain the first-order term for $k=1$ and the rate $O(1-s)$ for every $k$ by different methods in Theorems \ref{v:rate} and \ref{v:allrate}.
\end{vadd}

{\color{blue}\begin{proposition}[First-order expansion in operator norm
		and quadratic remainder]
		\label{prop:resolvent-expansion}
		Let $p=2$ and let $\Omega\subset\R^N$ be a bounded
		Lipschitz domain. We set
		$$
		R_s=(L_s+I)^{-1},\qquad R_1=(L_1+I)^{-1}.
		$$
		There exists a bounded, nonnegative, self-adjoint operator
		$\mathcal B$ on $L^2(\Omega)$, defined by
		\begin{equation}
			\label{eq:operator-B}
			\langle\mathcal Bf,g\rangle
			=
			\int_{\R^N}
			|\xi|^2\ln^2(|\xi|^2)
			\widehat{R_1f}(\xi)
			\overline{\widehat{R_1g}(\xi)}\,d\xi,
		\end{equation}
		such that
		\begin{equation}
			\label{eq:resolvent-remainder}
			\norm{R_s-R_1-(1-s)\mathcal B}_{\mathcal L(L^2(\Omega))}
			\le C(1-s)^2
		\end{equation}
		for $s$ sufficiently close to $1$.
		
		Moreover, let
		$\Lambda=\Lambda_{m,2}(\Omega)=\dots=
		\Lambda_{m+d-1,2}(\Omega)$
		be an endpoint eigenvalue of multiplicity $d$,
		with eigenspace $E$. Let $c_1\ge\dots\ge c_d$
		be the eigenvalues, counted with multiplicity,
		of the quadratic form
		$$
		\varphi\longmapsto
		\int_{\R^N}|\xi|^2\ln^2(|\xi|^2)
		|\widehat\varphi(\xi)|^2\,d\xi
		$$
		on $E$, relative to the $L^2(\Omega)$ inner product.
		Then, for $j=1,\ldots,d$,
		\begin{equation}
			\label{eq:eigenvalue-quadratic-remainder}
			\lambda^{s+\log}_{m+j-1,2}(\Omega)
			=
			\Lambda-(1-s)c_j+O((1-s)^2)
			\qquad\text{as }s\uparrow1.
		\end{equation}
	\end{proposition}
	
	\begin{proof}
		We use the notation of Section~\ref{sec:rate2}.
		We set $t=1-s$, $r=|\xi|^2$ and
		$$
		m_s(r)=r^s\ln r,\qquad
		b(r)=r\ln^2r,\qquad
		D_t(r)=m_1(r)-m_{1-t}(r).
		$$
		All Fourier transforms below are taken after extension
		by zero outside $\Omega$.
		
		\medskip
		\noindent\emph{Step 1. Boundedness of the first-order operator.}
		
		Let us fix $\delta\in(0,1/2)$.
		Since
		$$
		0\le b(r)\le C_\delta(1+r)^{1+\delta},
		\qquad r>0,
		$$
		Theorem~\ref{v:9.14} gives
		$$
		\begin{aligned}
			\int_{\R^N}b(r)|\widehat{R_1f}|^2\,d\xi
			&\le C_\delta
			\norm{R_1f}_{H^{1+\delta}(\R^N)}^2\\
			&\le C\norm f_{L^2(\Omega)}^2.
		\end{aligned}
		$$
		By the Cauchy--Schwarz inequality, the sesquilinear form
		in~\eqref{eq:operator-B} is bounded and Hermitian.
		The Riesz representation theorem therefore defines
		a bounded self-adjoint operator $\mathcal B$.
		Its nonnegativity follows from $b\ge0$.
		
		\medskip
		\noindent\emph{Step 2. A two-sided variational estimate.}
		
		Let $f\in L^2(\Omega)$ and put $w=R_1f$.
		For $s$ sufficiently close to $1$, the shifted form
		$Q_{s,2}+\norm{\cdot}_2^2$ is strictly positive.
		The variational characterization of the resolvent gives
		$$
		\langle R_sf,f\rangle
		=
		\sup_{v\in X_{s,2}(\Omega)}
		\left(
		2\operatorname{Re}\langle f,v\rangle
		-Q_{s,2}(v)-\norm v_2^2
		\right).
		$$
		Since $w\in X_{1,2}(\Omega)\subset X_{s,2}(\Omega)$,
		using $w$ as a competitor yields
		$$
		\langle(R_s-R_1)f,f\rangle
		\ge
		\int_{\R^N}D_t(r)|\widehat w|^2\,d\xi.
		$$
		On the other hand, Steps~1 and~2 in the proof of
		Theorem~\ref{v:9.13}, with the extension
		$\widehat{g^*}=(m_1+1)\widehat w$, give
		$$
		\langle R_sf,f\rangle
		\le
		\int_{\R^N}
		\frac{(m_1+1)^2}{m_s+1}
		|\widehat w|^2\,d\xi.
		$$
		Subtracting
		$$
		\langle R_1f,f\rangle
		=
		\int_{\R^N}(m_1+1)|\widehat w|^2\,d\xi
		$$
		and using
		$$
		D_t\frac{m_1+1}{m_s+1}
		=
		D_t+\frac{D_t^2}{m_s+1},
		$$
		we obtain
		\begin{equation}
			\label{eq:resolvent-sandwich}
			\begin{aligned}
				0
				&\le\langle(R_s-R_1)f,f\rangle
				-\int_{\R^N}D_t(r)|\widehat w|^2\,d\xi\\
				&\le
				\int_{\R^N}\frac{D_t(r)^2}{1+m_s(r)}
				|\widehat w|^2\,d\xi.
			\end{aligned}
		\end{equation}
		The integrability of the upper bound also follows from
		the estimates below.
		
		\medskip
		\noindent\emph{Step 3. Uniform control of the symbol remainder.}
		
		We claim that, for $0<t<\delta/2$ and every $r>0$,
		\begin{equation}
			\label{eq:symbol-quadratic-remainder}
			|D_t(r)-tb(r)|
			+\frac{D_t(r)^2}{1+m_s(r)}
			\le C_\delta t^2(1+r)^{1+\delta}.
		\end{equation}
		
		First, let $0<r\le e$. Since
		$$
		\partial_s m_s(r)=r^s\ln^2r,
		\qquad
		\partial_s^2m_s(r)=r^s\ln^3r,
		$$
		both derivatives are uniformly bounded on
		$(0,e]\times[1/2,1]$ in the variables $(r,s)$.
		Moreover,
		$$
		1+m_s(r)\ge1-\frac{1}{es}\ge1-\frac2e>0.
		$$
		Taylor's formula therefore yields
		$$
		|D_t(r)-tb(r)|\le Ct^2,
		\qquad
		\frac{D_t(r)^2}{1+m_s(r)}\le Ct^2.
		$$
		
		Next, let $r\ge e$. Taylor's formula and the monotonicity
		of $r^s$ with respect to $s$ imply
		$$
		0\le D_t(r)\le tr\ln^2r,
		$$
		and
		$$
		|D_t(r)-tb(r)|
		\le\frac{t^2}{2}r\ln^3r.
		$$
		Since $1+m_s(r)\ge r^{1-t}\ln r$, we also have
		$$
		\frac{D_t(r)^2}{1+m_s(r)}
		\le t^2r^{1+t}\ln^3r.
		$$
		For $0<t<\delta/2$, the estimate
		$$
		r^{1+t}\ln^3r
		\le C_\delta r^{1+\delta}
		$$
		follows from the boundedness of
		$r^{-\delta/2}\ln^3r$ on $[e,\infty)$.
		Combining the two ranges proves
		\eqref{eq:symbol-quadratic-remainder}.
		
		\medskip
		\noindent\emph{Step 4. Expansion in operator norm.}
		
		Combining~\eqref{eq:operator-B},
		\eqref{eq:resolvent-sandwich} and
		\eqref{eq:symbol-quadratic-remainder}, we find
		$$
		\begin{aligned}
			\left|
			\langle(R_s-R_1-t\mathcal B)f,f\rangle
			\right|
			&\le
			\int_{\R^N}
			\left(
			|D_t-tb|+\frac{D_t^2}{1+m_s}
			\right)|\widehat w|^2\,d\xi\\
			&\le C_\delta t^2
			\int_{\R^N}(1+r)^{1+\delta}
			|\widehat w|^2\,d\xi\\
			&\le Ct^2\norm f_{L^2(\Omega)}^2,
		\end{aligned}
		$$
		where the last inequality follows from
		Theorem~\ref{v:9.14}.
		Since $R_s-R_1-t\mathcal B$ is self-adjoint,
		taking the supremum over the unit sphere of $L^2(\Omega)$
		proves~\eqref{eq:resolvent-remainder}.
		
		\medskip
		\noindent\emph{Step 5. Expansion of the eigenvalues.}
		
		Let $\mu=(1+\Lambda)^{-1}$ and $A=R_1$.
		Relative to the orthogonal decomposition
		$L^2(\Omega)=E\oplus E^\perp$, we write
		$$
		A=
		\begin{pmatrix}
			\mu I&0\\
			0&A_0
		\end{pmatrix},
		\qquad
		\mathcal B=
		\begin{pmatrix}
			B_{11}&B_{12}\\
			B_{12}^*&B_{22}
		\end{pmatrix}.
		$$
		Since $\mu$ is an isolated eigenvalue of $A$,
		the operator $\mu I-A_0$ is boundedly invertible
		on $E^\perp$. We define
		$$
		K=-B_{12}(\mu I-A_0)^{-1},
		\qquad
		J=
		\begin{pmatrix}
			0&K\\
			-K^*&0
		\end{pmatrix}.
		$$
		The operator $J$ is bounded and skew-adjoint,
		so $e^{tJ}$ is unitary.
		By~\eqref{eq:resolvent-remainder}, expansion in operator
		norm yields
		$$
		\begin{aligned}
			e^{-tJ}R_se^{tJ}
			&=A+t(\mathcal B+AJ-JA)+O(t^2)\\
			&=
			\begin{pmatrix}
				\mu I+tB_{11}&0\\
				0&A_0+tB_{22}
			\end{pmatrix}
			+O(t^2),
		\end{aligned}
		$$
		where the off-diagonal terms vanish by the choice of $K$.
		
		Since $\mu$ is isolated, the spectrum of
		$A_0+tB_{22}$ remains at a fixed positive distance
		from $\mu$ for sufficiently small $t$.
		The minmax principle and the invariance of the spectrum
		under unitary conjugation imply that the $d$ ordered
		eigenvalues of $R_s$ near $\mu$ differ from those of
		$\mu I+tB_{11}$ by $O(t^2)$.
		
		For $\varphi,\psi\in E$, we have
		$R_1\varphi=\mu\varphi$ and $R_1\psi=\mu\psi$.
		Hence, we have
		$$
		\langle B_{11}\varphi,\psi\rangle
		=
		\mu^2\int_{\R^N}
		r\ln^2r\,\widehat\varphi\,
		\overline{\widehat\psi}\,d\xi.
		$$
		The eigenvalues of $B_{11}$ are therefore
		$\mu^2c_1,\ldots,\mu^2c_d$, in decreasing order.
		It follows that
		$$
		\frac{1}{1+\lambda^{s+\log}_{m+j-1,2}(\Omega)}
		=
		\mu+t\mu^2c_j+O(t^2).
		$$
		Taking reciprocals and using $\mu^{-1}=1+\Lambda$ gives
		$$
		\lambda^{s+\log}_{m+j-1,2}(\Omega)
		=
		\Lambda-tc_j+O(t^2).
		$$
		This proves~\eqref{eq:eigenvalue-quadratic-remainder}
		and completes the proof.
\end{proof}}

\begingroup\color{newgreen}
\section{First-order laws for every level}\label{S:fo}
Theorems~\ref{v:rate}, \ref{v:zero-law} and \ref{v:firstp} give first-order laws for $k=1$, for all $k$ if $p=2$, and at $p=2$ for the lowest and the highest level of a multiple eigenvalue. In this section we treat every level. In general we obtain bounds for the difference quotients by the extreme values of the first-order functional over the eigenfunctions at the level. If the eigenfunction is unique up to sign, the two bounds agree and give an exact law. We also treat the intermediate levels of a multiple eigenvalue as $p\to2$. Throughout, $\Omega$ is a bounded Lipschitz domain, $p>1$ and $k\ge1$.

For the first eigenvalue of the local $p$-Laplacian on a bounded $C^{1,\beta}$ domain, Barbatis and Lamberti \cite[Theorem 9]{bl}
proved $C^1$ dependence on $p$, with a formula for the derivative. Bobkov \cite[Lemma 2.4]{bobkov} extended this to rectangles. At
the double second eigenvalue of the Laplacian on the square he compared the derivatives in $p$ at $p=2$ of two branches with different
symmetry \cite[Lemma 2.7]{bobkov} and found that the branches separate. This is the mechanism of Theorem~\ref{fo:t-split} below in one
example of multiplicity two; there is no expansion of the genus levels there.

\subsection{Results}\label{sec:fores}
Let $U=((0,\frac12)\cup(\frac12,1))\times(1,\infty)$ and, for $a=(s,p)\in U$, let $K_k(a)$ be the set of the
eigenfunctions $u$ of $Q_{s,p}$ with eigenvalue $\lambda^{s+\log}_{k,p}(\Omega)$ and $\norm u_p=1$. It is symmetric, nonempty and compact. For $e=(e_1,e_2)\in\R^2$ let
$\mathcal L_e=e_1\dot{\mathcal R}_s+e_2\dot{\mathcal R}_p$, with $\dot{\mathcal R}_s,\dot{\mathcal R}_p$ as in Section~\ref{sec:lip}.

\begin{theorem}[Every level, interior parameters]\label{fo:t-int}
Let $a_0\in U$, $k\ge1$, $e\in\R^2$ and write $\lambda_k(s,p)=\lambda^{s+\log}_{k,p}(\Omega)$. Then
\begin{equation}
 \min_{K_k(a_0)}\mathcal L_e\le\liminf_{\vartheta\downarrow0}\frac{\lambda_k(a_0+\vartheta e)-\lambda_k(a_0)}\vartheta
 \le\limsup_{\vartheta\downarrow0}\frac{\lambda_k(a_0+\vartheta e)-\lambda_k(a_0)}\vartheta\le\max_{K_k(a_0)}\mathcal L_e .\label{fo:e-int}
\end{equation}
Consequently:
\begin{enumerate}
\item[(i)] if the eigenfunction with eigenvalue $\lambda_k(a_0)$ at the parameter $a_0$ is unique up to sign, $K_k(a_0)=\{\pm u\}$, then $\lambda_k$ is differentiable at $a_0$ with gradient $(\dot{\mathcal R}_s(u),\dot{\mathcal R}_p(u))$;
\item[(ii)] $\lambda_k$ is differentiable at almost every point of $U$, and there its gradient lies in the convex hull of $\{(\dot{\mathcal R}_s(u),\dot{\mathcal R}_p(u)):u\in K_k(a_0)\}$.
\end{enumerate}
\end{theorem}
We derive the explicit gradient in (i) only under the uniqueness assumption, and only for $0<s<1$, $s\ne\frac12$.

\begin{corollary}[Monotonicity in $s$ for $p$ near $2$]\label{fo:c-mono}
Let $J$ be a compact interval in $(0,\frac12)$ or in $(\frac12,1)$ and $k\ge1$. There is $\theta=\theta(J,k,N,\Omega)>0$ such that for
$|p-2|<\theta$ the function $s\mapsto\lambda^{s+\log}_{k,p}(\Omega)$ is strictly increasing on $J$.
\end{corollary}
Monotonicity across $s=\frac12$ fails in general for $p\ne2$, because of the normalization. At $s=\frac12$ the constant $C_{N,s,p}$ of \eqref{e:2.1} passes to a second branch, which is the first one multiplied by $\mathfrak r_p=\sqrt\pi/(2\Gamma(\frac{p+1}2))$. This factor does not depend on $s$, so $\lambda^{s+\log}_{k,p}(\Omega)$ is multiplied by $\mathfrak r_p$ there. For $p>2$ we have $\mathfrak r_p<1$, and a positive level drops at $s=\frac12$. For $p_\circ<p<2$, with $p_\circ\approx1.847$ from Section~\ref{S:2}, $\mathfrak r_p>1$, and a negative level drops.

For $s=0$ let $K_k^0$ be the set of the normalized eigenfunctions of $Q_{0,p}$ for $\lambda^{\log}_{k,p}(\Omega)$, that is, of the solutions of
\eqref{e:5.5}, and let $S_0$ be the functional \eqref{e:S0}. We recall that $p_*=4-2\sqrt2$.

\begin{theorem}[Every level as $s\downarrow0$]\label{fo:t-zero}
\begin{enumerate}
\item[(i)] For every $p>1$ and $k\ge1$, $S_0$ attains its minimum in $(-\infty,\infty]$ on $K^0_k$ and
\[
 \liminf_{s\downarrow0}\frac{\lambda^{s+\log}_{k,p}(\Omega)-\lambda^{\log}_{k,p}(\Omega)}s\ge\min_{K_k^0}S_0 .
\]
\item[(ii)] If $p_*<p<4$, then $S_0$ is finite and continuous on $K^0_k$ and
\[
 \limsup_{s\downarrow0}\frac{\lambda^{s+\log}_{k,p}(\Omega)-\lambda^{\log}_{k,p}(\Omega)}s\le\max_{K_k^0}S_0 .
\]
\end{enumerate}
In particular, if $p_*<p<4$ and $K_k^0=\{\pm u\}$, then $\lambda^{s+\log}_{k,p}(\Omega)=\lambda^{\log}_{k,p}(\Omega)+s\,S_0(u)+o(s)$.
\end{theorem}
The two bounds agree exactly when $S_0$ is constant on $K_k^0$.

For $s=1$ let $S$ be the functional of Theorem~\ref{i:rate}, and for $C_*>0$ let $K_k^1(C_*)$ be the set of all $u\in X_{1,p}(\Omega)$ with $\norm u_p=1$,
$Q_{1,p}(u)=\Lambda_{k,p}(\Omega)$ that solve the endpoint equation at the level $\Lambda_{k,p}(\Omega)$ and satisfy
\begin{equation}
 \Theta_u(r)=\sup_{|y|\le r}\norm{V(\nabla u(\cdot+y))-V(\nabla u)}_2^2\le C_*r,\qquad0<r\le1 .\label{fo:e-reg1}
\end{equation}

\begin{theorem}[Every level as $s\uparrow1$]\label{fo:t-one}
Let $p>1$ and $k\ge1$. There is $C_*=C_*(N,p,\Omega,k)$ such that $K_k^1=K^1_k(C_*)$ is nonempty and compact in $W^{1,p}_0(\Omega)$, $S$ is continuous on it, and
\begin{equation}
 \min_{K_k^1}S\le\liminf_{s\uparrow1}\frac{\Lambda_{k,p}(\Omega)-\lambda^{s+\log}_{k,p}(\Omega)}{1-s}
 \le\limsup_{s\uparrow1}\frac{\Lambda_{k,p}(\Omega)-\lambda^{s+\log}_{k,p}(\Omega)}{1-s}\le\max_{K_k^1}S .\label{fo:e-one}
\end{equation}
In particular, if the solutions in $K_k^1$ are $\pm u$ only, then $\lambda^{s+\log}_{k,p}(\Omega)=\Lambda_{k,p}(\Omega)-(1-s)S(u)+o(1-s)$.
\end{theorem}

The last result concerns $p\to2$. Let $i$ be the cohomological index of Fadell and Rabinowitz \cite{fr}; $i(A)\le\operatorname{gen}(A)$. For an even continuous function $f$ on the unit sphere $S(E)$ of a space $E$ of dimension $d$ and $1\le j\le d$, we set
\[
 c_j(f)=\inf_{\operatorname{gen}(A)\ge j}\max_Af,\qquad c_j^*(f)=\inf_{i(A)\ge j}\max_Af ,
\]
over compact symmetric $A\subset S(E)$. Thus $c_j\le c_j^*$, $c_1=\min f$ and $c_d=\max f$, and if $f$ is a quadratic form these are its eigenvalues.

\begin{theorem}[Splitting of a multiple eigenvalue as $p\to2$]\label{fo:t-split}
Let $s\in(0,1)\setminus\{\frac12\}$ and let $\lambda=\lambda^{s+\log}_{m,2}(\Omega)=\dots=\lambda^{s+\log}_{m+d-1,2}(\Omega)$ have multiplicity exactly $d$, with eigenspace $E$. Let $f=\dot{\mathcal R}_p|_{S(E)}$. For $j=1,\dots,d$, as $p\downarrow2$,
\begin{equation}
 (p-2)\,c_j(f)-o(p-2)\le\lambda^{s+\log}_{m+j-1,p}(\Omega)-\lambda\le(p-2)\,c_j^*(f)+o(p-2),\label{fo:e-split}
\end{equation}
and as $p\uparrow2$ the same holds with $|p-2|$ and $-f$ in place of $p-2$ and $f$. We have $c_j(f)=c_j^*(f)$ for $j\in\{1,2,d-1,d\}$. So for these $j$, and for all $j$ if $d\le4$, the level has the exact first-order term $c_j(f)$ on the right and $-c_j(-f)$ on the left of $p=2$ (as one-sided derivatives in $p$).
\end{theorem}
For $j=1$ and $j=d$ this is Theorem~\ref{v:firstp}(ii). The levels $j=2,\dots,d-1$ are new.

\subsection{A deformation that stays near the critical set}
Let $X$ be one of the spaces $X_{s,p}(\Omega)$, $0<s<1$, $s\neq\frac12$, or $X_{0,p}(\Omega)$, let $Q$ be the corresponding energy, $\mathcal R(u)=Q(u)/\norm u_p^p$ and $\mathbb S_X=\{u\in X:\norm u_p=1\}$. The functional $\mathcal R$ is even, of class $C^1$ and constant on rays, its sublevels on $\mathbb S_X$ are bounded in $X$, and $Q|_{\mathbb S_X}$ satisfies the Palais--Smale condition. For $s>0$ this is Proposition~\ref{o:4.1}. For $s=0$ the same proof applies: by \eqref{e:cutR}, $Q_{0,p}=E_R-(p\ln R-\varrho)\norm\cdot_p^p$ with $E_R$ convex, $X_{0,p}(\Omega)$ is uniformly convex and embeds compactly into $L^p(\Omega)$ (Lemma~\ref{v:5.9}). Let $\lambda_k$ be the genus levels, and $K$ the compact set of the critical points of $Q|_{\mathbb S_X}$ with value $\lambda_k$.

\begin{lemma}\label{fo:l-def}
For every $d>0$ there are $\delta'>0$ and an odd map $\Xi:\{u\in\mathbb S_X:Q(u)\le\lambda_k+\delta'\}\to\mathbb S_X$, continuous in $X$, such that $Q(\Xi(u))\le Q(u)$, $\norm{\Xi(u)-u}_X\le d$, and
\begin{equation}
 \operatorname{dist}_X(\Xi(u),K)<4d\qquad\text{or}\qquad Q(\Xi(u))\le\lambda_k-\delta' .\label{fo:e-def}
\end{equation}
If $A\subset\mathbb S_X$ is compact and symmetric in $X$, $\operatorname{gen}(A)\ge k$ and $\sup_AQ\le\lambda_k+\delta'$, then there is $v\in A$ with
\begin{equation}
 \operatorname{dist}_X(v,K)<5d\qquad\text{and}\qquad Q(v)\ge\lambda_k .\label{fo:e-find}
\end{equation}
\end{lemma}
\begin{proof}
The first part is Steps 2 and 3 in the proof of Lemma~\ref{v:envelope}, which use only the listed properties, with $X$ in place of $W^{1,p}_0(\Omega)$. For the second, $\Xi(A)$ is compact and symmetric with genus at least $k$, so $Q(\Xi(v))\ge\lambda_k$ for some $v\in A$. By \eqref{fo:e-def} $\operatorname{dist}_X(\Xi(v),K)<4d$, and $\norm{\Xi(v)-v}_X\le d$. Finally $Q(v)\ge Q(\Xi(v))\ge\lambda_k$.
\end{proof}
The second part is what makes the lower bounds work: an almost optimal set for a \emph{nearby} functional contains a point that is close to $K$ and whose value for $Q$ is not below $\lambda_k$.

\subsection{\texorpdfstring{Interior parameters: proof of Theorem \ref{fo:t-int} and Corollary \ref{fo:c-mono}}{Interior parameters}}\label{sec:foint}
We use the notation of Section~\ref{sec:lip}: $\mathcal R_a$, $X_a$, the map $\mathcal S_a$ of Lemma~\ref{v:noloss}, and the sets $\mathcal C$ of Lemma~\ref{v:regdiff}. We write $\lambda_a=\lambda_k(a)$, $a_\vartheta=a_0+\vartheta e$, $p_0=p_{a_0}$, $\mathcal L=\mathcal L_e$ and $K=K_k(a_0)$. All functions $\mathcal S_{a_0}(u)$ and $\mathcal S_{a_\vartheta}(u)$, with $u$ in a fixed sublevel, and all elements of $K$ lie in one set $\mathcal C$ for $a_0$. On $\mathcal C$, $\mathcal L$ is continuous in $L^{p_0}$ and \eqref{e:taylor} holds. Closed subsets of $\mathcal C$ in $L^{p_0}$ are compact in $X_{a_0}$, since $\mathcal C$ is bounded in $W^{\sigma,p_0}(\R^N)$ for some $\sigma>s_{a_0}$.

\emph{The map $\mathcal S_{a_0}$ fixes $K$.} By Lemma~\ref{v:quasireg} each $u\in K$ satisfies $P_{a_0}(w)\ge P_{a_0}(u)-M_2\norm{w-u}_{p_0}$ for all $w\in X_{a_0}$, with $M_2$ independent of $u$. In Lemma~\ref{v:noloss} $M$ may be any sufficiently large number, so let $M\ge M_2$. Then $u$ itself minimizes $P_{a_0}(v)+M\norm{v-u}_{p_0}$, and since the minimizer is unique, $\mathcal S_{a_0}(u)=u$.

\emph{Upper bound.} Let $d>0$ and take $\vartheta$-dependent sets $A$, admissible for $\lambda_{a_0}$, with $\sup_AQ_{a_0}\le\lambda_{a_0}+\vartheta^2$. Let $\Xi$ denote the map of Lemma~\ref{fo:l-def} for $Q_{a_0}$, and put $B=\mathcal S_{a_0}(\Xi(A))$. The set $B$ lies in $\mathcal C$, does not contain $0$, and has genus at least $k$. Let $v=\mathcal S_{a_0}(u)\in B$, $u\in\Xi(A)$. If $Q_{a_0}(u)\le\lambda_{a_0}-\delta'$, then $\mathcal R_{a_0}(v)\le\lambda_{a_0}-\delta'$ and $\mathcal R_{a_\vartheta}(v)\le\lambda_{a_0}-\delta'+C\vartheta$. Otherwise $\operatorname{dist}_{X}(u,K)<4d$. On the relevant sublevel, which is compact in $L^{p_0}$, $\mathcal S_{a_0}$ is uniformly continuous in $L^{p_0}$ and fixes $K$, so $\operatorname{dist}_{L^{p_0}}(v,K)\le o_d(1)$, where $o_d(1)\to0$ as $d\to0$. Hence $\mathcal L(v)\le\max_K\mathcal L+o_d(1)$ and, by \eqref{e:taylor},
\[
 \mathcal R_{a_\vartheta}(v)\le\lambda_{a_0}+\vartheta^2+\vartheta\bigl(\max_K\mathcal L+o_d(1)\bigr)+C\vartheta^2 .
\]
After normalization $B$ is admissible for $\lambda_{a_\vartheta}$, as in the proof of Theorem~\ref{v:lip}. So $\limsup_{\vartheta\downarrow0}(\lambda_{a_\vartheta}-\lambda_{a_0})/\vartheta\le\max_K\mathcal L+o_d(1)$, and $d\to0$ gives the last inequality in \eqref{fo:e-int}.

\emph{Lower bound.} Let $A_\vartheta$ be admissible for $\lambda_{a_\vartheta}$ with $\sup Q_{a_\vartheta}\le\lambda_{a_\vartheta}+\vartheta^2$, and let $A'_\vartheta$ be the set of the functions $\mathcal S_{a_\vartheta}(u)$, $u\in A_\vartheta$, normalized in $L^{p_0}$. It lies in a set $\mathcal C$, it is compact in $X_{a_0}$, its genus is at least $k$, and $\mathcal R_{a_\vartheta}\le\lambda_{a_\vartheta}+\vartheta^2$ on it. By \eqref{e:taylor} and the Lipschitz bound of Theorem~\ref{v:lip}, $\sup_{A'_\vartheta}Q_{a_0}\le\lambda_{a_0}+C\vartheta$. By Lemma~\ref{fo:l-def}, for every $d$ and $\vartheta\le\vartheta(d)$ there is $v\in A'_\vartheta$ with $\operatorname{dist}_{X_{a_0}}(v,K)<5d$ and $\mathcal R_{a_0}(v)\ge\lambda_{a_0}$. Choosing $d=d(\vartheta)\to0$ slowly we get $v_\vartheta\in A'_\vartheta$ with $\operatorname{dist}(v_\vartheta,K)\to0$ and
\[
 \lambda_{a_\vartheta}+\vartheta^2\ge\mathcal R_{a_\vartheta}(v_\vartheta)\ge\mathcal R_{a_0}(v_\vartheta)+\vartheta\mathcal L(v_\vartheta)-C\vartheta^2\ge\lambda_{a_0}+\vartheta\bigl(\min_K\mathcal L-o(1)\bigr).
\]
This proves \eqref{fo:e-int}.

\emph{Consequences.} (i) If $K=\{\pm u\}$, all directional derivatives exist and are linear in $e$. A locally Lipschitz function with this property is differentiable. (ii) $\lambda_k$ is locally Lipschitz (Theorem~\ref{v:lip}), so Rademacher's theorem applies. At a point of differentiability \eqref{fo:e-int} says $\nabla\lambda_k\cdot e\le\max_{u\in K}(\dot{\mathcal R}_s(u),\dot{\mathcal R}_p(u))\cdot e$ for every $e$. The set of these vectors is compact, and a vector whose product with every $e$ is at most the support function of a compact set lies in its closed convex hull, which is the convex hull.\qed

\emph{Proof of Corollary \ref{fo:c-mono}.} For $p=2$ and an eigenfunction $u$, $\dot{\mathcal R}_s(u)=\int|\xi|^{2s}\ln^2|\xi|^2\,|\hat u|^2d\xi>0$. We claim that there are $\theta,c>0$ with $\dot{\mathcal R}_s\ge c$ on $K_k(s,p)$ for all $s\in J$, $|p-2|<\theta$. Otherwise there are $(s_j,p_j)\to(s_0,2)$, $s_0\in J$, and $u_j\in K_k(s_j,p_j)$ with $\limsup\dot{\mathcal R}_s(u_j)\le0$. By Theorem~\ref{v:stabef} a subsequence converges in $L^{2}$, inside one set $\mathcal C$, to some $u\in K_k(s_0,2)$, and $\dot{\mathcal R}_s(u_j)\to\dot{\mathcal R}_s(u)>0$, a contradiction. Here the parameter varies with $j$ too: by Lemma~\ref{v:regdiff}(ii) the first derivatives of $b\mapsto\mathcal R_b(v)$ are Lipschitz in $b$ near $(s_0,2)$, uniformly for $v\in\mathcal C$, and by Lemma~\ref{v:regdiff}(iii) they converge along $u_j\to u$ at the fixed parameter $(s_0,2)$. By \eqref{fo:e-int} with $e=(1,0)$ the lower right derivative of the Lipschitz function $s\mapsto\lambda^{s+\log}_{k,p}(\Omega)$ is at least $c$ on $J$, so the function is strictly increasing.\qed

\subsection{\texorpdfstring{The limit $s\downarrow0$: proof of Theorem \ref{fo:t-zero}}{The limit s to 0}}\label{sec:fozero}
We write $\lambda_0=\lambda^{\log}_{k,p}(\Omega)$, $K=K_k^0$.

\emph{(i)} Let $s\downarrow0$ and let $A_s$ be admissible for $\lambda^{s+\log}_{k,p}(\Omega)$ with $\sup_{A_s}Q_{s,p}\le\lambda^{s+\log}_{k,p}(\Omega)+s^2$. The set $A_s$ is compact in $X_{0,p}(\Omega)$, and by the kernel bound $K_{s,p}\ge(1-Cs)K_0$ on $|z|<1$ and the convergence of the levels, $\sup_{A_s}Q_{0,p}\le\lambda_0+o(1)$. Lemma~\ref{fo:l-def}, with $d=d(s)\to0$ slowly, gives $v_s\in A_s$ with $\operatorname{dist}_{X_{0,p}}(v_s,K)\to0$ and $Q_{0,p}(v_s)\ge\lambda_0$. So
\[
 \frac{\lambda^{s+\log}_{k,p}(\Omega)-\lambda_0}s+s\ge\frac{Q_{s,p}(v_s)-Q_{0,p}(v_s)}s .
\]
Along a sequence that realizes the lower limit on the left, we pass to a subsequence with $v_s\to u\in K$ in $X_{0,p}(\Omega)$ and almost everywhere. Then $P^{\rm near}_0(v_s)\to P_0^{\rm near}(u)$, and the lower limit of the right side is at least $S_0(u)$, by the argument with Fatou's lemma in the lower bound of Theorem~\ref{v:zero-law}, which uses only these two facts. The same argument with $u_j\in K$, $u_j\to u$ shows that $S_0$ is lower semicontinuous on the compact set $K$, with values in $(-\infty,\infty]$, so it attains its minimum.

\emph{(ii)} For $p=2$ the statement is contained in Proposition~\ref{v:zero-linear}: $S_0$ is the form $B$ there, $K$ is the unit sphere of the eigenspace, and all $b_j$ lie between the minimum and the maximum of $B$. Let $p\ne2$, and let $q,t,\rho=2/|p-2|,\beta,\ell_\tau,D_\tau,G_\tau$ be as in Lemmas~\ref{v:5.10} and \ref{v:5.multiscale}. Here $\rho>1$ and $\beta>2$, because $p_*<p<4$.

\begin{lemma}[Regularity of all eigenfunctions]\label{fo:l-reg0}
Let $p>1$, $p\ne2$. There is $C_K$ such that for $u\in K$ and small $\tau$
\[
 D_\tau(u)\le C_K\ell_\tau^{-1-\rho},\qquad\omega_u(r)^p\le C_K\bigl(1+\ln\tfrac1r\bigr)^{-\beta}\quad(0<r<1).
\]
\end{lemma}
\begin{proof}
With $E_R$ from \eqref{e:cutR} the equation of $u$ reads $E_R'(u)\varphi=\mu p\int g_p(u)\varphi\,dx$, $\mu=E_R(u)>0$. Let $g=G_\tau(u)$, so $\norm g_p=\norm u_p=1$. By convexity of $E_R$
\[
 E_R(g)-E_R(u)\ge\mu p\int g_p(u)(g-u)\,dx=-\mu\int\bigl(|g|^p-|u|^p-pg_p(u)(g-u)\bigr)dx .
\]
Let $p>2$. The last integral is at most $C\norm{g-u}_p^2\le CD_\tau^{2/p}$ by Lemma~\ref{v:5.10}. With the net loss estimate of that lemma, $c\,\ell_\tau D_\tau\le C(\tau+\epsilon^{t/2}+D_\tau^{2/p})$. Either the first two terms dominate, and the claim is clear, or $D_\tau^{1-2/p}\le C/\ell_\tau$, that is, $D_\tau\le C\ell_\tau^{-p/(p-2)}=C\ell_\tau^{-1-\rho}$. Let $p<2$. The last integral is at most $C\int\mathcal B(u,g)dx$, so $E_R(g)-E_R(u)+C\int\mathcal B(u,g)dx\ge0$, and \eqref{e:netsmall} with this $C$ gives $c\ell_\tau D_\tau\le C(\tau^{p/2}+\ell_\tau^{-\rho})$. The bound for $\omega_u$ follows from $\omega_u(\tau)\le CD_\tau^{1/t}$ and $\beta=p(1+\rho)/t$.
\end{proof}
Since $\beta>2$, Lemma~\ref{fo:l-reg0} gives a majorant for $(1+|\ln|z||)G_u(z)K_0(z)$ on $|z|<1$ that is integrable and independent of $u\in K$. So $S_0$ is finite and continuous on $K$ in $L^p$.

\emph{Multiscale competitors that move little.} Let $F_\tau$ be the maps in the proof of Lemma~\ref{v:5.multiscale} with their constants $A$ and $L_0$, and let $\mathcal T_J=F_{\tau_0}\circ\dots\circ F_{\tau_{J-1}}\circ G_{\tau_J}$ be the map of that lemma, $\tau_i=e^{-\ell_i}$, $\ell_i=2^iL_0$. For the step $F_{\tau_i}$ applied to $v$ let $g=G_{\tau_i}(v)$, $D_i=D_{\tau_i}(v)$ and let $\theta_i\in[0,1]$ be the coefficient there, so that $F_{\tau_i}(v)=f/\norm f_p$ with $f=(1-\theta_i)v+\theta_ig$, and $\theta_i>0$ only if $D_i\ge A\ell_i^{-1-\rho}$. We showed there that $Q_{0,p}(F_{\tau_i}(v))-Q_{0,p}(v)\le\theta_i\norm f_p^{-p}[\dots]$, where the bracket is
\[
 C(\tau_i+\epsilon^{t/2}+D_i^{2/p})-c\ell_iD_i\quad(p>2),\qquad C(\tau_i^{p/2}+\ell_i^{-\rho})-c\ell_iD_i\quad(p<2).
\]
If $\theta_i>0$, the positive terms are at most a small multiple of $\ell_iD_i$, once $A$ and then $L_0$ are large. We fix $A$ and $L_0$ so that the bracket is at most $-\frac c2\ell_iD_i$. Since $\norm f_p\le1$,
\begin{equation}
 Q_{0,p}(F_{\tau_i}(v))\le Q_{0,p}(v)-\tfrac c2\,\theta_i\ell_iD_i .\label{fo:e-strict}
\end{equation}
Moreover $\norm{F_{\tau_i}(v)-v}_p\le C\theta_i\norm{g-v}_p$, and on the fixed sublevel $\norm{G_{\tau_i}(v)-v}_p\le CD_i^{1/t}+C\tau_i\le C\ell_i^{-1/t}$ by the shell estimate for $D_\tau$.

\emph{Conclusion.} Let $s_n\downarrow0$ realize the upper limit in (ii), and choose $J_n$ with $\frac1{2s_n}<\ell_{J_n}\le\frac1{s_n}$. Let $A_n$ be admissible for $\lambda_0$ with $\sup_{A_n}Q_{0,p}\le\lambda_0+s_n^2$, let $\Xi$ be the map of Lemma~\ref{fo:l-def} for $Q_{0,p}$ and $d=d_n\to0$ (slowly, so that $s_n\le\delta'(d_n)^2$), and put $B_n=\mathcal T_{J_n}(\Xi(A_n))$. This set is admissible for $\lambda^{s_n+\log}_{k,p}(\Omega)$. So there is $u_n\in\Xi(A_n)$ with $a_n=\mathcal T_{J_n}(u_n)$ satisfying $Q_{s_n,p}(a_n)\ge\lambda^{s_n+\log}_{k,p}(\Omega)-s_n^2$. By Lemma~\ref{v:5.multiscale} and, since $\beta>2$, by the proof of Theorem~\ref{v:5.7},
\[
 Q_{0,p}(a_n)\le Q_{0,p}(u_n)+Cs_n^{\rho},\qquad Q_{s_n,p}(a_n)\le Q_{0,p}(a_n)+Cs_n .
\]
If $Q_{0,p}(u_n)\le\lambda_0-\delta'(d_n)$, then $\lambda^{s_n+\log}_{k,p}(\Omega)\le\lambda_0-\delta'(d_n)+Cs_n+s_n^2<\lambda_0-s_n^{1/2}/2$ for large $n$, which is impossible by (i) in Theorem~\ref{v:5.7}. So $\operatorname{dist}_{X_{0,p}}(u_n,K)<4d_n$, and along a subsequence $u_n\to u\in K$.

We show that $a_n-u_n\to0$ in $L^p$. Let $\theta_i,D_i$, $0\le i<J_n$, belong to the steps that lead from $G_{\tau_{J_n}}(u_n)$ to $a_n$. By \eqref{fo:e-strict} and the bound for the first step,
\[
 Q_{0,p}(a_n)\le\lambda_0+s_n^2+Cs_n^\rho-\frac c2\sum_{i<J_n}\theta_i\ell_iD_i .
\]
On the other hand, by the choice of $a_n$ and the lower bound in Theorem~\ref{v:5.7},
\[
 Q_{0,p}(a_n)\ge Q_{s_n,p}(a_n)-Cs_n\ge\lambda^{s_n+\log}_{k,p}(\Omega)-s_n^2-Cs_n\ge\lambda_0-C's_n .
\]
Hence $\sum_i\theta_i\ell_iD_i\le Cs_n$. As $\ell_iD_i\ge A\ell_i^{-\rho}$ if $\theta_i>0$, we get $\theta_i\le Cs_n\ell_i^\rho$, which tends to $0$ as $n\to\infty$ for each fixed $i$. The steps with $i\ge i_0$ and the map $G_{\tau_{J_n}}$ move the function by at most $C\sum_{i\ge i_0}\ell_i^{-1/t}\le C\ell_{i_0}^{-1/t}$ in total, and the steps with $i<i_0$ by at most $C\sum_{i<i_0}\theta_i\to0$. So $\limsup_n\norm{a_n-u_n}_p\le C\ell_{i_0}^{-1/t}$ for every $i_0$, and $a_n\to u$ in $L^p$.

 The functions $a_n$ satisfy $\omega_{a_n}(r)^p\le C(1+\ln\frac1r)^{-\beta}$ for $e^{-2\ell_{J_n}}\le r<1$ and $\norm{\nabla a_n}_p\le Ce^{\ell_{J_n}}$ with $C$ independent of $n$. For $|z|<e^{-2\ell_{J_n}}$ the energy is $O(e^{-p\ell_{J_n}})=o(s_n)$. For $e^{-2\ell_{J_n}}\le|z|<1$ we have $|K_{s_n,p}-K_0|\le Cs_n(1+\ln\frac1{|z|})K_0$, and $(1+\ln\frac1{|z|})^{1-\beta}K_0(z)$ is integrable because $\beta>2$. By dominated convergence, and uniform convergence in the far and mass terms,
\[
 \frac{Q_{s_n,p}(a_n)-Q_{0,p}(a_n)}{s_n}\longrightarrow S_0(u)\le\max_KS_0 .
\]
As $Q_{0,p}(a_n)\le\lambda_0+s_n^2+Cs_n^\rho$ with $\rho>1$, this proves (ii).\qed

\subsection{\texorpdfstring{The limit $s\uparrow1$: proof of Theorem \ref{fo:t-one}}{The limit s to 1}}\label{sec:foone}
The proof of Theorem~\ref{v:allrate} compares $Q_{s,p}$ and $Q_{1,p}$ with the ends of a path up to an error $C(1-s)$. We change the path so that both errors become $o(1-s)$. This needs two paths, one from below and one from above.

Let $t=1-s$, $x=x_t(r)=pt\ln\frac1r$, $b=b_{N,p}$, and $a,c,A,D_u,F_u,\Theta_u$ as in Section~\ref{S:6}. Let $g$ be the function of Section~\ref{sec:allrate}, so $g(x)=1-2x$ for $x\le\frac18$ and $\frac12\le g\le1$, and put
\[
 \omega^-_t(r)=g(x)-at(2-x)e^{-x},\qquad\omega_t^+(r)=\tfrac12\bigl(1+e^{-4x}\bigr)-at(2-x)e^{-x} ,
\]
\[
 \mathcal G^\pm_{t,\epsilon}(u)=(a-bt)E_p(u)+\frac c2\int_\epsilon^1\omega^\pm_tF_u\frac{dr}r-\frac c2\int_1^\infty\bigl(1-2t(a-p\ln r)\bigr)D_u\frac{dr}r .
\]
Let $\ell^\pm_\epsilon(t)$ be the $k$th genus levels on $\{u\in W^{1,p}_0(\Omega):\norm u_p=1\}$, and $\ell_0^\pm(t)$ those for $\epsilon=0$, over $L^p$-compact sets on which the functional is finite, as for $\Lambda_{k,p}(\Omega)$. Since $\omega_0^\pm=1$, $\ell^\pm_0(0)=\Lambda_{k,p}(\Omega)$. We take $0\le t\le t_0$ with $t_0$ small, so that $\frac14\le\omega_t^\pm\le2$ and $a-bt\ge\frac a2$ (we recall that $a>0$).

\emph{Step 1 (what carries over).} The coercivity estimate, the Palais--Smale condition and Lemma~\ref{v:critreg} hold for $\mathcal G^\pm_{t,\epsilon}$, uniformly in $t\le t_0$. Three things differ from Section~\ref{sec:allrate}: the weight $\omega$ on $(0,1)$ has values in $[\frac14,2]$ instead of $[\frac12,1]$, the coefficient of $E_p$ is $a-bt\in[\frac a2,2a]$ instead of $a$, and the term over $r\ge1$ has the weight $1-2t(a-p\ln r)$. This term is of class $C^1$ on $L^p$, since $\int_1^\infty r^{-p}(1+\ln r)\frac{dr}r<\infty$, so coercivity and the Palais--Smale condition follow as before. In the proof of Lemma~\ref{v:critreg} the following changes, in the notation used there. In Step 1 the coefficient of $\Pi_A$ is at least $\frac{ca}{4p}+\frac c2\int_m^1\omega\frac{dr}r$. The term over $r\ge1$ is at most $C\int_1^\infty(1+\ln r)|\Pi(r)|\frac{dr}r\le C\norm{u-w}_p\le C\eta$, because $|\Pi(r)|\le Cr^{-p}\norm{u-w}_p$ for $r\ge1$. In the integral over $(\epsilon,m)$ we use $\omega\le2$. In Step 4, $\int_m^1\omega\frac{dr}r\ge\frac L4$. Steps 2 and 3 do not contain the weight. So critical points with values in $[-M_0,M_0]$ satisfy $\Theta_u(r)\le C_*r$, with $C_*$ independent of $t$ and $\epsilon<\epsilon_0$. For fixed $\epsilon>0$ the argument in the proof of Lemma~\ref{v:envelope}, with separate upper and lower bounds for the derivative, gives: $\ell^\pm_\epsilon$ is Lipschitz, and where it is differentiable
\begin{equation}
 \min\partial_t\mathcal G^\pm_{t,\epsilon}\le\frac d{dt}\ell^\pm_\epsilon(t)\le\max\partial_t\mathcal G^\pm_{t,\epsilon}\quad\text{over the critical points with value }\ell_\epsilon^\pm(t).\label{fo:e-env}
\end{equation}
Indeed, Step 4 there with $h>0$ gives $\ell(t+h)\le\ell(t)+h(\max\partial_t\mathcal G+2\delta)$, and with $h<0$ it gives $\ell(t+h)\le\ell(t)-|h|(\min\partial_t\mathcal G-2\delta)$.

\emph{Step 2 ($\epsilon\downarrow0$).} For each $t\le t_0$, $\ell_\epsilon^\pm(t)\uparrow\ell_0^\pm(t)$. First, $\ell^\pm_\epsilon(t)\le\ell_0^\pm(t)$. Let $A$ be $L^p$-compact in the unit sphere with $\mathcal G^\pm_{t,0}\le M$ on $A$. By coercivity $E_p$ and $\int_0^1F_u\frac{dr}r$ are bounded on $A$, so $Q_{1,p}$ is bounded on $A$. By Theorem~\ref{o:6.3}(ii), $A$ lies in a compact subset of $W^{1,p}_0(\Omega)$, on which the topologies of $L^p$ and $W^{1,p}_0$ coincide. So $A$ is compact in $W^{1,p}_0(\Omega)$ and admissible for $\ell^\pm_\epsilon(t)$, and $\mathcal G^\pm_{t,\epsilon}\le\mathcal G^\pm_{t,0}$ because $F_u\ge0$. For the same reason $\ell_\epsilon^\pm(t)$ increases as $\epsilon\downarrow0$. Let $L$ be the limit, which is at most $\ell_0^\pm(t)<\infty$, and let $A_\epsilon$ be admissible with $\sup_{A_\epsilon}\mathcal G^\pm_{t,\epsilon}\le\ell^\pm_\epsilon(t)+\epsilon$. These sets lie in a bounded set of $W^{1,p}_0(\Omega)$, which is precompact in $L^p$. Along a sequence they converge in the Hausdorff distance of $L^p$ to a compact symmetric set $A_0$ in the unit sphere, and $\operatorname{gen}(A_0)\ge k$. For fixed $\epsilon'$ and $\epsilon<\epsilon'$, $\mathcal G^\pm_{t,\epsilon'}\le L+\epsilon$ on $A_\epsilon$. The functional $\mathcal G^\pm_{t,\epsilon'}$ is lower semicontinuous in $L^p$: by \eqref{e:Gsplit} it is a positive multiple of $E_p$ plus a functional that is continuous on $L^p$. So $\mathcal G^\pm_{t,\epsilon'}\le L$ on $A_0$, and $\epsilon'\downarrow0$ gives $\mathcal G^\pm_{t,0}\le L$ on $A_0$. Hence $\ell_0^\pm(t)\le L$.

\emph{Step 3 (upper path).} We show
\begin{equation}
 \lambda^{s+\log}_{k,p}(\Omega)\le\ell_0^+(t)+Ct^2 .\label{fo:e-up}
\end{equation}
As in Section~\ref{sec:rateall}, $rk_s(r)=\frac12\partial_s(C_{N,s,p}r^{pt})$ with $C_{N,s,p}=ct(1-at+O(t^2))$, and this may be differentiated. So, uniformly for $0<r\le1$,
\begin{equation}
 -rk_s(r)=\frac c2\bigl[(1-x)e^{-x}-at(2-x)e^{-x}\bigr]+O(t^2).\label{fo:e-ks}
\end{equation}
By $1-x\le e^{-x}$ and the inequality of the means, $(1-x)e^{-x}\le e^{-2x}\le\frac12(1+e^{-4x})$. Therefore $-rk_s\le\frac c2\omega_t^++Ct^2$ on $(0,1)$. The expansions of the coefficient of $E_p$ and of $k_s$ on $r\ge1$ in Step 5 of the proof of Theorem~\ref{v:rate} then give, for $\norm v_p=1$ and $\mathcal G^+_{t,0}(v)\le M$,
\[
 Q_{s,p}(v)\le\mathcal G^+_{t,0}(v)+Ct^2\Bigl(1+E_p(v)+\int_0^1F_v\frac{dr}r\Bigr)\le\mathcal G_{t,0}^+(v)+C_Mt^2 ,
\]
by coercivity. By Lemma~\ref{v:5.4} this proves \eqref{fo:e-up}.

\emph{Step 4 (lower path).} We show
\begin{equation}
 \ell_0^-(t)\le\lambda^{s+\log}_{k,p}(\Omega)+o(t)\qquad(t\downarrow0).\label{fo:e-low}
\end{equation}
Let $\norm u_p=1$ and $Q_{s,p}(u)\le M$, and let $R=e^{-1/(pt)}$, $\eta=R^{1/8}$, $b_h$ and $w_\eta$ be as in the proof of Lemma~\ref{v:twoends}(i), where $b_h$ is the mollification called $b$ there. That proof gives $\Theta_{b_h}(r)\le C/\ln\frac1r$ for $R\le r\le\eta_0$ and
\begin{equation}
 Q_{s,p}(w_\eta)\le Q_{s,p}(u)-\frac{c_2}t\Theta_{b_h}(\eta)+C\Theta_{b_h}(\eta)+C\int_\eta^1\Bigl(\frac\eta r\Bigr)^q\Theta_{b_h}(r)\frac{dr}r+Ct^2 .\label{fo:e-r3b}
\end{equation}
The integral is $O(t)$, but it is in fact $o(t)$ up to a term that the gain absorbs. Let $\delta>0$ and $H\ge1$. On $(\eta,2^H\eta)$, we use $\Theta_{b_h}(2r)\le4\Theta_{b_h}(r)$. On $(2^H\eta,\sqrt\eta)$, we use $\Theta_{b_h}\le Ct$, and on $(\sqrt\eta,1)$, we use $\Theta_{b_h}\le C$. The integral is at most $C_H\Theta_{b_h}(\eta)+C2^{-qH}t+C\eta^{q/2}$. We choose $H$ with $C2^{-qH}\le\delta$. For $t\le t(\delta)$, $\frac{c_2}{2t}$ exceeds all the constants $C$, $C_H$ that multiply $\Theta_{b_h}(\eta)$, so
\begin{equation}
 Q_{s,p}(w_\eta)\le Q_{s,p}(u)-\frac{c_2}{2t}\Theta_{b_h}(\eta)+2\delta t .\label{fo:e-gain2}
\end{equation}
We now compare $\mathcal G^-_{t,0}(w_\eta)$ with $Q_{s,p}(w_\eta)$. On $(\eta,1)$ we have $x\le\frac18$ and $(1-x)e^{-x}\ge(1-x)^2\ge1-2x=g(x)$, so $\frac c2\omega_t^-\le-rk_s+Ct^2$ by \eqref{fo:e-ks}. On $(0,\eta)$ both weights are bounded and $\int_0^\eta F_{w_\eta}\frac{dr}r\le C\Theta_{b_h}(\eta)+C\eta$. The other two terms agree up to $O(t^2)$. As $\int_0^1F_{w_\eta}\frac{dr}r\le C$ and $E_p(w_\eta)\le C$,
\[
 \mathcal G^-_{t,0}(w_\eta)\le Q_{s,p}(w_\eta)+C\Theta_{b_h}(\eta)+Ct^2\le Q_{s,p}(u)+3\delta t
\]
for small $t$, uniformly in $u$. Moreover $\norm{w_\eta}_p^p=1+O(\eta)$. The map $u\mapsto w_\eta/\norm{w_\eta}_p$ is odd and continuous. We apply it to an admissible set for $\lambda^{s+\log}_{k,p}(\Omega)$ on which $Q_{s,p}\le\lambda^{s+\log}_{k,p}(\Omega)+t^2$. As $\delta$ is arbitrary, \eqref{fo:e-low} follows.

\emph{Step 5 (limits of critical points).} Let $\tau_n\downarrow0$, $\epsilon_n\downarrow0$, and let $u_n$ be critical points of $\mathcal G^\pm_{\tau_n,\epsilon_n}$ with value $\ell^\pm_{\epsilon_n}(\tau_n)$. We claim that along a subsequence $u_n\to u$ in $W^{1,p}_0(\Omega)$ with $u\in K_k^1(C_*)$ and
\begin{equation}
 \partial_t\mathcal G^\pm_{t,\epsilon_n}\big|_{t=\tau_n}(u_n)\longrightarrow-S(u).\label{fo:e-minusS}
\end{equation}
By Step 1, $\Theta_{u_n}(r)\le C_*r$. As in the proof of Theorem~\ref{v:allrate}(iii), a subsequence converges in $W^{1,p}_0(\Omega)$ to a function $u$ that satisfies \eqref{fo:e-reg1}, with $\norm u_p=1$. For every $r$, $F_{u_n}(r)\to F_u(r)$, and $F_{u_n}(r)\le Cr$ by Lemma~\ref{v:incr}(ii). By dominated convergence $\mathcal G^\pm_{\tau_n,\epsilon_n}(u_n)\to Q_{1,p}(u)$, and the weak equation passes to the limit as there. The derivatives $\frac d{dt}\ell_\epsilon^\pm$ are bounded uniformly in $t$ and $\epsilon$ by \eqref{fo:e-env}, because
\[
 |\partial_t\omega^\pm_t(r)|\le C\bigl(1+\ln\tfrac1r\bigr)
\]
and $F_{u}(r)\le Cr$ at critical points; with Step 2 at $t=0$, $\ell^\pm_{\epsilon_n}(\tau_n)\to\Lambda_{k,p}(\Omega)$. So $Q_{1,p}(u)=\Lambda_{k,p}(\Omega)$ and $u\in K_k^1(C_*)$. At fixed $r$, $\partial_t\omega_t^\pm(r)\to-2a-2p\ln\frac1r=-2(a+p\ln\tfrac1r)$ as $t\downarrow0$, since $g'(0)=-2=\frac d{dx}\frac12(1+e^{-4x})|_{x=0}$. Dominated convergence gives
\[
 \partial_t\mathcal G^\pm_{\tau_n,\epsilon_n}(u_n)\to-bE_p(u)-c\int_0^1(a-p\ln r)F_u\frac{dr}r+c\int_1^\infty(a-p\ln r)D_u\frac{dr}r=-S(u).
\]
The same reasoning with $u_n\in K_k^1(C_*)$ shows that this set is compact and that $S$ is continuous on it. It is nonempty by the claim, as $\ell^\pm_{\epsilon}(0)$ is a critical value.

\emph{Step 6 (conclusion).} By \eqref{fo:e-env} and Step 5, for every $\delta>0$ there are $t_\delta,\epsilon_\delta>0$ such that for $\epsilon<\epsilon_\delta$ and almost every $t<t_\delta$
\[
 -\max_{K^1_k}S-\delta\le\frac d{dt}\ell^\pm_\epsilon(t)\le-\min_{K_k^1}S+\delta .
\]
We integrate from $0$ to $t$ and let $\epsilon\downarrow0$ with Step 2:
\[
 \Lambda_{k,p}(\Omega)-t\bigl(\max_{K^1_k}S+\delta\bigr)\le\ell_0^\pm(t)\le\Lambda_{k,p}(\Omega)-t\bigl(\min_{K^1_k}S-\delta\bigr).
\]
The upper bound for $\ell_0^+$ with \eqref{fo:e-up}, and the lower bound for $\ell_0^-$ with \eqref{fo:e-low}, give \eqref{fo:e-one}.\qed

\subsection{\texorpdfstring{Splitting as $p\to2$: proof of Theorem \ref{fo:t-split}}{Splitting as p to 2}}\label{sec:fosplit}
Let $a_0=(s,2)$, $e=(0,\pm1)$, $\mathcal L=\mathcal L_e$, so that $\mathcal L=\pm\dot{\mathcal R}_p$, and let $W$ be the span of the eigenfunctions with eigenvalues less than $\lambda$, $\dim W=m-1$. We use \eqref{e:taylor} and write $f_e=\mathcal L|_{S(E)}$.

\emph{Lower bound.} Let $A$ be admissible for $\lambda_{m+j-1}(a_\vartheta)$ with $\sup_AQ_{a_\vartheta}\le\lambda_{m+j-1}(a_\vartheta)+\vartheta^2$, and let $A'$ be the set of the functions $\mathcal S_{a_\vartheta}(u)$, $u\in A$, normalized in $L^2$. Then $\operatorname{gen}(A')\ge m+j-1$. Let $Z=\{v\in A':P_Wv=0\}$ with the $L^2$ projection $P_W$ onto $W$. A closed neighborhood of $Z$ in $A'$ has the genus of $Z$, and on the rest $P_W$ is an odd map to $W\setminus\{0\}$. So $m+j-1\le\operatorname{gen}(Z)+m-1$, that is, $\operatorname{gen}(Z)\ge j$. We write $v\in Z$ as $v=y+v_+$, $y\in E$, $v_+$ in the closed span of the eigenfunctions with larger eigenvalues. As in the proof of Theorem~\ref{v:firstp}(ii), $\lambda+\gamma\norm{v_+}_2^2-C\vartheta\le\lambda+C\vartheta$, so $\norm{v_+}_2^2\le C\vartheta$ on $Z$. Hence $y\ne0$, and $v\mapsto y/\norm y_2$ is an odd continuous map of $Z$ onto a compact symmetric subset of $S(E)$ of genus at least $j$. So there is $v\in Z$ with $f_e(y/\norm y_2)\ge c_j(f_e)$. By the uniform continuity of $\mathcal L$ on the compact set $\mathcal C\cap\{\norm v_2=1\}$ in $L^2$, $\mathcal L(v)\ge c_j(f_e)-o(1)$, and
\[
 \lambda_{m+j-1}(a_\vartheta)+\vartheta^2\ge\mathcal R_{a_\vartheta}(v)\ge\mathcal R_{a_0}(v)+\vartheta\mathcal L(v)-C\vartheta^2\ge\lambda+\vartheta\bigl(c_j(f_e)-o(1)\bigr).
\]

\emph{Upper bound.} Let $\delta>0$ and let $A\subset S(E)$ be compact and symmetric with $i(A)\ge j$ and $\max_Af_e\le c_j^*(f_e)+\delta$. We set
\[
 \Sigma=\{\cos\theta\,w+\sin\theta\,y:\ w\in S(W),\ y\in A,\ 0\le\theta\le\tfrac\pi2\}
\]
($\Sigma=A$ if $m=1$). This is the join of $S(W)$ and $A$, that is, the $(m-1)$-fold suspension of $A$. The index increases by one under each suspension \cite{fr,pao}, so $\operatorname{gen}(\Sigma)\ge i(\Sigma)\ge m+j-1$. $\Sigma$ is a compact subset of a finite dimensional space of eigenfunctions, so it lies in a set $\mathcal C$. For $u=\cos\theta\,w+\sin\theta\,y\in\Sigma$ we have $\mathcal R_{a_0}(u)\le\lambda-\gamma\cos^2\theta$. If $\cos^2\theta\ge C'\vartheta$ with $C'$ large, then $\mathcal R_{a_\vartheta}(u)\le\lambda-C\vartheta$ with $C\ge\max|f_e|$. Otherwise $u$ has distance $O(\vartheta^{1/2})$ from $y\in A$ and $\mathcal R_{a_\vartheta}(u)\le\lambda+\vartheta(c_j^*(f_e)+\delta+o(1))$. As $\Sigma$ is admissible for $\lambda_{m+j-1}(a_\vartheta)$ after normalization, the upper bound follows. This proves \eqref{fo:e-split} on both sides of $p=2$.

\emph{Equality.} It suffices to show for the given $j$ that a closed symmetric $A\subset S(E)=\mathbb S^{d-1}$ with $i(A)\le j-1$ has $\operatorname{gen}(A)\le j-1$. Let $\bar A=A/\{\pm1\}\subset\R P^{d-1}$ and let $w$ be the generator of $H^1(\R P^{d-1};\mathbb Z_2)$; $i(A)\le j-1$ means $w^{j-1}|_{\bar A}=0$ in \v Cech cohomology.

$j=1$: $A=\emptyset$. $j=2$: $w|_{\bar A}=0$ says that the double covering $A\to\bar A$ is trivial, so there is an odd map $A\to\{\pm1\}$. $j=d$: a set with $i(A)\le d-1$ is not the whole sphere, and projection from a missing pair $\pm x$ gives an odd map to $\R^{d-1}\setminus\{0\}$.

$j=d-1$, $d\ge4$: here $w^{d-2}|_{\bar A}=0$. By the exact sequence of the pair and duality, $H^{d-2}(\R P^{d-1},\bar A;\mathbb Z_2)\cong H_1(\R P^{d-1}\setminus\bar A;\mathbb Z_2)$, the class $w^{d-2}$ comes from a class in $H_1(\R P^{d-1}\setminus\bar A;\mathbb Z_2)$ whose image in $H_1(\R P^{d-1};\mathbb Z_2)$ is not $0$. So the open set $\R P^{d-1}\setminus\bar A$ contains a closed curve that is not contractible in $\R P^{d-1}$, and, by general position, a smoothly embedded one, $\kappa$. It is enough to find an odd map $\mathbb S^{d-1}\setminus\tilde\kappa\to\R^{d-2}\setminus\{0\}$, where $\tilde\kappa$ is the preimage of $\kappa$. If $d\ge5$, then homotopic embedded curves in the $(d-1)$-manifold $\R P^{d-1}$ are ambient isotopic, and $\kappa$ is homotopic to a projective line, since $\pi_1(\R P^{d-1})=\mathbb Z_2$. The isotopy lifts to odd maps of the sphere, and for a great circle the orthogonal projection onto the complement of its plane is such a map. If $d=4$, an odd map $\mathbb S^3\setminus\tilde\kappa\to\mathbb S^1$ exists if $w$, restricted to $M=\R P^3\setminus\kappa$, is the reduction of a class in $H^1(M;\mathbb Z)$, that is, if its integral Bockstein $\beta w\in H^2(M;\mathbb Z)$ vanishes. On $\R P^3$ the class $\beta w$ is the generator of $H^2(\R P^3;\mathbb Z)\cong\mathbb Z_2$, which is Poincar\'e dual to the generator $[\kappa]$ of $H_1(\R P^3;\mathbb Z)$. The Poincar\'e dual of $[\kappa]$ is the image of the Thom class in $H^2(\R P^3,\R P^3\setminus\kappa;\mathbb Z)$, and so its restriction to $M$ is $0$. For $d\le3$ the values $j=1,2,d$ cover all levels.\qed

\begin{remark}\label{fo:t-rem}
(a) The case $k=1$ of Theorem~\ref{fo:t-one} is weaker than Theorem~\ref{v:rate}, which identifies the limit as $\max S$ over the first minimizers. For $k\ge2$, if $S$ is not constant on $K_k^1$, Theorem~\ref{fo:t-one} gives bounds and not the existence of the limit. The same applies to Theorems~\ref{fo:t-int} and \ref{fo:t-zero}.
(b) The uniqueness of the eigenfunction up to sign is the nonlinear form of simplicity. For $p\neq2$ we do not know when it holds for $k\ge2$, not even for $p$ near $2$ at a simple eigenvalue of the linear problem. For the local $p$-Laplacian Bobkov \cite{bobkov} states that a simple eigenvalue at $p=2$ can be a common point of several branches of eigenvalues. For a fixed rectangle his proof separates the branches at some $p>2$, not at $p$ arbitrarily close to $2$, so it leaves open that they coincide for $p$ just above $2$.
(c) For $k\ge2$ and $p\ge4$ or $p\le p_*$ we do not know whether the upper bound in Theorem~\ref{fo:t-zero}(ii) holds, nor whether the error is of order $s$.
(d) For the interior range, Theorem~\ref{fo:t-int} at $p_0=2$ and a simple eigenvalue is Theorem~\ref{v:firstp}(ii).
\end{remark}
\endgroup

\section{Numerical experiments}\label{sec:num}

In this section, we complement our theoretical analysis
with numerical experiments on the interval $I=(0,1)$.
Our main objective is to examine how the convergence rates
and the first-order asymptotic laws established in the
preceding sections are reflected in the discrete problems.

First, we introduce our finite element approximation and
describe the treatment of the singular integrals. Then, we
investigate the behavior of the first variational level
as $s\downarrow0$ and $s\uparrow1$, its sensitivity to
variations of $p$ near $2$, and the effect of domain
dilations. Next, in the quadratic case, we examine the
first-order expansions of higher eigenvalues and the
resolvent. Finally, we illustrate the behavior of the
functional $S$ on a Gaussian test function.

We write $q_h(s,p)$ for the computed first level. At $s=0$ and $s=1$, we use the logarithmic and finite-part energies, respectively. For $p\ne2$, we report candidates for the first minimum. For $p=2$, we compute ordered eigenvalues directly.

\subsection{Discretization of the two energies}

Let $V_h$ consist of continuous piecewise affine functions on $n$ equal
cells of length $h=1/n$, vanishing at both ends and extended by zero.
We set $\displaystyle M_p(v)=\int_I |v|^p\,dx$. For $0<s<1$, we use $F_{s,p}(v)=C_{1,s,p}\displaystyle\int_0^\infty G_v(r)r^{-1-sp}\,dr$, where $G_v(r)=\displaystyle\int_{\mathbb R}|v(x+r)-v(x)|^p\,dx$, and $Q_{s,p}=\partial_s F_{s,p}$ on each branch. We approximate the first level by minimizing
$Q_{s,p}(v)/M_p(v)$ on $V_h\setminus\{0\}$. To treat the cancellation as
$s\uparrow1$, we integrate the singular contributions to $F_{s,p}$ before
differentiating their weights at fixed $v$.

\paragraph{Pairs in the same cell.}
Let us set $C=C_{1,s,p}$, $d=p(1-s)$ and $R=C/d$. For a nodal increment
$D_i=v(ih)-v((i-1)h)$, the contribution of the $i$th cell to $F_{s,p}$ is
$$
C\frac{|D_i|^p}{h^p}\int_0^h(h-r)r^{d-1}\,dr
=W_s|D_i|^p,\qquad W_s=\frac{R h^{1-sp}}{1+d}.
$$
The corresponding weight for $Q_{s,p}$ is
$$
W_s'=W_s\left(\frac{R'}{R}-p\ln h+\frac{p}{1+d}\right).
$$
For clarity, we use the normalization
$$
C_{1,s,p}=\frac{sp\,2^{2s-1}\Gamma((1+sp)/2)}{\sqrt\pi\,\Gamma(1-s)}
\begin{cases}
	1,&0<s<1/2,\\
	\sqrt\pi/(2\Gamma((1+p)/2)),&1/2<s<1.
\end{cases}
$$ On the upper branch, we have
$$
R=\frac{s\,2^{2s-2}\Gamma((1+sp)/2)}
{\Gamma((1+p)/2)\Gamma(2-s)}.
$$
Therefore, $R(1)=1$, $R'(1)=a_{1,p}$ and $C'(1)=-p$. In particular, the
diagonal weight at the endpoint is $h^{1-p}(a_{1,p}+p-p\ln h)$.
These limits give the finite part directly. Indeed, for each fixed
$v\in V_h$, $G_v(r)=|r|^p E_p(v)+O_v(|r|^{p+1})$ as $r\to0$.
The error comes from a set of length $O_v(|r|)$ near the nodes, including
the two endpoints, on which the Lipschitz bound applies.

\paragraph{Adjacent cells.}
We split the square of distances from the common node into two triangles.
Writing the distances as $(r,rz)$ and $(rz,r)$, with $0<r<h$ and
$0<z<1$, gives the following contribution to $F_{s,p}$ after integration in $r$:
$$
\frac{C h^{1-sp}}{1+d}
\int_0^1\frac{|D_i+zD_{i+1}|^p+|zD_i+D_{i+1}|^p}
{(1+z)^{1+sp}}\,dz .
$$
Here and below, we count each unordered cell pair once, in accordance
with the factor $1/2$ in the double integral.

\paragraph{Exterior and remaining integrals.}
The interaction with $\mathbb R\setminus I$ contributes
$$
\frac{C}{sp}\int_0^1 |v(x)|^p
\bigl(x^{-sp}+(1-x)^{-sp}\bigr)\,dx
$$
to $F_{s,p}$. The first term on the first cell equals
$C h^{1-sp}|D_1|^p/[sp(1+d)]$, with the analogous expression on the right.
We apply Gauss--Legendre quadrature with $m=8$ points per variable to the
remaining integrals, including the mass and the separated cell pairs.
For each weight $Cw(s)$ we use $C'w+Cw'$ for the logarithmic energy,
with $C'=dR'-pR$. This avoids subtracting two nearly equal fractional
energies. We denote the computed quotients by a subscript $h$.

\paragraph{Minimization and checks.}
We use BFGS with the gradient obtained from
$(|z|^p)'=p|z|^{p-2}z$, interpreted as zero at the origin.
To reduce the effect of high frequencies we write
$$v(ih)=\sum_{j=1}^{n-1} y_j j^{-s}\sin(ij\pi/n).$$
By homogeneity we set $y_1=1$, which parametrizes directions with
nonzero first sine coefficient. We start with the first sine mode.
For the endpoint profiles and the tests near $p=2$, we also use two perturbed initial profiles and retain the smallest quotient. Agreement across starts does not certify global minimality.

\paragraph{Gradient in nodal variables.}
Every quadrature term has the form $w_\nu |b_\nu^T U|^p$, where $U$ is the
vector of interior nodal values. A row $b_\nu^T$ evaluates a function or
a difference of two values. In particular at most four entries are
nonzero. With $A$ and $D$ two such sums and $J=A/D$, differentiation gives
$$
\nabla J(U)=\frac{p}{D(U)}\sum_\nu
(w_\nu^A-J(U)w_\nu^D)
|b_\nu^T U|^{p-2}(b_\nu^T U)b_\nu .
$$
Here, a missing weight is set to zero. The formula applies also to the
ratio of two energies used below. Homogeneity gives $U^T\nabla J(U)=0$.
The gradient in the free sine coordinates is the transpose of the
corresponding nodal map applied to $\nabla J$. For shifted numerators
$Q+bF$, we divide the objective by $\max(1,|b|)$ during optimization
and restore its scale afterwards. The stopping tolerance on the infinity
norm of the transformed gradient is $5\times10^{-6}$, with at most
400 iterations. The two additional initial triples $(y_2,y_3,y_4)$ are
$(0.28,-0.18,0.13)$ and $(-0.35,0.24,0.10)$.

\paragraph{Consistency checks.}
On a nonsymmetric profile with $n=16$ and $m=10$, we check both the order derivative and the directional derivative in the sine coordinates. For $p=1.8,3$ and $s=0.25,0.75,0.99$, the relative differences from centered differences with step $10^{-5}$ are below $10^{-8}$.

On $16$ cells we repeated the minimization with $m=4,8,16,32$.
Taking $m=32$ as reference and maximizing over $s=1/4,3/4,1$,
the relative differences for $m=8$ were $8.54\times10^{-8}$,
$3.14\times10^{-12}$ and $3.14\times10^{-9}$ for $p=1.8,2,3$,
respectively. These differences also include effects of optimization.
\paragraph{Quadratic benchmark.}
For $p=2$ we also solve the generalized eigenvalue problem using an
independent Toeplitz assembly. Its fractional matrix has entries
$$
(A_s)_{ij}=\frac{h^{1-2s}}{2\Gamma(4-2s)\cos(\pi s)}
\sum_{\ell=-2}^{2}c_\ell |i-j+\ell|^{3-2s},
\qquad (c_\ell)=(1,-4,6,-4,1).
$$
This follows by inserting the Fourier transforms of the hat functions
in the quadratic form after extension by zero.
For the first-level check, we evaluate $A_s'$ by Cauchy's formula with 64 equispaced points on
a circle of radius $0.12$, using the analytic continuation at $s=1$.
With the exact mass matrix, the relative discrepancy in the first
level was below $10^{-8}$ for $s=1/4,3/4,1$ on the tested meshes.

\subsection{First-order behavior at both endpoints}
First, we explain how we evaluate $Q_{0,p,h}$ directly. We factor $C_{1,s,p}=sp(1-s)A(s)$, where on the lower branch
$$
A(s)=\frac{2^{2s-1}\Gamma((1+sp)/2)}{\sqrt\pi\,\Gamma(2-s)}.
$$
Thus, $R=sA(s)$ and $C_{1,s,p}/(sp)=(1-s)A(s)$. We differentiate these products before setting $s=0$. In particular, we avoid evaluating $1/s$ in the exterior weights. At zero order, $F_{0,p}=M_p$ before quadrature. We evaluate the two boundary-cell tails analytically, as above.

For $e\in\{0,1\}$, let $\sigma_e=1-2e$ and $s=e+\sigma_e\delta$. We introduce
$$
D_{e,h}(\delta)=\frac{q_h(s,p)-q_h(e,p)}{\sigma_e\delta},
\qquad E_{e,h}(\delta)=|q_h(s,p)-q_h(e,p)|.
$$
We compare these quotients with the predictions of Theorems~\ref{v:zero-law} and~\ref{v:rate}. For the first level, the limiting coefficients involve $S_0$ at the normalized ground state and the maximum of $S$ over the endpoint minimizers, respectively.

\begin{figure}[!ht]
	\centering
	\includegraphics[width=.98\linewidth]{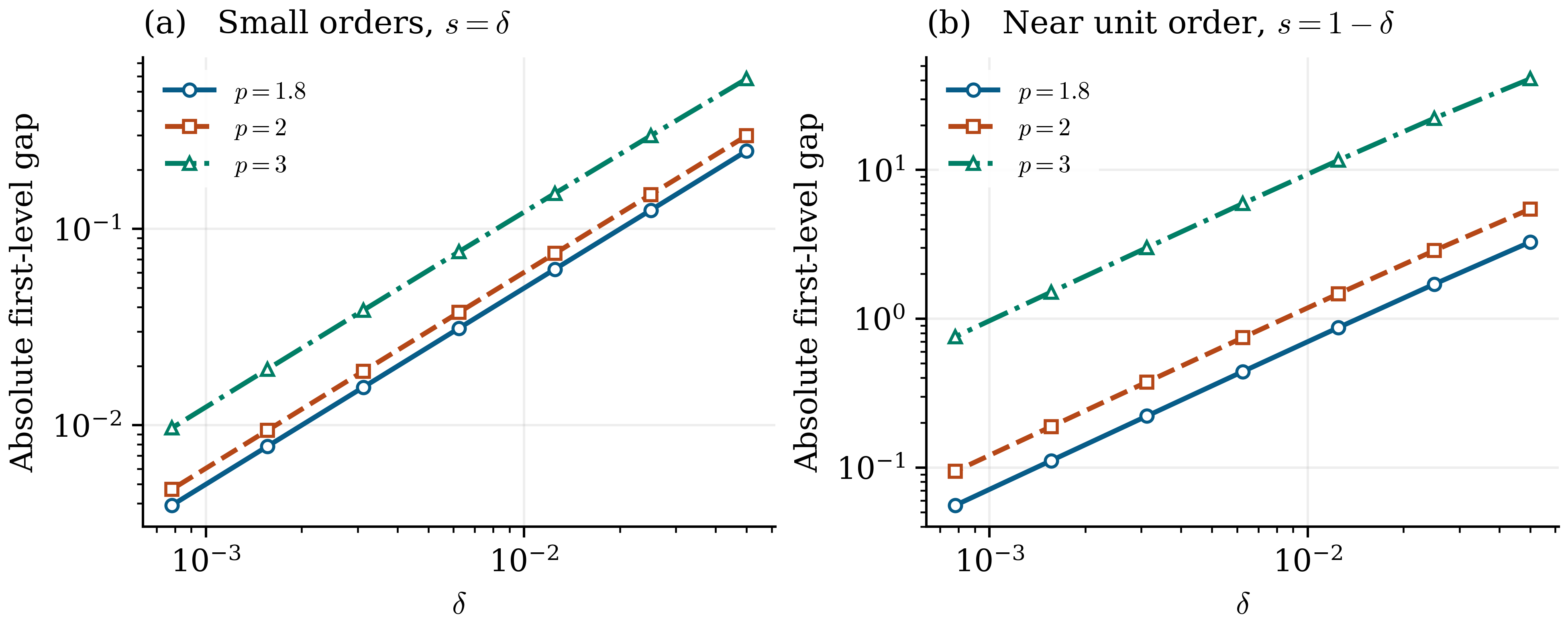}
	\caption{First-level gaps on $64$ cells. We halve $\delta$ from $0.05$ to $0.00078125$ and solve each problem on the same mesh.}
	\label{fig:plog-both}
\end{figure}

Next, we keep the computed endpoint profile $u_{e,h}$ fixed in the nodal basis. We denote by $d_{e,h}(a)$ the quotient above with both levels replaced by the Rayleigh quotients of this same function. Then, we approximate the derivative of the Rayleigh
quotient with respect to $s$ at the fixed endpoint profile
by Richardson extrapolation,
$$
c_{e,h}=2d_{e,h}(a/2)-d_{e,h}(a),
\qquad a=10^{-4}.
$$ This calculation requires no minimization at the displaced orders. We measure the observed order by $\alpha_h=\log_2(E_{e,h}(2\delta)/E_{e,h}(\delta))$.

\begin{table}[!ht]\centering
	\begin{tabular}{ccrrrr}\hline
		$e$ & $p$ & $q_h(e,p)$ & $D_{e,h}(\delta)$ & $c_{e,h}$ & $\alpha_h$\\\hline
		0&1.8&0.76034&4.99863&4.99945&0.9998\\
		0&2&0.71395&6.02796&6.03002&0.9995\\
		0&3&0.41459&12.36969&12.38654&0.9981\\
		1&1.8&21.83764&71.20743&71.30502&0.9980\\
		1&2&31.86966&120.61240&120.80930&0.9976\\
		1&3&153.51448&968.41123&971.11903&0.9960\\\hline
	\end{tabular}
	\caption{Reoptimized and fixed-profile slopes at $\delta=0.00078125$ on $64$ cells.}
	\label{tab:plog-orders}\end{table}

For $p=3$, the two observed orders are close to one, yet the slopes differ by a factor of about $78$. On $16$, $32$ and $64$ cells, the fixed-profile slopes are $12.387$, $12.386$ and $12.387$ at $s=0$, compared with $1029.19$, $987.66$ and $971.12$ at $s=1$. Thus, mesh refinement matters especially at unit order.

\subsection{Sensitivity at the quadratic exponent}
Now, we examine the dependence on $p$ in Theorem~\ref{v:firstp}. For $s=1/4,3/4$, we compute
$$
d^-_h(b)=\frac{q_h(s,2)-q_h(s,2-b)}{b},\qquad
d^+_h(b)=\frac{q_h(s,2+b)-q_h(s,2)}{b}.
$$
Let $v_h$ denote the computed profile at $p=2$ and let $J_{s,p,h}=Q_{s,p,h}/M_{p,h}$. To isolate the variation of the quotient, we keep $v_h$ fixed and evaluate
$$
c_h(b)=\frac{J_{s,2+b,h}(v_h)-J_{s,2-b,h}(v_h)}{2b}.
$$
Here we vary the normalization constant, the kernel, the powers of the increments and the mass.In particular, we also differentiate the denominator
to account for the dependence of the $L^p$ norm on $p$.

\begin{figure}[!ht]\centering
	\includegraphics[width=.98\linewidth]{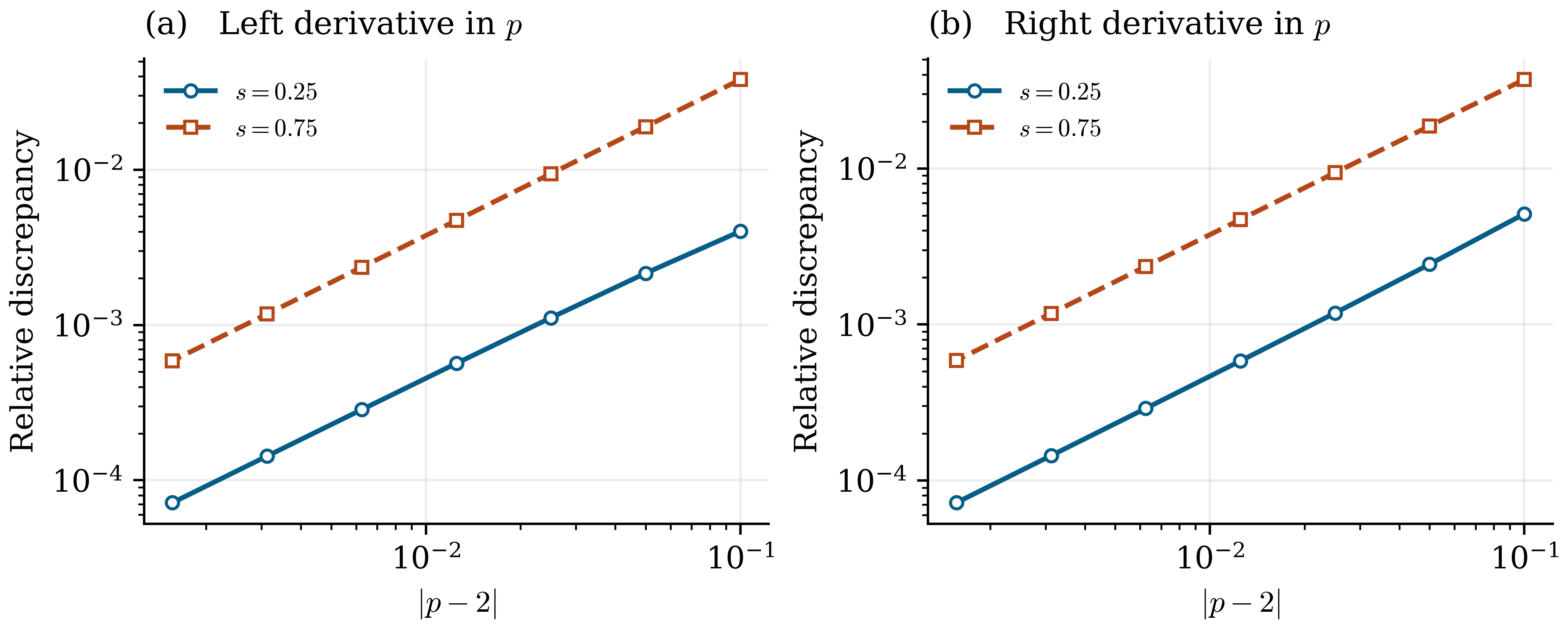}
	\caption{Relative differences $|d_h^\pm(b)/c_h(b)-1|$ on $32$ cells, with $b=0.1/2^j$ for $0\le j\le6$.}
	\label{fig:plog-pder}\end{figure}

At $b=0.0015625$, the left and right slopes are $1.12022$ and $1.12038$ for $s=1/4$, compared with $c_h(b)=1.12030$. For $s=3/4$, we obtain $16.05636$ and $16.07527$, compared with $16.06582$. The centered differences of the reoptimized values give $1.12030$ and $16.06582$, respectively. We restrict this test to the first level. It does not address the splitting of multiple eigenvalues.

\paragraph{Monotonicity on each branch.}
Then, we sample $s$ with step $0.05$ on $[0.10,0.45]$ and $[0.55,0.90]$ for $p=1.9,2,2.1$. On $32$ cells, all $42$ successive differences within these intervals are positive. The smallest increments are $0.29549$ and $1.02117$, respectively. This observation is consistent with Corollary~\ref{fo:c-mono}. The calculation gives no uniform neighborhood of $p=2$ and does not establish monotonicity between samples.

\paragraph{Crossing the normalization threshold.}
The two formulas for $C_{1,s,p}$ differ by a factor independent of $s$. Thus, the one-sided limits of the discrete energies at $s=1/2$ differ by the same factor. For $p=3$, we obtain
$$
\frac{q_h(1/2+10^{-5},3)}{q_h(1/2-10^{-5},3)}
\simeq 0.886311,\qquad \frac{\sqrt\pi}{2\Gamma(2)}\simeq 0.886227.
$$
This decrease explains why we examine monotonicity separately on the two branches.

\subsection{Dilation thresholds and sign changes}

We set $\alpha=sp$ for $s<1$ and $\alpha=p$ at the endpoint.
The change of variables from $(0,t)$ to $I$ gives the scaled first level
$$
H_h(b)=\inf_{0\ne v\in V_h}
\frac{Q_{s,p,h}(v)+bF_{s,p,h}(v)}{M_{p,h}(v)},
\qquad b=p\ln(1/t).
$$
Therefore, $H_h(b)$ approximates $t^\alpha$ times the first level on $(0,t)$.
Here, we use the parameter $b=p\ln(1/t)$, which is the
opposite of the parameter used in the proof of
Proposition~\ref{prop:threshold-stability}.
Both conventions yield the same dilation identity.
Since $F_{s,p,h}$ is positive on nonzero functions, the discrete
sign-change scale is characterized by
$$
T_h=\exp\left(\frac1p\inf_{0\ne v\in V_h}
\frac{Q_{s,p,h}(v)}{F_{s,p,h}(v)}\right).
$$
In particular, the threshold requires a separate minimization.
Evaluating both energies at a minimizer of $Q_{s,p,h}/M_{p,h}$ alone
would generally give only an upper estimate for $T_h$.

\begin{table}[!ht]
	\centering
	\begin{tabular}{r rr rr rr}
		\hline
		&\multicolumn{2}{c}{$s=1/4$}&\multicolumn{2}{c}{$s=3/4$}
		&\multicolumn{2}{c}{$s=1$}\\
		$n$ & $q_h$ & $T_h$ & $q_h$ & $T_h$ & $q_h$ & $T_h$\\ \hline
		16 & 3.68561 & 2.26582 & 36.14127 & 4.33447 & 156.32376 & 5.94780\\
		32 & 3.61060 & 2.24342 & 35.97459 & 4.32843 & 154.22583 & 5.80318\\
		64 & 3.57151 & 2.23156 & 35.88735 & 4.32601 & 153.51448 & 5.75460\\
		128 & 3.55151 & 2.22543 & 35.83998 & 4.32466 & 153.27788 & 5.73908\\ \hline
	\end{tabular}
	\caption{Computed first levels and sign-change scales for $p=3$.
		The last pair approximates $\Lambda_{1,3}$ and $T_{1,3}(I)$.}
	\label{tab:plog-mesh}
\end{table}

At $n=32$, doubling $m$ changed the values in Table~\ref{tab:plog-mesh}
by less than $10^{-7}$ in relative terms. The mesh effect is larger.
For example, the endpoint threshold decreases by about $0.27\%$ from
$64$ to $128$ cells. The digits displayed facilitate comparison between
meshes and do not represent certified continuum accuracy.

\begin{figure}[!ht]
	\centering
	\includegraphics[width=.98\linewidth]{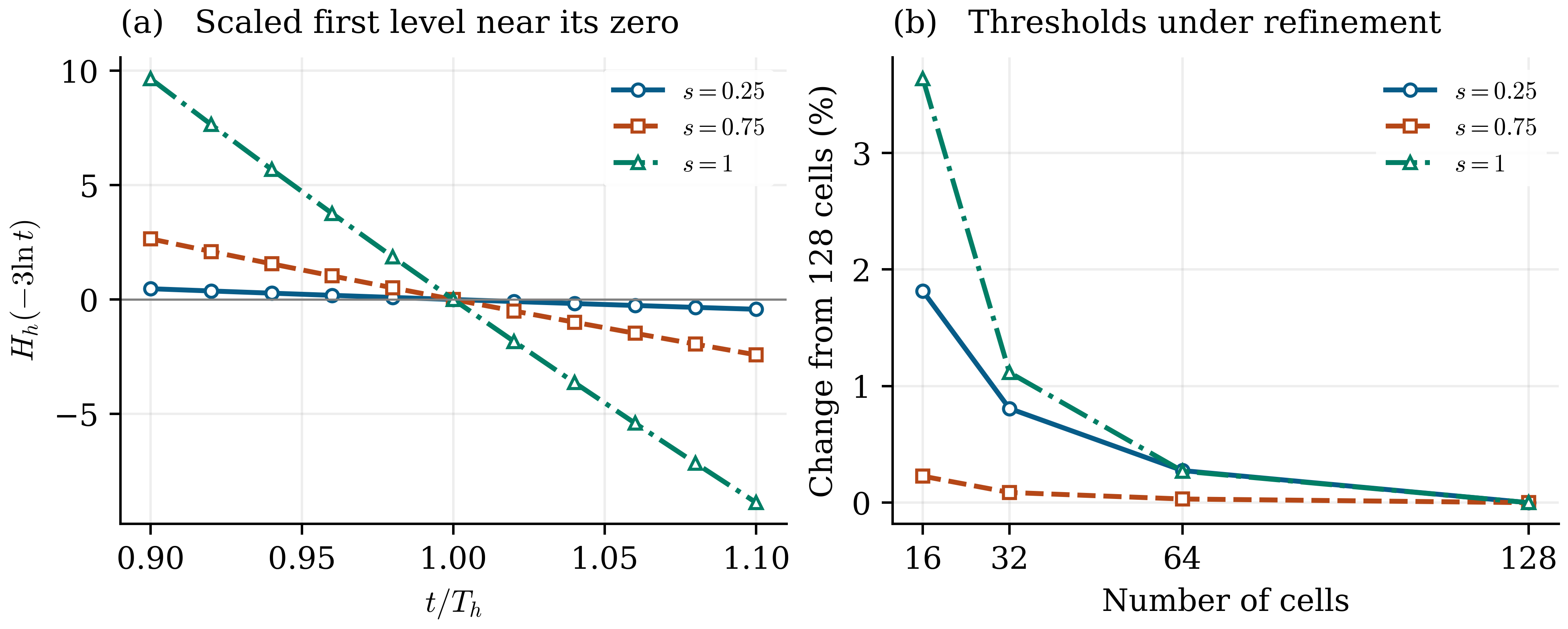}
	\caption{Left, $H_h(-3\ln t)$ on $32$ cells, sampled around each
		computed zero. Right, $100(T_h/T_{1/128}-1)$, with the finest mesh
		used only as a numerical reference.}
	\label{fig:plog-cross}
\end{figure}

For instance, at $s=1$ on $32$ cells, we obtain $H_h(-3\ln t)\simeq 1.8623$ at $t=0.98T_h$ and $-1.8316$ at $t=1.02T_h$. Thus, a change of only two percent on either side of the computed threshold already gives a clear change of sign.

\subsection{First-order coefficients for higher levels}
Now, we illustrate the first-order expansions established
in Theorem~\ref{v:1.11}(ii)--(iii) for higher eigenvalues
in the quadratic case. We use the same consistent mass matrix $M$ at both ends. Let $A_s$ denote the fractional matrix introduced above. For $e=0,1$, the discrete endpoint problem reads
$$
A'_e U_{k,e}=\lambda_{k,h}(e)M U_{k,e},\qquad U_{k,e}^T M U_{k,e}=1.
$$
For each simple discrete level, we differentiate the generalized eigenvalue equation and multiply on the left by $U_{k,e}^T$. By symmetry, the terms involving the derivative of the eigenvector cancel. Hence, we obtain
$$
c_{k,e,h}=\lambda'_{k,h}(e)=U_{k,e}^T A''_e U_{k,e}.
$$
We compute $A''_e$ independently of the parameter differences. More precisely, for each positive integer offset $j$ in the five-point stencil, we set
$$
f_j(s)=\frac{n^{2s-1}j^{3-2s}}{2\Gamma(4-2s)\cos(\pi s)},\qquad
b_j(s)=2\ln(n/j)+2\psi(4-2s)+\pi\tan(\pi s),
$$
where $\psi=\Gamma'/\Gamma$. Then, we apply the same stencil to
$$
f_j''(s)= f_j(s)\big[b_j(s)^2-4\psi'(4-2s)+\pi^2\sec^2(\pi s)\big],
\qquad f_0''(s)=0.
$$
We checked the separation of the first eleven discrete levels at each endpoint for $n=32,64,128,256$. For $k=1,2,5,10$, we evaluate
$$
r_{k,e,h}(\delta)=|\lambda_{k,h}(e+\sigma_e\delta)-\lambda_{k,h}(e)-\sigma_e\delta c_{k,e,h}|.
$$
\begin{figure}[!ht]\centering
	\includegraphics[width=.98\linewidth]{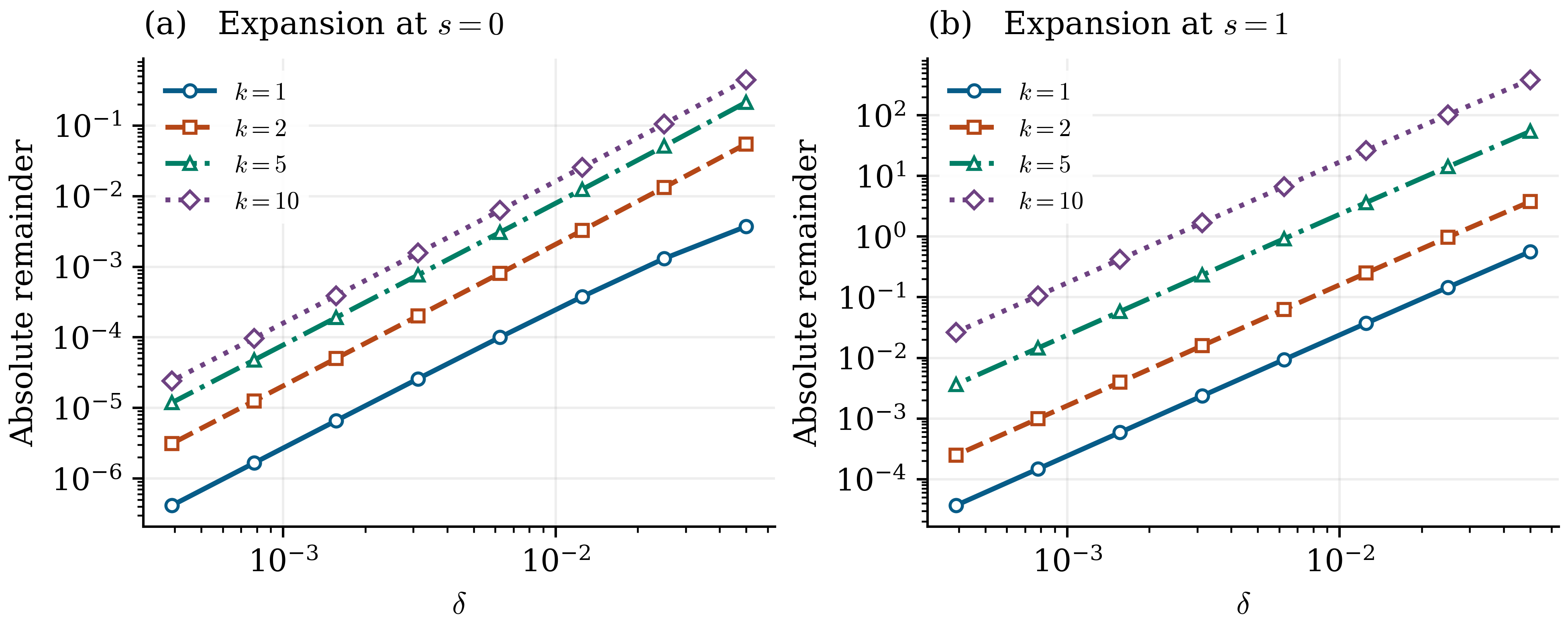}
	\caption{Remainder after subtracting the first-order term, with $p=2$ and $n=256$. We use $\delta=0.05/2^j$, $j=0,\ldots,7$.}
	\label{fig:plog-higher}\end{figure}

For $k=10$, the coefficients are $46.3881$ and $48756.69$ at $e=0$ and $e=1$, respectively. At the smallest step, the corresponding difference quotients are $46.4503$ and $48688.93$. The magnitude of the remainder depends strongly on the index. The observed quadratic behavior at zero order concerns the discrete matrices. We make no inference about a uniform second-order estimate as $h\downarrow0$.

\subsection{First-order expansion of the resolvent}
Now, we turn to the resolvent estimates of Section~\ref{S:9} with $\zeta=1$. The Euclidean norm of a
nodal vector depends on the basis. To measure the operator in the
discrete $L^2$ metric, we factor $M=LL^T$ and use the isometry $U\mapsto L^TU$.
In these coordinates, we define
$$
B_{s,h}=L^{-1}A_s'L^{-T},\qquad
R_{s,h}=(B_{s,h}+I)^{-1},\qquad
e_h(s)=\|R_{s,h}-R_{1,h}\|_2.
$$
Here $\|\cdot\|_2$ denotes the spectral norm.
To test Proposition~\ref{prop:resolvent-expansion}, we set
$$
D_h=L^{-1}A''_1 L^{-T},\qquad \mathcal B_h=R_{1,h}D_h R_{1,h}.
$$
Indeed, for $t=1-s$ we have $B_{1-t,h}=B_{1,h}-tD_h+O_h(t^2)$. Differentiating the inverse gives the positive sign in the expansion of the resolvent. Thus, we can compare $e_h(1-t)$ with
$$
\rho_h(t)=\|R_{1-t,h}-R_{1,h}-t\mathcal B_h\|_2.
$$
We compute $\mathcal B_h$ from the endpoint matrices alone, without fitting a slope to the measured gaps.
\begin{figure}[!ht]\centering
	\includegraphics[width=.98\linewidth]{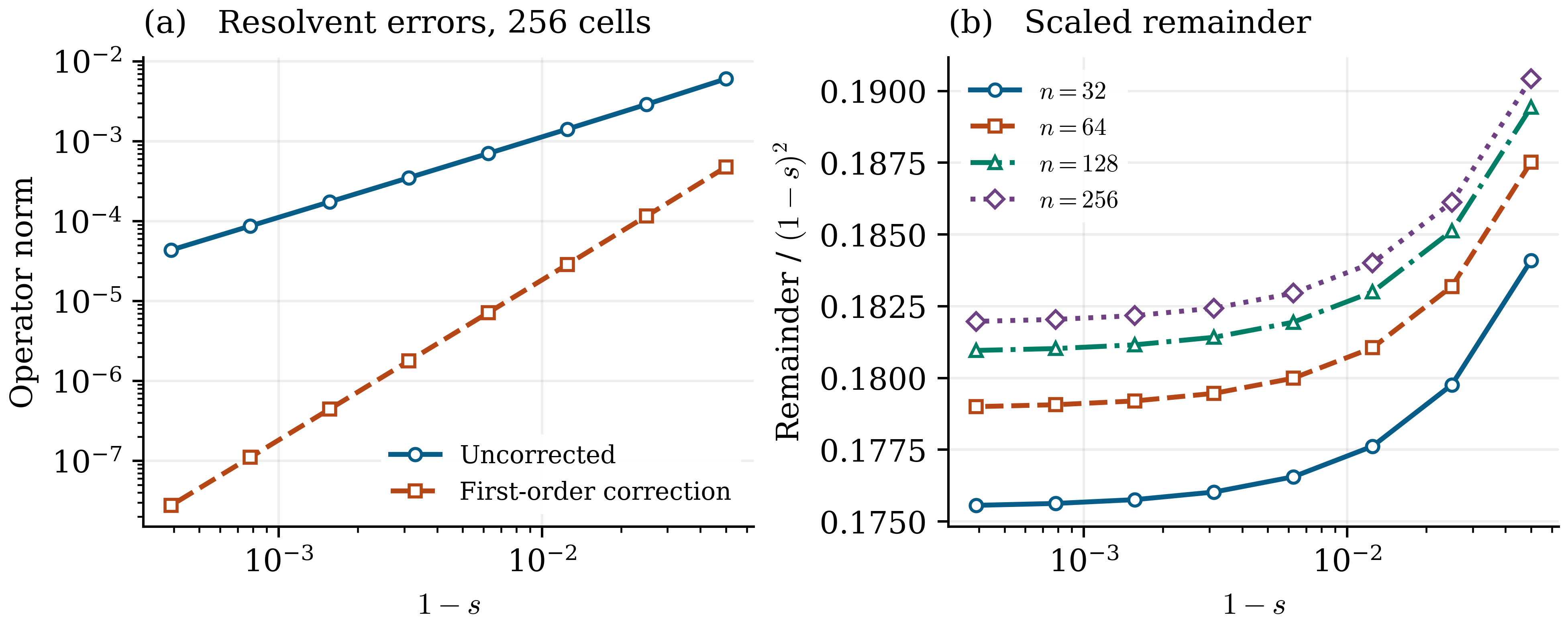}
	\caption{Effect of subtracting the first-order term and variation of $\rho_h(t)/t^2$ under mesh refinement.}
	\label{fig:plog-corrected}\end{figure}
\begin{table}[!ht]\centering
	\begin{tabular}{rrrr}\hline
		$t$ & $e_h(1-t)$ & $\rho_h(t)$ & $\rho_h(t)/t^2$\\\hline
		0.025 & $2.90185\times10^{-3}$ & $1.16329\times10^{-4}$ & 0.18613\\
		0.00625 & $7.03642\times10^{-4}$ & $7.14676\times10^{-6}$ & 0.18296\\
		0.0015625 & $1.74575\times10^{-4}$ & $4.44757\times10^{-7}$ & 0.18217\\
		0.000390625 & $4.35608\times10^{-5}$ & $2.77669\times10^{-8}$ & 0.18197\\\hline
	\end{tabular}
	\caption{Resolvent errors in the discrete $L^2$ metric on $256$ cells.}\label{tab:plog-corrected}
\end{table}
At the smallest step, the correction reduces the error by a factor of about $1570$. When we divide $t$ by four between two consecutive rows
of Table~\ref{tab:plog-corrected}, the uncorrected error
decreases by a factor close to four, whereas the corrected
error decreases by a factor close to sixteen. These computations illustrate the two orders on the discrete spaces.

Now, we compare the four meshes at $t=0.000390625$. For $n=32,64,128,256$, we obtain $\rho_h(t)/t^2\simeq 0.17556,0.17900,0.18096,0.18197$, respectively. These values vary by less than $4\%$ across the four meshes.

\subsection{A numerical example for the functional \texorpdfstring{$S$}{S}}\label{sec:numS}
Finally, we examine the sign of the functional $S$ in Theorem~\ref{v:rate}. To distinguish the behavior of $S$ on test functions from its behavior on first minimizers, we evaluate $S$ on $u(x)=e^{-x^2/2}$ on $\mathbb R$ for $p=3/2$. This Gaussian is not an endpoint eigenfunction on $I$.

First, we use symmetry about the midpoint of $x$ and $x+r$ to obtain
$$
E_p(u)=\left(\frac2p\right)^{(p+1)/2}\Gamma\left(\frac{p+1}2\right),\quad
D_u(r)=4\int_0^\infty\left[e^{-(y-r/2)^2/2}\frac{1-e^{-ry}}r\right]^pdy .
$$
Here $E_p(u)=\int_{\mathbb R}|u'|^p\,dx$ and $D_u(r)=2r^{-p}G_u(r)$. We evaluate $1-e^{-ry}$ using $-\operatorname{expm1}(-ry)$ to limit cancellation. With $a=a_{1,p}$ and $b=b_{1,p}$, we write $S(u)=T_1+T_2-T_3$, where
$$
T_1=b E_p(u),\quad T_2=p\int_0^1(a-p\ln r)(2E_p(u)-D_u(r))\frac{dr}{r},\quad
T_3=p\int_1^\infty(a-p\ln r)D_u(r)\frac{dr}{r}.
$$
Here $a=1+2\ln2+\tfrac p2\psi((1+p)/2)-\gamma_E$ and
$b=a^2+\tfrac{p^2}4\psi'((1+p)/2)-1-\pi^2/6$.

Then, we substitute $y=v^2$, $r=e^{-x}$ in $T_2$ and $r=e^z$ in $T_3$. We use composite Gauss--Legendre rules on $[0,6]$, $[0,20]$ and $[0,\ln30]$, with $24$, $40$ and $16$ equal panels, respectively. Beyond $r=30$, we replace $D_u(r)$ by $4\|u\|_p^p r^{-p}$ and integrate the resulting tail analytically. With $16$, $24$ and $32$ nodes per panel, we obtain the following values to six decimal places.
$$
T_1\simeq0.926213,\qquad T_2\simeq0.377818,\qquad
T_3\simeq1.326505,\qquad S(u)\simeq-0.022474.
$$
Since $\|u\|_p^p=\sqrt{2\pi/p}$, we obtain $S(u/\|u\|_p)\simeq-0.010981$. For $p=2$, the same calculation on the unnormalized Gaussian gives $0.829627$, in agreement with $\int_{\mathbb R}\xi^2\ln^2(\xi^2)e^{-\xi^2}\,d\xi$. The negative value for $p=3/2$ is a numerical observation. Agreement across the three quadrature rules tests the panel integration but does not certify the truncation error. The sign of $S$ on first minimizers remains a separate question.

\paragraph{Localization.}
Let $u_R=\chi(\cdot/R)u$ with $\chi\in C_c^\infty(\mathbb R)$ equal to one near zero. Then $u_R\to u$ in $W^{2,p}(\mathbb R)$. The estimate $\|r^{-1}(u_R(\cdot+r)-u_R)-u_R'\|_p\le r\|u_R''\|_p$ gives $0\le2E_p(u_R)-D_{u_R}(r)\le Cr$ for $r\le1$, while $D_{u_R}(r)\le Cr^{-p}$ for $r\ge1$, uniformly for $R\ge1$. Therefore, by dominated convergence, $S(u_R)\to S(u)$. If $S(u)<0$, the same sign persists for large $R$.

\subsection*{Concluding remarks on the numerical experiments}

Overall, our numerical experiments illustrate the theoretical
convergence rates and first-order asymptotic laws established
in the preceding sections. In particular, we observe nearly
linear convergence of the first variational level at both
endpoints, despite substantial differences in the magnitude
of the corresponding first-order coefficients. We also
illustrate the sensitivity of the eigenvalues to variations
of $p$ near $2$ and recover numerically the critical dilation
thresholds predicted by the theoretical analysis.

In the quadratic case, we observe a clear improvement in
the order of approximation of the resolvent after subtracting
the first-order correction, in agreement with the quadratic
remainder established in
Proposition~\ref{prop:resolvent-expansion}.

Finally, our experiments highlight the importance of
distinguishing the asymptotic behavior with respect to the
parameters from the effects of spatial discretization.
A rigorous analysis of the discretization error, particularly
its dependence on $s$ near both endpoints, remains an
interesting direction for future research.

\appendix
\begin{vadd}
\section{Regularity of the endpoint resolvent on Lipschitz domains}\label{S:10}\label{app:reg}
This appendix proves Theorem \ref{v:9.14}. We use the notation fixed at the beginning of Section~\ref{sec:rate2}, with $p=2$.

\begin{lemma}[Conjugation by diffeomorphisms]\label{o:10.1}\label{v:A.1}
Let $Y\in C_c^\infty(\mathbb R^N;\mathbb R^N)$, $\Phi_\tau=\mathrm{id}+\tau Y$ (a diffeomorphism for $|\tau|\le\tau_0$), $U_\tau u=u\circ\Phi_\tau^{-1}$. There are $C,\tau_0$ such that $a(U_\tau u)\le(1+C|\tau|)\,a(u)$ for $|\tau|\le\tau_0$ and $u\in H^1_{\log}$.
\end{lemma}

\emph{Proof.} Let $a_+(u)=\int r\ln(1+r)|\hat u|^2d\xi$. We start from the identities
\begin{rev}
\begin{align*}
 r\ln(1+r)&=\int_1^\infty\frac{r^2}{\lambda+r}\,\frac{d\lambda}{\lambda},\\
 \int\frac{r^2}{\lambda+r}|\hat u|^2d\xi
 &=\min_{G\in H^1(\mathbb R^N;\mathbb C^N)}
   \left\{\norm{\nabla u-G}_2^2+\frac1\lambda\norm{\nabla G}_2^2\right\}
   =:\Psi_\lambda(u).
\end{align*}
\end{rev}
The first one follows from $\frac r{\lambda(\lambda+r)}=\frac1\lambda-\frac1{\lambda+r}$. For the second one minimize over $\hat G(\xi)$ for each $\xi$; the minimizer is $\hat G=\frac\lambda{\lambda+r}\widehat{\nabla u}$, so $\norm G_2\le\norm{\nabla u}_2$. Hence $a_+(u)=\int_1^\infty\Psi_\lambda(u)\frac{d\lambda}\lambda$.

Let $G$ be the minimizer for $u$, and put $\tilde G=(D\Phi_\tau^{-T}G)\circ\Phi_\tau^{-1}$. Since $\nabla(U_\tau u)=(D\Phi_\tau^{-T}\nabla u)\circ\Phi_\tau^{-1}$, a change of variables gives
\[
 \norm{\nabla(U_\tau u)-\tilde G}_2^2\le(1+C|\tau|)\norm{\nabla u-G}_2^2,\qquad
 \norm{\nabla\tilde G}_2^2\le(1+C|\tau|)\norm{\nabla G}_2^2+C|\tau|\,\norm G_2^2,
\]
because the derivatives of $D\Phi_\tau^{-T}$ are $O(|\tau|)$. Using $\tilde G$ as a competitor for $U_\tau u$, we get $\Psi_\lambda(U_\tau u)\le(1+C|\tau|)\Psi_\lambda(u)+C|\tau|\lambda^{-1}\norm{\nabla u}_2^2$. We integrate against $d\lambda/\lambda$ over $(1,\infty)$:
\[
 a_+(U_\tau u)\le(1+C|\tau|)a_+(u)+C|\tau|\,\norm{\nabla u}_2^2 .
\]
Finally $m_1(r)=r\ln r=r\ln(1+r)-b(r)$ with $b(r)=r\ln(1+\frac1r)\in[0,1]$. As $\norm{U_\tau u-u}_2\le C|\tau|\,\norm{\nabla u}_2$ and $b(D)$ is bounded on $L^2$, the terms $\langle b(D)u,u\rangle$ and $\norm u_2^2$ change by at most $C|\tau|(\norm u_2^2+\norm{\nabla u}_2^2)$ when $u$ is replaced by $U_\tau u$. Since $a_+(u)\le a(u)+C\norm u_2^2$, $\norm{\nabla u}_2^2\le a(u)$ and $\norm u_2^2\le Ca(u)$, the claim follows. $\square$

\emph{Proof of Theorem \ref{v:9.14}.} Let $w=R_1f$, so $a(w,v)=\langle f,v\rangle$ for all $v\in X$, $a(w)=\langle f,w\rangle$, $\|w\|_2+\|\nabla w\|_2\le C\|f\|_2$.

\emph{Step 1 (energy of a one-sided difference).} Let $Y\in C_c^\infty$ and $\Phi_\tau=\mathrm{id}+\tau Y$ with $\Phi_\tau(\Omega)\subset\Omega$ for $0<\tau\le\tau_0$. Then $w_\tau=w\circ\Phi_\tau^{-1}$ vanishes off $\Omega$ and lies in $X$ by Lemma~\ref{v:A.1}, so it is an admissible test function and $a(w,w_\tau)=\langle f,w_\tau\rangle$. Hence, we get
\[a(w-w_\tau)=\bigl[a(w_\tau)-a(w)\bigr]+2\langle f,w-w_\tau\rangle\le C\tau a(w)+2\|f\|_2\|w-w_\tau\|_2\le C\tau\|f\|_2^2,\]
using $\|w-w_\tau\|_2\le C\tau\|\nabla w\|_2$. By $a\ge\|\nabla\cdot\|^2$: $\ \|\nabla(w-w_\tau)\|_2^2\le C\tau\|f\|_2^2$.

\emph{Step 2 (inward directions; the only place the boundary enters).} We cover $\overline\Omega$ by finitely many open sets $U_i$ in which, after a rotation, $\Omega\cap U_i=\{y_N>\varphi_i(y')\}\cap U_i$ with $\varphi_i$ $L_i$-Lipschitz (or $U_i\Subset\Omega$). The cone $V_i=\{v:v_N>L_i|v'|\}$ is open; we choose $v_{i,1},\dots,v_{i,N}\in V_i$ linearly independent. Moreover, we take a partition of unity $\psi_i$ and $\chi_i\in C_c^\infty(U_i)$, $0\le\chi_i\le1$, $\chi_i=1$ near $\operatorname{supp}\psi_i$. For $v\in V_i$, {\color{revisiongreen}$x\in\Omega\cap\operatorname{supp}\chi_i$ and uniformly small $\sigma\ge0$}, we have $x+\sigma v\in\Omega$, since $\varphi_i(x'+\sigma v')\le\varphi_i(x')+\sigma L_i|v'|<x_N+\sigma v_N$. Hence $\Phi_\tau=\mathrm{id}+\tau\chi_iv$ satisfies $\Phi_\tau(\Omega)\subset\Omega$ for small $\tau>0$, and Step 1 applies. Near $\operatorname{supp}\psi_i$, $\Phi_\tau$ is the translation by $\tau v$, and
\[\psi_iw-(\psi_iw)(\cdot-\tau v)=\psi_i(w-w_\tau)+\bigl(\psi_i-\psi_i(\cdot-\tau v)\bigr)w_\tau ,\]
so Step 1 and $\|w\|_{H^1}\le C\|f\|$ give, with $z=\psi_iw$ (extended by $0$) and $v=v_{i,j}$,
\[\int|1-e^{-i\tau v\cdot\xi}|^2\,|\xi|^2|\hat z|^2d\xi\le C\tau\|f\|_2^2\qquad(0<\tau\le\tau_0,\ j=1,\dots,N).\]

\emph{Step 3 (Fourier).} Let us fix $0<\gamma<1$. For a vector $v$ and $|v\cdot\xi|\ge1/\tau_0$, substituting $u=\tau|v\cdot\xi|$,
\[\int_0^{\tau_0}\tau^{-1-\gamma}|1-e^{-i\tau v\cdot\xi}|^2d\tau=|v\cdot\xi|^\gamma\int_0^{\tau_0|v\cdot\xi|}u^{-1-\gamma}|1-e^{-iu}|^2du\ge c_\gamma|v\cdot\xi|^\gamma,\]
with $c_\gamma=\int_0^1u^{-1-\gamma}|1-e^{-iu}|^2du>0$.
Since $v_{i,1},\dots,v_{i,N}$ is a basis, there is $c>0$ with $\max_j|v_{i,j}\cdot\xi|\ge c|\xi|$; we choose $R_0$ with $cR_0\ge1/\tau_0$. For $|\xi|\ge R_0$ some $j$ has $|v_{i,j}\cdot\xi|\ge1/\tau_0$, hence $|\xi|^\gamma\le C\sum_j\int_0^{\tau_0}\tau^{-1-\gamma}|1-e^{-i\tau v_{i,j}\cdot\xi}|^2d\tau$. We multiply the last display of Step 2 by $\tau^{-1-\gamma}$ and integrate over $(0,\tau_0)$; the right side is $C\|f\|^2\int_0^{\tau_0}\tau^{-\gamma}d\tau<\infty$ because $\gamma<1$. Therefore
\[\int_{|\xi|\ge R_0}|\xi|^{2+\gamma}|\hat z|^2d\xi\le C\|f\|_2^2,\qquad\int_{|\xi|<R_0}|\xi|^{2+\gamma}|\hat z|^2d\xi\le R_0^{\gamma}\|\nabla z\|_2^2\le C\|f\|_2^2,\]
i.e.\ $\psi_iw\in H^{1+\gamma/2}(\mathbb R^N)$ with norm $\le C\|f\|_2$. Summing over $i$ gives $w\in H^{1+\gamma/2}(\mathbb R^N)$ with the stated bound; $\varepsilon'=\gamma/2$. $\square$

\textbf{Remark.} The restriction $\gamma<1$, i.e.\ $\varepsilon'<\frac12$, matches the $H^{3/2-}$ regularity of the Dirichlet Laplacian on Lipschitz domains.
\end{vadd}

\color{black}

\end{document}